\documentclass[11pt]{article}

\usepackage[a4paper,hmargin=24mm,vmargin=22mm]{geometry}
\usepackage[T1]{fontenc}
\usepackage[utf8]{inputenc}
\usepackage{lmodern}
\usepackage{microtype}
\usepackage{amsmath,amssymb,mathtools,bm}
\usepackage{amsthm}
\usepackage{booktabs,array,multirow}
\usepackage{graphicx,float,placeins}
\usepackage{needspace,etoolbox}
\BeforeBeginEnvironment{theorem}{\Needspace{4\baselineskip}}
\BeforeBeginEnvironment{corollary}{\Needspace{4\baselineskip}}
\BeforeBeginEnvironment{proposition}{\Needspace{4\baselineskip}}
\BeforeBeginEnvironment{lemma}{\Needspace{4\baselineskip}}
\usepackage{enumitem}
\usepackage{tikz}
\usetikzlibrary{arrows.meta,positioning,calc,fit,matrix}
\usepackage[numbers,sort&compress]{natbib}
\definecolor{sea}{HTML}{075D59}
\definecolor{ink}{HTML}{193D55}
\usepackage[colorlinks=true,linkcolor=sea,citecolor=sea,urlcolor=sea]{hyperref}
\newcommand{\doi}[1]{\href{https://doi.org/#1}{doi: \nolinkurl{#1}}}
\usepackage[nameinlink,noabbrev]{cleveref}

\hypersetup{bookmarksnumbered=true,bookmarksopen=false}
\setlist[itemize]{leftmargin=*,topsep=3pt,itemsep=2pt}
\setlist[enumerate]{leftmargin=*,topsep=3pt,itemsep=2pt}
\AtBeginDocument{\setlength{\abovedisplayskip}{7pt plus 2pt minus 2pt}
\setlength{\belowdisplayskip}{7pt plus 2pt minus 2pt}
\setlength{\abovedisplayshortskip}{2pt plus 2pt}
\setlength{\belowdisplayshortskip}{5pt plus 2pt minus 2pt}}
\numberwithin{equation}{section}

\hypersetup{
  pdftitle={Internal Stability of Predictors with Arbitrarily Long Output Delays: How the Cost of Waiting Shapes Optimal Control},
  pdfauthor={Latchezar P. Tomov},
  pdfsubject={Internal stability, bounded control of integrator chains, variable output delays and measurement errors}
}

\newcommand{\maplink}[1]{\href{https://luchesart.github.io/Internal-Stability-of-Predictors-v3/}{#1}}
\newcommand{\leanlink}[1]{\href{https://github.com/luchesart/Internal-Stability-of-Predictors-v3/blob/main/Lean.zip}{#1}}
\hypersetup{bookmarksdepth=2,linktoc=all}
\newcommand{\proofdest}{}
\newcommand{\proofsource}[1]{\def\proofdest{#1}}
\newcommand{\proofanchor}[1]{\par\Needspace{4\baselineskip}\phantomsection\label{#1}}
\newcommand{\proofjump}{%
  \ifx\proofdest\empty\else
  \hspace{0.4em}\mbox{\normalfont\footnotesize\hyperref[\proofdest]{[Proof, p.~\pageref*{\proofdest}]}}\fi}
\newtheoremstyle{linked}{\topsep}{\topsep}{\itshape}{}{\bfseries}{}{.5em}%
  {\thmname{#1}\thmnumber{ #2}\thmnote{ \normalfont(#3)}.\proofjump}
\theoremstyle{linked}
\makeatletter
\newcommand{\compactcontents}{%
  \phantomsection\label{reader:contents}\pdfbookmark[1]{Contents}{contents}
  \begingroup
  \setcounter{tocdepth}{1}%
  \renewcommand*\l@section{\vskip 1.6pt plus .2pt\@dottedtocline{1}{0pt}{2.2em}}%
  \renewcommand*\l@subsection{\@dottedtocline{2}{2.2em}{3.35em}}%
  \small\setlength{\parskip}{0pt}\tableofcontents
  \endgroup}
\newcommand{\contentsgroup}[1]{\par\vspace{5pt}\noindent{\bfseries\color{ink}#1}\par\nobreak}
\makeatother

\newtheorem{theorem}{Theorem}[section]
\newtheorem{lemma}[theorem]{Lemma}
\newtheorem{mastertheorem}{Theorem}

\newtheorem{proposition}[theorem]{Proposition}
\newtheorem{corollary}[theorem]{Corollary}
\theoremstyle{definition}

\theoremstyle{remark}

\newcommand{\R}{\mathbb R}

\newcommand{\C}{\mathbb C}
\newcommand{\jj}{\mathrm j}
\newcommand{\diag}{\operatorname{diag}}
\newcommand{\col}{\operatorname{col}}
\newcommand{\spec}{\operatorname{spec}}

\newcommand{\norminf}[1]{\left\lVert #1\right\rVert_\infty}

\newcommand{\ep}{\varepsilon}
\newcommand{\cP}{\mathcal P}
\newcommand{\cI}{\mathcal I}
\newcommand{\cH}{\mathcal H}
\newcommand{\mass}[1]{\left\lVert#1\right\rVert_1}
\newcommand{\code}[1]{\texttt{\detokenize{#1}}}

\title{\vspace{-1.5em}\bfseries Internal Stability of Predictors\\
with Arbitrarily Long Output Delays\\[5pt]
{\normalfont\Large\itshape How the Cost of Waiting Shapes Optimal Control}}
\author{Latchezar P. Tomov\\[3pt]
\small Department of Informatics, New Bulgarian University, Sofia, Bulgaria\\
\small \href{mailto:lptomov@nbu.bg}{lptomov@nbu.bg}\quad
\href{https://orcid.org/0000-0003-1902-6473}{ORCID 0000-0003-1902-6473}}
\date{2 December 2026\quad $\cdot$\quad Revised 28 December 2026}
\begin{document}
\maketitle

\begin{abstract}
In my 2003 diploma thesis at the Technical University of Sofia I introduced the MIACE criterion for PID tuning. In 2007 in {\"O}rebro, I devised a predictor scheme that allowed me to raise the output delay from 8 to 100 seconds without losing stability. This scheme is very fruitful, as this paper shows, and its results have many applications.

For any hold period and scalar plant with a finite signed impulse measure of known nonzero gain, a single predictor setting with a first-order model tracks constants for every bounded sequence of measurement ages without knowing the bound. The absolute sum of each return row approaches its lower bound of $1/2$ uniformly in age, even for infinite memory without moment bounds. I prove internal exponential stability for exponentially stable $C_0$-semigroup realizations with bounded input and output operators.

For integrator chains the common input cancels from the prediction error. With exact delayed positions, arbitrary prehistory and an unknown constant delay, waiting out its known upper bound is minimax from rest. Yet the wait changes the best motion. MIACE squares the total error area, so each unit saved later is worth more. For a double integrator a single period can replace a finite stop by infinitely many crossings, even at zero actual delay.

For the triple integrator with bounded held jerk I construct an optimal input from any displacement at rest as a limit of finite convex problems with an explicit bound on the error in the value. For absolute error area alone, one starting distance gives a unique optimum with zero position at every tick from the third onwards. The particle keeps moving. Nearby, every finite stop still costs more. For alternating geometric motions the cost itself selects the sampling zero, at midpoints in even order and at ticks in odd order. Lean 4 proofs cover all 93 results and the numerical claims in 23 diagrams.

\end{abstract}


\par\medskip
\noindent{\color{ink}\rule{\linewidth}{0.6pt}}\par
\phantomsection\label{reader:example}\noindent\textbf{\color{ink}One period changes the optimum.}\quad
A double integrator starts from rest with unknown position in $[-x,x]$.
For plant gain $K$, input cap $U$ and period $H$, take $x=KUH^2/2$ and $\lambda=\alpha/H^4=1/20$.
The actual delay can be zero in both experiments.
\begin{center}
\small\renewcommand{\arraystretch}{1.2}
\begin{tabular*}{\linewidth}{@{\extracolsep{\fill}}lcl@{}}
\toprule
Information on the delay & Critical weight & Minimax motion at $\lambda=0.05$\\
\midrule
$D=0$ & $0.0365495\ldots$ & Two reversals, rest after four holds\\
$0\le\tau\le D$, $0<D\le H$ & $0.0740502\ldots$ & No finite motion attains the infimum\\
\bottomrule
\end{tabular*}
\end{center}
\noindent{\small
\hyperref[thm:cascade-opt]{Theorem~\ref*{thm:cascade-opt}} and
\hyperref[sec:signed-num]{the numerical comparison in \S\ref*{sec:signed-num}} give the two thresholds.
\hfill\hyperref[reader:contents]{Contents $\rightarrow$}}
\par\medskip
\centerline{\small\bfseries\maplink{Map and laboratory}\quad
{\color{ink}$\cdot$}\quad\leanlink{Lean 4 proofs}\quad{\color{ink}$\cdot$}\quad\hyperref[sec:verify]{Proof guide for all 93 results}}
\clearpage
\compactcontents
\clearpage
\section*{Main results}\label{reader:results}
\addcontentsline{toc}{section}{Main results}
\noindent
The same cancellation links prediction and optimal control. The plant and its model receive a common command, so their difference exposes any error that can persist. Two particles at different initial positions also receive a common command while their readings coincide. Their separation gives a lower bound on the cost of control.

\medskip\noindent\textbf{\color{ink}When does one predictor tuning suffice?}
Fix a hold period and a plant with a finite signed impulse measure of known nonzero mass. One tuning tracks constants for every bounded sequence of measurement ages, without knowing the age bound. The worst return gain approaches $1/2$ even without moments (Theorem~\ref{thm:measure-synthesis}). For strictly proper rational plants in minimal realization with nonzero gain, the exact boundary for internal exponential stability and tracking at all constant delays is the Hurwitz condition (Theorem~\ref{thm:fixed-plant-boundary}).

\medskip\noindent\textbf{\color{ink}What replaces the predictor for an integrator chain?}
During free motion a constant delay shifts the argument of a polynomial.
For a double integrator the slope still gives the velocity.
In any order, a single bounded law attains the optimal settling-time order $H+D+R_0$ for exact readings and an unknown constant delay. Here $H$ is the sampling period, $D$ the delay bound and $R_0$ the initial-state radius in time units defined by~\eqref{eq:time-radius}.
When ages vary within the bound and measurement errors are at most $\ep$, the same law achieves worst asymptotic position error $\ep$
(Corollary~\ref{cor:deadline-scale} and Theorem~\ref{thm:joint}).

\medskip\noindent\textbf{\color{ink}Why can waiting change the best motion?}
With exact readings, arbitrary prehistory, a known bound $D$ on a constant delay and initial rest at a position in $[-x,x]$, a controller can wait $w=\lceil D/H\rceil$ periods without sacrificing any attainable minimax bound.
The entire minimax problem reduces to a single motion from $x$.
If $A$ is its subsequent error area and $V$ its effort in normalized units, the squared cost is $(wx+A)^2+\lambda V^2$.
The term $2wxA$ makes every later reduction of the error area more valuable
(Theorem~\ref{thm:blind}).

\medskip\noindent\textbf{\color{ink}When does the optimum stop?}
For a double integrator with $0<x\le\kappa KUH^2$, $\kappa=0.706078\ldots$, the optimal motion passes through every finite reversal count as the effort weight decreases.
At the critical weight the unique relaxed optimum crosses the target infinitely often.
The transition price exceeds $1/12$ by an amount asymptotic to $\pi^2/(32j^2)$, whereas the weight interval selecting $j$ reversals has width of order $j^{-3}$
(Theorem~\ref{thm:cascade-opt} and Corollaries~\ref{cor:levels}, \ref{cor:passage-spacing}). At $x=4KUH^2$ a monotone optimum can disappear and then return as the weight increases (Theorem~\ref{thm:four}).

\par\medskip
\noindent{\color{ink}\rule{\linewidth}{0.55pt}}\par
\noindent\textbf{\color{ink}Which motion minimizes the cost?}\quad
In the example on page~\pageref{reader:example}, one wait moves the boundary past $\lambda=0.05$.
\begin{center}
\begin{tikzpicture}[x=1cm,y=1cm,font=\small]
  \definecolor{price}{HTML}{A14D20}
  \node[anchor=west,text=ink,font=\footnotesize\bfseries] at (0,0.54) {Wait};
  \node[anchor=west,text=ink,font=\footnotesize\bfseries] at (2.18,0.54) {Weight $\lambda$};
  \foreach \y/\w/\toStar/\toMono in {0/0/0.036549525861/0.083333333333,-1.05/1/0.074050245730/0.166666666667}{
    \node[anchor=west] at (0,\y) {$w=\w$};
    \begin{scope}[shift={(2.2,\y)}]
       \fill[ink!90] (0,-.17) rectangle ({62*\toStar},.17);
       \fill[sea!64] ({62*\toStar},-.17) rectangle ({62*\toMono},.17);
       \fill[ink!12] ({62*\toMono},-.17) rectangle (11.72,.17);
       \draw[ink,->] (11.72,0)--(12.14,0);
       \node[below,font=\footnotesize] at ({62*\toStar},-.17) {$\pgfmathprintnumber[fixed,precision=5]{\toStar}$};
       \node[below,font=\footnotesize] at ({62*\toMono},-.17) {$\pgfmathprintnumber[fixed,precision=5]{\toMono}$};
    \end{scope}
  }
  \draw[price,line width=1.1pt] (5.3,.32)--(5.3,-1.34);
  \node[above,text=price,font=\small\bfseries] at (5.3,.31) {0.05};
  \foreach \y in {0,-1.05}{\filldraw[fill=price,draw=white,line width=.6pt] (5.3,\y) circle (.085);}
  \foreach \x/\shade/\lab in {0/ink!90/Infinite reversals,4.35/sea!64/Rest with reversals,10.05/ink!12/Monotone optimum}{
    \fill[\shade] (\x,-2.16) rectangle ++(.36,.25);
    \node[anchor=west,font=\footnotesize] at (\x+.41,-2.035) {\lab};
  }
\end{tikzpicture}
\end{center}
\noindent{\small At the first boundary the motion reverses infinitely often. At the second a monotone motion is optimal. For the exact thresholds see Theorem~\ref{thm:cascade-opt} and~\eqref{eq:lambda-phase}.}

\medskip\noindent\textbf{\color{ink}Can every reading be zero while the particle is moving?}
From rest at distance $0.3367213948\ldots\,KUH^3$, the unique motion of least area for the triple integrator crosses the target at every tick from the third onwards (Figure~\ref{ic:fig:rest}). Theorems~\ref{ic:th:all} and~\ref{ic:th:full} give a finite computation with a prescribed value error for any starting distance. Theorem~\ref{ic:th:parity} explains how the cost selects a sampling phase.

\clearpage
\begin{figure}[H]
\centering
\includegraphics[width=.76\linewidth]{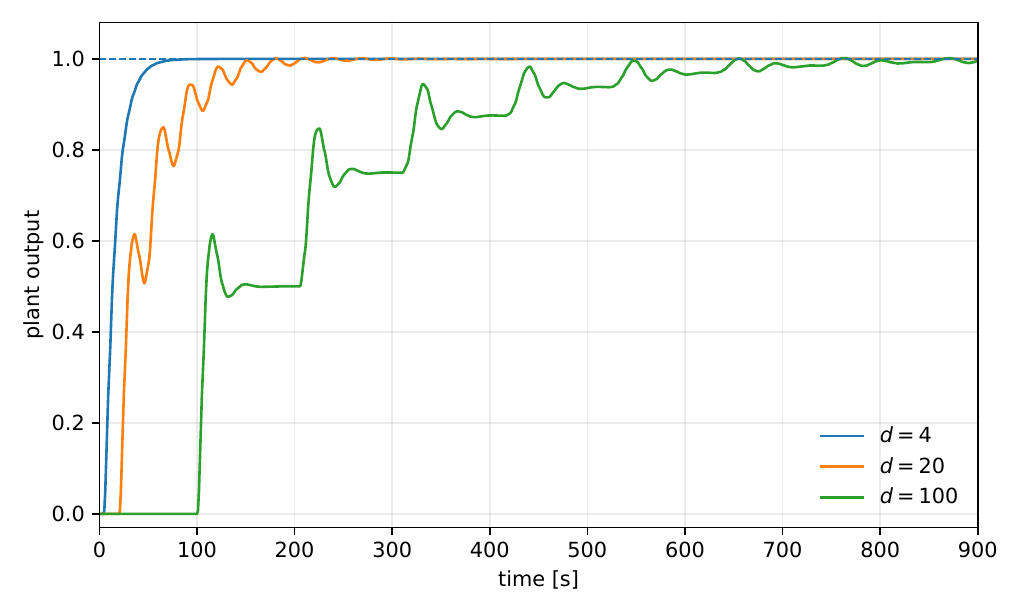}
\caption{One controller setting for output delays of 4, 20 and 100 seconds. The longest delay spans twenty controller periods. The curves show the measured unit-step responses of $P_0(s)=(s+1)^{-4}$ from rest, with gain $a=1$, model step 1~s and controller period 5~s.}\label{fig:long-delay-response}
\end{figure}

\section{Introduction}\label{sec:intro}

\subsection{Twenty commands before the first reading from the experiment}\label{intro:experiment}

In 2007, while working in {\"O}rebro, Sweden, I increased the output delay of a nonoscillatory process from $8$ to $100$ seconds without changing the controller setting. I wanted to know how far I could go. In Figure~\ref{fig:long-delay-response} the delays are $4$, $20$ and $100$ seconds. The corrections come farther apart, and in all three experiments the measured output approaches the reference.

Consider the first $100$ seconds of the last experiment. I could change the command every five seconds. By the time the measurement taken at the start reached me, I had already chosen twenty commands. What did I know when I chose them?

In my earlier work on multirate PID control I had used different periods for the integral action, the derivative action and the control update \citep{TomovGaripovMultirate2006}. In {\"O}rebro I ran a model between successive updates of a slower controller. I tried several models and variants of the Smith predictor. Each gave me a value to use at the next decision. How much of the plant's behaviour did the model have to reproduce for the output eventually to track the reference?

What would I have lost by waiting? Suppose a particle is at rest somewhere on either side of the target. I can leave it there until I know which way to move. Its position and velocity will be unchanged. Would I still choose the same motion? A single period of waiting can change whether the best motion ever ends (page~\pageref{reader:example}).

\subsection{An experiment I left out}\label{intro:state}

Imagine first a double integrator and an exact copy of it. Give them the same initial position and let the copy overestimate the velocity by $0.1\,\mathrm{m/s}$. After ten seconds it will be one metre ahead of the plant and after thirty seconds three metres. Which command would bring them together?

Both receive the same acceleration. When I subtract the equations, the command disappears. In my sampled predictor the physical plant and the backward-Euler model have different outputs, but their state updates in common controllable coordinates have the same input term. Their difference evolves freely. Starting both from rest hid a Jordan block of size $n$ at $1$ for $n$ integrators (Corollary~\ref{cOne:thm:chain}).

Later I shall subtract the motions of two plants giving me identical readings up to the first observation of their initial positions. The cancellation which exposed the defect of my predictor will tell me what I can gain by acting before I know where the particle is.

\subsection{What can one fixed setting accomplish?}\label{intro:fixed}

In the original design the controller period was $5$ seconds and the model step $0.1$ seconds. A reading delayed by $4$ seconds comes from one second into the preceding period. A reading delayed by $9$ seconds comes from the same point one period earlier. Adding five seconds changes the age of the reading and leaves the gain of its return path unchanged.

Why can I set aside the other forty-nine phases here when I could not set aside the initial error in the integrator chain? The unused cells forget their initial contents in finite time. I can retain the phase supplying the reading and account for every nonzero pole of the complete system (Proposition~\ref{prop:spectral-identity}). The small-gain test then applies to a scalar return. With a nonzero return, adding whole periods brings the spectral radius of the stable system arbitrarily close to one (Lemma~\ref{lem:common-root}). This explains why I have to wait longer for recovery even when I have no reason to retune.

For the fourth-order process all fifty return norms are less than $13/20$. I can multiply its gain by $1.5$ and retain stability at every positive delay on the fast grid. Could I do the same for every cascade of first-order lags of unit gain? With the original model the exact range covering every such cascade and every constant real delay is $0<K\le K_*=1.4547133\ldots$ (Proposition~\ref{prop:historical-cascade}). For unit gain the supremum of the return norm is $1/K_*$ even at a prescribed order and phase (Corollary~\ref{cor:uniform-return}).

How long does the plant remember a command? Even a first-order lag has \emph{infinite memory}. A pulse that ended an hour ago still contributes to the output, however slightly. Yet a single state variable summarizes the effect of the entire past. Could I use a first-order model for tracking even if no finite-dimensional linear time-invariant model could reproduce the plant's response?

I choose the model so that its deviation halves in one hold. Up to a scale factor, the command averages past values of the sum of the reference and the returned measurement. Imagine two contributions of opposite signs ten holds apart. Spreading the weights makes a shift of ten places change them arbitrarily little in absolute sum. This works for every fixed shift.

For a finite signed impulse measure I can make the total variation of the distant tail as small as I please, then handle all remaining shifts at once. Thus in Theorem~\ref{thm:measure-synthesis} I choose one setting for the plant and hold period before I know any bound on the varying measurement ages. For a signed response I may need a tail estimate as well as the nonzero static gain $K$. For a positive cascade $K$ alone suffices.

How small can I make the return? At equilibrium the opened path takes $r+y$ to $y$. To track $y=r\ne0$ it must have gain $1/2$ at zero frequency. Averaging brings the absolute sum of every return row arbitrarily close to this bound. A finite setting attains peak frequency gain $1/2$ at every phase precisely when the squared gain of the sampled plant is bounded above by $K^2(1+C\omega^2)$ near zero frequency, with the same constant $C$ for all phases. A finite second absolute moment suffices. A finite first absolute moment need not. The results for positive cascades and stable strictly proper rational plants follow as Corollaries~\ref{thm:cascade-half} and~\ref{thm:signed-synthesis}.

An integrator retains an initial displacement indefinitely. Here it matters where I take the measurement. A local reading available to the model before the delay lets an observer correct the initial discrepancy. The stabilizing gains for all constant delays then form an interval with an algebraic lower endpoint. For one integrator it is $1/6$ and is included. For two integrators $q=19/16$ works for every whole-period delay and fails at $27$ half-periods. I could have tried integer delays indefinitely and missed the instability (Theorem~\ref{thm:gain-exact} and Corollaries~\ref{cor:first-gain} and~\ref{cor:analog-delay}).

\subsection{Can I stop a particle before I know where it is?}\label{intro:delayed}

Remove the local reading and keep a fixed linear hold. With one delayed scalar per period and a nondecaying plant mode, every fixed finite-dimensional controller linear and time invariant at the updates loses internal exponential stability for all sufficiently large whole-period delays (Theorem~\ref{thm:fixed-plant-boundary}). What freedom have I left?

An observer may be given the commands and asked to reconstruct the present position. As the designer of the regulator I choose those commands. Suppose I set the acceleration to zero for a while. With constant delay $\tau$ the two straight lines are
\[
             y(t)=b+vt,\qquad y(t-\tau)=(b-v\tau)+vt .
\]
Two exact readings taken during this free motion give me $v$. I can cancel the velocity. Once the particle is at rest, every reading taken since it stopped gives me its present position. The very free motion which carried the model away from the plant in Section~\ref{intro:state} now supplies the information for the first correction.

How long must I leave the particle alone if the readings carry no time stamps? I use successively longer observation intervals. For a chain of order $n$ the free position is a polynomial of degree at most $n-1$. Subtracting a translate lowers the degree. Repeating the correction clears the physical state, the controller memory and the delay channel in finite time for every unknown constant delay (Theorem~\ref{thm:scheduled-reset}).

With a cap $|u|\le U$ I discard an entire proposed manoeuvre if one command exceeds the limit. Eventually every proposal fits. Once all readings come from their intended free intervals, $n$~accepted corrections suffice for exact data with a common delay in each window. The delay may change between windows. If the delays at the two ends of a secant differ, even its slope is uncertain. For $n\ge2$ no controller can guarantee finite settling under independent variations of this kind, even with ordered emissions. With exact readings on a doubling clock the error still decays faster than any inverse power for ages $o(t)$ (Sections~\ref{sec:law}--\ref{sec:obstruction}).

\subsection{When is an old reading more useful than a new one?}\label{intro:accuracy}

Suppose the readings at both ends of a secant have errors bounded by $\ep$. Over an interval of length $L$ they contribute at most $2\ep/L$ to the error in the slope. For estimating velocity I have a reason to keep an old reading. For position I would like the most recent one. Even if I have moved the plant in the meantime, I know what commands I sent and can subtract their contribution.

For the predictor there is a simple limit to what I can learn. A sensor bias of $\ep$ and an increase of $\ep$ in the reference give exactly the same sum at the controller input. With the same initialization, a controller that tracks the higher reference must therefore miss the original one by $\ep$ under that bias. The upper bound in Theorem~\ref{thm:measure-synthesis} approaches this limit.

For a chain of integrators I can hide the same ambiguity in the initial state. Start two particles at rest at $\ep$ and $-\ep$, with zero delay and constant measurement errors $-\ep$ and $\ep$. Their readings agree, so their commands agree. The particles remain $2\ep$ apart. For at least one of them $\limsup_{t\to\infty}|y(t)|\ge\ep$.

With two readings and two holds per stage for the double integrator, the infimum of the gain is five for a fixed pattern on a doubling clock and three for preassigned schedules with a linear deadline. Keeping earlier readings for the derivatives lets me attain one in every order with $3n$ persistent real registers and a clock (Sections~\ref{sec:noise} and~\ref{sec:timing}, Theorem~\ref{thm:anchor}). Was I buying this accuracy at the expense of the settling time?

Let $H$ be the sampling period, $D$ a bound on the ages and $R_0$ the time scale of the initial state in \eqref{eq:time-radius}. For each order a single bounded controller, given none of $D,R_0,\ep$, achieves
\[
 \begin{aligned}
 \sup_{\rm data}\limsup_{t\to\infty}|y(t)|&=\ep
    &&\text{for bounded ages and errors bounded by $\ep$},\\
 T_{\rm settle}&=O_n(H+D+R_0)
    &&\text{for exact readings and an unknown constant delay}.
 \end{aligned}
\]
The order of the time bound is sharp (Corollary~\ref{cor:deadline-scale} and Theorem~\ref{thm:joint}). Neither estimate tells me how far I moved the plant to find out whether a reading was late.

\subsection{The cost of finding out}\label{intro:information}

Suppose the particle appears to have stopped. The next reading might have been taken before I applied the brake. How would I recognize it? I can give the particle a small additional motion whose trace I know, then bring it back to the position and velocity it would have had without my intervention. The added motion has disappeared from the state. The measurement channel may still contain it.

For $n$ integrators the added motion returns to zero together with its first $n-1$ derivatives. For a prescribed excursion the normalized error and effort areas of one leg satisfy $A_e^{n-1}A_u=n^{n-1}$ (Proposition~\ref{prop:probe}). Making the excursion shrink with the data preserves both guarantees of Section~\ref{intro:accuracy} and gives stability at reset. For exact data and constant delay, once a nonzero reading at a positive sampling time has triggered the experiment, I can read even the fractional part of the delay from the returning signal (Theorem~\ref{thm:soft} and Corollary~\ref{cor:read-delay}).

In 2003, for my diploma work at the Technical University of Sofia, I formulated the Module of Integral Absolute Complex Error (MIACE) and implemented it in PIDBul2003 \citep[pp.~1--2]{TomovMIACE2026}. I would vary the PID settings and compare the areas under the absolute error and the absolute deviation of the control from equilibrium. The experiment with the returning probe suggests a different use for the same criterion. I can choose how long to observe the particle, how far to move it to learn about the delay and what to do once I know it. Which motion would I choose if I paid for all three decisions?

For exact readings, one unknown constant delay and a target at zero I charge from the start of the experiment,
\[
 \mathcal J_\alpha^2=\left(\int_0^\infty |y(t)|\,dt\right)^2+
 \alpha\left(\int_0^\infty |Ku(t)|\,dt\right)^2,\qquad y^{(n)}=Ku .
\]
An idle actuator contributes nothing to the second integral. As long as the particle is away from the target the first integral keeps growing.

For the initial states in \eqref{eq:time-radius} the minimax order of $\mathcal J_\alpha$ is $KU R_0((H+D+R_0)^n+\sqrt\alpha)$. If I know $D$, one law suffices for all initial boxes and weights. If I know $R_0$ and $\alpha$ instead, I can still attain this order, although insisting on the same linear deadline costs a logarithmic factor in worst-case absolute effort. Without either bound $D$ or $R_0$ I cannot attain the order uniformly (Theorem~\ref{thm:total} and Proposition~\ref{prop:replay-cost}). How much of the cost can I determine exactly?

\subsection{Should I act before the first reliable reading?}\label{intro:monotone}

Let the initial position lie in $[-x,x]$, with all higher initial derivatives zero. Suppose I know the delay bound $D$. I can wait $w=\lceil D/H\rceil$ periods with zero command. At time $wH$ I know its position exactly. Could I have used the time to start moving it towards zero?

Put one particle at $x$ and another at $-x$. Give them the same measurement history before the start and the same delay $D$. At each update before $wH$ I must give them the same command. Subtract their motions as in Section~\ref{intro:state} and divide by two. The resulting particle stays at $x$ throughout the wait. Afterwards its command still respects the cap and its cost cannot exceed the larger of the two costs. Conversely, once I know the initial position I can scale a motion from $x$ to suit it. Thus the entire minimax problem reduces, in every order, to choosing one motion after the wait (Theorem~\ref{thm:blind}).

For the double integrator let one period be the unit of time, $c=KUH^2$ and $\lambda=\alpha/H^4$. If the motion after the wait contributes error area $A$ and effort area $V$, I must minimize
\[
                        (wx+A)^2+\lambda V^2 .
\]
Waiting is therefore optimal in the minimax comparison, yet it changes the choice I face when the reading arrives. The term $w^2x^2$ is the same for every continuation. The term $2wxA$ rewards me for reducing the future error area in proportion to the area already accumulated. The longer I have waited, the more effort I may be prepared to spend to save the same amount of error area.

In my earlier tracking problem for a positive cascade, equality in the MIACE lower bound forces a monotone response \citep[Theorem~14]{TomovMIACE2026}. Here, for $0<x<c$, a monotone motion is optimal precisely when $\lambda\ge(w+1)/12$. At $x=4c$ keep $\lambda=3$ fixed and change only the delay bound. A monotone optimum exists for $D=0$, disappears for $0<D\le2H$ and returns for $D>2H$. In the gap the unique optimum reverses once and settles in seven holds after the wait (Theorems~\ref{thm:plateau}, \ref{thm:four} and~\ref{thm:signed-four}). At any displacement the weights admitting a monotone optimum form a finite union of closed intervals (Corollary~\ref{cor:components}). If effort is free, the only positive displacements admitting one are $c,2c,4c$ (Theorem~\ref{thm:shortlist}).

\subsection{Can a single wait change whether it is optimal to stop?}\label{intro:stop}

Take $x=c/2$ and $\lambda=1/20$. With known zero delay the best motion reverses twice and stops after four periods. Allow a delay in $[0,D]$ with $0<D\le H$. The first reading may predate the experiment. Waiting one period gives me the exact position. Now, whatever deadline I set, I can lower the minimax cost by extending it. The actual delay may be zero in both experiments (Section~\ref{sec:signed-num}).

I can still stop the particle in finite time. Can I do so at minimum cost? A finite optimum exists precisely when some sequence of finite motions approaching the infimum has a bounded number of reversals (Theorem~\ref{thm:relax}).

For $0<x\le\kappa c$, $\kappa=0.706078\ldots$, the critical weight $\lambda_*(w)$ rises from $0.0365495\ldots$ to $0.0740502\ldots$ with the first wait. My choice $1/20$ lies between them. As the weight decreases from $(w+1)/12$ towards $\lambda_*(w)$, every positive finite number of reversals becomes optimal in turn. At and below $\lambda_*(w)$ the unique relaxed optimum crosses the target once and reverses once on every hold after the first, indefinitely (Theorem~\ref{thm:cascade-opt}).

\subsection{What determines the next reversal?}\label{intro:constant}

In the predictor I had to locate the instant within a period at which a reading was taken. I now have to locate the instant at which the particle crosses the target. For a small displacement, how precisely must I specify the weight to obtain exactly $j$ reversals?

Put $E=wx+A$. If I save a little error area, how much extra effort can I afford? On the level curve $E^2+\lambda V^2=\mathrm{const}$ the slope $dE/dV$ is $-\lambda V/E$. At the optimum this gives the price $\beta=\lambda V/E$ in the linear problem of minimizing $E+\beta V$. For the transition prices and weights of Corollary~\ref{cor:levels},
\[
 M_j=\beta_j-\frac1{12}\sim\frac{\pi^2}{32j^2},\qquad
 \lambda_j^{\rm rev}-\lambda_*(w)\sim
 \lambda'_+(1/12)\frac{\pi^2}{32j^2}.
\]
Exactly $j$ reversals occur for $\lambda_{j+1}^{\rm rev}\le\lambda<\lambda_j^{\rm rev}$, $j\ge1$. The width is asymptotic to $\lambda'_+(1/12)\pi^2/(16j^3)$ (Corollary~\ref{cor:passage-spacing}). Doubling a large reversal count leaves about one eighth of the latitude in the choice of weight.

Where does the $\pi$ come from? Measure how far each crossing falls short of the end of its hold and read the equations backwards. Near the critical price the deficit $d$ increases by approximately $4p+2d^2$ per step, where $p$ is the excess price. The angle $\arctan(d/\sqrt{2p})$ advances by approximately $\sqrt{8p}$. In $j$ steps it covers nearly a right angle. This gives $j\sqrt{8p}\to\pi/2$. The same angle occurs in the passage near a quadratic tangency studied by \citet{Elaskar2010}.

For the extremal splines of \citet{Kovalenko2020}, the partition results of \citet{TilliZucco2020} lead to the coordinate $u(t)=\int_0^t\sqrt{g(v)}\,dv$ and the amplitude law $j^2K_j(g)\to u(\infty)^2/8$. Many weights give the required total length $\pi/2$. Can I match the crossings and the spline contacts at every intermediate fraction of the passage? Among the weights of Theorem~\ref{thm:arc-count} with $g(0)=1$ and finite length, this determines $g(t)=(1+t^2)^{-2}$ uniquely. Then $u(t)=\arctan t$.

Can I use the spline amplitudes to predict individual reversals? For this spline $M_j-K_j\sim(\pi^2/48)(\log j)/j^3$ (Theorem~\ref{thm:four-passages} and Corollary~\ref{cor:passage-spacing}). Eventually the difference exceeds even the spacing between successive control prices. How soon can I see the difference? The excess price first overtakes the spline amplitude at $j=100$. The scaled price $j^2M_j$ passes its own limit at $175$ and goes on increasing up to $477$ (Theorem~\ref{prop:finite-prices}). Had I stopped the calculation at $200$, I would have seen the sequence moving away from its limit.

\subsection{Can the best motion be invisible at every reading?}\label{intro:zeros}

The calculation for the double integrator brought me back to the predictor. When a measurement is delayed, the fractional part of the delay in periods determines where in a hold I observe the plant. At zero effort weight the late crossings of the optimum in Theorem~\ref{thm:cascade-opt} approach the middle of the hold. The ratio of successive signed velocities at the ticks tends to $-3+2\sqrt2$. I had already met this number as a zero of the transfer function for a sensor read halfway between ticks. Here I had integrated the absolute error continuously. What had chosen the sampling instant?

I tried replacing acceleration by jerk as the quantity held constant. At a particular starting distance the particle crosses the target shortly before the second tick and returns at the third. Thereafter a position sensor read at each tick gives exactly the record of a particle at rest at the target. Move the sensor clock half a period forward and the readings alternate in sign. Each has $2-\sqrt3$ times the magnitude of the previous one. Every excursion between readings costs something. Stopping the motion permanently would cost more.

This observation poses a difficulty for a numerical solution. Requiring rest at the end of the computation excludes the very motion I want to find. Leaving the final state free lets the optimizer postpone part of the cost beyond the horizon. For the triple integrator I can bound the difference between the two calculations. That makes it possible to compute the value for any starting distance and to ask a separate question about attainment. If I change the distance a little, the readings cease to be zero. Does the particle now stop?

\subsection{Relation to earlier work}\label{intro:literature}

\paragraph{Where the two experiments came from.}
In Part~III of my Bulgarian working manuscript I proposed a slow controller with a fast model and argued that it could tolerate an arbitrarily long delay. The comparison of $8$ and $100$ seconds is in Part~IV \citep[Part~III, p.~6, property~6, and Part~IV, Figs.~18--19]{TomovKalaykovGaripovPredictor}. In a companion manuscript I worked out a single-rate version for a chain of integrators and tested a two-rate implementation \citep[pp.~20--23, especially \S5.2.1]{TomovKalaykovGaripovChain}. I developed both designs and carried out the analysis and simulations myself. I included Ivan Kalaykov and Emil Garipov on the title pages of both working manuscripts. Their names appear in the references to identify those copies.

I had also studied the gain margin of a scalar loop with a one-sample delay. Changing the integration weight moves two coefficients of a quadratic together. The choice $\gamma=3/4$ gives the widest range of stabilizing gains \citep[Part~II]{TomovKalaykovGaripovPredictor}. I give the full gain region in \citet[Theorem~1]{TomovC2_2026}. In the \href{https://luchesart.github.io/-Internal-Stability-of-Predictors-with-Arbitrarily-Long-Output-Delays/}{interactive map of the original predictor} the reader can repeat the fourth-order experiment with the same setting and different delays.

\paragraph{What is available to correct the model?}
The classical Smith predictor compensates nominal dead time using a process model \citep{Smith1957,Smith1959,Palmor1996,NormeyRicoCamacho2007,NormeyRicoEtAl2022}. \citet[p.~385, (3)]{HajduInsperger2016} identify the open-loop denominator factor in the characteristic expression of a classical predictor with matching plant and model denominators. Robustness to model and delay errors has been studied in continuous and sampled implementations \citep{Palmor1980,PalmorHalevi1990,YamanakaShimemura1987,SantacesariaScattolini1993,Landau1995,LeeWangTan1996,FurutaniAraki1998,ZhangXu2001,Richard2003,YeginOzbay2023}. For a two-rate design I would first ask which signal is fast. Earlier designs include fast control with slower parameter estimation \citep{HangLimChong1989} and fast secondary measurements with slower primary measurements in a design first published in 2001 \citep{Ergon2007}. Dual-rate prediction and inferential control also address slow sensors, visual measurements and networked regulation \citep{SimHongLim2002,RossiterEtAl2005,CuencaEtAl2010,SaltSalaAlbertos2011,CuencaEtAl2018,LeeMorari1992,LiShahChen2002,SaltAlbertos2005}.

In the chain experiment a fast local observation can correct an initial velocity error. Updating the model twice as often without that observation still leaves the velocity error uncorrected. This distinction determines which of the two experiments in Sections~\ref{cOne:sec:chain} and~\ref{sec:two-rate-chain} applies.

\paragraph{Which setting is kept fixed?}
For delay-independent criteria and discrete-time frequency tests see \citet{MoriFukumaKuwahara1982,Verriest2001}. \citet{KapilaHaddadGrivas1999} treated state, actuation and measurement delays, and \citet{Olbrot2000} used a hybrid regulator for input-delay perturbations. \citet{MillerDavison2005} designed a periodic controller for a prescribed, arbitrarily large bound. \citet{GaudetteMiller2011} used adaptive control with generalized holds. For an unknown input delay, \citet{WeiLin2019} regulate the state and input to zero using the current state without a delay bound. Their plant poles lie at the origin or in the open left half-plane. In my setting only delayed output samples are available. For finite-dimensional LTI feedback, \citet[Theorem~13]{MiddletonMiller2007} prove that the achievable delay margin is unbounded if all closed-right-half-plane plant poles are at the origin. This supremum allows a different stabilizer for each bound. For discrete-time delay margins see \citet{Chen2019}. In my experiment I fixed the controller and sampling period before varying the output delay.

A stable positive system attains its peak gain at zero frequency. For discrete time see \citet[Theorems~3 and~6]{RantzerCDC2011} for scalar channels and \citet[Theorem~4]{Matsumura2013} for matrix channels. For continuous time see \citet[Theorem~3]{Rantzer2012}. The strict phase-gain bound in Theorem~\ref{thm:phase} suffices for stability. For the synchronized chain, Theorem~\ref{thm:gain-exact} allows equality in the absence of resonance. For filtered Smith predictors, \citet{NormeyRicoGarciaGonzalez2012} derived a stability interval for varying delays and \citet{FranklinSantos2020} redesigned a filter for a prescribed bound. \citet{Gonzalez2012} give a delay-dependent test for varying measurement delays. Packet loss and reordering require separate hypotheses \citep{AlcainaEtAl2019,WangEtAl2025}.

\paragraph{How much plant memory can be allowed?}
Finite Radon measures characterize scalar convolution operators bounded on $L^\infty$ \citep[Theorem~3]{Unser2020}. For system nodes with finite-dimensional inputs and outputs see \citet[Theorems~3.4--3.5]{Schwenninger2024}. With a right-continuous hold, \citet[Proposition~4.6 and Remark~4.9]{KeLogemannRebarber2009} obtain a summable discrete response with unchanged gain. Their Theorem~4.10 uses an exponential moment for oscillatory tracking. For exponentially stable systems, \citet[Theorem~4.2]{LogemannTownley1997} use point samples and a bounded observation operator in adaptive low-gain control. \citet[Theorem~3.1 and Remark~3.2(i)]{GilmoreGuiverLogemann2022} allow any sampling period with weighted output integrals. For constant network delays see \citet{HircheMatiakisBuss2009} and for small gain without a delay-rate bound see \citet{ZhuChen2015}. Here each reading is a point value of unknown age. Vanishing variation of averaging weights is classical \citep[Theorem~7]{Lorentz1948}. I show that \eqref{eq:r2} generates such weights at every hold period, giving a uniform bound in age without moment assumptions. Theorem~\ref{thm:measure-synthesis} also determines when a finite tuning attains the DC lower bound.

\paragraph{At what point in the period do I observe the plant?}
Predictors for integrating processes with long dead time have been developed by \citet{AstromHangLim1994,MatausekMicic1996,NormeyRicoCamacho1999}. Stabilizing a chain by a bounded control, by feedback with a delayed input, or by choosing multiple feedback delays poses other design problems \citep{Teel1992,MarchandHably2005,MazencMondieNiculescu2003,NiculescuMichiels2004}. A reading can come at any point in a hold. Backward-Euler and exact zero-order-hold models can differ in zeros and stability \citep{AstromWittenmark1997,AstromHaganderSternby1984,NesicTeelKokotovic1999,NesicTeelKokotovicACC1999}. Lifting preserves the order of events on a common time scale \citep{Kranc1957,ArakiYamamoto1986,KhargonekarPoollaTannenbaum1985,FrancisGeorgiou1988,Meyer1990,BamiehEtAl1991,BamiehPearson1992,ChenQiu1994,ChenFrancis1995}. The connection between sampling zeros and Euler--Frobenius polynomials is classical \citep{WellerEtAl2001,CarrascoGoodwinYuz2017}. \citet[(4) and Theorem~1]{Bondarko2015} studied the delayed sampled model and the asymptotics of its zeros, and \citet{Janson2013} describes the shifted polynomials and their nonnegative coefficients.

\paragraph{How do I choose the length of the wait?}
The act-and-wait method of \citet[Sections II and III.A]{insperger} separates free evolution from feedback. \citet[Theorem~1 and Proposition~1]{zfw} obtain fixed-time stabilization with delayed state feedback using a known delay bound. Their single-integrator result also covers unknown fast-varying measurement delays. For scalar output, \citet[Section~3.3, Theorems~5 and~6]{ZhangFridman2026} choose an observation interval using a prescribed upper bound on the delay. Their Corollary~3 uses $h\ge(n-1)d+\tau_M$. The repeated difference in Section~\ref{intro:delayed} has the same nilpotent origin. Without a bound I lengthen successive observation intervals until they cover the delay. The farther the plant travels while I wait, the harder it may be to correct its motion with a bounded actuator.

\citet{niu} study integrator chains with input constraints using multiple saturations and delays. \citet{yu} address universal output feedback for a class of nonlinear systems with unknown delays. \citet{iftime} study hyperexponential stabilization using time-varying delayed output feedback. \citet{OhChoi2026} study adaptive output regulation of an integrator chain without delay information when the input and measured output have unknown time-varying delays. \citet{Wang2026} prove small-disturbance input-to-state stability under saturated output feedback. In the problem considered here the controller can neither choose the emission time of a sample nor infer it from a time stamp. For decay estimates with unbounded delays in homogeneous positive systems see \citet{Feyz2014}. The bound here for sublinear sample ages comes from the successive observation windows. The decay obtained under arbitrary jitter can be slower than exponential.

\paragraph{When can I omit the cost already incurred?}
For plants with input saturation, \citet{Sirisena1968} minimized absolute error for a double integrator and squared error for a triple integrator. \citet{Fuller1985} studied powers of absolute error. \citet{Boyadjieff1964} studied how the choice of error and effort costs affects saturated second-order systems (see also the discussion by \citet{Oldenburger1964}). For the double integrator with dead time, \citet[Section~2, (5)--(6)]{Huba2022} tune PID controllers using $\mathrm{IAE}^k\,\mathrm{TV}_2(u)$, where the second factor measures excess command variation. In the sampled parking problem of \citet[Section~3 of the preprint]{Bourdin2015} the cost is $\int_0^{t_f}u^2\,dt$ with $t_f$ fixed.

For $E+\beta V$ with fixed $\beta$, waiting $w$ periods at $x>0$ adds $wx$ to every continuation and leaves their ranking unchanged. With the MIACE criterion \citep{TomovMIACE2026}, I integrate the error also between measurements, hold each command for a full period and allow any finite number of periods. The price $\beta=\lambda V/E$ supporting the optimum now depends on the total error area, including the wait. This is why a change in the delay bound can change the number of reversals even when I keep the weight $\lambda$ fixed.

\paragraph{Who chooses the sampling phase?}
\citet[(12) and Theorem~4 in the extended version]{WangChattering2025} solve an auxiliary problem of minimum area for a nonnegative triple-integrator trajectory starting at zero position and velocity with unit acceleration. Their switching times accumulate in finite time. In Section~\ref{ic:sec:triple} I minimize absolute area from rest at any displacement and allow crossings. The command can change only at ticks. The zeros of the held chain and their connection with cardinal splines are classical \citep{WellerEtAl2001,Janson2013,Jetter1991}. As in optimal interpolation and recovery \citep{GaffneyPowell1976,MRW1976,Boor2001}, I seek a sign function orthogonal to the permitted spline variations. Which variations survive the input bound, and when do they force the crossings?

\paragraph{From the return path to the optimal motion.}
The strict gain test, the lifted delay matrix and the storage inequality are applications of known results. I give the correspondence of variables where each is used. Section~\ref{sec:common} asks which states I may discard when I close the return path. Section~\ref{sec:measure-synthesis} shows how to choose the predictor even when the plant has no finite-dimensional model. In Sections~\ref{sec:law}--\ref{sec:timing} I can choose the motion to learn from the readings. In Section~\ref{sec:whole} I begin charging for the time and effort it took to obtain them.

Section~\ref{sec:passage} compares thresholds using half-line splines, partitions and intermittency. The experiments in Section~\ref{sec:examples} vary the delay, displacement and effort weight. Sections~\ref{ic:sec:triple} and~\ref{ic:sec:rest} solve the triple-integrator problem and identify the starting point in Figure~\ref{ic:fig:rest}. Section~\ref{ic:sec:parity} returns to the sampling polynomial, Section~\ref{ic:sec:effort} to the cost of waiting. Section~\ref{sec:verify} shows how the Lean proofs distinguish approaching an optimum from attaining it. Appendix~\ref{guide} gives seventeen worked explanations of the bounded controller.

\section{One return path and the complete state}\label{sec:common}
We call a matrix Schur if all its eigenvalues lie in the open unit disk. For a finite-dimensional system evolving once per controller period, this is equivalent to exponential decay from every initial state when the external input is zero. A reduced input--output response describes the solution from zero initial state. To infer internal stability from the response one must account for every state omitted by a reduction.

Open the feedback at the measurement delay. In one controller period let the retained state evolve as $x^+=Ax+Bv$ and let the possible returning signals be $s_j=C_jx+D_jv$. For any given delay only one phase $j$ is selected and its signal returns after $\nu$ whole periods, so $v=Z^{-\nu}s_j$. These equations describe a positive feedback interconnection; signs of individual correction terms are included in the return path. Put
\[
 T_j(Z)=D_j+C_j(ZI-A)^{-1}B,\quad p(Z)=\det(ZI-A),\quad
 n_j(Z)=D_jp(Z)+C_j\operatorname{adj}(ZI-A)B.
\]
The numerator here retains all common factors with $p$. In particular, two realizations of the same scalar transfer can have different internal dynamics.

\proofsource{arg:2927}
\begin{theorem}[A phase-gain test with full-state accounting]\label{thm:common-delay}
Let $A$ be Schur and $\max_j\|T_j\|_\infty<1$, where the norm is the maximum modulus on the unit circle and the phase set is finite. For any selected phase and any integer $\nu\ge0$, the retained feedback realization, including its $\nu$ delay cells, is internally exponentially stable. For $\nu=0$ the direct algebraic feedback is solved first. In any full realization whose state matrix is block triangular with this retained matrix and a complementary block $E$ on its diagonal, the full system is internally stable exactly when $E$ is Schur.
\end{theorem}

A pure delay has modulus one on the unit circle. Its phase changes with $\nu$, but it cannot turn a return signal of gain strictly below one into a self-sustaining oscillation. The second statement is what lets us apply this familiar small-gain argument \citep{ZhouDoyleGlover1996} to the actual plant, model, controller and memory. The determinant argument in \cref{app:common} also covers direct feedthrough and preserves pole multiplicities.

\proofsource{arg:2937}
\begin{lemma}[A finite-delay lower bound on the decay rate]\label{lem:common-root}
Fix a phase with $n_j(Z)=Z^s\widetilde n_j(Z)$, $\widetilde n_j(0)\ne0$. If $a=\deg p$ and $\nu>s$, the spectral radius of the retained realization is at least
\[
           |\widetilde n_j(0)|^{1/(a+\nu-s)}.
\]
Under the hypotheses of \cref{thm:common-delay}, its spectral radius tends to one along this phase as $\nu\to\infty$. More generally, for each $\nu>s$ let $F_\nu$ be any finite square matrix whose spectrum contains that of the retained realization. Its order may depend on $\nu$. Then $\rho(F_\nu)\ge|\widetilde n_j(0)|^{1/(a+\nu-s)}$ without any stability assumption. If $F_\nu$ is Schur for every $\nu>s$, then $\rho(F_\nu)\to1$ without a separate gain condition.
\end{lemma}

The finite bound uses the product of the nonzero roots. The qualitative limit also follows directly from a result that we use twice below.

\paragraph{Limits of the roots of a delayed return.}
For nonzero polynomials $p,J$, every neighbourhood of a point on $|z|=1$, or of a zero of $p$ in $|z|>1$, contains a zero of $z^d p-J$ for \emph{every sufficiently large} integer $d$. This is \citet[Theorem~1(i),(iii)]{BalcanEtAl2008} with $k=1$, $a_1=p$, $a_0=-J$. The quantifier is explicit in the lower limit of \citet[(1.6), Theorem~1.5]{Sokal2004}, a version of the Beraha--Kahane--Weiss theorem \citep{BerahaKahaneWeiss1975}. The bases $z,1$ are not proportional. Both dominate on the circle (case~b). Outside, only $z$ dominates and its coefficient vanishes at the indicated zeros of $p$ (case~a). Apply this statement with $J=n_j$ for the qualitative limit under the Schur hypothesis. It gives no rate at a specified delay.

\section{The dual-rate predictor for stable plants}
\label{sec:dual-rate}\label{sec:architecture-and-causal-schedule}
The main result is Theorem~\ref{thm:measure-synthesis}. I first recover the signal path of the original finite-dimensional experiment. I then retain the controller and replace the physical plant by a convolution, including direct transmission and distributed delays.

The controller works with two predictions of the process output. One comes from its own slow model, the other from a model that advances between controller updates. At the beginning of a slow period the controller also has a measurement of the physical plant, delayed by an unknown but constant number of fast samples. The following construction identifies which of those samples the controller actually uses.

Let $h>0$ be the fast sampling period, $H=mh$ the controller period, and $d\ge1$ the actual output delay in fast samples. The nominal model delay is $m$ samples. Write $y_s$ for the slow prediction, $y_f$ for the fast model output, $y_{fm}$ for its nominally delayed value, and $y_p$ for the measured plant output. At a controller update, the two discrepancies are $e_d=y_s-y_f$ and $e_m=y_{fm}-y_p$. The reference $r$ thus enters the slow block as
\begin{equation}
 r_2=r-e_m-e_d=r+y_p+y_f-y_{fm}-y_s .
 \label{eq:r2}
\end{equation}
For the next two results the scalar fast plant and fast model are finite dimensional and strictly proper. The slow block has outputs $u,y_s$ and admits the well-posed algebraic closure in \eqref{eq:alpha}. At fast index $k=\ell m$ the controller reads the current outputs, solves \eqref{eq:r2}, and holds $u_\ell$ for the next $m$ fast steps. The slow state advances once per frame. This order fixes both the internal dynamics and the phase of the delayed measurement.

\begin{figure}[htbp]
\centering
\begin{tikzpicture}[x=1.06cm,y=.90cm,>=Latex,thick,
 every node/.style={font=\small},
 block/.style={draw,rounded corners=2pt,align=center,minimum height=7mm,inner sep=3pt},
 total/.style={draw,circle,inner sep=2pt}]
\node[total] (refsum) at (.65,0) {$\Sigma$};
\node[block] (inner) at (2.7,0) {slow inner\\block};
\node[block] (plant) at (5.5,.82) {physical plant};
\node[block] (actual) at (8,.82) {actual delay};
\node[block] (model) at (5.5,-.76) {fast model};
\node[block] (nominal) at (8,-.76) {nominal delay};
\node[total] (corr) at (10.55,0) {$\Sigma$};
\draw[->] (-.12,0) node[left] {$r$} -- (refsum);
\draw[->] (refsum) -- node[above] {$r_2$} (inner);
\draw (inner.east) -- (4,0) node[midway,above] {$u$};
\fill (4,0) circle (1.4pt);
\draw[->] (4,0) |- (plant.west);
\draw[->] (4,0) |- (model.west);
\draw[->] (plant) -- (actual);
\draw[->] (actual.east) -- (9.88,.82) node[midway,above] {$+y_p$} -- (corr.north west);
\draw[->] (model) -- (nominal);
\fill (6.63,-.76) circle (1.4pt);
\draw[->] (6.63,-.76) -- (6.63,0) -- (corr.west) node[pos=.79,above] {$+y_f$};
\draw[->] (nominal.east) -- (9.88,-.76) node[midway,below] {$-y_{fm}$} -- (corr.south west);
\draw[->] (inner.south) -- (2.7,-1.74) -- (10.55,-1.74) node[pos=.75,above] {$-y_s$} -- (corr.south);
\draw[->] (corr.north) -- (10.55,1.77) -- (.65,1.77) -- (refsum.north);
\end{tikzpicture}
\caption{Signal paths of the dual-rate predictor. The slow block computes the held control and its predicted output at the beginning of each controller period. Only the physical measurement carries the unknown delay.}
\label{fig:architecture}
\end{figure}
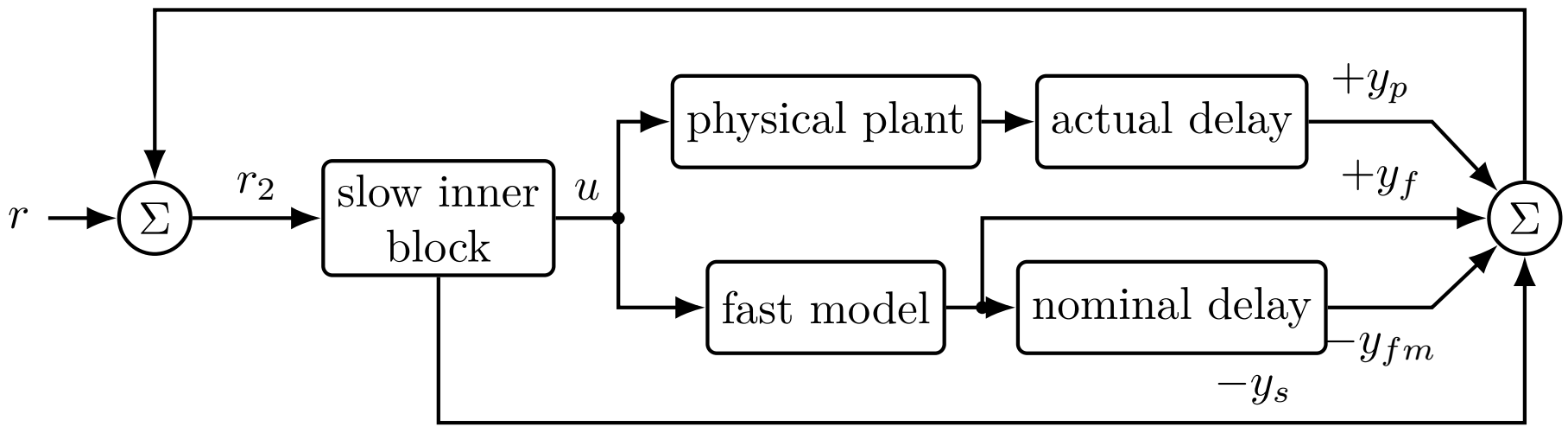

Cut the physical measurement path just before it enters \eqref{eq:r2} and call its input $w_\ell$. At zero reference the remaining frame dynamics have the form
\begin{equation}
 \mathcal X_{\ell+1}=A_c\mathcal X_\ell+B_c w_\ell,\qquad
 z_{\ell,j}=C_j\mathcal X_\ell+D_jw_\ell,\qquad
 T_j(Z)=C_j(ZI-A_c)^{-1}B_c+D_j .
 \label{eq:Tj}
\end{equation}
Here $z_{\ell,j}$ is the physical output before the delay at fast instant $\ell m+j$, with $0\le j<m$. It labels an internal quantity in the analysis. Implementation of this predictor needs only the delayed physical measurement. For $d=qm+r$, $0\le r<m$, write
\begin{equation}
 (j_r,\nu_r)=
 \begin{cases}(0,q),&r=0,\\(m-r,q+1),&r>0.\end{cases}
 \qquad w_\ell=z_{\ell-\nu_r,j_r}.
 \label{eq:jnu}
\end{equation}
In particular $\nu_r\ge1$. No matter how large the delay, the same $m$ phase transfers suffice.

Let $\Phi_d$ denote the one-frame matrix of the full plant, controller, models and both delay registers. Let $\Psi_d$ retain the exposed states $\mathcal X$ and only the $\nu_r$ samples of phase $j_r$ needed to close the actual delay. Their matrices are given in \eqref{eq:Phi} and \eqref{eq:Psi}.

\proofsource{arg:3490}
\begin{proposition}[Exact phase closure and spectral identity]\label{prop:spectral-identity}
Under the stated sampling schedule,
\begin{equation}
 \det(\lambda I-\Phi_d)=\lambda^{d-\nu_r}\det(\lambda I-\Psi_d),
 \qquad \rho(\Phi_d)=\rho(\Psi_d).
 \label{eq:spectral-identity}
\end{equation}
Thus $\rho(\Psi_d)<1$ is necessary and sufficient for internal exponential stability at the specified delay.
\end{proposition}

\proofsource{arg:3490}
\begin{theorem}[A sufficient phase-gain condition for all integer delays]\label{thm:phase}
If $A_c$ is Schur and
\begin{equation}
 \mu=\max_{0\le j<m}\|T_j\|_\infty<1,\label{eq:phasecert}
\end{equation}
the full dual-rate predictor with these fixed settings is internally exponentially stable for every finite constant integer fast-grid delay $d\ge1$ and every initial internal state.
The same test applies when the undelayed feedback and the signal entering the delay line are two linear observations of a shared fast state, as specified in Appendix~\ref{sec:dual-realization}.
\end{theorem}

The complementary states in \eqref{eq:spectral-identity} are finite shift registers. Any initial values in them are flushed out. That observation is what permits the common feedback argument to establish stability of the complete physical realization. The coordinate argument and the proofs of both results are in Appendix~\ref{sec:dual-realization}.

\subsection*{The original fifty phases}
In the 2007 example the process was $e^{-4s}/(s+1)^4$, the model was $e^{-5s}/(1.5s+1)^2$, and the two sampling periods were $h=0.1$~s and $H=5$~s. A true delay of 4~s selects phase $j=10$ in the previous controller frame. A delay of 9~s selects phase 10 again, two frames back. One additional whole frame multiplies the return transfer by $Z^{-1}$ and leaves its gain unchanged.

For the realization specified in Appendix~\ref{sec:dual-benchmark}, at inner gain $a=1$, rational interval calculations on the exact zero-order-hold coefficients prove $\mu<13/20$. The fifty checks therefore cover a constant delay of $0.1d$~s for every positive integer $d$ without retuning. At the original 4~s delay the full spectral radius is approximately $0.6462193$. It tends to one at long delays in every phase with nonzero return (Theorem~\ref{thm:full-nonuniform}). For the coarser step $h=1$~s, Theorems~\ref{thm:five-phase-gain} and~\ref{thm:first-delay-five} locate the unit-gain threshold and the first unstable delay at $a=13$.

\subsection{One tuning for a plant with arbitrary memory}\label{sec:measure-synthesis}

In my experiment I could list four time constants. What happens when no rational transfer function describes the plant?

Fix $H>0$. Let a real scalar causal plant act on a held command by
\[
 y(z)=y_{\rm free}(z)+\int_{[0,\infty)}u(z-s)\,d\mu(s),\qquad
 L=|\mu|([0,\infty))<\infty,\qquad K=\mu([0,\infty))\ne0 .
\]
Here $\mu$ is a signed Borel measure with known gain $K$. Atoms allow direct transmission and delayed inputs. Put $V(T)=|\mu|((T,\infty))$. I use \emph{infinite memory} to mean $V(T)>0$ for every finite $T\ge0$. Equivalently, the impulse measure has unbounded support.\par Take a bounded history of held commands and a bounded free output tending to zero. At update $\ell$ read $y(\ell H-\tau_\ell)+e_\ell$ before any switch at the observation time. Use $u(z)=u_j$ on $(jH,(j+1)H]$ in the convolution. This makes zero delay causal even with direct transmission. Negative observation times may use a separate bounded output history. All histories and free terms are defined pointwise.

Open the measurement channel in \eqref{eq:r2}. Let $U$ map $r+y_p$ to the command and $P_\theta$ map the held command to the output at phase $\theta$. Set $T_\theta=P_\theta U$. For $x=Z^{-1}$ and $\tau\ge0$ the return row is
\[
 R_\tau=x^\nu T_\theta,\qquad \nu=\lceil\tau/H\rceil,\qquad \theta=\nu-\tau/H .
\]
The norms $\|R\|_1$ and $\|R\|_\infty$ denote the absolute coefficient sum and the peak modulus on the unit circle. Each measurement age selects a row.

\Needspace{10\baselineskip}\proofsource{arg:measure}
\begin{mastertheorem}[One predictor for all bounded age sequences]\label{thm:measure-synthesis}
For each such plant and each $H>0$, use the controller of \eqref{eq:r2} with
\[
 \widehat P(s)=\frac{K}{1+sH/\log 2},\qquad a=\frac4{20+t},\qquad t\ge0.
\]
The opened controller is internally exponentially stable. All return rows have sum $1/2$, and
\[
 \frac12\le\|R_\tau\|_\infty\le\|R_\tau\|_1\le q_t,\qquad
 q_t=\frac12+\frac1{|K|}\int_{[0,\infty)}
 \min\left\{1,\frac{12\lceil s/H\rceil}{26+t}\right\}\,d|\mu|(s)
 \longrightarrow\frac12 .
\]
If $\mu/K$ is nonnegative, one can take $q_t=1/2$ for every $t\ge0$.

\smallskip\noindent
\textup{(i)} Choose any $t$ with $q_t<1$. The same setting works for every finite $D$ and every sequence $0\le\tau_\ell\le D$. Bounded references and measurement errors give bounded signals. For a constant reference $r$,
\[
 \limsup_{z\to\infty}|y(z)-r|
 \le \frac{q_t}{1-q_t}\limsup_{\ell\to\infty}|e_\ell| .
\]
In particular the output tracks $r$ when the errors vanish. The infimum of the worst asymptotic error for unit bounded errors is one among tracking controllers using only the shared input, initialized independently of $r$.

\smallskip\noindent
\textup{(ii)} There exists a finite $t$ giving $\|T_\theta\|_\infty=1/2$ simultaneously for all phases if and only if
\[
 C_*:=\sup_{0\le\theta<1,\ |x|=1,\ x\ne1}
 \frac{(|P_\theta(x)/K|^2-1)_+}{|1-x|^2}<\infty,\qquad v_+=\max(v,0).
\]
For any finite $C\ge C_*$ it suffices to take
\[
 t\ge\sqrt{324+\tfrac{1225}{6}(C-7/4)_+}-18 .
\]
In particular $C=LM_2/K^2$ works if $M_2=\int(1+s/H)^2\,d|\mu|(s)<\infty$.

\smallskip\noindent
\textup{(iii)} Suppose the plant has an exponentially stable strongly continuous semigroup realization with bounded input and output operators and possible direct transmission. For each fixed finite $D$, the tracking equilibrium in \textup{(i)} is internally exponentially stable at zero error, uniformly over the age sequences. For constant delay alone, the tuning in \textup{(ii)} also gives internal exponential stability and tracking for every finite real delay.
\end{mastertheorem}

Tracking $y=r\ne0$ in $y=T(1)(r+y)$ forces $T(1)=1/2$. Why can I approach this bound even with infinite memory? Commands older than $T$ contribute at most $\|u\|_\infty V(T)$ in absolute value. Since $L<\infty$, $V(T)\to0$. Part~\textup{(i)} requires no moment of positive order and allows arbitrarily slow decay. For example, take the density $1/(s\log^2 s)$ on $[e,\infty)$ and zero elsewhere. For $T\ge e$ its tail is $1/\log T$. For every $p>0$, the absolute moment of order $p$ is at least $T^p/\log T$ and hence infinite.

The estimate for $q_t$ separates the two choices. First choose an integer $N>0$ so that $V(NH)\le\delta |K|$ with $\delta<1/2$. This controls the contribution of the distant past. For $s\le NH$ the integrand is at most $12N/(26+t)$. Take $t$ large enough that $12NL/((26+t)|K|)<1/2-\delta$. Thus one tail estimate suffices to obtain $q_t<1$ before I know any delay bound. For a signed response $K$ alone need not suffice (Appendix~\ref{app:class-synthesis}).

\paragraph{What can fail without a rate of decay?}
Take $d\mu(s)=(1+s)^{-2}\,ds$. For a unit step from rest at zero delay, the nonnegative command weights of total mass $1/2$ give $0\le u\le1$ by induction. Hence $1-y(z)\ge V(z)=1/(1+z)$. The return attains $1/2$ and the output tracks, yet the error cannot decay exponentially. An unobservable unstable state can also escape any transfer test.

\subsection{Cascades and rational plants as special cases}

For a cascade of lags
\begin{equation}
 P(s)=K\prod_{i=1}^{n}(1+T_i s)^{-1},\qquad n\ge1,\quad K>0,\quad T_i>0,
 \label{eq:cascade-plant}
\end{equation}
the normalized measure is a convolution of exponential probability densities. Thus the tuning below requires neither the time constants nor an estimate of the tail.

\Needspace{5\baselineskip}\proofsource{arg:3898}
\begin{corollary}[One optimal return bound for every positive cascade]\label{thm:cascade-half}
For any $H>0$ and known $K>0$, set the nominal plant and the inner gain of the predictor to
\[
 \widehat P(s)=\frac{K}{1+sH/\log 2},\qquad a=1/5 .
\]
For every cascade \eqref{eq:cascade-plant}, the opened system is internally stable and $\|T_\theta\|_\infty=1/2$ at every phase. The physical closed loop is internally exponentially stable for each fixed finite real $\tau\ge0$ and tracks a constant reference with zero steady-state error. Among internally stable linear opened systems in which the reference and the returned measurement enter only through their sum as in \eqref{eq:r2}, the smallest return norm compatible with this tracking requirement is $1/2$.
\end{corollary}

The nominal model forgets half of its initial deviation in one hold period. The chosen tuning makes the required DC gain the largest gain at any frequency. In isolation a static command map $u=(r+y_{\rm delayed})/(2K)$ would also give this return norm for a positive cascade. Corollary~\ref{thm:cascade-half} specifies how to attain it within the dynamic predictor while keeping all its internal modes stable.

\proofsource{arg:3940}
\begin{proposition}[Scope and sharp gain margin of the original setting]\label{prop:historical-cascade}
Keep the original $H=5$~s, $a=1$ and unit-gain nominal model $(1+1.5s)^{-2}$. Every unit-gain cascade \eqref{eq:cascade-plant} is internally exponentially stable at every finite constant real output delay and tracks a constant reference. Over all such cascades of static gain $K>0$, with the model unchanged, the exact range guaranteeing stability is $0<K\le K_*=1/\|U_0\|_\infty$, where $U_0$ is the original opened map to the command and $1.45471332<K_*<1.45471334$. For any known $K>0$, scaling the nominal model by $K$ restores the unit-gain conclusions, including tracking.
\end{proposition}

\Needspace{5\baselineskip}\proofsource{arg:3898}
\begin{corollary}[Synthesis for a stable rational plant]\label{thm:signed-synthesis}
Let a real strictly proper finite-dimensional plant have a Hurwitz state matrix, impulse response $g$ and known static gain $K\ne0$. At any fixed hold period $H>0$, use the nominal plant of Corollary~\ref{thm:cascade-half} with this $K$ and put
\[
 L=\int_0^\infty |g(s)|\,ds,\qquad M_2=\int_0^\infty(1+s/H)^2 |g(s)|\,ds,\qquad
 C=LM_2/K^2 .
\]
Choose $a=4/(20+t)$ with
\[
 t\ge\sqrt{324+\tfrac{1225}{6}(C-7/4)_+}-18,\qquad x_+=\max(x,0).
\]
In particular $t=0$ suffices for $C\le7/4$. For $g/K\ge0$ any $t\ge0$ suffices regardless of $C$. The opened system is internally stable. Every phase has return norm exactly $1/2$. Internal exponential stability at every finite constant real output delay and exact steady-state tracking of a constant reference follow. Upper bounds on the two moments may replace their exact values.
\end{corollary}

\proofsource{arg:4031}
\begin{theorem}[Plant stability required by a single delayed sensor]\label{thm:fixed-plant-boundary}
Fix the frame period $H>0$ and a linear hold with the same rule in every frame. Suppose a fixed finite-dimensional controller is linear and time invariant at the frame updates and its only plant measurement is one scalar output returned per frame. If the delay-free plant has a state eigenvalue in the closed right half-plane, the loop fails to be internally exponentially stable for every sufficiently large whole-frame delay. For a strictly proper real rational plant in minimal realization with finite nonzero static gain, an internally exponentially stable design of this kind with a zero-order hold and unit steady-state tracking of constant references for every finite constant output delay exists if and only if the plant is Hurwitz.
\end{theorem}

\proofsource{arg:3967}
\begin{theorem}[Changing sample ages and the best asymptotic error]\label{thm:changing-ages}
Use the plant and nominal model of Corollary~\ref{thm:signed-synthesis}. Give the output a bounded, pointwise-defined history on $[-D,0)$. At update $\ell$ let the measured value be
$y(\ell H-\tau_\ell)+e_\ell$, with arbitrary $0\le\tau_\ell\le D$ and bounded errors. The controller need not know $D$ or any sample age. Put $C=LM_2/K^2$ and $a=4/(20+t)$. Choose
\[
 \begin{array}{lll}
 g/K\ge0: & t\ge0, & q_t=1/2,\\
 \text{general }g: & t\ge4\sqrt{13C}, &
 q_t=1/2+2\sqrt{13C}/(26+t).
 \end{array}
\]
For each fixed plant, tuning and finite $D$, the equilibrium tracking a constant $r$ is uniformly exponentially stable over all age sequences at zero error. Moreover,
\[
  \limsup_{s\to\infty}|y(s)-r|
  \le \frac{q_t}{1-q_t}\limsup_{\ell\to\infty}|e_\ell|.
\]
For the comparison, take internally stable controllers that track every constant reference, with initialization independent of the reference. The reference and the possibly corrupted measurement enter only through their sum as in \eqref{eq:r2}. In this class the infimum of the worst asymptotic tracking error under $|e_\ell|\le1$ is one. It is attained when $g/K\ge0$. Within this class, if $P$ has a positive real zero, no internally exponentially stable tracking controller that is linear and time invariant at frame updates attains one, even at zero delay.
\end{theorem}

Appendix~\ref{app:class-synthesis} proves these results. The exponential rate is uniform for a fixed age bound. It may deteriorate as that bound increases. For an integrator the first question is whether the model error decays at all.

\section{What the delayed output can hide in an integrator chain}
\label{cOne:sec:chain}

Consider a chain of four integrators with output delayed by twelve sampling
periods. At the setting $q=64$ defined below, the largest modulus obtained
from the synchronized state matrix is $0.9534$ to four decimal places.
A step response starting from rest settles. Yet the plant and its model
have four additional eigenvalues at $1$ when their initial states are
allowed to differ. This example asks a practical question about
prediction. Which measurement can tell the model that its initial state
was wrong?

Let the physical plant be $K/s^n$ with $K>0$ and $n\geq1$.
The sampling period is $h$, the control is held between samples,
and $d\geq0$ is a fixed integer number of sampling periods. Write $v$ for
the physical output before the delay, $y$ for the output received by the
controller, and $\widehat y$ for the model prediction. The single-rate
design uses
\begin{equation}
 e=r+y-2\widehat y,\qquad u=Ce,\qquad
 v=P_nu,\quad y=z^{-d}v,\qquad \widehat y=M_nu .
 \label{cOne:eq:signals}
\end{equation}
Here $P_n$ is the exact zero-order-hold (ZOH) plant, $M_n$ its
backward-Euler internal model, and $C$ a backward-Euler integral
controller of gain $k_i>0$. Equation~\eqref{cOne:eq:signals} specifies the
actual summing junction for this design. Define
\[
 \gamma=Kh^n,\qquad \beta=k_ih,\qquad q=\beta\gamma.
\]

\proofsource{arg:3358}
\begin{corollary}[Hidden integrator modes and their synchronization]
\label{cOne:thm:chain}
For the plant, controller and matched nominal gain in
\eqref{cOne:eq:signals}, the following conclusions hold.
\begin{enumerate}
\item If $q>2^{n+1}$, the closed loop restricted to synchronized
plant and model states is Schur for every $d\geq0$. In particular the
zero-state maps from the reference to the measured output and to the
held input are stable.
\item In common controllable coordinates for the plant and the model,
the difference $w=x_p-x_m$ satisfies $w^+=A_0w$, where $A_0$ has one
Jordan block of size $n$ at $1$. The full realization therefore has
these additional modes for every $d$ and every $q>0$.
\item Suppose a local sensor provides $v=C_px_p$ before the delay.
Adding $L(v-C_px_m)$ to the model-state update replaces the mismatch
block by $A_0-LC_p$. Its poles can be assigned inside the unit disk.
For $q>2^{n+1}$ this gives internal exponential stability for each
finite $d\geq0$ and every initial state, with one choice of $q,L$.
\end{enumerate}
\end{corollary}

This is the single-rate case of Theorem~\ref{thm:two-rate-chain}.
To see where the extra modes come from, consider the original updates.
The physical state and the model state are driven by the same $B_0u$.
That input drops out when one update is subtracted from the other.
Starting both systems at rest sets $w=0$ and keeps it there, so a
simulation from rest cannot reveal the mismatch. With a local
measurement, the residual $v-C_px_m$ supplies exactly the missing
information. This requires a sensor on the plant side of a communication
delay. When the physical process itself produces no measurable output
until after its dead time, the sensing assumption must be reconsidered.

\begin{figure}[htbp]
\centering
\includegraphics[width=.64\linewidth]{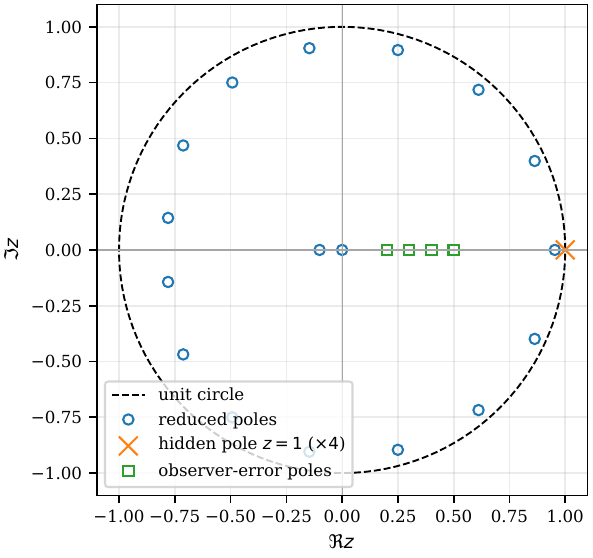}
\caption{Four integrators, $d=12$ and $q=64$. The synchronized system
has spectral radius approximately $0.9534$. The original plant--model
mismatch contributes four poles at $1$. Local output injection puts
those four poles at $0.2$, $0.3$, $0.4$ and $0.5$, with the synchronized
spectrum unchanged.}
\label{cOne:fig:four}
\end{figure}

The original manuscript also asked how much proportional gain stabilizes the backward-Euler model itself. With unit plant gain and a unit sampling period, a search in steps of $0.1$ found $4.1$ at order four and $27.1$ at order six \citep[p.~5, Table~1]{TomovKalaykovGaripovChain}. The following exact condition explains both entries. The thresholds are $4$ and $27$, respectively, and the inequality is strict. This result concerns the numerical model, whose direct term differs from that of the held physical plant.

\proofsource{arg:3302}
\begin{proposition}[Sharp proportional-gain threshold for the backward-Euler model]
\label{cOne:prop:BE}
Let $K_p>0$ be a proportional feedback gain around $M_n$, and put
$\alpha=KK_ph^n$. For $n=1$ every positive $\alpha$ gives Schur
stability. For $n\geq2$ the necessary and sufficient condition is
\[
                  \alpha>\bigl(2\cos(\pi/n)\bigr)^n .
\]
In particular the threshold is zero for $n=2$. It is $4$ for $n=4$.
\end{proposition}

Appendix~\ref{cOne:app:chain} derives the return path and the full
characteristic polynomial. It also gives the pole formula, the gain
mismatch bound and the loss of a common decay rate as the output
delay grows.

\section{A two-rate integrator chain with fast model synchronization}
\label{sec:two-rate-chain}

Suppose that a measurement travels to the controller through a slow communication channel, while a copy is available at the plant before it enters the channel. The model can then follow the physical integrator chain at the fast sampling instants, even though the control is updated only once per frame. A delayed measurement can come from the middle of a past hold interval. The sampled plant at that phase has its own numerator.

Let the plant be $K/s^n$, $K>0$, $n\geq1$, with exact zero-order-hold matrices $(A_h,B_h,C_p)$ at fast period $h$. Hold $u_\ell$ over the $m$ fast steps of frame $\ell$, of duration $H=mh$. At every fast tick $k$ the undelayed local sensor gives $v_k=C_p x_k$, and the plant and its local model advance by
\begin{equation}
 x_{k+1}=A_hx_k+B_hu_\ell,\qquad
 \widehat x_{k+1}=A_h\widehat x_k+B_hu_\ell+L(v_k-C_p\widehat x_k).
 \label{eq:chain-fast-sync}
\end{equation}
The output sent through the delay line is $v_k$. At the start of frame $\ell$ the slow controller uses the arriving value $y_\ell=v_{m\ell-d}$, where $d\geq0$ is a fixed integer. The controller also has the frame-start model state $\widehat x_{m\ell}$ or its required output without the unknown channel delay. For example, the controller and the model can share a processor at the plant, with a local pickoff used for synchronization and a separate delayed output branch used for correction. A single link that delays all information from the plant does not provide this access.

On the slow grid put $\gamma=KH^n$, $\beta=k_iH>0$ and $q=\beta\gamma$. The backward-Euler model output and integral controller are
\begin{equation}
 \widehat y_\ell=C_M\widehat x_{m\ell}+\gamma u_\ell,\quad
 e_\ell=r_\ell+y_\ell-2\widehat y_\ell,\quad
 u_\ell=\beta(c_\ell+e_\ell),\quad c_{\ell+1}=c_\ell+e_\ell .
 \label{eq:chain-two-rate-control}
\end{equation}
Here $C_M$ realizes $M_H(Z)=\gamma/(1-Z^{-1})^n$ on the synchronized slow state, as constructed in Appendix~\ref{app:shifted-phase}. At a frame boundary one first reads the states and the arriving sample, solves $(1+2q)u_\ell=\beta(c_\ell+r_\ell+y_\ell-2C_M\widehat x_{m\ell})$, and then advances the states. This also defines the zero-delay case because $v_{m\ell}$ is available before $u_\ell$ is applied.

\proofsource{arg:2940}
\begin{theorem}[Two-rate chain with fast local synchronization]
\label{thm:two-rate-chain}
For the schedule \eqref{eq:chain-fast-sync}--\eqref{eq:chain-two-rate-control}, choose $L$ so that $A_h-LC_p$ is Schur. If
\[
 q=Kk_iH^{n+1}>2^{n+1},
\]
the full system is internally exponentially stable for every finite constant delay $d\geq0$ on the fast grid, from arbitrary initial controller, plant, model and delay-register states. For any integer rate ratio $m\geq1$, the same sufficient bound on $q$ applies to every phase. With the synchronization term omitted the full realization has an autonomous mismatch block with $n$ eigenvalues at one.
For each fixed $d$ the exponential estimate holds at every fast tick. If $\chi_{\rm sync}$ is the frame characteristic polynomial on the synchronized subspace including the $d$ delay cells, then the full frame characteristic polynomial is
\[
 \chi_{\rm full}(Z)=\det\!\bigl(ZI-(A_h-LC_p)^m\bigr)\,\chi_{\rm sync}(Z).
\]
\end{theorem}

The reason the gain threshold survives the change in sampling rate is a property of the held integrator. The numerator for each sampling phase is a polynomial with nonnegative coefficients summing to one. Its magnitude on the unit circle is therefore at most one for every phase, including the phases strictly between control updates. The synchronization term governs the remaining state error. Appendix~\ref{app:shifted-phase} proves both steps and gives the full characteristic polynomial.

As a numerical example, take a fourth-order chain, three fast samples per update, $d=4$ and $q=64$. The arriving measurement is at phase $j=2$ of frame $\ell-2$. With fast observer poles $0.2,0.3,0.4,0.5$, the full frame spectral radius is approximately $0.836041$. Removing the synchronization restores four eigenvalues at one.

For $m=1$ this schedule recovers the corrected single-rate chain. For $m>1$ the theorem covers every residue of $d$ modulo $m$, with one observer and one controller setting for the chosen $(h,H)$. If the fast period is changed, the observer must still make its fast error matrix Schur. An intrinsic dead time upstream of the only sensor makes the local sample in \eqref{eq:chain-fast-sync} unavailable.

\subsection*{Which gains work for every delay?}

The sufficient tuning in Theorem~\ref{thm:two-rate-chain} can leave out usable gains. The \href{https://arxiv.org/abs/2612.06619v1}{first version of this preprint} gave the three stability tests below. Here we reduce the phases to at most two and show that the gain set is a single upper ray with one contact frequency in $(0,\pi)$ at its endpoint. Open the delayed feedback at one measurement phase. Write $a=n+1$ and let $A_{n,\theta}$ be the numerator of the held integrator at phase $\theta$, given by \eqref{eq:shifted-chain-numerator}. The denominator and return numerator in the forward variable $Z$ are
\[
 D_q(Z)=(Z-1)^a+2qZ^a,\qquad
 B_\theta(Z)=qZ^a A_{n,\theta}(Z^{-1}).
\]
Both are polynomials of degree at most $a$. A measurement from phase $\theta=j/m$ returns $\nu$ whole controller periods later. The possible lags are $S_0=\{0,1,2,\ldots\}$ and $S_\theta=\{1,2,\ldots\}$ for $\theta>0$.

\proofsource{arg:3035}
\begin{theorem}[Exact gain set of the synchronized chain]\label{thm:gain-exact}
Fix $n,m\ge1$, the sampling periods and a local observer with Schur error matrix as in Theorem~\ref{thm:two-rate-chain}. For $q>0$ the full physical loop is internally exponentially stable at every constant fast-grid delay if and only if all three conditions hold.
\begin{enumerate}
\item $D_q$ is Schur, equivalently $2q>\bigl(2\cos(\pi/a)\bigr)^a$.
\item For each $\theta=0,1/m,\ldots,(m-1)/m$ and each $|z|=1$, one has $|B_\theta(z)|\le |D_q(z)|$.
\item At every point of equality in the second condition, $B_\theta(z)/D_q(z)$ does not belong to $\{z^\nu:\nu\in S_\theta\}$.
\end{enumerate}
In the last two conditions it suffices to keep the phases
\[
 \Theta_{n,m}=
 \begin{cases}
  \{0\}, & n\ {\rm odd},\\
  \{1/2\}, & n,m\ {\rm even},\\
  \{(m-1)/(2m),(m+1)/(2m)\}\cap[0,1),& n\ {\rm even},\ m\ {\rm odd}.
 \end{cases}
\]
The admissible gains form a single upper ray. Its lower endpoint
$q_*(n,m)$ is algebraic and lies strictly between
$q_D=(2\cos(\pi/a))^a/2$ and $2^a$. Above $q_*$ the magnitude comparison is strict.
At $q_*$ the gap has one quadratic contact in $0<\omega<\pi$ for each selected phase. Only at $q_*$ is the power test needed. For a continuous transport delay use
$\Theta_{n,2}$ and $q_*(n,2)$ at every order.
All selected phases share the same contact frequency at $q_*$. If $n$ is odd or $m$ is even, the admissible gain sets for all grid delays and for all continuous transport delays coincide, including the decision at the endpoint. For even $n$ the thresholds at odd rate ratios satisfy
\[
 q_*(n,1)<q_*(n,3)<q_*(n,5)<\cdots\longrightarrow q_*(n,2).
\]
\end{theorem}

A scalar precedent for stability at unit peak gain is $x_{k+1}=(x_k-x_{k-d})/2$ for positive integer $d$. Take $\alpha=-1/2$ and $\beta=1/2$ in the criterion of \citet{Cermak2012} as restated by \citet[Theorem~1.2(ii)]{Cermak2014}. Its return $-1/(2z-1)$ has unit modulus only at $z=1$, where it equals $-1$. No delay power of $1$ can equal $-1$. Here we must test such contacts for each physically available phase and retain all internal modes.

The phases in $\Theta_{n,m}$ give the same magnitude. At equality their arguments can differ, so both members of a pair must be tested.

Appendix~\ref{app:exact-chain-gain} gives a finite procedure for the threshold
and its inclusion.

\proofsource{arg:3219}
\begin{corollary}[Exact gain for one integrator]\label{cor:first-gain}
For $n=1$, the set of positive gains giving internal exponential stability for every constant delay is
\[
                              q=Kk_iH^2\ \in\ [1/6,\infty).
\]
This holds for every positive integer rate ratio and for the continuous output transport of Corollary~\ref{cor:analog-delay}, with the same local sensing assumptions.
\end{corollary}

For two integrators the endpoints are also included. They are $q_*(2,1)\simeq1.177237$ for whole periods and $q_*(2,2)\simeq1.201776$ for continuous transport. Thus $q=19/16$ works for every whole period. It fails on every finer grid, starting with a counterexample at $m=2$, $d=27$ fast ticks (Appendix~\ref{app:exact-chain-gain}).

\subsection*{What if the only measurement is already delayed?}

Suppose the sensor supplies only $y(t-\tau)$, with no emission time attached and no local copy of $y(t)$. The location of this sensor changes what a fixed predictor can accomplish. Even a single integrator rules out one fixed linear controller of the following kind.

\proofsource{arg:3241}
\begin{corollary}[Single delayed measurement, Theorem~\ref{thm:fixed-plant-boundary} at $\lambda=1$]\label{thm:sensor-obstruction}
Let the plant be $K/s^n$, $K>0$, $n\ge1$. Suppose the controller is finite dimensional and linear time invariant at the measurement updates, one scalar plant sample is returned per update, and the controller has no other plant measurement. Keep the controller, linear hold and sampling period $H>0$ fixed. For every sufficiently large integer $D$, the closed loop with output delay $D$ whole sampling periods fails to be internally exponentially stable.
Let $J$ be the signed scalar return numerator formed with the characteristic polynomial of the full opened system as denominator, before cancellation. For every $D\ge1$, the closed loop has an eigenvalue at $1$ if and only if $J(1)=0$.
\end{corollary}

A different limitation applies to an observer asked to follow the current plant state under every prescribed, known input. At unit sampling period, the outputs $y_1(t)=t+1$ and $y_2(t)=t+2$ produce exactly the same measurement record when their respective delays are one and two. Both trajectories are physically possible under the same command. Their current outputs remain one unit apart, so a single observer cannot have error tending to zero on both. Appendix~\ref{app:sensor-proof} gives the commands and the resulting delay bound.

For regulation the controller chooses its own commands. I use that freedom to alternate quiet observation and actuation on a schedule fixed in advance. During a quiet interval the free output of an $n$-integrator chain is a polynomial of degree less than $n$. An unknown delay translates its argument. If the controller brings the translated estimate to rest, the error left in the physical plant is a difference of two translates of the same polynomial. It has lower degree. For a double integrator the first correction therefore cancels the velocity and leaves a constant position error. The second correction cancels the position error as well.

\Needspace{12\baselineskip}
\proofsource{arg:3250}
\begin{theorem}[Scheduled regulation from delayed output alone]\label{thm:scheduled-reset}
Fix $n\ge1$, $K>0$ and a hold period $H>0$. There is one deterministic linear time-varying regulation law using scalar delayed measurements and piecewise-constant commands on this grid with the following property. For every unknown finite constant real output delay $\tau\ge0$, every initial plant state and every real-valued initial output history on $[-\tau,0)$, the physical state, the stored measurements and commands, and the output in the transport channel all vanish after finite time. With the schedule started at zero and $b=\lceil\tau/H\rceil$, a settling-time bound is
\[
 H\left(\frac{(n+1)b(b+1)}2+2n^2(b+1)\right).
\]
The controller uses $n$, $K$, $H$ and its clock. It requires neither an upper bound on $\tau$ nor a time stamp from the sensor.
\end{theorem}

For a constant input delay $0\le\tau<\bar\tau$, \citet[Proposition~4 and Theorem~5]{GaudetteMiller2011} choose a pulse width $h$ and a nonpathological sampling period $T>\bar\tau+h$. Their adaptive law drives the sampled input and output to zero. Their bound enters the choice of sampling period. Here the delay affects the only measurement. In Theorem~\ref{thm:scheduled-reset} the grid stays fixed and the quiet intervals grow until finite settling occurs. The bound is measured from the start of that clock and depends on the actual delay. There is no prescribed command limit. Appendix~\ref{app:sensor-proof} gives the construction.

\section{Bounded commands from a single delayed sensor}\label{sec:law}

The first sweep of Theorem~\ref{thm:scheduled-reset} may ask for more force than the actuator can exert. Clipping a single command spoils the cancellation on which the next sweep relies. I keep the entire correction or discard it. Waiting then serves two purposes. It increases the chance that the measured positions come from the same free motion, and it increases the displacement that a bounded command can produce.

For a double integrator the free motion is a straight line. With a common delay its measured slope is correct and its intercept may be wrong. With two different delays even the slope can change. To see the effect on the controller, it is useful to put the two schedules in the same polynomial coordinates.

\subsection{Plant and measurements}
Consider
\begin{equation}\label{plant}
 y^{(n)}(t)=K u(t),\qquad n\ge1,\quad K>0,\qquad |u(t)|\le U,\quad U>0.
\end{equation}
The initial derivatives $y^{(r)}(0)$, $0\le r<n$, are arbitrary. A pointwise-defined real-valued output history is given for negative times and may be independent of the initial state. At a grid time $t=kH$, $H>0$, the available scalar is
\begin{equation}\label{read}
 z(t)=y(t-d_t)+e_t,\qquad 0\le d_t\le D,\qquad |e_t|\le\ep .
\end{equation}
The numbers $D,\ep$ are finite and unknown. From here on $D$ is a bound in physical time. A whole-period delay of $d$ ticks corresponds to $dH$ in these units. No bound is supplied unless explicitly announced, as in Section~\ref{sec:whole}. No statistical, ordering or differentiability assumption is imposed on the delays or errors. A negative known $K$ is handled by input reversal. A constant reference can be subtracted from the position throughout. There are no plant disturbances, actuation delays or rate limits in \eqref{plant}. All exact statements use real arithmetic.

\paragraph{Which values of the initial history matter?}
For a fixed delay record only the finitely many grid times $t<D$ can have $t-d_t<0$. Keep the history at those emission times and set it to zero elsewhere. The resulting bounded history gives exactly the same observations and commands by induction on the sampling times. Thus allowing unbounded histories changes neither the attainable records nor the bounds on the settling time and the cost. The argument also applies if $d_t<t$ eventually. Estimates in a history norm require a bound on the history over the interval in question.

\subsection{The clock}
Write
\begin{equation}\label{clock}
 T=2n+1,\quad R=2T,\quad L_j=2^j H,\quad t_j=T(L_j-H),\quad X=\frac{t+TH}{L_j}.
\end{equation}
Stage $j\ge0$ lasts $T L_j$ and runs from $X=T$ to $X=R$. Thus the old coordinate equals twice the new one at a change of scale. This particular choice of the origin removes a translation from every update. Let $p_j\in\cP_{n-1}$, the space of polynomials of degree less than $n$, be the free output extrapolated from the start of the stage in the coordinate $X$. In particular
\[
 p_0(X)=\sum_{r=0}^{n-1}\frac{H^r y^{(r)}(0)}{r!}(X-T)^r.
\]
The controller never needs this polynomial. It is the state used in the proof.

\begin{center}
\small\renewcommand{\arraystretch}{1.23}
\begin{tabular}{@{}lll@{}}
\toprule
Elapsed time in units of $L_j$ & Information or action & Index range\\\midrule
$[0,n+1)$ & Set $u=0$ & \\
$1+i$ & Store $z_{j,i}$ at $v_i=T+1+i$ & $0\le i<n$\\
$[n+1+i,n+2+i)$ & Hold a command starting at $w_i=T+n+1+i$ & $0\le i<n$\\
$2n+1$ & Clear the data and double $L_j$ & $w_n=R$\\\bottomrule
\end{tabular}
\end{center}
\noindent All times are on the original grid. The last measurement precedes the first command by $L_j$. The clock starts at zero and keeps running even at rest. The controller has a fixed number of real registers and an unbounded stage counter.

\subsection{From readings to held commands}
Let $\cI z=\sum_{i=0}^{n-1}z_i\ell_i$ denote interpolation at the distinct $v_i$, where $\ell_i$ is the $i$th cardinal polynomial. Set $r_j=\cI z_j$. For the moment allow arbitrary switching nodes $w_0<\cdots<w_n$ in a coordinate $X=(t-t_0)/L$, $L>0$. A hold $u_i$ on $[w_i,w_{i+1})$ has normalized value $a_i=KL^nu_i$. For $a\in\mathbb R^n$ put
\[
 h_i(X)=\frac{(X-w_i)^n-(X-w_{i+1})^n}{n!},\qquad
 \cH a=\sum_{i=0}^{n-1} a_i h_i.
\]
This is the extrapolated free polynomial due to the commands after they have all been applied.

\proofsource{arg:steer}
\begin{lemma}[Steering by held inputs]\label{steer}
There is a unique linear map $F$ on $\cP_{n-1}$ with $\cH Fr=-r$. For $a=Fr$ the normalized holds are $a_i=n!\sum_{l=0}^i b_l$, where
\begin{equation}\label{mom}
 \sum_{l=0}^{n} b_l(-w_l)^k
 =-\frac{[X^{n-k}]r}{\binom nk},\qquad 0\le k\le n .
\end{equation}
The algebraic assertions hold for any list of pairwise distinct real nodes $w_0,\ldots,w_n$. The interpretation as consecutive holds requires the nodes in increasing order.
\end{lemma}

\paragraph{The identity common to both schedules.}
Suppose the free output is $p$ and the interpolant used for steering is $r$. After the last hold the free continuation is $p+\cH Fr=p-r$ in this coordinate. If the next coordinate $X'$ is related by $X=\alpha X'+\beta$, its state polynomial is
\begin{equation}\label{eq:common-sweep}
 p_{\rm next}(X')=(p-r)(\alpha X'+\beta).
\end{equation}
For $r(X)=p(X-\delta)$ and $A$ the differentiation operator, $p-r=(I-e^{-\delta A})p$. The same factor occurs in the period map $e^{3hA}(I-e^{-\tau A})$ for delayed state feedback \citep[Theorem~1, (8)]{zfw} and for output feedback on controllable and observable nilpotent systems \citep[proof of Corollary~2]{ZhangFridmanLTI2026}. Both designs use a delay bound. Here each difference lowers the degree of a nonconstant polynomial and kills a constant. This argument allows the shift to change between sweeps and survives every affine coordinate change with $\alpha\ne0$. In Appendix~\ref{app:sensor-proof} the coordinate starts at actuation and shifts by $n$ after the unit holds. In the doubling law it is rescaled by two. This explains why the same calculation works on both clocks.

\paragraph{The actuator test.}
Return to the unit-spaced nodes of Section~\ref{sec:law} with $L=L_j$. The fixed $n\times n$ matrix $F\cI$ can be computed once. Set $Q=UK$, $S_j=L_j^n$ and propose $a=Fr_j$. The applied normalized vector $c_j$ and the physical commands are
\begin{equation}\label{gate}
 c_j=\begin{cases}a,&\|a\|_\infty\le Q S_j,\\0,&\text{otherwise},\end{cases}
 \qquad u_{j,i}=\frac{c_{j,i}}{K S_j}.
\end{equation}
Equality is accepted. A rejected block leaves the plant entirely free. Clipping individual holds would generally destroy the polynomial identity of Lemma~\ref{steer}. The cap in \eqref{plant} holds at every instant, including the first unsuccessful trial.

For $0\le r<n$ and $x_+=\max(x,0)$ define
\begin{equation}\label{trace}
 Y_r(p,c;X)=p^{(r)}(X)+\sum_{i=0}^{n-1} c_i
 \frac{(X-w_i)_+^{n-r}-(X-w_{i+1})_+^{n-r}}{(n-r)!}.
\end{equation}
Integrating \eqref{plant} gives $L_j^r y^{(r)}(t)=Y_r(p_j,c_j;X)$. The terms and their derivatives through order $n-1$ agree at the switching instants. Beyond the last hold the position polynomial is $p_j+\cH c_j$. Consequently, with $\mathcal Dp(X)=p(2X)$,
\begin{equation}\label{update}
 p_{j+1}=\mathcal D(p_j+\cH c_j)
 =\begin{cases}\mathcal D(p_j-r_j),&\text{accepted},\\ \mathcal D p_j,&\text{rejected}.\end{cases}
\end{equation}
This holds for arbitrary recorded numbers. If $L_j\ge D$, every emission used for this stage falls into its own free interval since $0\le (1+i)L_j-d_{j,i}<(n+1)L_j$. We call such stages qualified. Then
\begin{equation}\label{qualified}
 z_{j,i}=p_j(v_i-\delta_{j,i})+e_{j,i},\qquad \delta_{j,i}=d_{j,i}/L_j\in[0,1].
\end{equation}
Being qualified is a property used in the analysis. It is independent of the controller's decision to accept a block.

\section{Why only finitely many blocks can be rejected}\label{sec:admission}
The state may grow while an inadequate proposal is discarded. What matters for the next trial is the size of that state compared with the displacement that a bounded command can produce in the longer time available.

For a polynomial $p$ of degree less than $n$ write $\mass{p}=\sum_{k<n}|[X^k]p|$ and put $A_j=\mass{p_j}$. Define the following constants, all depending only on the chosen order and nodes,
\begin{align}
 \Lambda&=\sum_i\mass{\mathcal D\ell_i},&
 B&=\Lambda nR^n,&
 G&=\tfrac12\sum_i\mass{h_i},\nonumber\\
 M&=R^n\left(1+\sum_{l,i}|(F\ell_i)_l|\right),&
 P&=(n!+nM)R^n.\label{const}
\end{align}
These conservative constants give simple deadlines. We will calculate a much smaller, exact noise gain separately.

\proofsource{arg:one}
\begin{lemma}[One observation window]\label{one}
On every qualified stage, $\|Fr_j\|_\infty\le M(A_j+\ep)$ and $|Y_r(p_j,c_j;X)|\le P(A_j+\ep)$ for $T\le X\le R$ and $0\le r<n$. If accepted, the stage satisfies
\begin{equation}\label{pert}
 A_{j+1}\le \frac{BD}{L_j}A_j+\Lambda\ep .
\end{equation}
On any rejected stage, $A_{j+1}\le 2^{n-1}A_j$.
\end{lemma}

\proofsource{arg:adm}
\begin{theorem}[Permanent admission]\label{adm}
Let $D_*=\max(D,2BD)$ and take $J$ to be the first index with $L_J\ge D_*$. Put
\begin{equation}\label{budget}
 V=\frac{A_0}{H^n}+2GQ+(4\Lambda+1)\frac{\ep}{H^n}.
\end{equation}
Choose any integer $m\ge0$ such that $M(3/4)^m V\le Q$. Every block from $N=J+m$ onwards is accepted. This conclusion permits arbitrary data on unqualified stages. In particular $m$ can be chosen independently of $D$ and of the initial history.
\end{theorem}
Before the readings become reliable, the input cap bounds the effect of every accepted block. The clock advances even after a rejection. Doubling the slot length multiplies the available command scale by $2^n$, while the coefficient norm of the free polynomial grows by at most $2^{n-1}$.

\paragraph{A less conservative test in an individual experiment.}
One may replace $V$ in the argument by $V_J=\bigl(A_J+(4\Lambda+1)\ep\bigr)/S_J$, or start at any later qualified index for which $BD/L_j\le 1/2$. These are estimates for an analyst with access to the state and bounds. The controller simply performs the comparison in \eqref{gate}.

\section{Time to rest and the effect of varying delays}\label{sec:time}
\proofsource{arg:rest}
\begin{theorem}[Exact rest for common delays]\label{rest}
Suppose $\ep=0$ and all $n$ readings of each qualified stage have the same delay $d_j$. This delay can change between stages. With $J,m$ as in Theorem~\ref{adm}, all plant derivatives of order below $n$, stored readings and applied commands vanish from $t_{J+m+n}$ onwards. The output history of length $D$ is zero by
\begin{equation}\label{deadline}
 t_{J+m+n}+D\ \le\ 2T\,2^{m+n}(H+D_*)+D .
\end{equation}
For fixed order, gain, cap, grid and initial state the right side is $O(H+D)$ as $D$ increases.
\end{theorem}

\paragraph{How much comes from the clock alone?}
For comparison, keep exactly the unrestricted sweeps of Appendix~\ref{app:sensor-proof}. There a trial with waiting parameter $b$ costs $(n+1)b+2n^2$ ticks, including the final wait. For a constant delay $D$ take $b_j=n(2^j-1)$ and $b=\lceil D/H\rceil$. With $J_0=\lceil\log_2(1+b/n)\rceil$ the time through the first guaranteed successful trial is at most
\[
 H\left[n(n+1)(2^{J_0+1}-1)+(J_0+1)n(n-1)\right]<8H(n+1)(n+b).
\]
This follows by summing the trial lengths and using $J_0+1\le2^{J_0}<2(1+b/n)$. Thus the linear order already follows from a change of clock for unrestricted commands. Theorem~\ref{rest} retains it with a prescribed input cap. A bound uniform over unbounded initial states would contradict $|y^{(n-1)}(t)-y^{(n-1)}(0)|\le Qt$.

\proofsource{arg:jitter}
\begin{theorem}[Bounded and sublinear sample ages]\label{jitter}
Let $N=J+m$ as in Theorem~\ref{adm}. For exact measurements,
\begin{equation}\label{speed}
 A_{N+k}\le A_N (BD/L_N)^k\,2^{-k(k-1)/2},\qquad k\ge0 .
\end{equation}
For every $a\ge0$, $t^a y^{(r)}(t)\to0$ for $0\le r<n$, and $t^a u(t)\to0$. For bounded measurement errors,
\begin{equation}\label{tail}
 \limsup_{j\to\infty} A_j\le\Lambda\ep,\qquad
 \limsup_{t\to\infty}|y(t)|\le P(\Lambda+1)\ep .
\end{equation}
For $1\le r<n$ we have the quantitative derivative bound
\[
 \limsup_{t\to\infty}t^r|y^{(r)}(t)|\le R^r P(\Lambda+1)\ep ,
\]
and $u(t)=O(t^{-n})$.

The asymptotic conclusions, including eventual acceptance, hold even for
unbounded ages if $\eta_j=\max_i d_{j,i}/L_j\to0$. In particular this
allows $d_t=o(t)$ on the sampling grid. In \eqref{speed} replace the
factor multiplying $A_N$ by $\prod_{\ell=N}^{N+k-1}B\eta_\ell$ and take
$N$ sufficiently large.
\end{theorem}

\proofsource{arg:sharp}
\begin{proposition}[Sharpness of the leading exponent for this law]\label{sharp}
Let $n\ge2$ and $\ep=0$. For any $C>0$ and $0\le\alpha<1$,
the age bound $d_t\le C H(1+t/H)^\alpha$ gives
\[
 \limsup_{t\to\infty}
 \frac{\log|y(t)|}{(\log(t/H))^2}\le-\frac{1-\alpha}{2\log 2},
 \qquad \log 0=-\infty .
\]
Equality is possible along the stage boundaries with every block accepted.
The case $\alpha=0$, $C=D/H$ includes every fixed $D>0$.
\end{proposition}

\subsection{Stability for a fixed reset time}
Convergence from each initial state leaves a separate question about small initial errors. Here the clock always starts at $t=0$. Let $b$ bound the absolute value of the prehistory on $[-D,0)$, and let
\[
 E_0=\max(A_0,b)+\ep,\quad
 W=1+P+2^{n-1}(1+2GM),\qquad E=(W^J+2\Lambda)E_0 .
\]
\proofsource{arg:small}
\begin{proposition}[Uniform small-data bound]\label{small}
For fixed $D$ and $ME\le QH^n$, all $j$ satisfy $A_j+\ep\le E$ and $|y^{(r)}(t)|\le PE/L_j^r\le PE/H^r$ on stage $j$ for $0\le r<n$. Every stage is accepted, including those before $J$. In particular the origin is Lyapunov stable from the prescribed reset time, uniformly over the allowed delays at that bound.
\end{proposition}

Neither this statement nor \eqref{deadline} asserts uniform stability for an arbitrary starting phase of an already running clock. Long free intervals also permit large transient displacements under a tight input constraint.

\section{What can be inferred from unlabelled readings?}\label{sec:obstruction}
We now allow an arbitrary deterministic causal regulator with the same information. It may keep an unlimited record and may use every position reading on the grid. The input on $[kH,(k+1)H)$ is determined by the record through $kH$ and a fixed initialization. We assume ordinary zero-order holds and no direct state information.

\proofsource{arg:limits}
\begin{proposition}[Two lower bounds]\label{limits}
For constant delay $D>0$ the worst time to plant rest is at least $D$, and clearing the output history can require at least $2D$. For $\ep>0$ no regulator can guarantee $\limsup_{t\to\infty}|y(t)|<\ep$ for every admissible experiment, even when $D=0$.
More precisely, for every $a>0$ one of the initial positions $\pm a$, with zero higher derivatives, zero prehistory and exact readings, gives $|y(D)|\ge a$ at constant delay $D>0$. For $\ep>0$ at zero delay one can choose $y(0)\in\{-\ep,\ep\}$, zero higher derivatives and the constant bias $e_t=-y(0)$ so that $|y(kH)|\ge\ep$ for infinitely many $k$ in this single experiment.
\end{proposition}

\paragraph{A common time scale for information and actuation.}
In Theorem~\ref{thm:scheduled-reset}, increasing the initial velocity can be met by increasing the input. Under a cap we must allow extra time. For $R_0>0$ define the set of initial states
\begin{equation}\label{eq:time-radius}
 \mathcal B(R_0)=\{x: |y^{(r)}(0)|\le Q R_0^{n-r},\quad 0\le r<n\},\qquad Q=KU .
\end{equation}
The parameter $R_0$ has units of time. For the double integrator the least such radius for a nonzero state is the larger of $\sqrt{|y(0)|/Q}$ and $|y'(0)|/Q$.

\proofsource{arg:4524}
\begin{corollary}[Order of the worst settling time under an input cap]\label{cor:deadline-scale}
Fix $H,K,U>0$, $D\ge0$ and $R_0>0$. For exact readings and an unknown constant delay in $[0,D]$, let $\mathcal T$ be the infimum, over the causal held-input laws described above satisfying $|u|\le U$, of the worst time from the clock reset to permanent plant rest over $\mathcal B(R_0)$ and all admissible histories and delays. Put $t_d=H\lceil D/H\rceil$ and
\[
 \ell_1=R_0,\qquad
 \ell_n=R_0+\sqrt{6R_0^2+4R_0t_d}\quad(n\ge2).
\]
For some constant $C_n$ depending only on the order,
\begin{equation}\label{eq:sharp-scale}
 t_d+H\max\{2n-1,\lceil\ell_n/H\rceil\}
 \ \le\ \mathcal T\ \le\ C_n(H+D+R_0).
\end{equation}
For each fixed set of parameters the infimum is a minimum and $\mathcal T/H$ is an integer.
The controller \eqref{gate} attains this order without knowing $D$ or $R_0$. Its upper bound also covers exact delays common within each qualified window, including clearance of the output history. With arbitrary bounded errors and delays, permanent admission occurs by time $C_n(H+D+R_0+(\ep/Q)^{1/n})$, increasing $C_n$ if necessary.
\end{corollary}

There are two reasons for the lower bound. Two opposite initial states can give the same first $n-1$ genuine readings. Even after they become distinguishable, at least $n$ more holds may be needed. For $n\ge2$ the last two state coordinates form a double integrator. A large initial value of $|y^{(n-1)}|$ can make the time needed to brake and return decisive. Appendix~\ref{proof:cor:deadline-scale} proves both bounds and shows how the clock reaches the required scale.
If the exact constant delay is supplied, the sampling bound is attained for all sufficiently small $R_0$ (Appendix~\ref{proof:cor:deadline-scale}).

With no delay I need only one more position reading to find the velocity of the double integrator. If I round the continuous braking time up to the grid and allow one more hold, will I always have time to bring the plant to rest?

\proofsource{arg:4585}
\begin{corollary}[Two holds beyond the braking bound]\label{cor:two-ticks}
In Corollary~\ref{cor:deadline-scale} take $n=2$ and $D=0$. Put $r=R_0/H$ and $k=\lceil(1+\sqrt6)r\rceil$. Then
\[
 \max\{3,k\}\le\frac{\mathcal T}{H}\le k+2.
\]
The upper bound is attained at $r=23/20$. More precisely, $\mathcal T/H$ is the least $M+1$, $M\ge2$ an integer, for which a single $s\in[-1,1]$ satisfies
\[
 |r^2+i s|+(i+\tfrac12)r
 \le \frac{i(i-1)+(M-i)(M-i+1)}2,\qquad i=1,\ldots,M.
\]
For $M=k+1$ one can always take $s=0$.
\end{corollary}

Here $s$ is the first command in units of $U$ when $y(0)=QR_0^2$. It must serve for both signs of the velocity. One tick later we know the velocity and can choose the remaining commands accordingly.

Take $r=1$ and $r=23/20$. In both cases the braking bound gives four ticks. For $r=1$ four fail at $i=2$, but five suffice with $s=-1/2$. For $r=23/20$ even five fail. At $M=4$, $i=3$ the term $7r/2=161/40$ alone exceeds the right hand side $4$. Six suffice with $s=0$. We can also attain the braking bound. For $r=3/2$ take $M=5$ and $s=-1/2$.

Thus we need only intersect the intervals for $M=k-1$ and, if necessary, for $M=k$, omitting values below two. Appendix~\ref{proof:cor:two-ticks} derives the intervals and proves the bound.

\proofsource{arg:imposs}
\begin{theorem}[No universal finite settling under independent jitter]\label{imposs}
For $n\ge2$, any $D>0$ and exact readings, every such regulator admits an initial state and a delay sequence in $[0,D]$ for which the output is nonzero at arbitrarily late times. This holds even when $D$ is known to the regulator and the emissions are strictly ordered. In fact, for each positive grid index $k$ one may prescribe any
nonempty open interval $I_k\subset(0,\min\{D,H\})$ for the age.
The conclusion holds even if the controller knows all these intervals.
One can take $y(0)=0$, $1<Hy'(0)<2$ and $y^{(r)}(0)=0$ for $2\le r<n$, with $d_0=0$ and $y(kH-d_{kH})\ne0$ for every $k\ge1$.
\end{theorem}

The prescribed intervals $I_k$ in Theorem~\ref{imposs} may force the ages to decrease to zero below any prescribed positive envelope, even a summable one. If all ages lie below $\eta H$, linear interpolation yields a continuous delay of Lipschitz constant at most $\eta$. Exact time stamps, additional velocity measurements and continuous observation change the information used in this argument. For a single integrator a free interval has constant position, so the velocity ambiguity disappears.

\section{The exact asymptotic cost of measurement noise}\label{sec:noise}
The constants in \eqref{tail} count the effect of extrapolation several times. To see the true cost, record the effective error of a reading relative to the free motion at its nominal time,
\[
 f_{j,i}=z_{j,i}-p_j(v_i).
\]
For qualified stages $\|f_j\|_\infty\le\ep+nR^n A_jD/L_j$. Since $A_j$ is eventually bounded, the positive excess over $\ep$ tends to zero. This statement is uniform over the $n$ readings of the stage, even for errors selected using the previous motion. For the larger age class of Theorem~\ref{jitter}, use $nR^n A_j\eta_j$
in place of $nR^n A_jD/L_j$. It still tends to zero, so the exact gain
below also holds when the supremum is taken over all such sequences.

For fixed-period linear sampled-data systems, \citet[Theorem~3.1]{SivashankarKhargonekar1992} compute the induced $L_\infty$ norm by maximizing over the phase within a period. The lifted operator row appears in \citet[(16), Remarks~1--2]{KimHag2015}. Here the stage lengths grow and the quantity of interest is an asymptotic gain. After permanent admission, only two consecutive vectors of effective errors enter the position at a given phase. For $f,g\in\mathbb R^n$ define $q_f=-\mathcal D\cI f$ and the scalar linear functional
\begin{equation}\label{pair}
 \Phi_X(f,g)=Y_0(q_f,F(q_f+\cI g);X).
\end{equation}
Let $e_i^*$ denote the coordinate vectors. Put
\begin{equation}\label{sharp_gain}
 \gamma_n(X)=\sum_i\big(|\Phi_X(e_i^*,0)|+|\Phi_X(0,e_i^*)|\big),\qquad
 \Gamma_n=\max_{T\le X\le R}\gamma_n(X).
\end{equation}
\proofsource{arg:gain}
\begin{theorem}[Two consecutive windows]\label{gain}
For the controller \eqref{gate} and any $\ep\ge0$,
\[
 \sup_{\text{admissible experiments}}\limsup_{t\to\infty}|y(t)|=\Gamma_n\ep .
\]
The equality holds for each fixed $H,U,K>0$ and each fixed allowed delay bound $D\ge0$. The same equality holds under $\eta_j\to0$ as in Theorem~\ref{jitter} in place of a fixed age bound. In both classes a zero-delay experiment starting at rest attains the supremum. Two alternating error vectors give $y=\Gamma_n\ep$ at a fixed maximizing phase $X_*$ on every sufficiently late odd stage.
\end{theorem}

The maximization in \eqref{sharp_gain} is finite in an algebraic sense. Between switches each coefficient is a polynomial with rational coefficients. Split at the real zeros of the nonzero coefficients, then check endpoints and real critical points of each resulting polynomial sum. Constant pieces require only one endpoint. The gain belongs to this schedule. Proposition~\ref{limits} supplies a separate lower bound for all controllers.

\begin{figure}[htbp]
\centering\includegraphics[width=.90\linewidth]{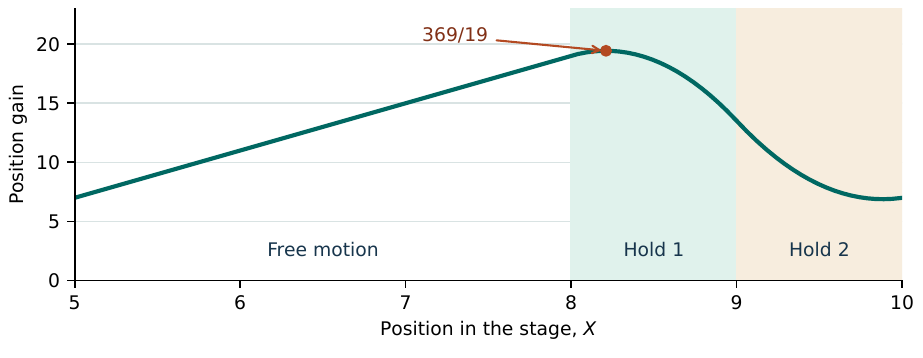}
\caption{The exact position gain for the double integrator. Recording only the end of each stage gives a gain of $7$. The largest excursion occurs inside the first hold.}\label{fig:gain}
\end{figure}

\proofsource{arg:double}
\begin{corollary}[One and two integrators]\label{double}
One has $\Gamma_1=1$ and $\Gamma_2=369/19$.
\end{corollary}
The second value is reached at $X=8+4/19$, between two sampling instants. Formula~\eqref{gain2} gives the complete profile in Figure~\ref{fig:gain}.

\addtocontents{toc}{\protect\setcounter{tocdepth}{2}}
\section{From the noise bound to optimal control}\label{sec:timing}

The first six subsections ask what can be guaranteed in the limit. The remaining six charge for the path to that limit. For the cost of waiting, start at Section~\ref{sec:whole}. For the change from finite settling to infinitely many reversals, see Section~\ref{sec:signed}.
The value $369/19$ suggests that we should take the two readings further apart. There is a price to pay. The error in the slope of a line is divided by the distance between its two observations, but the line is extrapolated until the next correction begins. Increasing both distances in the same proportion gives little improvement.

In this section the gain of a law means the supremum of $\limsup_{t\to\infty}|y(t)|/\ep$ over admissible experiments with $\ep>0$. We keep $H,K,U$ fixed. For the first five rows below we require a deadline of $O(H+D)$ for noiseless constant delay, with a constant allowed to depend on the design and initial state, uniformly over output histories of norm at most one. The first six constructions also tolerate changes of the common delay between the relevant observation windows. The last row uses a single constant delay for its deadline. The finite sampling argument of Section~\ref{sec:law} applies to any real-valued prehistory whenever a norm bound is not specified. The following distinctions are essential.
\begin{center}
\small\renewcommand{\arraystretch}{1.2}
\begin{tabular}{@{}p{.62\linewidth}ll@{}}
\toprule
What may change & Best gain & Status\\\midrule
Five slots, one slot for computation & $369/19$ & Minimum\\
Five slots, immediate actuation allowed & $175/19$ & Minimum\\
Fixed pattern on a doubling clock, any stage length & $5$ & Infimum only\\
Preassigned two-reading schedules with a linear deadline & $3$ & Infimum only\\
Velocity estimates of Theorem~\ref{memory} & $1$ & Infimum\\
Growing separation, Theorem~\ref{thm:anchor} & $1$ & Minimum\\
Active test, Theorems~\ref{thm:joint} and~\ref{thm:soft} & $1$ & Minimum\\\bottomrule
\end{tabular}
\end{center}
The first two minima use integer slots and one initial slot without readings. Theorem~\ref{thm:anchor} allows a slowly growing factor in the deadline. The distinction between an infimum and a minimum matters here. For a fixed linear deadline the memory designs in Theorem~\ref{memory} approach one as the deadline constant increases.

\subsection{The cost of an arbitrary pair of holds}
For now retain the doubling clock \eqref{clock}, with $T$ free. Denote the two observation nodes by $v_0,v_1$ and the three switching instants by $a,b,c$. Write
\[
 T\le v_0<v_1\le a<b<c=2T,\qquad
 s=v_1-v_0,\quad h=b-a,\quad k=c-b,\quad S=c-a.
\]
For a physical implementation on the original grid, $T$ and the offsets from $T$ are integers in slot units. Real-valued nodes in the optimization first give a relaxation. We require a positive guard $v_0-T$ when using these nodes for unknown delays. A guard of one slot gives exactly the qualification condition of Section~\ref{sec:law}. A smaller fixed positive guard replaces $D$ in that condition by $D/(v_0-T)$. The command test \eqref{gate}, the proof of permanent admission and the linear deadline still apply with the new nodes and their constants. A last observation at $a$ is causal because position cannot jump in response to a held command.

\proofsource{arg:4613}
\begin{theorem}[Exact peak and time of the peak]\label{timingpeak}
The maximum asymptotic gain and its location are
\begin{equation}\label{timingvalue}
 \boxed{\quad\Gamma=1+\frac{2(2a-v_1)}s+
 \frac{4hS}{s(b+c)},\qquad X_*=a+\frac{2hS}{b+c}.\quad}
\end{equation}
At zero delay, repeating the pair of errors $(\ep,-\ep)$ realizes the pointwise envelope at every phase of each stage for which both that stage and its predecessor are accepted. The displayed peak is the maximum over those phases.
\end{theorem}
The largest position error occurs strictly inside the first hold. For the maximizing pair of errors the plant is still moving away from zero at the first switch. The additional distance travelled before the velocity vanishes gives the last term of \eqref{timingvalue}. Appendix~\ref{proof:timingpeak} gives the three pieces of the error curve.

\proofsource{arg:4642}
\begin{theorem}[Optimal grid]\label{grid}
Allow one or more slots at the start and for each hold, and require a gap of at least $\rho$ slots after the second observation. For integers $\rho\ge0$, $T>3+\rho$, the unique optimum is
\[
 (v_0,v_1,a,b)=(T+1,\,2T-2-\rho,\,2T-2,\,2T-1).
\]
The exact minimum is
\begin{equation}\label{gridgain}
 \Gamma_{\min}(T,\rho)=5+\frac{8+6\rho}{T-3-\rho}
             +\frac{8}{(T-3-\rho)(4T-1)} .
\end{equation}
Its infimum over integer $T$ is $5$. Even allowing arbitrary real times in the doubling pattern cannot give equality with $5$.
\end{theorem}
The earliest first reading and the latest second reading give the largest separation. Two holds of minimum length leave room for both readings and minimize the extra distance travelled during braking. The equality conditions in Appendix~\ref{proof:grid} give uniqueness.

For $T=5$, $\rho=1$ the original five-slot experiment was already optimal. At $\rho=0$ the two readings can instead be taken at offsets $1$ and $3$, with actuation starting at $3$. The gain falls from $369/19$ to $175/19$. A long stage gives the second reading more leverage on the slope, while the two commands can still be held for one slot each.

\subsection{Changing the rate of growth of the clock}
Here a timing change means an arbitrary preassigned sequence of consecutive stages on the original $H$-grid. In each stage take two distinct observations while coasting, extrapolate the affine fit and cancel it with two consecutive holds, subject to the same whole-block test. In this subsection we use physical time. A schedule is independent of the readings and of $D,\ep$.

\proofsource{arg:three}
\begin{lemma}[Unavoidable extrapolation]\label{three}
Every such schedule has gain at least $3$.
\end{lemma}

\proofsource{arg:4652}
\begin{proposition}[The lower limit cannot be attained with a uniform linear deadline]\label{prop:echo}
Consider a fixed sequence of consecutive stages on the $H$-grid, with two readings $u_j<v_j\le a_j$, two holds $[a_j,b_j)$ and $[b_j,c_j)$, and $c_j\le u_{j+1}$. Use the same affine interpolation, exact two-hold cancellation and whole-block test as above. Suppose the asymptotic position gain is at most $3$. Even with zero initial state and exact readings, for every positive integer $k$ and all sufficiently large $D\in H\mathbb N$ there is an output history of norm at most one for which $y(t)\ne0$ at some $t\in H\mathbb N$ with $kD<t<(k+1)D$ with constant delay $D$. Thus a deadline $C(H+D)$ uniform over these histories requires gain strictly greater than $3$.
For the nonzero response it suffices to assume the one-sided bound $\limsup_j y(a_j)/\ep\le3$ for the single pattern $(\ep,-\ep)$ repeated at zero delay from rest for each $\ep>0$. Here $j$ runs over all stages.
\end{proposition}
At gain three, the extrapolation estimate~\eqref{extrapolation} in the proof of Lemma~\ref{three} forces the observation spacings to become small relative to the elapsed time. Many corrections can then be made before the first of them is seen. By choosing the prehistory we can make each of the first $k$ responses die away and still obtain a later nonzero response. Appendix~\ref{proof:prop:echo} gives the construction, including the scaling that keeps every command within the cap through this later response.

\proofsource{arg:4685}
\begin{theorem}[Sharp infimum over preassigned timings]\label{slow}
In the class of Lemma~\ref{three} with a uniform linear deadline the infimum is $3$ and no schedule attains it. More precisely, for an integer $N\ge1$ and a real $r>1$, take
\[
 L_j=H\lceil r^j\rceil,\quad t_0=0,\quad t_{j+1}=t_j+(N+4)L_j .
\]
Measure at offsets $1,N+1$ and apply the two unit holds starting at $N+2,N+3$ in units of $L_j$. The exact gain is
\begin{equation}\label{slowgain}
 G(N,r)=1+\frac{2(3+r(N+2))}{N}+
 \frac{r^2}{N\{r(N+7/2)+1/2\}} .
\end{equation}
The two readings may be arbitrary real numbers at every stage with $L_j<D$. For some $J$ all stages $j\ge J$ are qualified and accepted, with
\[
 t_{J+2}\le C_{N,r}\left(H+D+\frac{|y(0)|+\ep}{QH}+\frac{|y'(0)|}{Q}\right),\qquad Q=KU .
\]
If the readings are exact with a common delay in each qualified pair, this also bounds the time to permanent rest.
\end{theorem}
Take $r=1+1/N$ and let $N$ increase. The first two terms of \eqref{slowgain} tend in sum to three and the last tends to zero. Each such clock has a linear deadline, with a constant depending on the clock. Appendix~\ref{proof:slow} proves the formula including the effect of rounding to the grid.

\subsection{How far can we go by retaining earlier readings?}\label{sec:memory}
A short interval between two position measurements magnifies the error in their difference quotient. A long interval reduces this error, but may contain several changes of input. For uniformly sampled signals with known positive bounds on the measurement noise and the second derivative, \citet[Theorem~1]{diff} determine the best worst-case accuracy of causal differentiation. Here we know the acceleration on every past hold and can subtract its contribution exactly. We can therefore use a long interval for estimating velocity and a short one for correcting position, keeping the same sensor and actuator limit.

\proofsource{arg:4708}
\begin{theorem}[Approaching the information bound]\label{memory}
For each integer $m\ge16$ there is a delayed-position controller with $|u|\le U$ whose worst asymptotic position gain $G_m$ satisfies, with $\kappa=1/(10000m)$,
\begin{equation}\label{memorygain}
 1+\frac{4}{2m+1}\ \le\ G_m\ \le\ 1+\frac{10}{m-7\kappa}.
\end{equation}
Here $G_m$ is the supremum of $\limsup_{t\to\infty}|y(t)|/\ep$ for $\ep>0$ over the admissible data. The bounds also hold at each fixed positive error bound. For exact measurements with a common delay within each pair, the time to rest is $O_m(H+D)$ for fixed initial state, grid, gain and actuator limit. The delay may change between pairs. With exact measurements and arbitrary bounded delays, convergence is faster than every inverse power of time.
\end{theorem}

\paragraph{Construction.}
Use $m$ blocks of length $4h$ at each scale $h=2^jH$, starting with $j=0$. Within a block keep the input zero for $2h$ and read the position at offsets $h$ and $2h$. Denote these readings by $z^-$ and $z$, and the second reception time by $t$. Write $\ell=(z-z^-)/h$. At the first scale use $\widehat v=\ell$. Subsequently retain the second reading $z_o$ of the corresponding block at the preceding scale. For block $i=0,\ldots,m-1$ its age is
\[
 L=(2m+2i+1)h,\qquad 2mh\le L\le 4mh.
\]
Only the last $m$ second readings and the intervening applied commands are needed. Form
\[
 \Delta=K\int_{t-L}^{t}u(r)\,dr,\qquad
 s=\frac{z-z_o+K\int_{t-L}^{t}(r-t+L)u(r)\,dr}{L}.
\]
Both integrals are finite sums over known holds. Use the local estimate $\widehat v=\ell$ if
\begin{equation}\label{selector}
 L|\ell-s|\le\kappa h\bigl(|\ell|+|\ell-\Delta|\bigr)
\end{equation}
and otherwise use $\widehat v=s$. At $t$ set $b=h\widehat v$ and propose two normalized commands
\[
 a_0=-z-3b/2,\qquad a_1=z+b/2 .
\]
Apply $a_0/(Kh^2)$ and $a_1/(Kh^2)$ for $h$ each if both magnitudes are at most $U$. Otherwise discard both. The first hold uses the reading at the same grid instant, as allowed by causal zero-order hold control.

For fixed $h$ the nominal pair and its feasibility test coincide with the two-step law on $G(2)$ of \citet[Sections~2.2 and~3.2, (2.12) and (3.12)--(3.14)]{Gao2004}. Indeed, in coordinates $x_1=y-hy'/2$, $x_2=y'$ the exact held update is $x_1^+=x_1+hx_2$, $x_2^+=x_2+hKu$. Evaluate the law at $(z-h\widehat v/2,\widehat v)$ with acceleration bound $KU$. The analysis in Appendix~\ref{proof:memory} accounts for the estimation errors and the decision to discard the entire pair outside that region.

With exact readings and a common delay within each pair, the short difference gives the velocity exactly once both emissions lie in the same coast. The first accepted correction on a sufficiently large scale removes the velocity and the next removes the position error. With noise the long difference limits the error in the slope. The block estimates in Appendix~\ref{proof:memory} show why the selector retains both properties.

\paragraph{The leading constant for the memory law.}
Keeping the actual age of the stored reading in each block sharpens \eqref{memorygain}. Put
\[
 d=2m+1,\qquad A=\frac{11}4-\frac{3d}{4(d+2)},\qquad
 C_m=\frac2d\left(4+\frac1{4A}\right),\qquad
 \beta=\frac{4\kappa}{m-7\kappa}.
\]
Then
\begin{equation}\label{eq:memory-sharp}
  1+C_m\le G_m\le 1+(1+\beta)C_m,
  \qquad \lim_{m\to\infty}m(G_m-1)=\frac{33}{8}.
\end{equation}
The gap between these bounds is $O(m^{-3})$.

The worst block in the estimate is the second one at the new scale. Alternating the signs of the errors from one scale to the next gives the matching lower bound to leading order. The calculation follows the proof of Theorem~\ref{memory} in Appendix~\ref{proof:memory}.

\begin{figure}[htbp]
\centering\includegraphics[width=\linewidth]{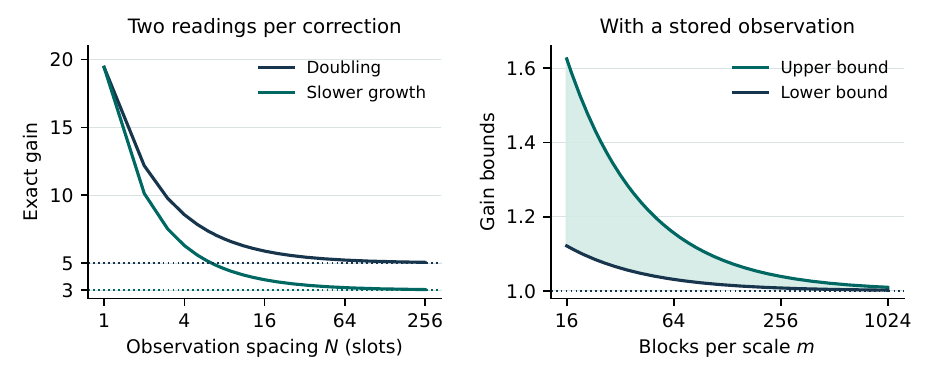}
\caption{Left, the optimal one-slot computation gap design on a doubling clock with $T=N+4$, and the slower clock $r=1+1/N$. Right, the bounds in \eqref{memorygain}. The horizontal axes represent different design choices. The plotted quantities impose no common bound on the time constant.}\label{fig:timing}
\end{figure}

The sharper estimate guarantees $G_m<1.10$ at $m=41$ and $G_m<1.01$ at $m=412$. The preceding integers fail by the lower bound. Figure~\ref{fig:timing} shows the simpler estimates of \eqref{memorygain}.

\paragraph{Choosing a design.}
For a one-slot computation gap and a target gain above five, \eqref{gridgain} gives a direct test of the shortest admissible dyadic stage. Write the target as $5+\delta$ and $N=T-4$. One needs
\[
 4\delta N^2+(15\delta-56)N-218\ge0 .
\]
Thus one takes the ceiling of the positive root, with a minimum of one. For example $N=14$ still gives a gain above six and $N=15$ brings it below six. A target between three and five calls for a different clock. For $r=1+1/N$, formula \eqref{slowgain} gives $3<G(N,r)\le3+17/N$ for $N\ge1$. For a target between one and three the additional measurement retained by the velocity estimator is crucial in our construction.
\subsection{Attaining unit gain in every order}\label{sec:anchor}
\citet[Theorem~1]{Choi2023States} regulates the chain when each state has its own unknown, bounded measurement delay. Here only position is observed. Two readings far apart give a good estimate of velocity. For order $n$ we need $n-1$ such distances, without storing the intermediate readings. The key is to let those distances grow relative to the duration of a correction.

\proofsource{arg:thm:anchor}
\begin{theorem}[Unit asymptotic position gain]\label{thm:anchor}
For every $n\ge1$ a single causal controller for \eqref{plant}--\eqref{read} uses at most $3n$ persistent real registers in addition to the clock. It respects the cap and, for each $D,\ep\ge0$, satisfies
\[
 \sup_{\text{admissible data}}\limsup_{t\to\infty}|y(t)|=\ep,
 \qquad y^{(r)}(t)\to0\ (1\le r<n),\qquad u(t)\to0 .
\]
For exact readings convergence is faster than every inverse power. If in addition the delays agree within each qualified block, the plant reaches permanent rest. Given any nondecreasing unbounded function $\omega\ge1$ on $[1,\infty)$, the clock can be chosen to guarantee rest on $\mathcal B(R_0)$ within $O_n(S\,\omega(S/H))$, where $S=H+D+R_0$.
All conclusions remain valid if the readings in blocks with slot length $h<D$ are replaced by arbitrary real numbers. The deadline is uniform over these replacements.
\end{theorem}

\paragraph{The controller.}
At scale $h=2^jH$ run $m_j$ consecutive blocks of $2n$ slots of length $h$. Start with $m_0=1$, increase by zero or one at each scale and require $m_j\to\infty$. The simplest choice is $m_j=j+1$. Leave the first $n$ slots free, reading at the end of each. Let $t$ be the last reading time, $X=(s-t)/h$ and $p$ the free polynomial at $t$ in this coordinate. Use the coefficient one-norm throughout. Form two interpolants of degree below $n$.
\begin{itemize}
\item The local interpolant $p^s$ uses the current readings at $1-n,\ldots,0$.
\item The long interpolant $p^\ell$ uses $z(t)$ at zero and one stored reading from each of the preceding $n-1$ scales. Store the last reading of the first free interval of each scale. For a stored time $b$ use at $(b-t)/h$ the value
\[
 z(b)+K\int_b^t\frac{(b-s)^{n-1}}{(n-1)!}u(s)\,ds .
\]
Taylor's formula backwards shows that this equals $p((b-t)/h)+E_b$, where $E_b=z(b)-y(b)$. Update the integral for each retained time by adding the contribution of every applied hold. Store also the local norm $\|p^s_b\|$ computed at $b$.
\end{itemize}
Each retained block contributes two numbers, a corrected value and a norm. This takes at most $2n$ registers. Use the other $n$ registers for the short samples. At the decision time overwrite them with the commands of the current block, after updating the retained values for these commands. This advance correction is valid because the block runs to completion before another sample is needed.

Use $\widehat p=p^s$ until all stored times are available. Thereafter use $p^s$ if
\[
 \|p^s-p^\ell\|\le \frac{\sigma_n}{m_j}\bigl(\|p^s\|+\textstyle\sum_b\|p^s_b\|\bigr),
 \qquad \sigma_n=\frac{1}{n(3n+2)^{n-1}},
\]
and $p^\ell$ otherwise. The factor $\sigma_n$ compensates for adding $n$ norms and extrapolating a polynomial of degree $n-1$. Starting at $t$, apply the $n$ holds of Lemma~\ref{steer} at nodes $0,\ldots,n$ with $a=F\widehat p$ and the test $\|a\|_\infty\le Qh^n$ of \eqref{gate}. Keep the first stored sample of the current scale separately until the scale ends. Register precision and counter range are unrestricted. For $n=1$ the two interpolants coincide.

\subsection{One controller for both bounds}\label{sec:joint}
Can we dispense with the factor $\omega$ in Theorem~\ref{thm:anchor}? For constant delay we can. The useful observation is that a large delay can reveal itself \emph{after} a correction appears to have succeeded. We leave a recognizable interval in the motion and keep looking for it, even when the plant appears to be at rest.

\proofsource{arg:thm:joint}
\begin{theorem}[Unit gain and a linear settling time]\label{thm:joint}
For each $n\ge1$ a single causal law for \eqref{plant}--\eqref{read}, specified by $n,H,K,U$, uses at most $4n$ persistent real registers in addition to the clock, launch index and discrete logic, respects $|u|\le U$, and has both properties below for every real-valued prehistory, including unbounded ones.
\begin{enumerate}
\item For every finite $D,\ep\ge0$ the worst asymptotic error over all admissible data satisfies
\[\sup_{\rm data}\limsup_{t\to\infty}|y(t)|=\ep.\]
\item With $e_t=0$ and $d_t=\tau\in[0,D]$ constant, every initial state in $\mathcal B(R_0)$ reaches permanent rest by
\[
 T_{\rm settle}\le C^2(\tau+nH+R_0).
\]
Here $C$ depends only on $n$. An additional $D$ clears the measurement channel.
\end{enumerate}
\end{theorem}

The two quantifiers matter. The second assertion concerns the same delay at every reading, including those used to detect the initial signal. The first is a bound on the entire continuous motion in the limit. Neither assertion limits the transient displacement. The construction below deliberately excites the plant.

\paragraph{Clock and restart rule.}
Keep $u=0$ until the first nonzero reading at a positive grid time $B$. Each episode starts at the \emph{absolute} time $B$ and uses its multiples as a grid. Write $J=\Lambda nR^n$ for the coefficient denoted by $B$ in \eqref{const}. Choose $c$ as the ceiling of the maximum below and put
\begin{align}
 W&=\sum_{r=0}^{n-1}(1+T)^r,\qquad
 c=\left\lceil\max\{n+3,\,2J(n+2),\,8MW(n+3)\}\right\rceil,\nonumber\\
 C&=n+2+T(2^n-1)c+(n+2)T2^n c .\label{eq:joint-clock}
\end{align}
Apply $u=U$ on $[B,E)$, $E=(n+2)B$. For the rest of the episode limit all commands to $U/4$ by the whole-vector test \eqref{gate}. Start a rolling test at $s=(n+3+k)B$, $k=0,1,\ldots$, reporting at $s+nB$. Raise a flag if
\begin{equation}\label{eq:alarm}
 \left|\Delta_B^n z(s)\right|>QB^n/2,\qquad
 \Delta_B z(s)=z(s+B)-z(s).
\end{equation}
A rejected vector raises the flag at the last reading used for that vector. Keep the first flag, applying zero in place of each rejected vector. If the first flag occurs at $t$, start a fresh episode at $B'=\max(CB,t)$, clearing all stored values. A restart takes precedence over any command then due. With no flag the episode continues indefinitely.

\paragraph{The first $n$ corrections.}
Starting at $E$, run exactly $n$ stages of Section~\ref{sec:law} with slot lengths $2^i cB$, $0\le i<n$. They end at $S_0=E+T(2^n-1)cB$. Discard their observations. Only the plant state passes to the next part of the controller.

\paragraph{Subsequent corrections.}
At scale $j\ge0$ use $n2^j$ blocks of $T$ slots each, with slot length $h_j=2^j h_0$, $h_0=2^ncB$. In a block starting at $s_0$ write $X=T+(s-s_0)/h_j$. Read at $t=s_0+nh_j$, so $X_*=T+n$. Scale zero is entirely quiet. At each scale retain the readings from blocks $i2^j$, $0\le i<n$, numbered from zero. These will be the anchors for the next scale.

In each block of scale $j\ge1$ use the preceding anchors at times $b_i$, spaced by $L=T2^{j-1}h_{j-1}$. Update their readings with the actual applied holds, using the backward integral in Section~\ref{sec:anchor}. In the coordinate $V=(s-b_0)/L=a+bX$ the anchors have coordinates $i$. Interpolate their corrected values by $r(V)$ of degree below $n$. Use
\begin{equation}\label{eq:recenter}
 \widehat p(X)=r(a+bX)+z(t)-r(a+bX_*),\qquad b=\frac{2}{T2^{j-1}} .
\end{equation}
Propose $F\widehat p$ on the last $n$ slots as in Section~\ref{sec:law}, testing against $Qh_j^n/4$. Thus the newest reading fixes the height of the interpolant. The older readings determine its shape. The first active block ends at $CB$.

\paragraph{Memory.}
Keep two banks of $n$ corrected values, one for the current scale and one for the next. The pending commands take another $n$ cells. The detector stores only the last $n$ readings. The incoming reading completes the difference before the oldest value leaves the window. During the coarse sweeps reuse one of the first three banks, since the fine stage starts with all three empty. Within a coarse sweep the command vector can be recomputed from its $n$ readings. This gives $4n$ persistent real cells, excluding fixed design constants and temporary arithmetic. This count is an upper bound.

The deadline has the optimal order by Corollary~\ref{cor:deadline-scale}. Its constant is conservative. In particular the waiting rule preserves a zero record, but an arbitrarily small nonzero constant initial position with zero delay triggers a full pulse at $H$. Its displacement at $E$ is $Q((n+1)H)^n/n!$. The law is therefore not Lyapunov stable at the origin with this clock reset.

\subsection{A returning probe and stability at the origin}\label{sec:soft}
The pulse in Theorem~\ref{thm:joint} has two drawbacks. Its size is fixed, and it leaves momentum which must later be removed. Can a much smaller pulse produce an equally decisive test? In exact arithmetic a test may be as small as the signal that defines its threshold. With unknown noise we must also decide how to increase the threshold if a test is misleading.

We first design a probe which restores the free motion exactly. To measure its cost I use the two absolute areas of the MIACE criterion \citep[Sec.~3, (10)--(11)]{TomovMIACE2026}. A chain has no finite static gain. Here the reference for the probe is the unforced motion, and the equilibrium command for the added displacement is zero. This distinction allows us to evaluate the extra motion even on a moving plant.

\proofsource{arg:prop:probe}
\begin{proposition}[Cost and visibility of a returning probe]\label{prop:probe}
Fix a time unit $B>0$, a duration factor $m>0$ and a displacement $\Delta>0$. Use $n$ consecutive holds of length $mB$ to add a displacement $\Delta$ at rest relative to the free motion. Apply their negatives, in the same order, over another $n$ holds. The unique outward commands are
\[
 Ku_i=\frac{\Delta}{(mB)^n}(-1)^i\binom{n-1}{i},\qquad 0\le i<n .
\]
Each leg is monotone relative to the free motion. At the end all added derivatives of orders $0,\ldots,n-1$ vanish. In units $B,\Delta$, with command $v=KB^nu/\Delta$, the absolute tracking-error and command areas of one leg satisfy
\begin{equation}\label{eq:probe-areas}
 A_e=\frac{nm}{2},\qquad A_u=\frac{2^{n-1}}{m^{n-1}},\qquad
 A_e^{n-1}A_u=n^{n-1}.
\end{equation}
The complete probe, measured against zero added displacement, has squared cost $4(A_e^2+\alpha A_u^2)$. At $\alpha=1$ the choice $m=n+1$ uniquely minimizes this cost and maximizes the first-lobe difference $\Delta/m^n$ among $m\ge n+1$, provided it meets the cap.
\end{proposition}

\proofsource{arg:thm:soft}
\begin{theorem}[Unit gain, linear settling time and stability at reset]\label{thm:soft}
For each $n\ge1$ a law using only $n,H,K,U$ satisfies both conclusions of Theorem~\ref{thm:joint}, with an order-dependent change of the deadline constant. In addition, write $b$ for the history bound and set
\[
 \delta=b+\ep+\max_{0\le r<n}H^r|y^{(r)}(0)|.
\]
For every fixed finite $D$ there are $\delta_*>0$ and $F_*<\infty$ such that, for $\delta\le\delta_*$, uniformly over all permitted ages and errors,
\begin{equation}\label{eq:soft-stability}
 \sup_{t\ge0}\max\left\{\,\max_{0\le r<n}H^r|y^{(r)}(t)|,\ KH^n|u(t)|\,\right\}
 \le F_*\delta .
\end{equation}
In particular the origin is Lyapunov stable for exact measurements from the prescribed reset time.
\end{theorem}

\paragraph{Choice of amplitude.}
Put $\mu=\binom{n-1}{\lfloor(n-1)/2\rfloor}$. Let $g$ initially be the first positive grid time with a nonzero reading. The silent case is as in Theorem~\ref{thm:joint}. Leave the input zero from $g$ to $B=(n+1)g$ and let $M_g$ be the maximum magnitude among the $n$ readings at $2g,3g,\ldots,B$. Set
\begin{equation}\label{eq:soft-update}
 A=\min\{QB^n/\mu,\ \max(M_g,a)\},\qquad q=A/B^n,
\end{equation}
where $a=|z(g)|$ initially and $a=2A_{\rm previous}$ subsequently. Start the probe of Proposition~\ref{prop:probe} at $B$ with $m=n+1$ and $\Delta=m^n A$. Proposition~\ref{prop:probe} compares durations at fixed $B,\Delta$. Here we choose the duration first and scale $\Delta$ with $A$, so that the difference on a full first-lobe window is exactly $A$. The first lobe has $Ku=q$, the largest magnitude is $\mu q\le Q$, and the probe ends at $E=eB$, $e=1+2n(n+1)$. Now use the rolling test \eqref{eq:alarm} starting at $E+B$, with threshold $A/2$. Run exactly the coarse and fine blocks of Theorem~\ref{thm:joint} from $E$, replacing the ordinary bound on $|Ku|$ by $q/4$. For the constants $J,M,W$ of that theorem take
\begin{align}
 K_d&=n[4(n+1)]^{n-1},\qquad s=\max(2^n\mu,2n!K_d),\qquad \lambda=(1+e)s,\nonumber\\
 c&=\left\lceil\max\{\lambda,2Je,8MW\lambda,2e+n+1\}\right\rceil,\nonumber\\
 C&=e+T(2^n-1)c+(n+2)T2^n c .\label{eq:soft-clock}
\end{align}

\paragraph{How to restart after a late report.}
As before, act on the first flag at $t=\max(CB,t_{\rm flag})$. Until then retain the whole-vector gate, applying zero on rejection. At $t$ interrupt the current block and use its slot length $h$ (the just completed length at an endpoint). Thus $H\le h\le t$. Before beginning another quiet interval, apply the ordinary law of Section~\ref{sec:law} with bound $|Ku|\le Q/4$ at successive slot lengths $h,2h,\ldots,2^{k-1}h$, where $k$ is the least nonnegative integer with $2^kh\ge t$. Clear the old records. The next quiet interval starts at
\begin{equation}\label{eq:soft-bridge}
 g'=t+T(2^k-1)h,\qquad t\le g'\le(1+2T)t,\qquad B'=(n+1)g'.
\end{equation}
There are no detector tests during this transition or the quiet interval. These intermediate corrections prevent a small velocity at a very late report from acting freely for a time comparable to the entire elapsed time.

\citet[Sec.~2.2, (5)--(7)]{BelkouraRichardFliess2008} recover the delay of a single integrator by convolution. For a first-order lag, \citet[Result~2(iii), (27)]{LeonBarraEtAl2008} use the times of extrema after a doublet pulse. Here the last hold of the returning probe lets us read the delay from regularly spaced positions at any order.

\proofsource{arg:cor:read-delay}
\begin{corollary}[Reading the delay from the returning probe]\label{cor:read-delay}
Assume exact measurements with an unknown constant delay $\tau$. If a nonzero reading occurs at a positive sampling time, the same controller can also produce an estimate that becomes exactly equal to $\tau$ within $O_n(H+D+R_0)$ time and stays there. This includes delays between sampling instants. No additional actuation is required.

For a separate readout with errors bounded by a supplied $\ep$, consider any episode with constant $\tau\le E$. Let $l_i$ be the cardinal polynomials on $e,e+1,\ldots,e+n-1$ and put
\[
 \Gamma_n=1+\max_{0\le j\le e,\ j\in\mathbb Z}\sum_{i=0}^{n-1}|l_i(j)|,
 \qquad \rho=\Gamma_n\ep,\qquad
 a=B(2n!\rho/A)^{1/n}.
\]
If $a\le B$, the estimate satisfies $\widehat\tau\le\tau\le\widehat\tau+a$. In the model where each residual can be perturbed independently by at most $\rho$, the midpoint has minimax absolute error $a/2$ over $0\le\tau\le E$.
\end{corollary}
The readout compares the observed return with a polynomial fitted after the probe has left the plant. The last residual above the noise threshold identifies the relevant interval. Equation~\eqref{eq:delay-read} gives the estimate within it.

If the record is identically zero the controller never acts. A plant at rest with zero history produces this same record for every $\tau$. Identification in that case would require an independent excitation. The feedback never uses the estimated delay or a supplied noise bound. The noisy enclosure is conditional on $\tau\le E$. For a desired relative resolution $a/B\le\beta\le1$ it suffices to have $A\beta^n\ge 2n!\Gamma_n\ep$. This explains why reducing the amplitude at fixed absolute noise eventually loses this guarantee.

For a positive cascade of stable lags starting from zero, attainment of the MIACE lower bound forces a monotone step response \citep[Theorem~14]{TomovMIACE2026}. In our regulation problem the history can conceal even the sign of the initial position.

\proofsource{arg:prop:soft-limit}
\begin{proposition}[Why monotonicity cannot hold for the entire experiment]\label{prop:soft-limit}
No causal law with the histories in Section~\ref{sec:law} can bring every constant initial position to rest at zero delay and keep $|y(t)|\le|y(0)|$ for all constant delays, even with zero higher initial derivatives and constant history $|y(0)|$ on negative times. The model allows a jump at time zero.

More precisely, suppose that with exact readings and zero delay the motion from $a>0$ with zero higher initial derivatives satisfies $y(\ell H)=0$ for some integer $\ell\ge1$. For some integer $k\ge1$, constant delay $kH$ and constant history $a$ give $|y(kH)|>a$ for at least one of the two initial positions $\pm a$. If the zero-delay samples satisfy $|y(iH)|\le a$ for $0\le i<\ell$, then with delay $\ell H$ there is also a history of norm at most $a$ for which the motion from $-a$ satisfies $y(\ell H)=-2a$. In all these experiments the higher initial derivatives vanish.
\end{proposition}

\subsection{MIACE over the whole motion}\label{sec:whole}
A pulse that costs little can leave a very expensive correction. Even the time spent waiting for information enters the error integral. I now apply the two-area criterion of \citet[Sec.~3, (10)--(12)]{TomovMIACE2026} to the actual output, with reference and equilibrium command zero. In physical time put
\begin{equation}\label{eq:whole}
 {\cal E}=\int_0^\infty |y(t)|\,dt,\qquad
 {\cal V}=\int_0^\infty |Ku(t)|\,dt,\qquad
 {\cal J}_\alpha=\sqrt{{\cal E}^2+\alpha{\cal V}^2},\qquad \alpha>0 .
\end{equation}
A weight on $\int|u|$ is converted by dividing it by $K^2$. The units of $\alpha$ are time to the power $2n$. We optimize \eqref{eq:whole} for exact measurements and one constant unknown delay. With persistent errors even a constant offset can have infinite area. The asymptotic guarantee for noisy data will be stated separately.

\proofsource{arg:thm:total}
\begin{theorem}[The price of the complete transient]\label{thm:total}
Set $S=H+D+R_0$, $R_0>0$. Over the box \eqref{eq:time-radius}, all pointwise-defined real-valued histories and $0\le\tau\le D$, the infimum of the worst cost among causal, capped, finite-settling laws satisfies
\begin{equation}\label{eq:total-rate}
 \inf_{\cal K}\sup_{\rm data}{\cal J}_\alpha
 \asymp_n Q R_0\bigl(S^n+\sqrt\alpha\bigr).
\end{equation}
A valid lower constant is
\[
 c_n=\bigl((2^n(n+1)!)^2+1\bigr)^{-1/2}.
\]
Both constants depend only on $n$. The comparison remains valid when we divide the cost by $QR_0(S^n+\sqrt\alpha)$ \emph{before} taking the supremum and let the adversary also choose the parameters withheld from the controller. The two information patterns are as follows.
\begin{enumerate}
\item Given $D$, the same law works for all $R_0$ and all weights. It settles in time $O_n(S)$.
\item Given $R_0$ and the weight, a single law works simultaneously for every $D$ without receiving it. Its time bound is $O_n(S+\alpha^{1/(2n)})$. If started on the faster clock below, it settles in $O_n(S)$ and satisfies
\begin{equation}\label{eq:fast-cost}
 {\cal E}\lesssim_n QR_0 S^n,\qquad
 {\cal V}\lesssim_n QR_0\left(1+\log\left(1+\frac{D}{H+R_0}\right)\right).
\end{equation}
Both settings of this second law retain $\limsup |y|\le\ep$ on the box for arbitrary bounded ages and errors. The gain one is sharp for small positive $\ep$.
\end{enumerate}
\end{theorem}
The fast clock starts with $b=H\lceil\max(H,R_0)/H\rceil$. For the weighted clock replace the maximum by $\max(H,R_0,\alpha^{1/(2n)})$. The extra effort for an unannounced delay bound is logarithmic. Proposition~\ref{prop:replay-cost} shows why a uniform linear deadline can force this expense.

\proofsource{arg:prop:replay-cost}
\begin{proposition}[The cost of an unannounced delay]\label{prop:replay-cost}
Any single law independent of $D$ with deadline $c(H+D+R_0)$ for every $D$ must spend, in the worst case, at least
\[
 \Omega_c\bigl(QR_0[1+\log(1+D/(H+R_0))]\bigr)
\]
in absolute force area. More precisely, put $V=QR_0$ and choose an integer $b_*\ge\max(2,2c)$. For the effort lower bound no command cap is needed. It suffices that for every whole-period delay $\tau$ and bounded prehistory, the two initial states with $y^{(n-1)}(0)=\pm V$ and all lower derivatives zero satisfy $y^{(n-1)}(kH)=0$ whenever $kH\ge c(H+\tau+R_0)$. For each $D\ge0$ some whole-period delay $\tau\in[0,D]$, bounded prehistory and finite prefix of $N$ holds give, already for the positive initial sign,
\[
 \int_0^{NH}|Ku(t)|\,dt\ge
 V\,\frac{1+\log(1+D/(H+R_0))}{1+\log 3+\log b_*}.
\]

If in addition to the cost upper bound with constant $C_0$ in \eqref{eq:total-rate} one requires a deadline $c(H+D+R_0+L)$ with $L\ge0$ independent of $D$, then
\[
 \alpha^{1/(2n)}\lesssim_{c,C_0} H+R_0+L .
\]
Thus the extra time scale of the weighted law is necessary when it dominates $H+R_0$. Finally a single law independent of both $D$ and $R_0$ cannot satisfy the upper order in \eqref{eq:total-rate} simultaneously for every box, even at a fixed positive weight.
\end{proposition}

\subsection{An exact reduction to one trajectory}\label{sec:blind}
Suppose all higher initial derivatives vanish, the initial position lies in $[-x,x]$ with $x>0$, and $D$ is announced. Put $w=\lceil D/H\rceil$.

\proofsource{arg:thm:blind}
\begin{theorem}[The optimal use of the blind interval]\label{thm:blind}
In every order the minimax cost equals the infimum for a single trajectory starting from $x$, waiting with zero input for $w$ holds, and then reaching permanent rest. The equality holds at the level of attainable cost bounds. It also holds with the requirement of monotone motion towards zero.
Both assertions hold for all $\alpha\ge0$, with only the error area charged at $\alpha=0$.
\end{theorem}

For the two extreme initial positions the controller can receive exactly the same record up to the last decision before $wH$. The common input disappears from the half-difference. By waiting, the controller obtains the initial position at $wH$ and can scale the motion from $x$ to that position. This is the point at which the ambiguity of a delayed measurement becomes an initial cost for a fully observed problem. For two integrators we shall see this cost change the number of reversals. For three we shall bound the extra effort it induces without having to predict the number of crossings (Corollary~\ref{ic:cor:trade}).

\proofsource{arg:cor:one-total}
\begin{corollary}[Scalar optimum, allowing overshoot]\label{cor:one-total}
For $n=1$ and $\alpha\ge0$ write $x=kQH+r$ with $0\le r<QH$. The exact minimum squared cost is
\[
 \bigl(xwH+Q(kH)^2/2+r(kH+H/2)\bigr)^2+\alpha x^2 .
\]
More generally, consider two finite-settling scalar motions starting at $x_1\ge x_2$ with the same commands for the first $w$ holds. They may settle at different times. Put $\Delta=x_1-x_2$. For every integer $m\ge0$,
\[
 \mathcal E_1+\mathcal E_2\ge
 H\bigl[(w+m+\tfrac12)\Delta-m(m+1)QH\bigr],
 \qquad \mathcal V_1+\mathcal V_2\ge\Delta .
\]
\end{corollary}

\paragraph{Finite computations for arbitrary order.}
From here to the end of the section the unit of time is $H$. Write $u_i$ for the normalized force $H^n Ku$ on the $i$th hold after the wait, $c=QH^n$ and $\lambda=\alpha/H^{2n}$. Thus $\mathcal J_\alpha/H$ equals
\[
 J=\sqrt{E^2+\lambda V^2},\qquad E=wx+\int_0^\infty |y(s)|\,ds,\qquad V=\sum_{i\ge0}|u_i|
\]
with $s$ measured from the end of the wait. Let $J_M$ be the minimum for at most $M$ holds after the wait and $J_*$ the unrestricted infimum over all finite settling times. A finite feasible problem is convex. Terminal derivatives are affine, the box is compact, and the integral of the absolute value of an affine family of polynomials is convex and continuous. Exact area evaluation can split the holds at the real zeros. A feasible starting motion exists by Lemma~\ref{steer} with sufficiently long equal holds.

For convergence of finite-horizon values with additive stage costs see \citet[Theorem~6.1(ii)]{KG1988}. Here the norm is taken after accumulating both areas. We give an explicit error bound at a specified horizon.

\proofsource{arg:thm:repair}
\begin{theorem}[A geometric bound on the missing tail]\label{thm:repair}
There is a computable $L_n\ge1$ independent of $x,w,c,\lambda$. Given a feasible cost $U_0>0$, set
\[
 P_1=(1+\sqrt\lambda)L_n,\quad
 \eta=\min\{x/(8U_0),c/U_0\},\quad
 \rho=P_1/(P_1+\eta),\quad d_N=P_1 U_0\rho^{N-1}.
\]
For $N\ge1$ and $d_N\le c$,
\[
 \boxed{J_*\le J_{N+n}\le J_*+d_N.}
\]
Alternatively, $L_n U_0/N\le c$ suffices for the additive bound $P_1 U_0/N$ in place of $d_N$.
Both bounds hold for $\lambda\ge0$ and with $wx$ replaced in $E$ by any fixed $W\ge0$. This term is an initial contribution to the error area. It is the same for every competitor and is retained at every cut. The active holds still have unit length.
\end{theorem}

An independent lower bound is useful when these general constants are large. Partition the first $N$ active slots into cells $s$ of lengths $\ell_s$. Write $\int_s y=x\ell_s+\sum_i h_{si}u_i$, where $h_{si}$ is the integral of the unit-hold kernel in \eqref{trace}. Return to $W=wx$. For $|\phi_s|\le1$, $b\ge0$ and $\lambda+b^2>0$ put
\begin{equation}\label{eq:dual-cost}
 Z=x\left(w+\sum_s\phi_s\ell_s\right)
    -c\sum_{i=0}^{N-1}\left(\left|\sum_s\phi_s h_{si}\right|-b\right)_+,
 \qquad J_*^2\ge\frac{\lambda(Z_+)^2}{\lambda+b^2}.
\end{equation}
Indeed, $E+bV\ge Z$ by testing the cell integrals and minimizing each force term on $[-c,c]$. For $\lambda>0$ Cauchy--Schwarz gives the bound. At $\lambda=0$ and $b>0$ it reduces to nonnegativity. There is no terminal constraint in this lower estimate. A feasible trajectory supplies the other side. The two computations can use different horizons.

\subsection{When is a monotone motion optimal?}\label{sec:greedy}
For the double integrator put $v_j=-y'(j)$ in normalized time, with $v_0=v_N=0$ and zero padding. The velocity is linear on each slot. A monotone decrease from $x$ is equivalent to $v_j\ge0$ and $\sum v_j=x$. The cap is $|v_j-v_{j-1}|\le c$. Integrating the triangular basis functions for velocity and taking their first moments gives
\begin{equation}\label{eq:whole-grid}
 E=wx+\sum_{j\ge1}jv_j,\qquad V=\sum_{j\ge1}|v_j-v_{j-1}|.
\end{equation}

\proofsource{arg:thm:greedy}
\begin{theorem}[Optimal monotone motion on the grid]\label{thm:greedy}
The minimum for all monotone motions, over all horizons, is given by a finite list of scalar quadratic minimizations. At a fixed speed limit $p>0$, put $f(v)=\sum_{i\ge0}(v-ic)_+$ for $v\ge0$. With $S_0=0$ take
\[
 v_j=\min\{jc,p,f^{-1}(x-S_{j-1})\},\qquad S_j=S_{j-1}+v_j .
\]
It suffices to compare these motions as $p$ varies.
\end{theorem}

For these comparisons we also allow $\lambda=0$. The restriction to one direction can sometimes be dropped. The following threshold concerns the weight on \emph{squared absolute input area}. In particular, changing the sampling period changes the numerical value of the physical threshold.

\proofsource{arg:thm:plateau}
\begin{theorem}[A sharp threshold for monotone optimality]\label{thm:plateau}
For $0<x\le2c$ and $\lambda\ge0$, a monotone minimizer among all finite motions exists if and only if
\begin{equation}\label{eq:threshold}
 \boxed{\lambda\ge\lambda_{\rm crit}(x),\qquad
 \lambda_{\rm crit}(x)=
 \begin{cases}
 (w+1)/12,&0<x<c,\\
 0,&x=c\ \text{or}\ x=2c,\\
 ((w+2)x-c)/(6c),&c<x<2c .
 \end{cases}}
\end{equation}
At $x=c$ the first knot $c$ alone suffices below $(w+1)/12$. For $c<x\le2c$ put $a_0=(w+2)x-c$. Use $(c,x-c)$ from $a_0/(6c)$ to $a_0/(4c)$. At $x=2c$ use $(c,c)$ also below $a_0/(6c)$. The following formulas cover the rest of the optimal monotone range.

More generally the following motions are globally optimal whenever the stated peak $p$ satisfies $p\le c$. In each list omit the initial and final zero velocities. At zero weight only the error area is minimized.
\begin{enumerate}
\item Use $k\ge1$ copies of $p=x/k$ when
\begin{equation}\label{eq:flat-weight}
 \lambda=\lambda_k(\theta)=\frac{k^2(2w+k+1)(k-1+2\theta)}{16},
 \qquad 0\le\theta\le1,\qquad \theta\ge1/3\ \text{if }k=1 .
\end{equation}
\item Between $\lambda_{k-1}(1)$ and $\lambda_k(0)$, $k\ge2$, use $k-1$ copies of $p$ and a final $r=x-(k-1)p$, where
\[
 \lambda=\frac{[wx+kx-k(k-1)p/2]\,k(k-1)}{8p},
 \qquad x/k\le p\le x/(k-1) .
\]
\end{enumerate}
For either of the two lists with $k\ge2$ and the indicated weight, put
\[
 E^\circ=(w+k)x-\tfrac12 k(k-1)p,\qquad V^\circ=2p .
\]
Every finite signed competitor satisfies
\[
 J^2\ge (E^\circ)^2+\lambda(V^\circ)^2
            +(E-E^\circ)^2+\lambda(V-V^\circ)^2 .
\]
This bound holds even if $p>c$. If $p\le c$, every minimizer at positive weight has the same two areas.
\end{theorem}

In particular the critical weight is discontinuous at saturation. Its left and right limits at $c$ are $(w+1)/12$ and $(w+1)/6$, yet the value at $c$ is zero. At $2c$ the left limit is $(2w+3)/6$ and the value is again zero. The statement concerns the existence of an optimal monotone path. It does not imply a discontinuity of the best cost.

\paragraph{The price of restricting the pulse shape.}
At $w=0$, $k\ge2$, $\theta=1/[2(k+1)]$ and $x/k\le c$, we obtain $\lambda=k^4/16$ and $J_*^2=x^2(2k^2+2k+1)/4$. Two opposite rectangular pulses of equal integer duration $m$ with no intervening coast require $x/m^2\le c$. Their cost satisfies
\[
 J_{\rm pair}^2=x^2(m^2+4\lambda/m^2)\ge x^2 k^2 .
\]
Taking $m=\lceil k/\sqrt2\rceil$ gives at most $x^2(k^2+4)$ by completing the square. At fixed $x,c$ the ratio of optimal cost to best paired cost therefore tends to $1/\sqrt2$. The saving comes from coasting between acceleration and braking.

\subsection{Arbitrary displacement and the failure of a single threshold}\label{sec:all-x}
There is a reason for stopping the preceding threshold formula at $2c$. At larger distances the set of weights can be disconnected, even though each fixed motion is optimal on an interval of weights. The distinction is between keeping one velocity profile and allowing the best monotone profile to change with the weight.

Use Theorem~\ref{thm:greedy} to choose a best monotone motion $v$, and remove trailing zero holds. Thus $v_0=v_N=0$ and $v_j>0$ for $0<j<N$. The travel distance $x$ and variation $V$ determine this trimmed minimizing profile for fixed $c$. Indeed, each speed is at most $V/2$, since the motion starts and ends at rest. The greedy construction with this ceiling dominates every partial distance and uses variation at most $V$. A strict increase in any partial distance would reduce the first moment and hence the cost. Thus all partial distances agree. Let $d_i=v_i-v_{i-1}$, so the normalized input is $-d_i$. Write
\begin{equation}\label{eq:pressure}
 s=2\lambda V/E,\qquad
 f_\ell(\delta)=\ell(\ell+1)/2-\ell\delta,\qquad
 P_i=f_{N-i}(\delta)-e .
\end{equation}
Here $E$ includes the wait. The two real parameters $\delta,e$ must be nonnegative and pass the following tests for $1\le i\le N$.
\begin{equation}\label{eq:prices}
\begin{array}{c|ccccc}
d_i & c &(0,c)&0 &(-c,0)&-c\\ \hline
P_i & \ge s &=s &[0,s] &=0 &\le0
\end{array}
\end{equation}
For an interior braking step at the end, $e=0$. Introduce
\begin{align}
 P^{+}_1(\delta,u)&=\delta-(1-u)^3/3,\nonumber\\
 P^{+}_j(\delta,u)&=j\delta-j(j-1)/2-1/3+(2j-1)u-u^2,\quad j\ge2.\label{eq:future}
\end{align}

\proofsource{arg:thm:strip}
\begin{theorem}[A finite test against arbitrarily long reversals]\label{thm:strip}
If $s\ge2/3$, a monotone minimizer among all finite motions exists if and only if there are $\delta,e\ge0$ and $0\le u\le1$ satisfying \eqref{eq:prices} and
\begin{equation}\label{eq:finite-strip}
 e\le P^{+}_1(\delta,u),\qquad
 P^{+}_j(\delta,u)\le e+s\quad(2\le j\le K),\qquad K=2+\lceil N/2\rceil .
\end{equation}
In this range it suffices to compare the motion with signed competitors stopping by $N+K$. At the proposed $u$ the upper tests in \eqref{eq:finite-strip} reduce to the one at $j=\max(2,\lceil\delta+2u\rceil)$. For every $s\ge0$ the exact general test is \eqref{eq:prices} together with the existence of a measurable $q$, $|q|\le1$, such that
\begin{equation}\label{eq:strip}
 0\le Y_j=-e+j\delta-\tfrac16+\int_0^j K_j(t)q(t)\,dt\le s,\qquad
 K_j(t)=\frac{(j-t)_+^2-(j-1-t)_+^2}{2},\quad j\ge1 .
\end{equation}
\end{theorem}

All inequalities of the finite test are affine in $e,\delta$ at fixed $u$. Eliminating these two variables leaves polynomial inequalities of degree at most three in $u$ on $[0,1]$. No approximation to a terminal time is required. The number $2/3$ here is a sufficient width for the periodic continuation. The next result deals with narrower intervals.

\proofsource{arg:4862}
\begin{theorem}[The five remaining distances]\label{thm:shortlist}
Suppose $x>2c$ and $0\le s<2/3$. A monotone minimizer is globally optimal exactly when it has $v_i=c\min(i,N-i)$ for $0\le i\le N$ and belongs to the following table, including the stated lower bound.
\begin{equation}\label{eq:exceptions}
\begin{array}{c|ccccc}
 x/c&4&6&9&12&16\\ \hline
 N&4&5&6&7&8\\
 \text{least }s &0&\sigma_6&\sigma_9&7/15&7/12
\end{array}
\end{equation}
Each $\sigma_r$ is the minimum width in \eqref{eq:prices}, \eqref{eq:strip} for its indicated profile. These are two universal computable real numbers. In particular, with zero effort weight the complete set of positive displacements admitting a monotone optimum is $\{c,2c,4c\}$.
\end{theorem}

At these prices the final braking step must be saturated. Working backwards, at most one increment can lie between the two saturation values. Since the increments sum to zero, only a triangular velocity profile, possibly with two equal central values, can survive. The inequalities in Appendix~\ref{proof:thm:shortlist} leave precisely the five distances in \eqref{eq:exceptions}. For $\sigma_6$ and $\sigma_9$ the same appendix gives two rational linear programs whose bounds differ by at most $7000/L$ for even $L\ge7000$.

\proofsource{arg:thm:four}
\begin{theorem}[Two disjoint weight intervals at four cap units]\label{thm:four}
Let $x=4c$ and let $t_0$ be the unique root in $[0,1/10]$ of
\[
 5t^3-6t^2-18t+1=0,\qquad s_0=3/2-t_0^3/6 .
\]
A monotone minimizer among all finite motions exists exactly for
\begin{equation}\label{eq:disconnected}
 \boxed{\quad 0\le\lambda\le\frac{w+2}{2}s_0
 \qquad\text{or}\qquad
 \lambda\ge\frac{3(4w+9)}{10}.\quad}
\end{equation}
In particular, under Theorem~\ref{thm:blind} with $x=4QH^2$ and $\alpha=3H^4$, there exists a minimax law giving monotone motion for every initial position if and only if $D=0$ or $D>2H$.
\end{theorem}

This example separates two design questions. The optimal monotone cost has a finite construction at every displacement. Whether allowing a reversal improves it can change more than once as effort becomes more expensive.

\proofsource{arg:cor:components}
\begin{corollary}[The set of admissible weights]\label{cor:components}
For every $x,c>0$ and $w\ge0$, the nonnegative weights admitting a monotone minimizer form a finite union of closed intervals, possibly including singletons. One interval is unbounded. It contains $[\lambda_k(0),\infty)$ for $k=\max(2,\lceil x/c\rceil)$.
\end{corollary}

\subsection{Finite settling or infinitely many reversals?}\label{sec:signed}

When a reversal helps, the infimum over finite motions need not be a minimum. Both behaviours occur for the same double integrator. At four cap units one reversal suffices throughout the gap of Theorem~\ref{thm:four}. At sufficiently small distances there is a second threshold, below the monotonicity threshold, at which finite settling itself is lost. We first establish what the limiting motion means.

Use zero-based slots $[i,i+1]$ after the wait, with $v_i=-y'(i)$ and $D_i=v_{i+1}-v_i$ (thus $D_i=d_{i+1}$ in \eqref{eq:prices}). Put $a_i=\int_i^{i+1}|y|$, $T_i=\sum_{j\ge i}a_j$ and
\[
 E=wx+T_0,\qquad V=\sum_{i\ge0}|D_i|,\qquad
 \beta=\lambda V/E=s/2 .
\]
In this subsection $\beta$ denotes the effort price, distinct from the displacement multiplier used in the proof of Theorem~\ref{thm:strip}. A relaxed trajectory has $y(0)=x>0$, $v_0=0$, linear velocity on every hold, $|D_i|\le c$ and $T_0<\infty$. We allow infinitely many nonzero commands. For fixed $\beta$, $a_i+\beta|D_i|$ is a norm of $(y(i),v_i,D_i)$ since a quadratic vanishing throughout a slot has zero coefficients. Removing the cap thus places the additive problem in the linear Minkowski regulator setting of \citet[Section~2.1, (2.1), (2.2) and (2.5)]{Rakovic2021}. We keep the cap and ask when a minimizing trajectory stops.

\proofsource{arg:thm:relax}
\begin{theorem}[Attainment and the number of reversals]\label{thm:relax}
The relaxed minimum exists and equals $J_*$. It is attained by a finite motion if and only if there is a minimizing sequence of finite motions with a uniformly bounded number of reversals. If there is no such minimum, every relaxed minimizer crosses the target infinitely often and the number of reversals tends to infinity along every minimizing sequence.
More generally, fix an integer $q\ge1$. If every relaxed optimum has at least $q$ reversals, then every minimizing sequence of finite motions eventually has at least $q$ reversals.

For every relaxed trajectory, including at zero effort weight, the knot velocities are absolutely summable and
\[
 V+6x\le12T_0,\qquad
 \sum_{i\ge n}|D_i|\le32T_n\quad(n\ge0).
\]

For a nonsettling minimizer and any positive integer $\ell$ with $\ell^2>4\beta$, every sufficiently late block of $2\ell+1$ holds contains both signs of the position error.

Set $P=12+384\lambda$, $\rho=1-1/P$. For a relaxed minimizer and any integer $M\ge32T_0/c$,
\begin{equation}\label{eq:signed-decay}
 T_{M+k}\le \rho^k T_M,\qquad T_M\le Pc/32,\qquad k\ge0 .
\end{equation}
\end{theorem}

In Fuller's double-integrator problem \citep{Fuller1960}, infinitely many control switches accumulate in finite time \citep[Section~1, after Fig.~1.2]{Borisov2000}. Here the hold length is positive. We count velocity reversals, and a nonsettling optimum oscillates over unbounded time.

\paragraph{A common local test.}
For $j\ge1$ add $h$ to $v_j$ and subtract $h$ from $v_{j+1}$. The position changes by $-h B_j$ on slots $j-1,j,j+1$, where the three pieces of $B_j$ in local time $t$ are
\begin{equation}\label{eq:bump}
 \tfrac12t^2,\qquad\tfrac12+t-t^2,\qquad\tfrac12(1-t)^2 .
\end{equation}
This is the cardinal quadratic B-spline, with piece integrals $1/6,2/3,1/6$ \citep[Theorem~3.1, (3.2)--(3.3) with $n=3$, and Appendix~B]{Janson2013}. If $\phi=\operatorname{sign} y$ off the zero set and $|\phi|\le1$ there, choose supporting slopes $g_i$ of $\beta|D|$ on $[-c,c]$ at $D_i$. A sufficient test is
\begin{equation}\label{eq:bump-support}
 g_{j-1}-2g_j+g_{j+1}=\int B_j\phi,\qquad j\ge1 .
\end{equation}
For a finite candidate, or one with geometric decay and bounded supporting slopes, the test proves optimality for $E+\beta V$ and hence for $J$ at $\lambda=\beta E/V$. See Appendix~\ref{detail:local} for the cancellation argument.

\proofsource{arg:thm:tail-price}
\begin{theorem}[A terminal obstruction and a horizon bound]\label{thm:tail-price}
At $\beta<1/12$ every finite optimum has a saturated acceleration on one of the last two holds before rest. Every nonsettling relaxed optimum at this price crosses zero and reverses exactly once on each sufficiently late hold. If $0\le\lambda\le1/144$ and $U$ is any upper bound on $J_*$, any finite optimum must reach permanent rest within
\begin{equation}\label{eq:stop-limit}
 \left\lceil 32(U-wx)/c\right\rceil+40
\end{equation}
holds after the wait.
For the same weights and $M=\lceil32(U-wx)/c\rceil$, every nonsettling relaxed optimum crosses the target exactly once and then reverses exactly once on each slot $[j,j+1]$ with $j\ge M+40$, numbering slots from zero after the wait.
\end{theorem}

The bound restricts the stopping time of a candidate. Its optimality still requires comparison with arbitrarily long competitors. We now solve that comparison explicitly on a whole interval of displacements.

\proofsource{arg:thm:cascade-opt}
\begin{theorem}[The threshold for finite settling]\label{thm:cascade-opt}
For $0<x\le\kappa c$, where $\kappa=0.7060783577\ldots$ is specified below, there is a number $\lambda_*(w)$, independent of $x,c$, with $0<\lambda_*(w)<(w+1)/12$. The following three alternatives are exhaustive.
\begin{enumerate}[label=\textnormal{(\roman*)},leftmargin=2em]
\item $0\le\lambda\le\lambda_*(w)$. No finite motion attains $J_*$. The unique relaxed optimum crosses the target once and reverses once on each hold after the first.
\item $\lambda_*(w)<\lambda<(w+1)/12$. The unique optimum settles in finite time and has at least one reversal. The required number of reversals tends to infinity as $\lambda$ decreases to $\lambda_*(w)$.
\item $\lambda\ge(w+1)/12$. There is a monotone finite optimum.
\end{enumerate}
The construction below gives $\lambda_*(w)$, the optimal knots and the number of reversals. In case \textnormal{(i)}, write $\theta_j$ for the local crossing time on slot $j\ge1$ and $r_j=|v_{j+1}/v_j|$. For $\lambda<\lambda_*(w)$,
\begin{equation}\label{eq:phase-limit}
 \theta_j\to\tau,\qquad
 r_j,\ |y(j+1)/y(j)|\to q,\qquad
 3\tau^2-2\tau^3=\tfrac12+6\beta,\qquad \tau(1+q)=1-\sqrt q .
\end{equation}
Here $1/2\le\tau<1$ and $0<q\le3-2\sqrt2$, with the largest ratio at $\lambda=0$. At the critical weight
\begin{equation}\label{eq:phase-critical}
 1-\theta_j\sim\frac1{2j},\qquad r_j\sim |y(j+1)/y(j)|\sim\frac1{4j^2}.
\end{equation}
The range for $\lambda\ge\lambda_*(w)$ extends to $0<x/c\le K(1/12)$, with $K$ defined below. In this larger range conclusions \textnormal{(ii)} and \textnormal{(iii)} still hold. At $\lambda=\lambda_*(w)$ the unique relaxed optimum is nonsettling, crosses the target once and reverses once on each hold after the first. No finite motion attains $J_*$ there.
\end{theorem}

\paragraph{Computing the threshold and the motion.}
At a fixed price $0\le\beta\le1/6$, integrate the three pieces of the local test~\eqref{eq:bump} from zero to $t$.
\[
 L(t)=t^3/6,\qquad C(t)=t/2+t^2/2-t^3/3,\qquad R(t)=(1-(1-t)^3)/6 .
\]
Starting at $\theta_0=0$, take the nondecreasing solution for $j\ge1$ of
\begin{equation}\label{eq:clipped}
 C(\theta_j)=\min\{2/3,\ 1/6+2\beta+L(\theta_{j-1})+R(\theta_{j+1})\}.
\end{equation}
Let $m$ be the first index with $\theta_m=1$, or $\infty$ if there is none. For finite $m$ set $r_j=0$ and $H_j=1/2$ for $j\ge m$. On earlier slots, or by backward iteration from a remote endpoint when $m=\infty$, use
\begin{equation}\label{eq:ratios}
 r_j=\frac{(1-\theta_j)^2}
 {1-\theta_j^2+2\theta_{j+1}-(1+r_{j+1})\theta_{j+1}^2},\qquad
 H_j=\theta_j-(1+r_j)\theta_j^2/2 .
\end{equation}
Put $p_1=x/(1/2+H_1)$, $p_{j+1}=r_jp_j$ and $v_j=(-1)^{j+1}p_j$. When $m$ is finite the motion has $m-1$ reversals and takes $m+1$ holds after the wait. The cap requires
\[
 x/c\le K(\beta)=\frac{1/2+H_1}{1+r_1},\qquad \kappa=K(0).
\]
For this motion put $A_\beta=T_0/x$ and $V_\beta=V/x$. The correspondence between price and weight is
\begin{equation}\label{eq:lambda-phase}
 \lambda(\beta)=\beta(w+A_\beta)/V_\beta,\qquad
 \boxed{\lambda_*(w)=\frac{w+A_{1/12}}{12V_{1/12}}}
\end{equation}
In this family the critical price is $1/12$. The waiting time enters only when we convert this price to a weight.

The limiting law \eqref{eq:phase-limit} also applies at any displacement to a nonsettling optimum with $\beta<1/12$. The last part of the \hyperref[arg:thm:cascade-opt]{proof} gives this extension.

A related use of thresholds occurs for perfect splines on a half-line. In \citet[Theorem~2 of the preprint]{Kovalenko2020} amplitude intervals determine the number of free knots and oscillation points between prescribed envelopes. Here the knots are fixed and a price determines how many times the velocity reverses before rest. Section~\ref{sec:passage} compares the two sequences quantitatively.

\proofsource{arg:cor:levels}
\begin{corollary}[Every finite number of reversals occurs]\label{cor:levels}
For $0<x/c\le K(1/12)$, with $K$ as in Theorem~\ref{thm:cascade-opt}, define $\beta_j$ by
\[
 2\beta_j+L(\theta_{j-1}(\beta_j))=1/3,\quad j\ge1,\qquad
 \lambda_j^{\rm rev}=\lambda(\beta_j).
\]
Then $\beta_1=1/6$ and $\beta_j$ decreases strictly to $1/12$. The unique optimum has exactly $j-1$ reversals for $\lambda_j^{\rm rev}\le\lambda<\lambda_{j-1}^{\rm rev}$, $j\ge2$.
The weights $\lambda_j^{\rm rev}$ decrease strictly from $\lambda_1^{\rm rev}=(w+1)/12$ to $\lambda_*(w)$. At the first weight the unique optimum has no reversals.
Moreover
\begin{equation}\label{eq:phase-clock}
 \lim_{j\to\infty} j^2(\beta_j-1/12)=\pi^2/32,\qquad
 \lim_{j\to\infty} j^2(\lambda_j^{\rm rev}-\lambda_*)=
 \frac{\pi^2}{32}\lambda'_+(1/12).
\end{equation}
The right derivative is finite and strictly positive. In an interval with $j-1$ optimal reversals, every minimizing sequence eventually has at least $j-1$ reversals.
\end{corollary}

\proofsource{arg:thm:signed-four}
\begin{theorem}[One reversal suffices throughout the four-unit gap]\label{thm:signed-four}
Let $x=4c$. A finite optimum exists for every weight. Strictly between the endpoints in \eqref{eq:disconnected}, the unique optimal motion, up to padding, has seven holds after the wait and one reversal. In units $c=1$ the interior speeds are
\begin{equation}\label{eq:seven}
 \boxed{1,\quad 2-2(1-b)h,\quad 1+h,\quad h,\quad -bh,\quad -bh .}
\end{equation}
The parameters below give the crossing time $5-t$ and the reversal time $5-b/(1+b)$.
Uniqueness in the open gap holds among all relaxed trajectories. Every relaxed minimizer there is at permanent rest from the seventh knot onwards.
\end{theorem}

Use $t_0,s_0$ of Theorem~\ref{thm:four}. For $0\le t\le t_0$ set
\[
 b=\frac{t^2}{3+2t-t^2},\qquad
 \delta=\frac{7/3+3t+t^2}{5},\quad e=\delta-t^3/3,\quad s=3-2\delta-e .
\]
First keep $t=t_0$ and increase $h$ from zero to $1/(3-2b)$. Then keep $h=1/(3-2b)$ and decrease $t$ to zero. The weight along these two branches is $\lambda=sE/(2V)$, with $E$ and $V$ evaluated on~\eqref{eq:seven}.

The existence or nonexistence of a finite minimizer transfers to the minimax question of Theorem~\ref{thm:blind}. A finite minimizing law would give a finite minimizing waiting trajectory by the half-difference argument. Conversely, scaling any optimal finite trajectory gives a minimizing law. In the nonattainment regime the finite repairs approach the same infimum. Allowing asymptotic regulation also permits the scaled relaxed motion itself.

\subsection{Why do three different problems give the same constant?}\label{sec:passage}

For the one-sided passage near a quadratic tangency the angle in \eqref{eq:flow-angle} tends to $\pi/2$. The same angle governs the excess price $M_j=\beta_j-1/12$. Since $j\sqrt{8M_j}\to\pi/2$, the first limit in \eqref{eq:phase-clock} is $(\pi/2)^2/8=\pi^2/32$. For free-knot splines the corresponding limit is $L^2/8$, where $L$ measures the half-line in a new coordinate. Many weights give $L=\pi/2$. Which normalized weight also reproduces the entire limiting profile?

\proofsource{arg:thm:arc-count}
\begin{theorem}[Contact distribution for second-order perfect splines]\label{thm:arc-count}
Let $g$ be continuous, positive and nonincreasing on $[0,\infty)$, with $\int_0^\infty(1+t)g(t)\,dt<\infty$. Let $K_j(g)$ be the minimum uniform norm of a perfect $g$-spline of order two on this half-line with at most $j-1$ knots. Thus its acceleration alternates between $g$ and $-g$. Write
\[
 u(t)=\int_0^t\sqrt{g(v)}\,dv,\qquad L=u(\infty).
\]
At the extremal amplitude take the alternating contacts $t_0,\ldots,t_j$ of the spline in \citet[Theorem~2 and Remark~2 of the preprint]{Kovalenko2020}, including the endpoint at infinity. Then
\begin{equation}\label{eq:arc-count}
 j^2 K_j(g)\longrightarrow L^2/8,\qquad
 \max_{0\le i\le j}|u(t_i)-iL/j|\longrightarrow0\quad(L<\infty).
\end{equation}
The first limit includes $+\infty$.
Write $t_{j,i}$ for the $i$th contact at level $j$, with $t_{j,0}=0$ and $t_{j,j}=\infty$. The contact partition is unique. For every $j\ge1$, whether $L$ is finite or infinite,
\[
 K_{j+1}(g)<K_j(g),\qquad
 t_{j+1,i}<t_{j,i}<t_{j+1,i+1}\quad(1\le i<j).
\]
\end{theorem}

For instance $g(t)=e^{-t}$ gives $1/2$ in the first limit, whereas $g(t)=[(e+t)\log(e+t)]^{-2}$ gives infinity. The very existence of the thresholds therefore leaves their asymptotic scale undetermined.

\paragraph{Four ways to count to $j$.}
Keep the hypotheses of Corollary~\ref{cor:levels}. Put $P=\pi/2$, $A=P/\sqrt8$ and $C_*=A^2=\pi^2/32$. In the table $p$ denotes the level in the row under consideration, $e_i=1-\theta_i(\beta_j)$, and $0\le i\le j$. The angles all increase in the direction of their index.
\begin{center}\small
\begin{tabular}{@{}lll@{}}
\toprule
Level & Definition & Angle $\alpha_i$\\\midrule
$M_j$ & $\beta_j-1/12$ & $P-\arctan(e_i/\sqrt{2p})$\\
$O_j$ & $\dot x=4p+2x^2$, $x(0)=0$, $x(j)=1$ & $\arctan(x(i)/\sqrt{2p})$\\
$D_j$ & $x_{i+1}=x_i+4p+2x_i^2$, $x_0=0$, $x_j=1$ & $\arctan(x_i/\sqrt{2p})$\\
$K_j$ & $K_j(g_\circ)$, $g_\circ(t)=(1+t^2)^{-2}$ & $\arctan t_i$\\
\bottomrule
\end{tabular}
\end{center}
Strict comparison gives unique positive levels $O_j$ and $D_j$. The map is the type-I normal form \citep[(5.7), (5.9)--(5.10)]{SchusterJust2005}. For the flow take $a=2$, $\varepsilon=4p$ and $c=1$ in \citet[(1), (11)--(12), (18)]{Elaskar2010}. We start at the tangency and stop at one, without averaging over entrance points. With $\rho_j=\sqrt{2O_j}$ and $y_j=2j\rho_j$ the one-sided passage time gives
\begin{equation}\label{eq:flow-angle}
 j=\frac{\arctan(1/\rho_j)}{2\rho_j},\qquad
 y_j+\arctan \rho_j=P,\qquad y_j\tan y_j=2j,\quad 0<y_j<P .
\end{equation}
This is also the first Robin frequency equation of \citet[(2.3)]{Keady2018} with $c=2j$, $\beta=1$ and frequency $\rho_j$.

For the map, $u_i=1/2+2x_i$ gives $u_{i+1}=u_i^2+1/4+8p$, from $u_0=1/2$ to $u_j=5/2$. The orbit from $u_0=0$ traverses both sides and gives $\pi$ \citep[(3)--(4)]{Klebanoff2001}. Our orbit starts at the tangency $u_0=1/2$, so $j\sqrt{8D_j}\to\pi/2$ by the auxiliary orbit in \citet[(13), pp.~395--396]{Klebanoff2001}. Moving the exit from $2$ to $5/2$ costs at most one iterate. How much time does the discrete step add, and does the same correction hold for the optimal motion?

\proofsource{arg:thm:four-passages}
\begin{theorem}[Matched profiles and different second terms]\label{thm:four-passages}
For each row $S$ there is a finite $b_S$ such that
\begin{equation}\label{eq:shift}
 j-\frac{A}{\sqrt{S_j}}=q_S\log j+b_S+o(1),\qquad
 (q_M,q_O,q_D,q_K)=(1/3,0,1,0).
\end{equation}
Uniformly in $i$, $\alpha_i=iP/j+O(\log(j+1)/j)$, with error $O(1/j)$ for $K$ and $O$. In particular, as $i/j\to s\in(0,1)$,
\begin{equation}\label{eq:matched}
 t_i\to\tan(Ps),\qquad
 j e_i\to \tfrac{\pi}{4}\cot(Ps),\qquad
 \frac{t_i e_i}{\sqrt{2M_j}}\to1.
\end{equation}
Among the weights of Theorem~\ref{thm:arc-count} with $L<\infty$ and $g(0)=1$, the last limit for every such $s$ characterizes $g_\circ$.
\end{theorem}

\proofsource{arg:cor:passage-spacing}
\begin{corollary}[Separation and spacing of individual levels]\label{cor:passage-spacing}
For all four sequences,
\[
 S_j=\frac{C_*}{j^2}+\frac{2C_*(q_S\log j+b_S)}{j^3}+o(j^{-3}),
 \qquad j^3(S_j-S_{j+1})\longrightarrow\frac{\pi^2}{16}.
\]
In particular
\begin{equation}\label{eq:separation}
 \boxed{\lim_{j\to\infty}\frac{j^3(M_j-K_j)}{\log j}=\frac{\pi^2}{48}},
 \qquad \lim_{j\to\infty}\frac{j^3(D_j-O_j)}{\log j}=\frac{\pi^2}{16}.
\end{equation}
For the effort weights in Corollary~\ref{cor:levels},
\[
 j^3(\lambda_j^{\rm rev}-\lambda_{j+1}^{\rm rev})\longrightarrow
 \frac{\pi^2}{16}\lambda'_+(1/12).
\]
For all sufficiently large $j$, $D_j>M_j>\max\{K_j,O_j\}$.
\end{corollary}

For the controller the last limit gives the width of the weight interval selecting exactly $j$ reversals. The shared distribution $2\arctan(t)/\pi$ on $t\ge0$ counts deterministic events, with the MIACE order reversed for the scaled deficits. It entails no assumption about the statistics of reinjection.

\proofsource{arg:cor:flow-finite}
\begin{corollary}[The half-step correction at a finite index]\label{cor:flow-finite}
Put $\delta_j=j+1/2-\sqrt{C_*/O_j}$, $\gamma_j=C_*/O_j-j(j+1)$ and $\gamma_*=\gamma_1$. Both sequences increase strictly to the indicated limits,
\[
 j^2O_j\nearrow C_*,\qquad j^2\delta_j\nearrow\frac{\pi^2}{96}.
\]
For every $j\ge1$,
\[
 0<\delta_j<\frac{\pi^2}{96j^2}<\frac1{2(1+j^2)},\qquad O_j<D_j ,
\]
\[
 \frac{C_*}{(j+1/2)^2}<O_j\le\frac{C_*}{j(j+1)+\gamma_*}<\frac{C_*}{j(j+1)} .
\]
The coefficient $\pi^2/96$ cannot be reduced.
The largest constant $\gamma$ such that $(j(j+1)+\gamma)O_j\le C_*$ for all $j\ge1$ is $\gamma_*=C_*/O_1-2$. Equality holds only at $j=1$. In fact,
\[
 \tfrac1{16}<\gamma_*<\tfrac3{20}<\gamma_j\qquad(j\ge2).
\]
\end{corollary}

\addtocontents{toc}{\protect\setcounter{tocdepth}{1}}
\section{Numerical checks and the cost of waiting}\label{sec:examples}
Set $n=2$, $H=K=1$, $y(0)=3$, $y'(0)=-2$, with constant prehistory $3$ and delay bound $D=5/2$. In the first two runs the delay equals its bound. The last two use a reproducible varying sequence. In Table~\ref{tab:data} the indices start at zero. \emph{First on} denotes the first accepted block and \emph{First zero} the first stage ending with both state components exactly zero. A dash means that this did not occur in the fourteen stages computed.
\begin{table}[!htb]
\centering\small\renewcommand{\arraystretch}{1.2}
\begin{tabular}{@{}lcccccc@{}}
\hline
Delay & $U$ & $\varepsilon$ & First on & First zero & Peak $|u|$ & $|y(81915)|$ \\
\hline
Fixed & $100$ & $0$ & 0 & 3 & $383/64$ & $0$ \\
Fixed & $1/8$ & $0$ & 8 & 9 & $2423/32768$ & $0$ \\
Jitter & $1/8$ & $0$ & 8 & -- & $0.0737934$ & $4.60358\times10^{-16}$ \\
Jitter & $1/8$ & $1/20$ & 8 & -- & $0.0737927$ & $0.0996546$ \\
\hline
\end{tabular}
\caption{Four runs through $t_{14}=81915$. Peaks refer to applied input. Decimal entries are rounded only for display.}\label{tab:data}
\end{table}

With $U=100$, the first two blocks act on data which can still refer to the preceding motion. The first qualified stage is $j=2$. It leaves the state $(15/32,0)$ and the next ends at $(0,0)$ at time $75$. With $U=1/8$ the first eight blocks are discarded. At $t_8=1275$ the state is $(-2547,-2)$. The next two endpoints are $(-5,0)$ and $(0,0)$, so the time to rest is $5115$. These figures illustrate the price paid for waiting. An input bound alone offers little protection against a large excursion in position.

\begin{figure}[!htb]
\centering\includegraphics[width=.94\linewidth]{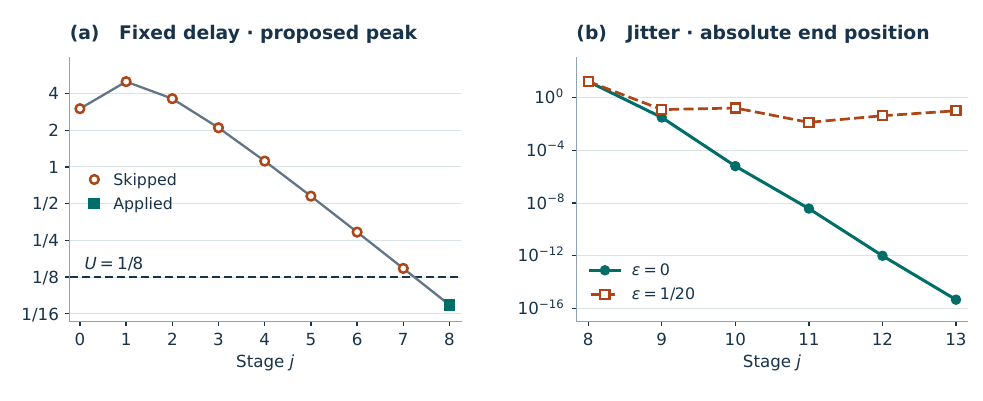}
\caption{The same plant with $U=1/8$. The proposed peak is tested before any command is applied. The right panel shows position at stage ends for the two varying-delay runs. The noisy run is one realization, while Figure~\ref{fig:gain} describes the worst case over the whole stage.}\label{fig:run}
\end{figure}

For replication, each random stream updates $x\leftarrow(1664525x+1013904223)\bmod 2^{32}$ before a draw and returns $r=\lfloor x/2^{16}\rfloor/65535$. The delay stream starts at $42$, and the error stream starts at the bitwise exclusive-or of $42$ and \code{0x91e10da5}. Use $d=Dr$ and $e=\ep(2r-1)$ with separate draws. The Python calculation superposes physical rectangular pulses. The browser implementation advances each state through free and forced intervals with rational arithmetic. The independent implementations agree exactly on all 56 stage records.

\paragraph{Changing only the schedule and the input constraint.}
Table~\ref{tab:same-data} repeats the constant-delay calculation with identical initial state, history, grid and gain. The first two rows use the same unrestricted steering map and change only the sequence of waiting times. The last two use the doubling law with the indicated cap. The example in Appendix~\ref{app:sensor-proof} has a different prehistory, $7-2t$, and is retained for comparison with the earlier experiment.

\begin{table}[!htb]
\centering\small\renewcommand{\arraystretch}{1.2}
\begin{tabular}{@{}lrrrr@{}}
\toprule
Schedule & Rest & Channel clear & Peak $|u|$ & Peak $|y|$\\\midrule
Successive waits $B=j$ & $47$ & $99/2$ & $152595/8192$ & $3229353/135808$\\
Geometric waits $B=2(2^j-1)$ & $42$ & $89/2$ & $4511/512$ & $1628/133$\\
Five slots, $U=100$ & $75$ & $155/2$ & $383/64$ & $8554/383$\\
Five slots, $U=1/8$ & $5115$ & $10235/2$ & $2423/32768$ & $9958645/2423$\\
\bottomrule
\end{tabular}
\caption{The same double integrator with history $3$ and delay $5/2$. Rest is the first time from which the state stays zero. The delayed output clears exactly $5/2$ later. Only the last two laws impose an input cap by design.}\label{tab:same-data}
\end{table}

The input peaks in the first two rows happen to be below $100$. That is a property of these trajectories. The last row shows why a bound on the command can coexist with a large excursion in position. For this row $Q=1/8$ and $R_0=16$. The lower bound in \eqref{eq:sharp-scale} is $3+\lceil16+\sqrt{1728}\rceil=61$ for the worst case over the initial set. The value $5115$ is the observed time for this one trajectory. The order estimate does not optimize the multiplicative constant.

I evaluated each quadratic segment at both ends and at any interior zero of the velocity. Propagation at the switches agrees with direct superposition of the rectangular inputs in \eqref{trace}. The next readings after rest occur at $54$, $62$, $91$ and $6139$, respectively. By then the channel is clear and the stored data have been discarded. Thus none of the four trajectories restarts.

\paragraph{Checking the timing optimization.}
Exact arithmetic over $5\le T\le24$ and $\rho\in\{0,1\}$ gave the predicted unique minimum for every one of the forty grids, covering 95,633 choices of grid, gap and nodes. For $T\le9$ an independent calculation solved the two terminal equations for the accelerations and checked all sixteen sign patterns at the endpoints, switches and proposed peak. For $N=16$ the one-slot gap doubling design gives $5.88133$ and the slower clock with $r=17/16$ gives $3.76895$.

\paragraph{The price of the memory estimate.}
For the same initial state $(3,-2)$, $U=1/8$ and fixed delay $5/2$, the design in Theorem~\ref{memory} with $m=16$ first admits block 176 and reaches permanent rest at $t=37\,748\,672$. The original law takes $5115$ in this experiment. Both have linear growth in $D$ for fixed design. This large difference makes it important to specify the acceptable transient duration before selecting a noise gain.

A separate run starts at rest with $D=0$, $H=K=1$, $U=10$, $\ep=1$ and the alternating errors from the proof of Theorem~\ref{memory}. For $m=101$ the first two peaks are $37/4$ and $54443/4063$. The peak on each of scales 2 through 5, including the stationary points inside the holds, was $173858/167069\approx1.04064$. The observed value equals the lower bound in \eqref{eq:memory-sharp}. The universal upper bound exceeds it by less than $1.6\cdot10^{-9}$.

\paragraph{How long can the transient last?}
For Theorem~\ref{thm:anchor} take $H=K=1$, $U=1/8$, $m_j=j+1$, history $3$ and initial derivatives $(3,-2,0,\ldots)$. At order two and constant delay $5/2$, the last nonzero hold ends at $45060$. Now number blocks by $k$ from zero and readings by $i=0,\ldots,n-1$. Take age $((7k+3i+2)\bmod 11)/4$ and error $(-1)^{k+i}$. The following intervals enclose the maximum of $|y|$ on scale $21$. The lower endpoints use slot boundaries and the upper endpoints use the largest absolute Bernstein coefficient over the slots.
\begin{center}
\begin{tabular}{@{}lrrr@{}}
\toprule
Selector factor & $n=2$ & $n=3$ & $n=4$\\\midrule
$\sigma_n$ & $[1.186,1.210]$ & $[1.323,1.362]$ & $[4.413,4.529]$\\
$1$ & $[1.186,1.210]$ & $[219,256]$ & $[4580,4713]$\\
\bottomrule
\end{tabular}
\end{center}
Either fixed positive factor gives the same limiting guarantee. The difference at finite times is substantial. Unit gain concerns the limit superior. It allows substantial transient peaks. I used rational arithmetic throughout this comparison.

\subsection{The cost of detecting a late reading}\label{sec:joint-numeric}
For Theorem~\ref{thm:joint} take $H=K=1$, $U=32\cdot2^n$, history $3$ and initial derivatives $(3,-2,0,\ldots)$ truncated to order $n$. In the constant-delay runs below, the first reading starts the controller at $B=1$. For $n=2$, \eqref{eq:joint-clock} gives $c=308\,000$ and $C=29\,260\,004$. The following times refer to permanent plant rest, excluding channel clearance.
\begin{center}
\small
\begin{tabular}{@{}rrrr@{}}
\toprule
$\tau$ & First flag & Last start & Time of rest\\\midrule
$0$ & none & $1$ & $1\,540\,004$\\
$3/2$ & none & $1$ & $4\,620\,004$\\
$13/2$ & $9$ & $29\,260\,004$ & $135\,181\,335\,520\,016$\\
$401/4$ & $103$ & $29\,260\,004$ & $135\,181\,335\,520\,016$\\\bottomrule
\end{tabular}
\end{center}
The last two signals return at different times, yet both flags precede the same restart. The two runs have the same settling time. Even with $\tau=0$ the peak exceeds $3.52\cdot10^8$. This is an existence construction. A shorter wait and a smaller excursion are important design objectives.

To isolate the role of memory, now use zero delay and exact readings until the quiet seed. In block $k$ of scale $j$ take the reading error $(-1)^{\lfloor k/2^j\rfloor}$, so consecutive stored anchors have opposite errors. The intervals enclose the maximum of $|y|$ over the entire indicated scale. Bounds use exact slot polynomials, endpoint and midpoint evaluations and the convex hull of Bernstein coefficients on each half-slot, rounded outwards.
\begin{center}
\small
\begin{tabular}{@{}rrr@{}}
\toprule
Scale $j$ & $n=2$ & $n=3$\\\midrule
1 & $[5.8,6]$ & $[112.197,112.742]$\\
2 & $[8.2,8.6]$ & $[207.730,208.366]$\\
5 & $[1.90,1.95]$ & $[26.404,26.423]$\\
9 & $[1.05625,1.059375]$ & $[2.584,2.585]$\\\bottomrule
\end{tabular}
\end{center}
The peak may rise from one scale to the next. The bound of one is asymptotic. The offline map includes these cases, constant bias, changing ages and trials with shorter slots. Only the settings from \eqref{eq:joint-clock} invoke the general deadline estimate.

\subsection{How small can a detectable signal be?}\label{sec:soft-numeric}
Keep $H=K=1$ and $U=32\cdot 2^n$. Take position and history equal to $x>0$ with zero higher derivatives. In this experiment we compare the same initial conditions across delay choices. The table shows peaks for Theorem~\ref{thm:soft}, divided by $x$. The entries are identical for $x=1,10^{-3},10^{-6},10^{-9}$.
\begin{center}
\small
\begin{tabular}{@{}rrrrr@{}}
\toprule
Order & $\max|u|/x$ & $\max|y|/x$, $\tau=0$ & $\max|y|/x$, $\tau=100.25$ & First flag at $100.25$ delay\\\midrule
1 & $1/2$ & 3 & 4 & 104\\
2 & $1/9$ & 10 & 18 & 108\\
3 & $1/32$ & 65 & 128 & 116\\
4 & $3/625$ & 626 & 1250 & 230\\\bottomrule
\end{tabular}
\end{center}
Here $A=x$ on the first attempt, so both the marker and the threshold shrink in proportion to $x$. At order two the first probe uses $B=3$, $m=3$ and $\Delta=9x$. In the delayed run the second difference at time $108$ is $263x/288>x/2$. In a separate test, changing the age from zero to $21$ at the single tick $42$ and back to zero gives a false flag at $48$. The controller recovers in both cases. Appendix~\ref{g:soft} works through the first calculation.

The estimate \eqref{eq:delay-read} recovers the delay in all 32 constant-delay trials. For $n=2$ and $\tau=100.25$ the second episode has $B=517\,853\,952\,117$ and $A=2x$. Hence $j_*=0$ and $r_0=x(100.25/B)^2$, about $3.75\cdot10^{-20}x$. This is a much smaller signal than the first alarm. We used rational arithmetic throughout. A further 56 readout tests for $1\le n\le8$ include a nonconstant free polynomial for $n>1$, grid contacts and delays close to both endpoints.

As an example with noise take $n=2$. The late nodes are $13,14$, so $\Gamma_2=28$. For $B=3$, $A=x$ and $\ep=x/11200$ we get $\rho=x/400$ and $a=0.3$. Every delay in $[0,39]$ is then enclosed within $0.3$ time units, independently of the signs of the measurement errors. Decreasing the amplitude and the noise together preserves this resolution. In 64 tests for orders one through four we included $\tau=a$ with error $-\ep$ at $E$ and $\ep\,\operatorname{sign}(l_i(0))$ at $2E+iB$. Then $\widetilde r_0=\rho$, no index passes the strict test and the lower endpoint is zero. At $\tau=2.25$ the alternating errors in the order-two example give $\widehat\tau\simeq2.22991$.

The large time constants persist. At order two the times to rest are $1\,241\,856\,039$ and $6\,732\,101\,377\,521$ for the two constant delays. These values illustrate why a bound on the excursion and a good numerical time constant are different design requirements.
\subsection{How much can be saved over a complete motion?}\label{sec:whole-numeric}
The examples use the normalized variables of Section~\ref{sec:blind}.

\paragraph{Coasting.}
Take $x=c=1$, $w=0$, $\lambda=256$. Theorem~\ref{thm:plateau} gives eight positive velocity knots of height $1/8$. The first and last holds supply all the acceleration. This gives $E=9/2$, $V=1/4$ and $J^2=145/4$ in nine holds. The best two equal, contiguous pulses have $m=6$ (compare the two integers around $\sqrt{32}$), $J^2=580/9$ and twelve holds. The reduction in $J$ is exactly $25\%$.

\paragraph{Checking global optimality.}
The accompanying program checks the monotone optimum with rational arithmetic for $c=1$, three distances, three waits and three weights. Theorem~\ref{thm:plateau} and a second sufficient test together prove optimality with changes of direction allowed in 16 of the 27 cases. The theorem covers twelve cases, the test eleven and their intersection seven. The second test allows active acceleration bounds (Appendix~\ref{detail:cap}).

\paragraph{Thresholds on either side of saturation.}
Let $c=1$, $w=3$. At $x=1/2,1,3/2,2$ the respective thresholds are $1/3,0,13/12,0$. In the first and third examples, at half the positive threshold replace the last speed $1/2$ by $79/156,-1/156$. This gives a strict improvement in both cases. The crossing occurs $1/8$ of a slot before the end of the braking hold. The program integrates both sides of the crossing exactly.

\paragraph{A useful crossing.}
For $x=5$, $c=1$, $w=3$, $\lambda=1$ the best monotone list is $(1,2,3/2,1/2)$, with $E=53/2$ and $V=4$. The admissible list $(1,2,41/27,14/27,-1/27)$ crosses zero at active time $4+2/3$ and ends at rest at time six. Its negative area is $8/729$. Including that area, $E$ falls by $49/1458$ and $V$ rises to $110/27$. The net decrease in $J^2$ is $2512649/2125764$. This is a strict comparison, with no assertion of optimality for the second list.

\paragraph{Higher orders.}
For $x=c=1$ Table~\ref{tab:total-higher} bounds the optimum with either sign allowed. The lower bound uses \eqref{eq:dual-cost} on 30 slots, each split into 18 cells. For the upper bound we check a rational sequence of 30 commands, the cap and every terminal derivative exactly. On each of 32 equal subdivisions per slot express the position in the degree-$n$ Bernstein basis. Its absolute integral is bounded by the subinterval length times the mean of the absolute coefficients, since the basis is nonnegative with equal integrals. A numerical search proposes the data. A separate rational computation verifies both sides and rounds the endpoints outwards. The largest relative width is below $0.0014\%$.
\begin{table}[H]\centering
\caption{Bounds valid over all finite settling times, including those longer than 30 active slots.}\label{tab:total-higher}
\begin{tabular}{@{}rrrrr@{}}\toprule
$n$ & $w$ & $\lambda$ & Lower bound on $J_*$ & Upper bound on $J_*$\\\midrule
3&0&1&2.54111463&2.54113833\\
3&3&16&6.41395545&6.41395652\\
3&0&256&5.71130663&5.71131563\\
4&0&1&3.24296029&3.24300451\\
4&3&16&7.15359260&7.15359683\\
4&0&256&6.05275198&6.05280643\\\bottomrule
\end{tabular}
\end{table}

\paragraph{What a false history can cost.}
Set $n=H=Q=R_0=1$, take the fast projection law and replay the reports in Proposition~\ref{prop:replay-cost} with $L_j=2\cdot8^j$. The first eight absolute input areas are $1,3,\ldots,15$. At $D=4194304$ the same plant would require just one unit of effort with the delay bound supplied. Only the histories and the initial sign change across the replay experiments, apart from the delay.

\subsection{Testing larger displacements}\label{sec:all-ex}
At $x=4$, $c=1$, $w=0$, the endpoints of \eqref{eq:disconnected} are approximately $1.4999728613$ and exactly $2.7$. At $\lambda=35/16$ the best monotone list is $(1,3/2,5/4,1/4)$, with $E=35/4$, $V=3$. For an explicit improvement, take $h=10^{-5}$ and use
\[
 (1,3/2,5/4+h,1/4+h,-h,-h).
\]
The two new negative knots return the displacement to four. Effort rises to $3+2h$. The first four holds have nonnegative position. On the fifth, at local time $t$, the position is $(1/4+h)(1-t)^2/2+ht^2/2-2h$. It is nonnegative up to $31/32$ and at least $-2h$ afterwards. The final two holds contribute $7h/6$ in absolute area. Thus $E\le35/4+(-5/3+1/8)h$, which gives a strict decrease in squared cost. The optimum in Theorem~\ref{thm:signed-four} gives a larger saving.

For the two constants of \eqref{eq:exceptions}, rational arithmetic gives
\[
\begin{aligned}
 0.09678170437585096696565623&<\sigma_6<0.09678170437585096696565624,\\
 0.12388708642088850060112621&<\sigma_9<0.12388708642088850060112622 .
\end{aligned}
\]
For reproducibility, let $N=5,6$ respectively and choose 25 rational coefficients with $\sum\gamma_j=1$, $\sum j\gamma_j=-2$. Since $e+2\delta\ge3-(6-N)s$, summing \eqref{eq:strip} gives
\[
 s\left(6-N+\sum_j(-\gamma_j)_+\right)\ge
 19/6-\int_0^{25}\left|\sum_j\gamma_j K_j(t)\right|dt .
\]
The upper estimate of the last integral uses the quadratic Bernstein formula on rational subdivisions. The other side uses all prefix supports, 26 successive averages and a constant continuation of $B$. Outward rounding gives the strict endpoints above. These two numerical enclosures are separate from the Lean proof of the general bounds. A value inside an enclosure may require further refinement to decide optimality.

In the 27 examples from Section~\ref{sec:whole-numeric} the general test raises the number of confirmed global optima from 16 to 20 and proves that a reversal improves the other seven. The general table includes 92 cases up to $x/c=64$. A separate check holds $\lambda=3$ and $x=4$, $c=1$ fixed. For $w=0,1,2,3$ the best monotone squared costs are $307/3$, $3600/19$, $304$ and $448$. Only the first and last are global minima. At $w=2$ and $3$ the same knots $(1,2,1)$ give the monotone minimum. The extra wait changes $s$ from $3/2$ to $6/5$.

\subsection{How small is the gain from an optimal reversal?}\label{sec:signed-num}
For $x=4$, $c=1$ the following entries compare the best monotone squared cost with the seven-hold optimum of Theorem~\ref{thm:signed-four}. The last column is rounded.
\begin{center}\small
\begin{tabular}{rrrr}
\toprule
$w$&$\lambda$&Monotone $J^2$&Optimal $J^2$\\\midrule
0&$35/16$&$385/4$&$96.249762530334$\\
1&$3$&$3600/19$&$189.473395523759$\\
2&$3$&$304$&$303.999999986769$\\
0&$269/100$&$22529/225$&$100.128888817811$\\\bottomrule
\end{tabular}
\end{center}
For $w=2$, rounding to six decimal places hides the strict gain. The accompanying program uses rational bounds for the cubic root, interval evaluation on the first branch and bisection on the second. It gives 21 comparisons with the monotone algorithm, including nine exact rational parameter choices.

For the small-displacement family, rational enclosures from \eqref{eq:clipped}--\eqref{eq:lambda-phase} give
\[
\begin{aligned}
 0.70607835772173083269 &< \kappa <0.70607835772173083270,\\
 0.901139335 &< K(1/12)<0.901139345,\\
 0.03654952586127338291 &<\lambda_*(0)<0.03654952586127338292 .
\end{aligned}
\]
The enclosure uses 47 crossing phases with upper and lower boundary data. Appendix~\ref{detail:brackets} gives the rounding and tail bounds.

At $x=1$, $c=2$, $w=0$ we obtain the following transition. On the first two rows the displayed value is an infimum over finite motions.
\begin{center}\small
\begin{tabular}{rrrrr}
\toprule
$\beta$&$\lambda$&$J_*^2$&Holds&Reversals\\\midrule
$0$&$0$&$0.903974996129$&$\infty$&$\infty$\\
$1/12$&$0.036549525861$&$1.130398550426$&$\infty$&$\infty$\\
$21/250$&$0.036903693218$&$1.132144995829$&22&20\\
$7/80$&$0.038775068434$&$1.141293159360$&9&7\\
$1/10$&$0.045610294310$&$1.173667732488$&5&3\\
$1/8$&$0.059822162326$&$1.236804464975$&3&1\\
$1/6$&$1/12$&$4/3$&2&0\\\bottomrule
\end{tabular}
\end{center}
The exact price in the first column specifies the weight. The rounded decimal alone cannot locate a point at the critical boundary.

\paragraph{A discontinuity at zero delay uncertainty.}
Fix $\lambda=1/20$ and $0<x\le\kappa c$. For $w=0$ the two prices $107/1000$ and $11/100$ both give four holds and yield weights within $10^{-6}$ of $0.049529$ and $0.051225$, respectively. By monotonicity and Corollary~\ref{cor:levels}, at $1/20$ the optimum has four holds and two reversals. In contrast,
\[
 0.07405024572980100680<\lambda_*(1)<0.07405024572980100681.
\]
By \eqref{eq:lambda-phase} the threshold increases linearly with $w$. Thus any positive announced bound $D$, however small, forces $w\ge1$ and makes the minimax infimum unattainable by a finite-settling law. The discontinuity is due to the sampling clock and the freedom in the prehistory in Theorem~\ref{thm:blind}. It concerns uncertainty before the experiment, even if the actual delay happens to be zero.

\paragraph{A finite optimum at zero price with a large displacement.}
The cap matters even if effort is free. For $c=1,x=80$ take nine increments $+1$, ten increments $-1$ and one increment $+1$. The successive position pieces are $80-t^2/2$ until time nine, $(18-t)^2/2-1$ until time 19 and $-(20-t)^2/2$ through time 20. Thus $E=80w+712+4\sqrt2/3$, $V=20$. This one-reversal motion is optimal for $0\le\lambda\le E/160$.

The optimality argument in Appendix~\ref{detail:twenty} applies to competitors of arbitrary duration.

\subsection{Distinguishing four nearly equal thresholds}\label{sec:pass-ex}
The leading constant is $\pi^2/32\simeq0.30842514$ in all four columns. To see the logarithm sooner, put $B_S(j)=j-A/\sqrt{S_j}$ and take the difference $Q_S(j)=(B_S(j)-B_S(j/2))/\log2$. This cancels $b_S$ in \eqref{eq:shift}. Thus $Q_M$ should approach $1/3$ and $Q_D$ should approach $1$.
\begin{center}\small
\begin{tabular}{@{}rrrrrrr@{}}
\toprule
$j$ & $j^2 M_j$ & $j^2 K_j$ & $j^2 O_j$ & $j^2 D_j$ & $Q_M$ & $Q_D$\\\midrule
64 & 0.3053865 & 0.3067237 & 0.3036621 & 0.3432959 & 0.2967171 & 1.0277938\\
256 & 0.3087277 & 0.3079928 & 0.3072239 & 0.3201946 & 0.3243104 & 1.0146834\\
1024 & 0.3087767 & 0.3083166 & 0.3081242 & 0.3121608 & 0.3312393 & 1.0055913\\
4096 & 0.3085824 & 0.3083980 & 0.3083499 & 0.3095631 & 0.3328601 & 1.0018808\\
\bottomrule
\end{tabular}
\end{center}
The four parameters are determined independently. For $M_j$ use the contact equation, for $K_j$ the median costs, for $O_j$ the time in \eqref{eq:flow-angle} and for $D_j$ forward iteration. The last two columns also use the levels at $j/2$. All entries are rounded only after taking the indicated differences and ratios.

In the column for $j^2M_j$ the first entry is below the limit and the second is above it. The excess at $1024$ is greater than at $256$. At $4096$ it is already smaller. Could the scaled price start increasing again?

\proofsource{arg:4904}
\begin{theorem}[The unique maximum of the scaled price]\label{prop:finite-prices}
For $j\ge1$ put $U_j=j^2M_j$ and $C_*=\pi^2/32$. Then
\[
 \boxed{U_1<\cdots<U_{476}<U_{477}>U_{478}>U_{479}>\cdots\longrightarrow C_* .}
\]
For the matching spline $(j+1/30)^2K_j\le C_*$ for every $j\ge1$. Each comparison changes sign exactly once,
\[
 \begin{aligned}
 M_j<K_j &\quad(1\le j\le99),  &M_j>K_j &\quad(j\ge100),\\
 U_j<C_* &\quad(1\le j\le174), &U_j>C_* &\quad(j\ge175).
 \end{aligned}
\]
\end{theorem}

Near the maximum, seven decimal places would again conceal the difference. The following entries have absolute error less than $5\cdot10^{-13}$.
\begin{center}\small
\begin{tabular}{@{}rrrrr@{}}
\toprule
$U_{174}$ & $U_{175}$ & $U_{476}$ & $U_{477}$ & $U_{478}$\\\midrule
0.308424077334 & 0.308430631324 & 0.308852486318 & 0.308852487313 & 0.308852486448\\
\bottomrule
\end{tabular}
\end{center}
The gap to the larger neighbour of $U_{477}$ exceeds $8\cdot10^{-10}$. For the comparison with the spline,
\[
 M_{99}<0.0000313550<K_{99},\qquad K_{100}<0.0000307329<M_{100}.
\]
It is $j^2M_j$ that has a maximum at $477$. The prices $\beta_j$ themselves decrease throughout. The index counts the first contact, so at $\beta_{477}$ the optimal motion has $476$ reversals in the range of Corollary~\ref{cor:levels}.

The proof in Appendix~\ref{app:peak} combines exact comparisons through $1024$ with one estimate for every larger index. Between two contacts put $p=4(\beta-1/12)$ and $d=1-\theta_j(\beta)$. The ratio $(d-d^2+d^3/3)/p$ runs from zero to one as the price decreases. Adding it to $j$ gives a continuously varying index. Differentiating the scaled price at this index reduces the comparison to a bound on the sensitivity of the last crossing. This is the step that a longer numerical table alone cannot supply.

Returning to the weights, at $\beta=1/12$ the linearized system gives $V'_+(\beta)\simeq-4.70545051$. The constant and linear coefficients in $\lambda'_+(1/12)\simeq0.53069250+0.52941616w$ are rounded separately, with total error at most $5(1+w)\cdot10^{-9}$. For $w=0$ the interval selecting exactly 4096 reversals has width $4.76520\cdot10^{-12}$ to six significant figures. Multiplication by $4096^3$ gives $0.327462$, close to the limit $0.32736$.

\proofsource{}
\section{The triple integrator from an arbitrary displacement}\label{ic:sec:triple}

For $0<x\le\kappa c$ and $\lambda=0$, \eqref{eq:phase-limit} gives $\tau=1/2$ and $q=3-2\sqrt2$. The signed velocity ratio tends to $-q$, the stable zero of $Z^2+6Z+1$. This is precisely the numerator in \eqref{eq:shifted-chain-numerator} for $n=2$ and $\theta=1/2$, up to a constant factor. The calculation of that numerator used only the held input and the time of observation. Why should it occur in a problem that charges for the error at \emph{every} instant?

For $n=3$ we can see the reason on a single hold. Its signed area is a sum of two terms, one evaluated at each end. Add these identities with alternating signs. All intermediate terms cancel, leaving a lower bound on the absolute area in terms of the initial state. A motion with just the right signs attains that bound. The difficulty is to reach such a motion from rest.

\subsection{Units and the two parts of the error area}\label{ic:sec:units}
Keep the physical plant $y_{\rm ph}^{(n)}=K u_{\rm ph}$, $|u_{\rm ph}|\le U$, of \eqref{plant}, and put $Q=KU$. In Sections~\ref{ic:sec:triple}--\ref{ic:sec:effort} we measure position in units of $c=QH^n$ as well as time in periods. With $t_0$ the start of the active motion, put
\[
 y(s)=y_{\rm ph}(t_0+Hs)/c,\qquad
 u_j=u_{\rm ph}(t_0+jH)/U,\qquad
 E(y)=\int_0^\infty |y(s)|\,ds,\qquad V(u)=\sum_{j\ge0}|u_j|.
\]
Thus $y^{(n)}=u_j$ on $[j,j+1)$ and $|u_j|\le1$. All derivatives through order $n-1$ are continuous and their initial values are specified. We write $x$ for a signed starting position in these units and $X$ for a bound on its magnitude. Here $E$ counts only the active motion. For a wait of $w$ holds at rest,
\begin{equation}\label{ic:eq:units}
 \frac{\mathcal J_\alpha}{Hc}=\sqrt{(W+E)^2+\lambda V^2},
 \qquad W=w|x|,\qquad \lambda=\alpha/H^{2n}.
\end{equation}
Indeed, the two physical integrals are $Hc(W+E)$ and $QH V$. For $\lambda=0$ the wait adds a constant, so we first minimize $E$ alone. Section~\ref{ic:sec:effort} returns to both integrals.

A relaxed motion may have infinitely many nonzero holds. A finite stop means that all states and controls vanish permanently after some tick. The proof of Theorem~\ref{thm:blind} applies to relaxed motions as well. Taking half the difference preserves the input cap and bounds both integrals, whether or not either motion stops.

\proofsource{arg:ic:lem:repair}
\begin{lemma}[Finite repair]\label{ic:lem:repair}
If $E<\infty$, all states at the knots and all inputs tend to zero. The infimum over finite stops agrees with that over relaxed motions. If the latter is finite it is attained in the relaxed class.
\end{lemma}
\proofsource{}

\subsection{A geometric motion with zero readings}
Use the state $X_j=(y_j,v_j,a_j)$ with $v=y'$ and $a=y''$. Thus positive velocity points towards increasing $y$. The exact equations are
\begin{equation}\label{ic:eq:dyn}
 y_{j+1}=y_j+v_j+a_j/2+u_j/6,\qquad v_{j+1}=v_j+a_j+u_j/2,\qquad a_{j+1}=a_j+u_j .
\end{equation}
One linear functional will be used twice, first on the entire motion and then only after the third hold.
\proofsource{arg:ic:lem:potential}
\begin{lemma}[Alternating area]\label{ic:lem:potential}
For $F(X)=y/2-a/24$,
\begin{equation}\label{ic:eq:pot}
 \int_j^{j+1}y(t)\,dt=F(X_j)+F(X_{j+1}),\qquad
 \int_j^\infty|y(t)|\,dt\ge |F(X_j)|.
\end{equation}
\end{lemma}
\proofsource{}

\proofsource{arg:ic:th:mode}
\begin{theorem}[A zero at every knot]\label{ic:th:mode}
Put $r=\sqrt3$, $\mu=r-2$. For $X_0=(0,v,-2rv)$, $6(r-1)|v|\le1$, the unique minimizer has
\[
 X_j=\mu^jX_0,\qquad u_j=6(r-1)\mu^jv,\qquad E_*=\frac{r}{12}|v|.
\]
For $v\ne0$ this is a strict infimum over finite stops.
\end{theorem}
\proofsource{}

With zero positions at successive ticks, elimination of the input gives the matrix
$\left(\begin{smallmatrix}-2&-1/2\\-6&-2\end{smallmatrix}\right)$ on $(v,a)$. Its characteristic polynomial is $z^2+4z+1$. The stable eigenvector is precisely the initial line in \cref{ic:th:mode}. In physical units the line is $a=-2rv/H$, the cap condition is $6(r-1)|v|\le QH^2$, and the minimum is $rH^2|v|/12$.

\subsection{Starting at rest}\label{ic:sec:all}
Let $E_*(x)$ be the minimum relaxed area from $(x,0,0)$. Can we compute $E_*(x)$ with a prescribed error and recover an optimal infinite input without guessing its switching pattern? We give a construction for every real $x$. Later we describe the pattern itself on an open interval.

\paragraph{Four coefficients per hold.}
Write $B=B_3=\mathbf1_{[0,1]}^{*4}$ for the cubic cardinal spline. Set $b_i=x$ for $i<0$ and choose $b_i$ for $i\ge0$. Then
\begin{equation}\label{ic:eq:spline}
 y(t)=\sum_{i\in\mathbb Z} b_i B(t-i),\qquad
 u_i=b_i-3b_{i-1}+3b_{i-2}-b_{i-3}.
\end{equation}
On hold $j$ the multipliers of $b_{j-3},\dots,b_j$ at fractional time $s$ are
\[
 \tfrac16\big((1-s)^3,\ 4-6s^2+3s^3,\ 1+3s+3s^2-3s^3,\ s^3\big).
\]
They sum to one. The resulting spline has the prescribed initial state and third derivative. Conversely the triangular difference equation gives exactly one such coefficient sequence for every input.

Define $e_j=\int_j^{j+1}|y|$ and let $q$ collect the four \emph{signed} integrals on consecutive quarters of this hold. Integrating the four polynomials and inverting gives
\begin{equation}\label{ic:eq:inverse}
 \begin{pmatrix}b_{j-3}\\ b_{j-2}\\ b_{j-1}\\ b_j\end{pmatrix}
 =\tfrac13\begin{pmatrix}
 325&-715&545&-143\\
 -55&185&-163&45\\
 45&-163&185&-55\\
 -143&545&-715&325
 \end{pmatrix}q,\qquad \|q\|_1\le e_j .
\end{equation}
In particular finite area implies absolute summability of the nonnegative-index coefficients and of their third differences.

\proofsource{arg:ic:lem:cut}
\begin{lemma}[Cutting a spline]\label{ic:lem:cut}
Set $b_i=0$ from index $j$ onwards, keeping the previous coefficients. If $587e_j\le1$, this change is admissible and its area from tick $j$ onwards is at most $101e_j$.
\end{lemma}
\proofsource{}

\subsection{Value and a particular optimal input}
For each $N\ge1$ let $A_N(x)$ be the minimum of $\sum_{j=0}^{N-1}e_j$ over the $N$ free coefficients $b_0,\ldots,b_{N-1}$ subject only to $|u_j|\le1$ for $j<N$. This is a finite convex problem on a compact polytope. Equivalently minimize over the input cube. Each integral is obtained by splitting a cubic at its real zeros in $[0,1]$ and evaluating its primitive. For algebraic data this is a finite semialgebraic optimization, including the case of a zero polynomial.

\proofsource{arg:ic:th:all}
\begin{theorem}[Constructive solution for every displacement]\label{ic:th:all}
For $x\ne0$ take any positive integer $m$ with $2m^3\ge|x|$ and put
\[
 M=2m|x|,\qquad C=\max(101,587M),\qquad q_0=1-1/C,\qquad
 \eta_N=CMq_0^{N-1}.
\]
Then $A_N(x)\uparrow E_*(x)$ and
\begin{equation}\label{ic:eq:all}
 0\le E_*(x)-A_N(x)\le\eta_N .
\end{equation}
Every relaxed optimum satisfies $\int_j^\infty |y|\le M q_0^j$. A canonical optimal input is obtained as follows. In the $N$-hold problem minimize
\[
 \sum_{j<N}e_j+\sqrt{\eta_N}\sum_{j<N} u_j^2
\]
and extend the resulting \emph{input vector} by zeros for comparison in $\ell^2$. These vectors converge strongly in $\ell^2$ to the unique minimum-$\ell^2$ member of the set of area minimizers. For $x=0$ the zero input is the unique optimum.
\end{theorem}
\proofsource{}

The zero extension here need not be a finite stop. The spline cut gives a genuine finite stop. The bound on value is uniform on bounded displacement intervals if $M$ is taken at their largest absolute displacement. It need not be an efficient stopping test or an error estimate for individual controls.

\subsection{Finite certificates for an infinite problem}\label{ic:sec:finite}
A practical alternative to the uniform estimate uses any step function $\sigma$ with $|\sigma|\le1$ supported in $[0,N]$. Define
\[
 h_i(t)=\frac{(t-i)_+^3-(t-i-1)_+^3}{6}.
\]
For every finite stopping spline $Y$ from the given state respecting the cap,
\begin{equation}\label{ic:eq:finitecert}
 x\int_0^N\sigma-\sum_{i<N}\left|\int_0^N\sigma h_i\right|
 \le A_N(x)\le E_*(x)\le \int_0^\infty |Y| .
\end{equation}
The first inequality follows by substituting $y=x+\sum u_i h_i$ in the signed integral. 

For an explicit lower approximation maximize the left side over signs in $[-1,1]$ constant on a mesh of width at most $\Delta$ aligned with all quarter ticks. The result $L$ is a linear program. By finite linear programming duality it is the minimum over the input cube of $\sum_{j<N}l_j$, where $l_j$ is the sum of absolute values of the signed cell integrals on hold $j$. Indeed maximizing over the signs for fixed inputs gives precisely this sum, and minimizing for fixed signs gives the left side of \eqref{ic:eq:finitecert}.

\proofsource{arg:ic:cor:mesh}
\begin{corollary}[A finite stop with prescribed accuracy]\label{ic:cor:mesh}
Let $x\ne0$, $\kappa_{\rm mesh}=174\Delta^2$ and $N\ge1$. From any minimizing input for the cell problem one can construct a finite stopping motion $Y$ satisfying
\[
 L\le E_*(x)\le\int_0^\infty|Y|\le (1+\kappa_{\rm mesh})L+\eta_N .
\]
Thus one may fix the mesh independently of the horizon. For rational $x$ on a rational mesh the input, the stop and both bounds can be obtained by rational arithmetic.
\end{corollary}
\proofsource{}

For a requested absolute error $\varepsilon$, it suffices to take $174M\Delta^2\le\varepsilon/2$ and $\eta_N\le\varepsilon/2$. In practice we use the gap in \eqref{ic:eq:finitecert} itself.

The lower test in \eqref{ic:eq:finitecert} uses the same held impulse responses as \eqref{eq:dual-cost}, now testing the area directly. For the upper certificate we integrate intervals of known sign exactly. More generally on any subinterval the area is bounded by the interval length times the mean absolute value of the four cubic Bernstein coefficients. This follows by nonnegativity and the common integral of the basis functions. Subdivision sharpens the bound near zeros. The supplied checker uses only rational arithmetic for the displayed enclosures. Floating point is used to find witnesses.

\begin{center}\small
\begin{tabular}{@{}rrr@{\qquad}rrr@{}}\toprule
$x$ & Lower & Upper & $x$ & Lower & Upper\\\midrule
$.01$ & .0139207895 & .0139207918 & $.5$ & .7497437197 & .7497437222\\
$.10$ & .1392078991 & .1392079068 & $1$ & 1.7589280045 & 1.7589280301\\
$.25$ & .3480197469 & .3480197635 & $2$ & 3.9994874396 & 3.9994874450\\
$.33$ & .4594064920 & .4594064984 & $5$ & 14.0131435326 & 14.0131435546\\
$.34$ & .4736163311 & .4736163475 & $32$ & 162.2030015260 & 162.2030022581\\\bottomrule
\end{tabular}
\end{center}
The bounds concern infinite time. Each upper witness is at rest at zero by tick 22. This fact alone gives no information about finite attainment.

\subsection{Which command reaches the bound first?}
For small displacements the table suggests a constant cost per unit distance. We locate the end of this linear regime. In this subsection $u_1$ is the \emph{second} command.

\proofsource{arg:ic:th:small}
\begin{theorem}[First saturation]\label{ic:th:small}
There are constants $C_*,x_c$ with
\[
 1.39207896<C_*<1.392079054,\qquad
 .32646<x_c<.32667
\]
such that $E_*(x)=C_*|x|$ exactly for $|x|\le x_c$ and $E_*(x)>C_*|x|$ otherwise. For every $|x|\ge x_c$ each minimizing motion reaches the input bound at some tick. For $|x|<x_c$ there is a minimizing motion with uniform slack. For $x_c\le x\le .34$ every minimizing motion has $u_1=1$ and all other commands strictly inside their bounds. For negative displacements the signs reverse.
\end{theorem}
\proofsource{}

The parameter $x_c$ marks the loss of proportionality of the optimum value. Below it a fully slack minimizing motion exists by scaling. The theorem does not require uniqueness of the unconstrained minimizer.

\FloatBarrier
\section{When do the readings vanish from the third tick onwards?}\label{ic:sec:rest}
Starting on the line of \cref{ic:th:mode} prescribes the velocity and the acceleration in a special ratio. We now start at $X_0=(x,0,0)$ and let the optimization produce that ratio. Theorem~\ref{ic:th:small} places the first saturation just below the starting distance we need. This singles out $u_1$ as the command whose bound can support the optimum.

Choose $\theta\in(0,1)$ as the unique root of
\begin{equation}\label{ic:eq:root}
 (1+\theta)^4-\theta^4=14,\qquad T=1+\theta,\qquad K_{\theta}=1+3\theta+3\theta^2.
\end{equation}
The left side increases from 1 to 15. Define
\begin{align}
 c_*&=\frac{6-K_{\theta}+2\theta^3}{12+2r-K_{\theta}},&
 \alpha_*&=\frac{c_*-1}{2},&
 \beta_*&=-\frac12-\left(\frac72-r\right)c_*,\label{ic:eq:ab}\\
 v&=\frac{c_*}{1+r},&
 x_*&=\frac{3-(6+r)c_*}{6},&
 \ell(x)&=(2\theta-\tfrac12)x+\frac{\theta^4-1}{12}.\label{ic:eq:x}
\end{align}

\proofsource{arg:ic:th:rest}
\begin{theorem}[An exact displacement from rest]\label{ic:th:rest}
For every $x$ we have $E_*(x)\ge\ell(x)$, with equality precisely at $x=x_*$. At that displacement the unique minimizing motion has the three initial inputs
\[
  (u_0,u_1,u_2)=(\alpha_*,1,\beta_*).
\]
Its first crossing is at $T$, and $X_3=(0,v,-2rv)$. From then on it follows \cref{ic:th:mode}. In particular
\[
 x_*\simeq0.3367213948,\qquad E_*(x_*)\simeq0.4689198408 .
\]
No motion stopping after finitely many holds attains this value.
\end{theorem}
\proofsource{}

\begin{figure}[htbp]\centering
\includegraphics[width=.98\linewidth]{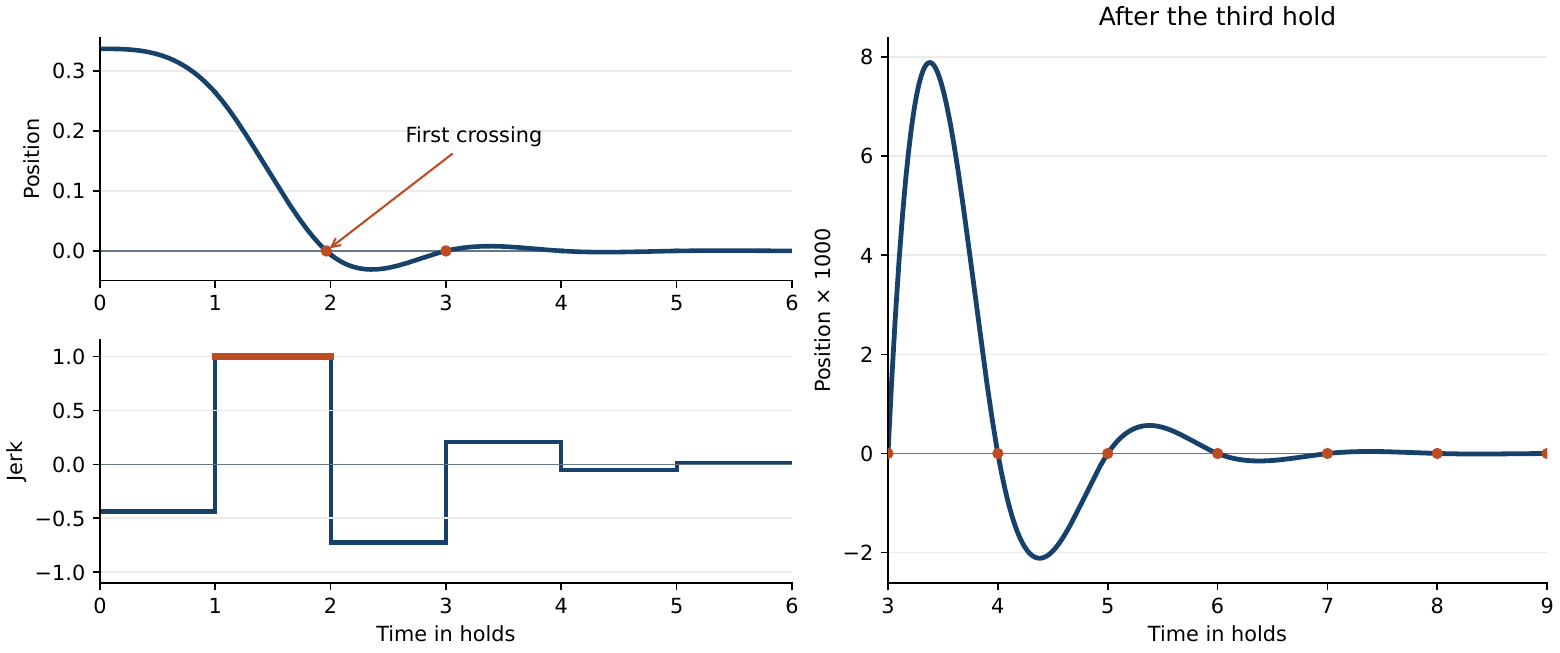}
\caption{The exact solution from rest. The first crossing precedes tick 2. The magnified portion shows a nonzero excursion between each successive pair of zero readings. The jerk reaches its bound only on the second hold.}\label{ic:fig:rest}
\end{figure}

\proofsource{arg:ic:cor:wait}
\begin{corollary}[Unknown output delay at zero effort price]\label{ic:cor:wait}
At time zero the particle is at rest at an unknown position of magnitude at most $X QH^3$ for any $X\ge0$. A causal controller receives $y_{\rm ph}(kH-\delta)$ at tick $k$ when $kH\ge\delta$, for an unknown constant $\delta\in[0,D]$. Earlier measurements are prehistory data that may be identical for the two extreme positions. As in Theorem~\ref{thm:blind}, put $w=\lceil D/H\rceil$. For the minimax absolute error area the value is
\[
 QH^4\big(w X+E_*(X)\big).
\]
For its square, square this expression.
\end{corollary}
\proofsource{}

The qualification about the prehistory matters. If the sensor already reports the unknown initial position throughout the prehistory, the two extreme records can be distinguished at time zero.

\subsection{A constraint on the crossing errors}\label{ic:sec:curvature}
To find the next term after the support line we must allow all the late zeros to move. One linear identity will connect the entire sequence of their displacements to the starting point.

\proofsource{arg:ic:lem:constraint}
\begin{lemma}[One constraint on all crossing errors]\label{ic:lem:constraint}
Put $A=(12+2r)/K_{\theta}$, $z=y(T)$ and $Y_k=y(3+k)$. Every finite-area trajectory from $(x,0,0)$ satisfies
\begin{equation}\label{ic:eq:link}
 (A-1)(x-x_*u_1)= A z-(1-\mu)\sum_{k\ge0}\mu^kY_k .
\end{equation}
\end{lemma}
\proofsource{}

\Needspace{12\baselineskip}
\subsection{An open interval of infinite optimal motions}\label{ic:sec:local}
Put $p=-\alpha_*(1/2+\theta)-\theta^2/2>0$, the magnitude of the first crossing velocity at $x_*$. The exact zeros at the knots in \cref{ic:th:rest} are exceptional. Infinite motion is robust. Put $\rho=2-\sqrt3=-\mu$ for this section. The following two rates have different meanings. One describes the signed motion, the other measures how rapidly its crossing times approach the clock.

\proofsource{arg:ic:th:continuation}
\begin{theorem}[Continuation from rest]\label{ic:th:continuation}
On the open interval $|x-x_*|<10^{-10}$, the relaxed minimizer from rest is unique and never stops. Only $u_1=1$ saturates. There is a continuously differentiable local coordinate $d=d(x)$ increasing through zero at $x_*$. The successive zeros occur at
\[
 T(d),\qquad 3+k+\delta_k(d)\quad(k\ge0),\qquad
 T(0)=T,\quad\delta_0=d .
\]
They are simple. For any one fixed $\rho<\gamma<\sqrt\rho$ we may choose the interval so that
\begin{align}
 \delta_k&=D(d)\rho^k+O(d^2\gamma^{2k}),\qquad D(d)=d+O(d^2),\label{ic:eq:shifts}\\
 \mu^{-k}X_{3+k}&\longrightarrow (0,v_d,-2\sqrt3\,v_d),\qquad v_d>0,\label{ic:eq:asympt}\\
 \frac{u_{4+k}}{u_{3+k}}&\longrightarrow \mu .
\end{align}
For $d\ne0$ the knot positions are eventually nonzero and $y_{4+k}/y_{3+k}\to-\rho^2$. Thus exact entry into the zero-position mode occurs only at $x_*$ in this interval. No finite stop attains the infimum anywhere in it.
\end{theorem}
\proofsource{}

A sensor read at a tick close to a simple crossing records, to first order, the product of the velocity and the signed time since the crossing. Equations~\eqref{ic:eq:shifts} and~\eqref{ic:eq:asympt} explain the squared decay factor in the position. The interval above is a certified neighborhood. Its endpoints are not claimed to be transition points.

\subsection{The local cost}
\proofsource{arg:ic:th:curvature}
\begin{theorem}[Exact second-order contact]\label{ic:th:curvature}
Let $p=-\alpha_*(1/2+\theta)-\theta^2/2>0$ denote the magnitude of the first crossing velocity. Then
\begin{equation}\label{ic:eq:curv}
 E_*(x_*+h)=\ell(x_*+h)+
 \frac{(A-1)^2}{A^2p+(1-\mu)^2v/(1-|\mu|^3)}\,h^2+o(h^2).
\end{equation}
The linear coefficient is $2\theta-1/2$ and the coefficient $C$ of $h^2$ is approximately $1.70855946$. For $|h|<10^{-10}$, the absolute value of the remainder is at most
\[
  \big[1+10^4(70000+8000000C)\big]|h|^3 .
\]
\end{theorem}
\proofsource{}

\FloatBarrier
\section{How does the error area select a sampling zero?}\label{ic:sec:parity}
At zero effort weight the crossings in Theorem~\ref{thm:cascade-opt} approach phase $1/2$. Those in Theorem~\ref{ic:th:rest} occur at phase zero from the third tick onwards. To see which feature of the cost determines these two choices, fix an order $n\ge2$ and charge only the absolute error area. A pure geometric motion has the form
\begin{equation}\label{ic:eq:pure}
 y(j+s)=\lambda_0^j P(s),\qquad 0\le s\le1,\quad -1<\lambda_0<0,
 \qquad P^{(i)}(1)=\lambda_0P^{(i)}(0)\quad(0\le i<n),
\end{equation}
where $P$ is a nonzero polynomial of degree at most $n$. Necessarily its degree is $n$, since otherwise the highest nonzero derivative is constant and violates the matching equation.

\proofsource{arg:ic:th:parity}
\begin{theorem}[Phase criterion for a single mode]\label{ic:th:parity}
An admissible motion \eqref{ic:eq:pure} minimizes the absolute error area for its own initial state among \emph{all} admissible motions if and only if
\[
 P(0)=0\quad(n\ \text{odd}),\qquad
 \text{or}\qquad P(1/2)=0\quad(n\ \text{even}).
\]
In either case it is the unique minimizer. No finite stop attains its value.
\end{theorem}
\proofsource{}

\subsection{How to compute the multipliers}
Use the exact unit-hold matrices $(A_n,B)$ for the chain, with zero-based indices $0\le i,j<n$, $(A_n)_{ij}=1/(j-i)!$ for $j\ge i$ and zero otherwise, $B_i=1/(n-i)!$. Normalize the first input to one. The initial state of a single mode of ratio $z$ is $(zI-A_n)^{-1}B$. At the selected phase $s$ the numerator is
\[
 (z-1)^n\left[\sum_{i=0}^{n-1}\frac{s^i}{i!}[(zI-A_n)^{-1}B]_i+\frac{s^n}{n!}\right].
\]
The bracket and \eqref{eq:shifted-chain-numerator} with $\gamma=1$ give the same phase-$s$ response to a unit pulse. Thus the numerator equals $N_{n,s}(z)=z^n A_{n,s}(z^{-1})$ for $|z|>1$, hence everywhere by polynomial identity. For $z\ne0$ this is $z^n\Phi_n(s;z)$ in the spline notation of \citet[(B.2)--(B.4)]{Janson2013}. In the predictor a delay fixes $s$. Here Theorem~\ref{ic:th:parity} selects $s$ by optimality.

Each root in $(-1,0)$ gives a mode. Scaling its amplitude down respects the input bound.
\begin{center}\small
\begin{tabular}{@{}ccll@{}}\toprule
$n$ & Phase & Monic polynomial & Roots in $(-1,0)$\\\midrule
2 & $1/2$ & $z^2+6z+1$ & $-3+2\sqrt2$\\
3 & $0$   & $z^2+4z+1$ & $-2+\sqrt3$\\
4 & $1/2$ & $z^4+76z^3+230z^2+76z+1$ & $-.361341,\ -.013725$\\
5 & $0$ & $z^4+26z^3+66z^2+26z+1$ & $-.430575,\ -.043096$\\\bottomrule
\end{tabular}
\end{center}
\subsection{Combining the two stable zeros of order four}\label{ic:sec:mix}
The fourth order is the first with two stable zeros at the selected phase. Every combination still passes through zero at all midpoints. A second crossing in the first hold can change optimality, even when both constituent motions are individually optimal.

Let $a<b$ be the two negative roots in $(-1,0)$ of the fourth-order polynomial in the table. The other roots are their reciprocals. Write the two profiles with initial position one as $P_z(s)=(1-2s)q_z(s)$ for $z=a,b$. Substitution in \eqref{ic:eq:pure} gives
\begin{align*}
 d_z&=z^3+61z^2+115z+15,\\
 q_z(s)&=1+\frac{2(z-1)(z^2+30z+17)s+4(z-1)^2(z+7)s^2+8(z-1)^3s^3}{d_z}.
\end{align*}
Define
\[
 R=q_a/q_b,\qquad \rho=a/b,\qquad \zeta=2^{-4/5},\qquad \kappa_4=R(\zeta).
\]
Here $\rho\simeq26.326406$ and $\kappa_4\simeq5.758372$. Apart from the pure fast mode and a possible reversal of all signs, every nonzero combination is
\begin{equation}\label{ic:eq:comb}
 y(j+s)=d\big[a^jP_a(s)-k b^jP_b(s)\big],\qquad d>0,\quad k\in\R.
\end{equation}
The ratio $k$ therefore refers to profiles with unit initial position.

\proofsource{arg:ic:th:mix}
\begin{theorem}[Two stable modes]\label{ic:th:mix}
For an admissible motion \eqref{ic:eq:comb}, the following table gives exactly the values of $k$ for which it minimizes $E$ among all admissible motions from its initial state.
\begin{center}
\begin{tabular}{@{}ll@{}}\toprule
Initial input & Optimal ratios\\\midrule
$|u_0|<1$ & $k\le1$ or $k=\kappa_4$\\
$|u_0|=1$ & $k\le1$, or $\kappa_4\le k\le\rho$, or $k=\rho\kappa_4$\\\bottomrule
\end{tabular}
\end{center}
Every optimum in the table is unique and no finite stop attains its area. The pure fast mode is covered by \cref{ic:th:parity}.
\end{theorem}
\proofsource{}

\begin{figure}[htbp]\centering
\includegraphics[width=.98\linewidth]{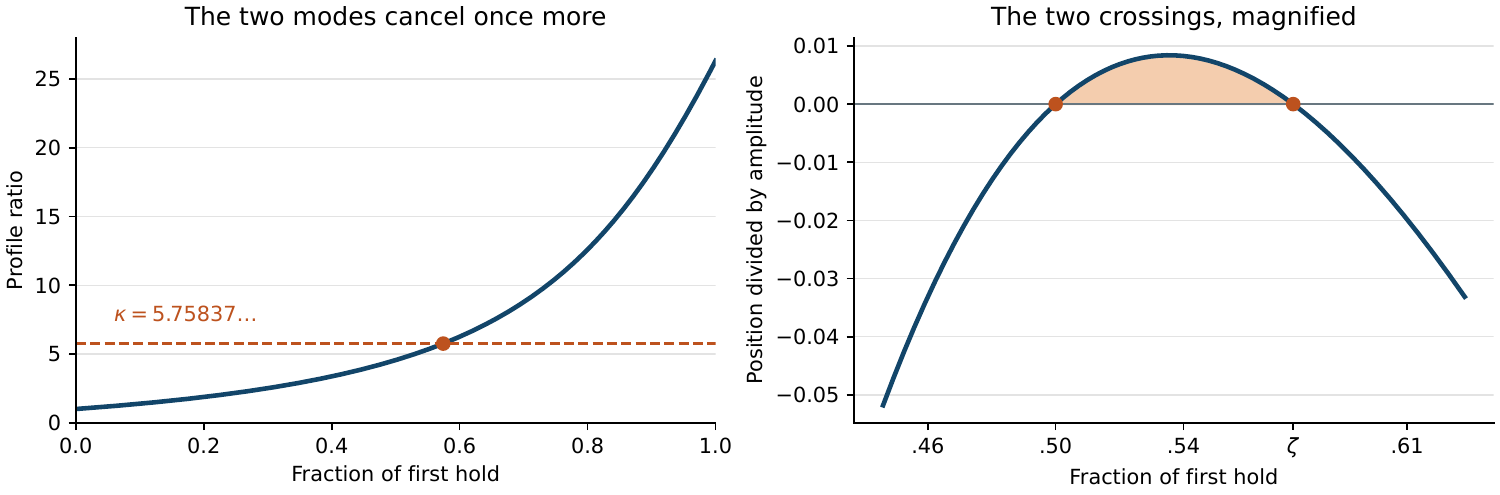}
\caption{Order four. The ratio $R$ reaches $\kappa_4$ (marked $\kappa$) at $\zeta=2^{-4/5}$. Both profiles vanish at $1/2$. In the short interval between the two crossings the position has the opposite sign from the two adjacent portions of the first hold. The vertical scale removes the common amplitude $d$.}\label{ic:fig:mix}
\end{figure}
The exceptional slack ratio in \cref{ic:fig:mix} has zeros at $1/2$ and $\zeta\simeq .574349$ in the first hold. Its extra crossing is fixed by the fourth moment of the sign change. The two modal rates then determine how much of each mode is needed to place it there.

\FloatBarrier
\section{How does waiting change the optimal effort?}\label{ic:sec:effort}
Suppose two motions from the same state differ in error area by $\delta>0$. If both start after a wait that has cost $W$, the advantage of the smaller area increases by exactly $2W\delta$ in squared cost. Can we tell how much extra effort the controller will spend to obtain it? For the triple integrator write
\[
 P(y)=\sqrt{(W+E(y))^2+\lambda V(u)^2},\qquad W,\lambda\ge0 .
\]
By \eqref{ic:eq:units} the weight is $\lambda=\alpha/H^6$ when effort is measured by $\int|Ku_{\rm ph}|$. The physical squared cost is $Q^2H^8P(y)^2$. We allow any $W\ge0$, reserving the choice $W=wX$ for the minimax problem.

\proofsource{arg:ic:th:full}
\begin{theorem}[The full cost from an arbitrary displacement]\label{ic:th:full}
Let $x\ne0$, take $m,M$ as in \cref{ic:th:all} and set
\begin{align*}
 M_\lambda&=\sqrt{M^2+\lambda(2|x|/m^2)^2},\\
 C_\lambda&=\max\{101+888\cdot768\lambda,\ \sqrt{101^2+888^2\lambda},\ 587M_\lambda\},\\
 q_\lambda&=1-1/C_\lambda,\qquad
 \eta_{\lambda,N}=C_\lambda M_\lambda q_\lambda^{N-1}.
\end{align*}
Write $P_*$ for the minimum over relaxed motions and $P_N$ for the free $N$-hold minimum using both integrals up to $N$. Then
\[
 P_N\uparrow P_*,\qquad 0\le P_*-P_N\le\eta_{\lambda,N},\qquad
 \int_j^\infty|y|\le M_\lambda q_\lambda^j
\]
for every optimal motion in the last inequality. The constants are independent of $W$. Every optimum has the same area, and for $\lambda>0$ the same total effort. The minimum-$\ell^2$ optimal control is the strong limit of the zero-extended minimizers of the prefix norm plus $\sqrt{\eta_{\lambda,N}}\sum_{j<N}u_j^2$.

Let $L_\lambda$ be the minimum prefix norm with $e_j$ replaced by $l_j$ from \cref{ic:cor:mesh}. From a minimizing vector we obtain a finite stop $Y$ with
\begin{equation}\label{ic:eq:full}
 L_\lambda\le P_*\le P(Y)\le L_\lambda+174\Delta^2 M_\lambda+\eta_{\lambda,N}.
\end{equation}
The cell problem for the squared norm is a convex quadratic program with linear constraints. For $x=0$ the zero input uniquely attains $W$.
\end{theorem}
\proofsource{}

The two finite calculations now bound the same quantity from opposite sides. In the notation of Theorem~\ref{thm:repair}, take the starting distance $cX$, so that $J_*/c=P_*(X;wX,\lambda)$. For $X>0$ and $N+2\ge4m$ the construction gives
\begin{equation}\label{ic:eq:bracket}
 P_N\ \le\ J_*/c\ \le\ J_{N+2}/c\ \le\ P_N+\eta_{\lambda,N}.
\end{equation}
Indeed, discarding the terminal conditions gives the first inequality. Cutting the minimizing prefix at tick $N-1$ takes three more holds, or we use the $4m$-hold comparison if the cut would exceed the cap. This proves the last inequality by the same estimate as in Theorem~\ref{ic:th:full}. The error bound is independent of the duration of the wait.

\proofsource{arg:ic:cor:miace}
\begin{corollary}[Minimax MIACE under uncertain delay]\label{ic:cor:miace}
Under the information assumptions of \cref{ic:cor:wait}, the normalized minimax squared cost for any $\lambda\ge0$ is
\[
 \big[P_*(X;W=wX,\lambda)\big]^2,\qquad w=\lceil D/H\rceil .
\]
It is attained in the relaxed class by waiting $w$ holds, then scaling one motion from $X$. The infimum over finite stops is identical. Squaring the endpoints of \eqref{ic:eq:full} bounds this minimax value.
\end{corollary}
\proofsource{}

\subsection{How much does waiting change the motion?}
Let $(E_i,V_i)$ be the optimal area of the motion alone and the optimal effort at $W_i$, with the same $x$ and $\lambda>0$. Write $\Delta$ for the second value minus the first.

\proofsource{arg:ic:cor:trade}
\begin{corollary}[Sensitivity to waiting]\label{ic:cor:trade}
If $W_2>W_1$, then
\[
 (\Delta E)^2+\lambda(\Delta V)^2\le -\Delta W\,\Delta E,\qquad
 -\Delta W\le\Delta E\le0,\qquad
 0\le\Delta V\le\frac{\Delta W}{2\sqrt\lambda}.
\]
Both the decrease in area and the increase in effort are strict if the optimal pair changes. For $x=\lambda=1$, increasing $W$ from zero to two decreases the motion area strictly and increases optimal effort by more than one third.
\end{corollary}
\proofsource{}

Here are outward enclosures for $x=\lambda=1$ from the rational witnesses in \path{effort.json}, checked by \path{verify_effort.py}. Each trial stops by tick 18.
\begin{center}\small
\begin{tabular}{@{}cccc@{}}\toprule
$W$ & Squared optimum & Optimal motion area & Optimal effort\\\midrule
$0$ & $[6.457335309,6.457335320]$ & $[2.139160,2.139361]$ & $[1.371358,1.371559]$\\
$2$ & $[18.672573444,18.672575767]$ & $[1.895692,1.898741]$ & $[1.865097,1.868146]$\\\bottomrule
\end{tabular}
\end{center}
The two area intervals are disjoint and $3\cdot1.865097>4\cdot1.371559$.

\begin{figure}[htbp]
\centering
\includegraphics[width=.98\linewidth]{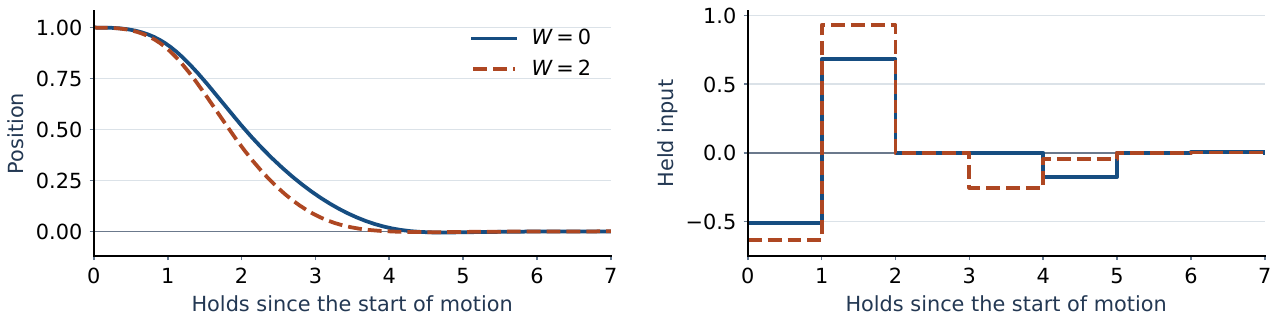}
\caption{Two finite stops for $x=\lambda=1$, aligned at the first command after the wait. The extra initial area makes a stronger second command worthwhile. The bounds in \cref{ic:cor:trade} concern the two optimal totals. Individual commands here are those of the feasible upper witnesses.}
\label{ic:fig:wait}
\end{figure}

The same increase in effort occurs at zero actual delay if the controller follows the minimax waiting strategy designed for a bound of two periods. Its active motion saves more than $0.24$ units of error area. It cannot recover the two units already spent waiting. \Cref{ic:fig:wait} shows the two trial motions used to certify this change.

\FloatBarrier

\Needspace{10\baselineskip}
\subsection{Which part of the zero-price solution fails?}

\proofsource{arg:ic:p:price}
\begin{proposition}[A positive price excludes the same tail]\label{ic:p:price}
For the chain of any order $n\ge2$, a tail satisfying the optimal phase criterion of \cref{ic:th:parity} with nonzero amplitude cannot be optimal for
\[
 (W+E)^2+\lambda V^2,\qquad W\ge0,\quad\lambda>0.
\]
\end{proposition}
\proofsource{}

\FloatBarrier

\section{Reading the Lean proofs}\label{sec:verify}
In the experiment on page~\pageref{reader:example}, the controller can bring the particle to rest in either case. Why, then, does the second row say that no finite motion is optimal? A calculation over a million holds would still leave open what happens in the next one. How can a proof distinguish a value reached in finite time from one approached indefinitely?

\paragraph{Can one setting work for every delay bound?}
Fix the plant and the hold period in Theorem~\ref{thm:measure-synthesis}. Keep the first-order model fixed. As $t$ increases, the controller gain $a=4/(20+t)$ decreases and the common upper bound $q_t$ on the absolute row sums tends to $1/2$. We need only choose $t$ large enough to make $q_t<1$. In \code{result_3_A} this choice precedes the bound on the measurement ages. It works even when the impulse measure has no finite first absolute moment. To attain a peak gain of exactly $1/2$ at every phase with a finite setting, we need the additional condition $C_*<\infty$.
\par The decay rate has a different dependence on the delay. For an exponentially stable semigroup realization with bounded input and output operators, \code{InternalConclusion} fixes $D$ before choosing the exponential rate. That rate then works for all age sequences bounded by $D$. The predictor setting is still the same.\par
\paragraph{Can a finite stop attain the value?}
For the triple integrator in Corollary~\ref{ic:cor:miace}, the $w=\lceil D/H\rceil$ waiting holds contribute $wX$ to the area. In \code{result_16_2} a single waiting policy attains $P_*^2$ in the relaxed class. For each $\varepsilon>0$ the proof also constructs a policy that stops in finite time and guarantees a cost at most $P_*^2+\varepsilon$. Its stopping time can depend on $\varepsilon$. This proves equality of the infima. For the double integrator on page~\pageref{reader:example}, Theorem~\ref{thm:cascade-opt} goes further. In \code{result_11_26} a finite optimum exists precisely when $\lambda>\lambda_*(w)$. The bounds in Section~\ref{sec:signed-num} place $1/20$ above $\lambda_*(0)$ and below $\lambda_*(1)$.

\paragraph{Can a plot distinguish the two cases?}
In Figure~\ref{viz:m5480} two sequences of crossing phases tend to the same limit. At $\beta=1/10$ the fourth phase is the first to equal one. At $\beta=1/12$ every finite phase is strictly smaller than one, although the limit is one. The Lean proof checks the first ten phases plotted for each of the three prices. At the critical price, a first contact in \eqref{eq:clipped} would force all earlier phases to equal one, contradicting $\theta_0=0$.

\paragraph{Following a proof.}
Open \code{Statements.md} in the \leanlink{Lean archive} and select a result by number. Of the 93 entries, 37 lead directly to existing proofs. Each of the other 56 has its own theorem in \code{PredictorsPaper}. For example, \code{result_13_5} combines the finite error bound with convergence to a particular optimal input for the triple integrator. The same index lists the numerical claims in the 23 diagrams in the \hyperref[viz:guide]{visual guide}.
Lean checks the formal statements. Comparing their hypotheses and conclusions with the text requires mathematical judgment. The proofs concern the quantities represented in the diagrams. The drawing routines and the \maplink{interactive experiments} are separate.

Section~\ref{app:formalization} and Appendix~\ref{app:lean-index} trace the main arguments to their Lean declarations.
\clearpage
\section{Conclusions}\label{sec:implications}
\begingroup\clubpenalty=10000 \widowpenalty=10000
In my diploma work in 2003 I used MIACE to compare different settings of a PID regulator. For each setting I calculated in PIDBul2003 the area under the absolute error and the area under the absolute deviation of the control from its equilibrium value. Four years later in {\"O}rebro I kept the setting fixed and varied the delay.
By the time the measurement taken at the beginning of the last experiment in Figure~\ref{fig:long-delay-response} reached me, a hundred seconds had elapsed and I had already chosen twenty commands. It was in trying to establish how much I could accomplish with these commands, before I had received a single measurement from the experiment, that I came back to the two integrals of my diploma work.

I had used a second-order model for a fourth-order process. To track a constant I can reduce the order of the model to one and dispense even with the assumption that the plant has a rational transfer function. Consider first the effect of a single pulse on the original cascade and on a plant with impulse density $(1+s)^{-2}$. However long I wait after the pulse has ended, it still contributes to both outputs.
In this sense both plants have infinite memory. In the cascade I can account for the contributions of all past commands by specifying four numbers. No finite number of states of a linear time-invariant system will do this for the second plant. Yet, at unit gain, I can use the same first-order model and the same setting for both, and the absolute sum of every return row is exactly $1/2$ at every measurement age.

What matters here is how the model distributes the weights with which past values of $r+y$ enter the command. If the impulse response changes sign, two contributions which cancel in the static gain may have been produced many periods apart. By spreading the weights I can make the effect of shifting them by any given number of places as small as I please.
It suffices to do this over a finite interval, since I can first bound the total variation of the impulse measure beyond that interval. I may need this bound in addition to the static gain to choose the setting. Once chosen, the setting serves for every bounded sequence of measurement ages, however large the bound. Even a tail decreasing as slowly as $1/\log T$ permits this construction.

The difference between the two plants becomes apparent if I time the recovery. For the second plant the error after a unit step from rest is still at least $1/(1+z)$ at time $z$, even with zero delay. For the cascade I have exponential decay for each fixed bound on the delay. The extension of this last assertion to infinitely many states in Theorem~\ref{thm:measure-synthesis}\textup{(iii)} uses an exponentially stable semigroup realization with bounded input and output operators.

At equilibrium the return must take $2r$ into $r$, whereas a constant error in the measurement has precisely the same effect at the controller input as an equal change in the reference. A constant bias must therefore appear in full in the tracking error, even though the least possible return gain is only $1/2$.
As the bound $q$ on the absolute row sums decreases to $1/2$, the bound $q/(1-q)$ on the asymptotic error gain decreases to one. To attain a peak frequency gain of exactly $1/2$ at every phase with a finite setting I need the additional restriction on the rise of the plant gain near zero frequency in Theorem~\ref{thm:measure-synthesis}\textup{(ii)}.

For the double integrator I can make an exact copy of the plant and still be ten metres out at the end of the same hundred seconds. It suffices to overestimate the initial velocity by a tenth of a metre per second.
Whatever acceleration I give the particle, I give to its copy as well, so that on subtracting the two equations I am left with the original error in velocity. A local reading enables me to correct the copy before the measurement enters the delay line.
Even then I have to specify where in the period the measurement was taken. At $q=19/16$ in Section~\ref{intro:fixed} I have stability at delays of thirteen and fourteen periods and instability at thirteen and a half. For any specified order and rate ratio I can decide whether to include the endpoint of the interval of stabilizing gains. Its inclusion for every pair remains open.

With only the delayed positions at my disposal I can put the free motion which caused the discrepancy to some use. If I leave the acceleration zero, a constant delay translates the straight line traced by the position without altering its slope. The farther apart I take the two readings, the less a given error in either of them affects the velocity I calculate. Thus I have a reason to keep an old reading even when I have a more recent one.
For the double integrator the excess $G_m-1$ with $m$ blocks per scale is asymptotic to $33/(8m)$ by \eqref{eq:memory-sharp}. By retaining progressively older readings for the derivatives and a recent one for the position I attain the limiting gain of one in every order. With exact readings and an unknown constant delay the same controller respects the input bound and brings the plant to rest in time of the optimal order.

To measure the delay itself I must have something by which to recognize a past position. A particle at rest at the origin with zero history will give me the same readings for every delay. The additional motion in Section~\ref{sec:soft} leaves a record in the channel after its contribution to the state has disappeared. Once a nonzero reading at a positive sampling time has started the experiment, I can recover even the fractional part of a constant delay from exact data.
In the separate model of independently perturbed residuals, halving the relative width of the interval in Corollary~\ref{cor:read-delay} at a fixed error bound requires a factor $2^n$ in the probe amplitude. In the experiment several residuals may contain the same reading. The least excursion with which an arbitrary controller can secure a prescribed accuracy by a given time still has to be determined.

Suppose now that I know an upper bound $D$ on the constant delay, that the readings are exact and that the particle starts from rest somewhere in $[-x,x]$. I can compare the commands I might give before the first reliable reading with the simple expedient of leaving the particle alone. I now subtract the motions of two particles starting at $x$ and $-x$. With delay $D$ and identical histories before the start, the two give me the same readings at every update strictly before $D$.
Whatever I have done in the meantime, half the difference of their positions has remained equal to $x$. Subsequently half the difference of the commands is itself an admissible command, and the cost of the resulting motion cannot exceed the larger of the two costs.
Conversely, if I wait $w=\lceil D/H\rceil$ periods, the exact reading tells me by how much to scale a motion from $x$. The cancellation which prevented me from correcting my copy of the plant now proves that waiting loses nothing in the minimax comparison (Theorem~\ref{thm:blind}).

There is a qualification to this conclusion which I find particularly interesting. In the two experiments on page~\pageref{reader:example} let the actual delay be zero and the particle be at rest at $x=1/2$, with $c=1$ and $\lambda=1/20$. In the first I am told that the reading is current.
In the second I am told only that the delay is at most one period, and I follow the minimax waiting strategy. When I start moving the particle I have exactly the same choice of accelerations in the two experiments. If a sequence of accelerations gives me error area $A$ and effort $V$ from then on, the same calculation I used in tuning the PID regulator gives
\[
 J_0^2=A^2+\tfrac1{20}V^2,\qquad
 J_1^2=(\tfrac12+A)^2+\tfrac1{20}V^2=J_0^2+A+\tfrac14 .
\]
In comparing two continuations I can strike out the quarter. The term $A$ remains, so that a saving of a tenth in future error area is now worth an additional tenth in squared cost. In the first experiment the best motion reverses twice and ends in four periods.
In the second I can still bring the particle to rest at the target, but for every motion ending in finite time I can find one which costs less. If I allow asymptotic approach, the optimal motion crosses the target infinitely often.

There is a practical difficulty here which I can illustrate by changing the initial displacement. At $x=4$, $c=1$, $w=2$ and $\lambda=3$ I obtain $304$ for the squared cost of the best monotone motion and approximately $303.999999986769$ for a motion with one reversal. To six decimal places the two entries are identical. In the small-displacement problem the interval of weights for which I obtain exactly $j$ reversals decreases in width as $j^{-3}$.
Thus the accuracy with which I have to specify the weight itself depends on how many reversals I want to distinguish. At the critical weight the ratio of successive speed magnitudes is asymptotic to $1/(4j^2)$. Any fixed resolution of the instrument will eventually give me a record indistinguishable from that of a particle at rest.

For the triple integrator the difficulty persists even when I charge nothing for the effort. In a finite computation I can either leave the final state free or require the particle to stop. The first calculation allows me to leave part of the area out of the account, while the second may exclude the very motion I am looking for.
By bounding the difference I can prescribe the accuracy of the value for any initial displacement from rest and, by adding a quadratic term whose coefficient tends to zero, obtain an optimal sequence of held jerks as a limit.

I can go a step further at $x_*=0.3367213948\ldots$ in the units of Section~\ref{ic:sec:units}. Here even an instrument of unlimited precision, if it measures position at the ticks, will give me a succession of zeros from the third tick onwards.
If I move the clock forward by half a period, the readings alternate in sign and each is $2-\sqrt3$ times the preceding one in absolute value. The excursions between the zero readings all enter the integral. It would cost more to put an end to them.

In deriving \eqref{eq:shifted-chain-numerator} for the predictor I knew the instant of observation and calculated the zeros. Here I had integrated the error over the whole period without selecting an instant at which to observe the particle.
For a single alternating geometric motion the condition for least area itself selects the midpoint in even order and the tick in odd order, and I obtain the same numerator again (Theorem~\ref{ic:th:parity}). Already at order four I can combine two individually optimal motions so that every midpoint reading is still zero and an extra crossing between readings destroys optimality.

For the triple integrator I can separate the two properties by changing the starting distance a little. For $x\ne x_*$ near $x_*$ the late readings cease to be zero, yet throughout $|x-x_*|<10^{-10}$ the unique optimum continues indefinitely (Theorem~\ref{ic:th:continuation}). The approach to zero is so rapid because both the speed at a crossing and the distance in time from the crossing to the nearest tick decrease in absolute value with limiting ratio $2-\sqrt3$.
Their product gives the magnitude of the reading to first order. I do not know how far the interval of infinite optimal motions extends. Charging for effort excludes the exact geometric tail, but I have yet to determine whether the optimal motion must then stop and whether the transition weights, if they exist, follow the inverse-square law of the double integrator.

In {\"O}rebro I varied the delay and kept the setting fixed. I can now keep the delay at zero and vary only the upper bound supplied to the controller. For the triple integrator at unit displacement and unit effort weight, allowing for two periods of delay increases the optimal effort of the waiting strategy by more than a third and saves more than $0.24$ units of error area during the ensuing motion (Figure~\ref{viz:o6314}).
When I give the first command the particle has the same position, velocity and acceleration in the two experiments. I have spent nothing on control in either of them. In one of them, however, I have already accumulated two units of error area which I can never recover. It is precisely because I included those two units in the integral before squaring it that I am prepared to spend so much more effort to save a fraction of a unit afterwards.
\par\endgroup

\clearpage

\proofsource{}
\addtocontents{toc}{\protect\contentsgroup{Appendices\hfill\protect\hyperref[viz:guide]{\protect\normalfont Visual guide, p.~\protect\pageref*{viz:guide}}}}
\appendix

% Illustrations embedded at the steps they explain.
\definecolor{rust}{HTML}{AA4928}
\definecolor{slate}{HTML}{566C79}
\definecolor{mist}{HTML}{EAF1F4}
\newcounter{proofview}[section]
\renewcommand{\theproofview}{\thesection.\arabic{proofview}}
\newenvironment{proofpic}[2]{%
  \par\addvspace{.8\baselineskip}%
  \noindent\begin{minipage}{\linewidth}%
  \refstepcounter{proofview}%
  \def\proofcaption{#2}%
  \centering\setlength{\parskip}{0pt}%
  \noindent\makebox[\linewidth][l]{\color{sea}\rule[.1ex]{1em}{1.2pt}\hspace{.54em}%
    \normalfont\sffamily\small\bfseries \hyperref[viz:guide]{Fig.\ \theproofview}\hspace{.9em}\color{ink}#1}\par
  \vspace{5pt}\noindent\ignorespaces
}{%
  \par\vspace{2pt}\raggedright\normalfont\small\proofcaption\par
  \vspace{3pt}{\color{slate!45}\hrule height .35pt}%
  \end{minipage}\par\addvspace{.8\baselineskip}%
}

\phantomsection\label{viz:guide}\pdfbookmark[1]{A visual guide to the proofs}{visualguide}
\begingroup
\setlength{\parindent}{0pt}\setlength{\parskip}{0pt}
{\LARGE\bfseries\color{ink} A visual guide to the proofs}\par
\vspace{7pt}
Select a title to go to the corresponding proof. Select the number above a drawing to return here.
To find the proof of a numerical claim, look up the figure number in \code{Statements.md} in the \leanlink{Lean archive}. Figure numbers and theorem numbers have separate entries.\par
\newcommand{\viewgroup}[2]{\par\addvspace{13pt}
  {\large\bfseries\color{ink}#1}\par\vspace{2pt}
  {\small #2}\par\vspace{5pt}{\color{sea!50}\hrule height .55pt}\vspace{3pt}}
\newcommand{\viewentry}[2]{\noindent\hyperref[#1]{%
   \makebox[3.5em][l]{\sffamily\bfseries\ref*{#1}}\color{ink}#2%
   \nobreak\hspace{.6em}{\color{slate!65}\dotfill}\hspace{.25em}%
   \makebox[2em][r]{\color{sea}\sffamily\pageref*{#1}}}\par\vspace{2.1pt}}
\viewgroup{Which delay is the controller actually seeing?}{A reading selects a phase and a memory cell. Keeping track of both reveals the modes of the closed loop.}
\viewentry{viz:a2824}{Why a stable loop can decay arbitrarily slowly}
\viewentry{viz:a2919}{Two readings in the same frame}
\viewentry{viz:a2991}{Why reducing the gain takes a contact inside the disk}
\viewentry{viz:a3168}{The first successful trial for a double integrator}
\viewentry{viz:a3387}{Only one chain of register cells closes the loop}
\viewentry{viz:a3714}{How close did phase one come to instability before the first crossing?}
\viewgroup{How can one setting cover every bounded sequence of ages?}{A change of age shifts the command weights. The cost of this shift can be bounded before the age is known.}
\viewentry{viz:i3782}{Which hold contains an impulse at a switching time?}
\viewentry{viz:i3838}{How much does shifting a row cost?}
\viewentry{viz:i3909}{A long lag turns a small angle into half a turn}
\viewgroup{What can be learned from delayed positions?}{Subtracting a fitted motion removes a polynomial term. Measurement errors survive the subtraction.}
\viewentry{viz:j4308}{Two estimates from the same last reading}
\viewentry{viz:k4520}{Why three corrections suffice for a quadratic free motion}
\viewentry{viz:k4571}{A single record can describe two different motions}
\viewentry{viz:l4926}{Why the correction stays between the two errors}
\viewgroup{When does a finite stop cease to be optimal?}{Compare motions that agree at the ends. Their areas can differ even when their net displacements agree.}
\viewentry{viz:m5205}{What is gained by moving half a unit three knots earlier?}
\viewentry{viz:m5321}{Why the support stays in the strip after four holds}
\viewentry{viz:m5454}{Three changes in acceleration preserve both terminal conditions}
\viewentry{viz:m5480}{Reaching the end of a hold or only approaching it}
\viewentry{viz:m5710}{Why the median lies to the left of the angular midpoint}
\viewgroup{What happens between two zero readings?}{A triple integrator can cross zero at every tick and keep moving. The area between ticks determines the cost.}
\viewentry{viz:o5989}{Why cutting the coefficients leaves three more holds}
\viewentry{viz:o6064}{Why the signed area singles out the second command}
\viewentry{viz:o6184}{Why the cost of shifting a crossing decays like $\rho^{3k}$}
\viewentry{viz:o6237}{Which division of a hold makes the two signed integrals equal?}
\viewentry{viz:o6314}{How much extra effort can a longer wait justify?}
\endgroup
\clearpage
\section{The full characteristic polynomial of a delayed return}\label{app:common}
\proofanchor{arg:2927}
\paragraph{Discrete small gain in Theorem~\ref{thm:common-delay}.}
Apply the discrete small-gain criterion of \citet[Section~5, Fig.~5 and the small-gain condition]{Mao2022} to the stable blocks $T_j$ and $-Z^{-\nu}$ in negative feedback. Since $\|Z^{-\nu}\|_\infty=1$, the inverse $(1-Z^{-\nu}T_j)^{-1}$ is stable and proper for every $\nu\ge0$.

\paragraph{Uncancelled states.}
For $\nu\ge1$ a length-$\nu$ shift register has characteristic polynomial $Z^\nu$ and transfer $Z^{-\nu}$. Eliminate the retained state and the register successively at $Z\ne0$ outside the spectrum of $A$. The determinant of their joint realization is
\[
       Z^\nu p(Z)\{1-Z^{-\nu}T_j(Z)\}=Z^\nu p(Z)-n_j(Z).
\]
The identity extends everywhere by polynomial equality. A zero on or outside the disk would contradict stable invertibility since $p$ is Schur. For $\nu=0$, $|D_j|\le\|T_j\|_\infty<1$ and the characteristic polynomial of $A+B(1-D_j)^{-1}C_j$ is $(p-n_j)/(1-D_j)$. The complementary block contributes the factor $\det(ZI-E)$ in either case.

\proofanchor{arg:2937}
\paragraph{Finite delay in Lemma~\ref{lem:common-root}.}
After removing $Z^s$, the monic polynomial $Z^{\nu-s}p-\widetilde n_j$ has degree $a+\nu-s$ and constant term $-\widetilde n_j(0)$. The product of its roots gives the displayed geometric-mean bound directly by Vi{\`e}te's formula. Spectral inclusion gives the same lower bound for $\rho(F_\nu)$. This bound tends to one, and the Schur condition on $F_\nu$ supplies the upper bound one.

\begin{proofpic}{Why a stable loop can decay arbitrarily slowly}{Take $T_j(Z)=1/(2Z)$, so $p(Z)=Z$ and $n_j(Z)=1/2$. The dots solve $Z^{\nu+1}=1/2$. All of them have modulus $2^{-1/(\nu+1)}$, so the geometric-mean bound is exact here. The dashed circle is the stability boundary.}
\label{viz:a2824}\begin{tikzpicture}[x=1cm,y=1cm,font=\footnotesize,>=Stealth]
\foreach \c/\k/\v/\r/\rp in {0/2/1/.70710678/.7071,5/4/3/.84089642/.8409,10/16/15/.95760328/.9576}{
 \begin{scope}[shift={(\c,0)}]
 \node[ink] at (0,1.58) {$\nu=\v$};
 \draw[slate!42,thin] (-1.4,0)--(1.4,0) (0,-1.34)--(0,1.34);
 \draw[slate,dashed] (0,0) circle[radius=1.24cm];
 \draw[sea,thick] (0,0) circle[radius={1.24*\r*1cm}];
 \pgfmathtruncatemacro{\last}{\k-1}
 \foreach \i in {0,...,\last}
   \fill[ink] ({360*\i/\k}:{1.24*\r}) circle[radius=1.65pt];
 \node[ink] at (0,-1.62) {$\rho\simeq 0\rp$};
 \end{scope}
}
\end{tikzpicture}
\end{proofpic}

\proofanchor{arg:2940}
\section{Phase outputs and internal stability of the two-rate chain}
\label{app:shifted-phase}
To prove Theorem~\ref{thm:two-rate-chain}, we first compute the output at each phase of a hold. We then close the delayed path and restore the states that do not appear in that path.

\subsection{Exact held outputs at intermediate fast ticks}
In slow time units write $\theta=j/m$ for the phase $j=0,\ldots,m-1$, and put $s=Z^{-1}$. For a unit input held for one frame, the physical output at time $(a+\theta)H$, $a=0,1,\ldots$, is
\[
 \frac{\gamma}{n!}\big[(a+\theta)^n-(a+\theta-1)_+^n\big],\qquad x_+=\max\{x,0\}.
\]
This follows by subtracting two time-shifted step responses. Summing this impulse response gives the transfer from the held input sequence to the output at phase $\theta$:
\begin{equation}
 P_\theta(Z)=\frac{\gamma A_{n,\theta}(s)}{(1-s)^n},\qquad
 A_{n,\theta}(s)=\frac{(1-s)^{n+1}}{n!}
             \sum_{a=0}^{\infty}(a+\theta)^n s^a,\quad |s|<1.
 \label{eq:shifted-chain-numerator}
\end{equation}
In the notation of \citet[(1.1)--(1.6), (A.3)--(A.5)]{Janson2013}, $A_{n,\theta}=P_{n,\theta}/n!$ is a probability generating polynomial of degree at most $n$ for $0\le\theta\le1$. Its constant and $s^n$ coefficients are $\theta^n/n!$ and $(1-\theta)^n/n!$ for $n\ge1$. Thus
\begin{equation}
 |A_{n,\theta}(s)|\leq1\qquad(|s|\leq1,\ 0\leq\theta<1).
 \label{eq:shifted-chain-phase-bound}
\end{equation}
At zero phase $A_{n,0}(0)=0$ for $n\geq1$, consistently with the absence of direct feedthrough at the beginning of a hold interval.

\subsection{The exposed synchronized system}
Set $A_H=A_h^m$ and $B_H=\sum_{k=0}^{m-1}A_h^kB_h$. The transfer $P_0$ in \eqref{eq:shifted-chain-numerator} has an uncancelled pole of order $n$ at $Z=1$, since $A_{n,0}(1)=1$. The $n$-state physical realization is therefore minimal. With the controllable pair $(A_H,B_H)$ one can select $C_M$ so that
\[
 C_M(ZI-A_H)^{-1}B_H+\gamma=\frac{\gamma}{(1-Z^{-1})^n}.
\]
Indeed the strictly proper difference on the right after subtraction of $\gamma$ has denominator $(Z-1)^n$; controllability gives all numerators of degree less than $n$ by varying the output row. The same argument at period $h$ proves observability of $(C_p,A_h)$, which allows the error poles to be assigned inside the disk.

There is also a direct construction on the physical state. Measure time in units of one frame and write $p(X)$ for the free output from the current state. Its degree is less than $n$. After a unit pulse and $a$ further unforced frames the state is
\[
 p_a(X)=\frac{\gamma}{n!}\big[(X+a+1)^n-(X+a)^n\big].
\]
Set $Q(X)=\prod_{j=1}^n(X+j)$ and define the model output row by
\[
 C_M p=\sum_{i=0}^n\frac{[X^{n-i}]p\,[X^i]Q}{\binom ni}.
\]
The binomial formula gives $C_M((X+a)^n)=Q(a)$ when the same linear functional is evaluated on polynomials of degree at most $n$. Thus $C_M p_a=\gamma\big[\binom{a+n+1}{n}-\binom{a+n}{n}\big]$. Together with the direct term $\gamma$, these are exactly the impulse coefficients of $M_H$. This identifies the output row on the same state and input that produce the physical phase samples.

One can likewise choose a local injection explicitly. In the time units used for $p$, let $h_*>0$ be one fast step and let $L$ be the polynomial of degree less than $n$ whose values at $-h_*,-2h_*,\ldots,-nh_*$ are $1,0,\ldots,0$. The error update is $p^+(X)=p(X+h_*)-L(X)p(0)$. Its value at $-h_*$ vanishes after one step. At each subsequent step that zero propagates to the next node while a new zero appears at $-h_*$. After $n$ steps all $n$ values vanish, so the error polynomial is zero. This supplies one fixed observer for every communication delay.

On the invariant subspace $x=\widehat x$, regard $b_\ell=r_\ell+y_\ell$ as an independent input. Equations \eqref{eq:chain-two-rate-control} give the open transfer and its characteristic denominator
\begin{equation}
 U/b=\frac{\beta(1-s)^n}{(1-s)^{n+1}+2q}
 =\frac{\beta Z(Z-1)^n}{D_q(Z)},\qquad
 D_q(Z)=(Z-1)^{n+1}+2q Z^{n+1}.
 \label{eq:two-rate-chain-open}
\end{equation}
Here $U/b$ denotes the transfer from $b$ to the held input. Both $D_q(0)$ and $D_q(1)$ are nonzero, so the transfer has McMillan degree $n+1$. The synchronized open plant and controller have exactly $n+1$ states. Their characteristic polynomial is therefore $D_q/(1+2q)$. For $|Z|\geq1$, $|1-Z^{-1}|^{n+1}\leq2^{n+1}<2q$, so this open realization is internally Schur.

The transfer from $b$ to the physical output at phase $j$ is $T_j=P_{j/m}(U/b)$. Thus
\begin{equation}
 T_j(Z)=\frac{qA_{n,j/m}(s)}{(1-s)^{n+1}+2q},\qquad
 \max_{0\leq j<m}\|T_j\|_\infty
 \leq\frac{q}{2q-2^{n+1}}<1 .
 \label{eq:two-rate-chain-all-phases}
\end{equation}
For $d=m\nu-j$ take $\nu=\lceil d/m\rceil$ and $j=m\nu-d$. Then $v_{m\ell-d}$ is the output at phase $j$ of frame $\ell-\nu$. Closing the exposed system therefore applies the delay $Z^{-\nu}$ to the single selected return $T_j$. For $d=0$, $\nu=j=0$ and $T_0$ is strictly proper. Equation \eqref{eq:two-rate-chain-all-phases} and the common delay argument of Theorem~\ref{thm:common-delay} prove internal Schur stability on the synchronized subspace, including the finite memory for each fixed $d$.

\subsection{The missing modes and the full characteristic polynomial}
The observer error follows the standard discrete observer equation \citep[Theorem~31, (7.3) and Remark~7.1.4]{Sontag1998}, with the opposite sign for the injection gain. For the observer error $w_k=x_k-\widehat x_k$, direct subtraction in \eqref{eq:chain-fast-sync} gives $w_{k+1}=(A_h-LC_p)w_k$. Its dynamics are autonomous, so using $w_{m\ell}$ as the first frame-state coordinate makes the full matrix block triangular. The complementary diagonal block is the synchronized realization just analyzed. Sampling the observer error over one frame gives the first factor in the following formula. Define $N_{n,\theta}(Z)=Z^n A_{n,\theta}(Z^{-1})$. With the raw shift register of length $d$ fast ticks the full frame characteristic polynomial is
\begin{equation}
 \chi_{\mathrm{frame}}(Z)=
 \det\bigl(ZI-(A_h-LC_p)^m\bigr)\;
 Z^{d-\nu}\,
 \frac{ Z^\nu D_q(Z)-qZ N_{n,j/m}(Z)}{1+2q}.
 \label{eq:two-rate-chain-full-factor}
\end{equation}
To verify the last two factors, open the delayed feedback at the input $b$. The synchronized open state and the physical delay memory form a cascade whose open characteristic polynomial is $D_q(Z)Z^d/(1+2q)$: the raw shift, advanced by $m$ ticks per frame, is nilpotent. The scalar return to $b$ is $Z^{-\nu}T_j(Z)$. The rank-one determinant identity multiplies the open characteristic polynomial by $1-Z^{-\nu}T_j(Z)$, giving \eqref{eq:two-rate-chain-full-factor} wherever its resolvent exists and hence as a polynomial identity. The returning sample precedes the new hold input for $d\geq1$; for $d=0$ the physical output at frame start has no direct feedthrough. Thus in both cases the scalar closure has no instantaneous return term.

This proves Theorem~\ref{thm:two-rate-chain} for every initial state. The finitely many within-frame update maps also give exponential decay at fast ticks for each fixed delay. With $L=0$, the error block is $A_h^m=A_H$, with characteristic polynomial $(Z-1)^n$. The same formulas also show why there is no common exponential rate as $d$ grows. At a fixed phase $\theta=j/m$, \citet[(A.5)]{Janson2013} gives $N_{n,\theta}(0)=(1-\theta)^n/n!>0$. For $\nu>1$, $Z^\nu D_q-qZN_{n,\theta}$ has a simple zero at the origin. Lemma~\ref{lem:common-root} applied to its monic factor gives the explicit estimate
\[
 \rho_{\mathrm{frame}}\ \geq \left(\frac{q(1-\theta)^n}{(1+2q)n!}\right)^{1/(n+\nu)}.
\]
All poles of the synchronized closed loop and the chosen observer are strictly inside the disk. The lower bound therefore gives $\rho_{\mathrm{frame}}\to1$ as $\nu\to\infty$ along each fixed phase.

\begin{corollary}[A continuous output delay before sampling]
\label{cor:analog-delay}
Keep the fast local synchronization and slow held controller of Theorem~\ref{thm:two-rate-chain}, including availability of its frame-start model output at the controller. Suppose now that the physical output is delayed in continuous time and then sampled at each slow update, so that the controller receives $y_\ell=v(\ell H-\tau)$ for a fixed real $\tau\geq0$. Give the transport channel a bounded, pointwise-defined output history on $[-\tau,0)$ with the supremum norm. Under the same gain and observer conditions the closed loop is internally exponentially stable for each such $\tau$.
In particular, let $B$ bound the initial data, including the history in supremum norm. If $|v((j+\theta)H)|\le CB\rho^j$ for $j\ge0$, $0\le\theta<1$, $C\ge1$ and $0<\rho<1$, then for every integer $k\ge0$ and $t\ge kH$,
\[
 \sup_{0\le u\le\tau}|v(t-u)|\le (1+C)\rho^{-\nu} B\rho^k,\qquad
 \nu=\lceil\tau/H\rceil .
\]
\end{corollary}
\begin{proof}
Write $\nu=\lceil\tau/H\rceil$ and $\theta=\nu-\tau/H\in[0,1)$. For $\tau=0$ the plant has no direct feedthrough. In all cases the controller reads the output at time $(\ell-\nu+\theta)H$. Equation~\eqref{eq:shifted-chain-numerator} is derived from the continuous held step response for every real $\theta$, and \eqref{eq:shifted-chain-phase-bound} is uniform over this interval. The synchronized closure is again $1-Z^{-\nu}T_\theta(Z)$ with $\|T_\theta\|_\infty<1$. Its lifted realization needs only the stored phase sample from each of the preceding $\nu$ frames. The autonomous fast-observer block is unchanged. The initial history drives the loop only during the first $\tau$ units of time. Thereafter its contents are a finite window of the exponentially decaying physical output. Bounded within-frame evolution and the finite initial interval give the asserted exponential estimate for each fixed $\tau$.
Indeed, each nonnegative argument $t-u$ belongs to a frame of index at least $k-\nu$. A negative argument is possible only for $k<\nu$, when $B\le B\rho^{k-\nu}$. These two estimates give the stated bound for the entire channel.
\end{proof}
This corollary applies when the delayed continuous output can be sampled at the controller. A discrete buffer holding only the fast-grid samples implements the integer-delay schedule of Theorem~\ref{thm:two-rate-chain}. The quantifier fixes the delay for each realization. The integer-delay subfamily already precludes a common decay rate.

For a numerical example outside the fast grid, keep $n=4$, $m=3$, $q=64$ and the observer poles used in the text. A transport delay of $5H/4$ selects phase $3/4$ two frames back, although the fast sensor grid has phases $0,1/3,2/3$. The full spectral radius is approximately $0.832786$. Direct evaluation of the continuous held output and the phase realization give the same characteristic polynomial in rational arithmetic.

\begin{proofpic}{Two readings in the same frame}{With $m=3$, a delay of four fast ticks returns phase $2/3$. The continuous delay $5H/4$ reaches a point between fast ticks. Both readings come from frame $\ell-2$, so both use $\nu=2$. Only the phase changes.}
\label{viz:a2919}\begin{tikzpicture}[x=1cm,y=1cm,font=\footnotesize,>=Stealth]
\fill[mist] (0,-.55) rectangle (5.7,2.1);
\foreach \X/\J in {0/{\ell-2},5.7/{\ell-1},11.4/\ell}{
 \draw[slate!70] (\X,-.55)--(\X,2.1);
 \node[ink,above] at (\X,2.1) {$\J$};
}
\foreach \Y in {1.38,0}{
 \draw[slate] (0,\Y)--(11.4,\Y);
 \foreach \i in {0,...,6} \draw[slate,line width=.6pt] (1.9*\i,\Y-.10)--(1.9*\i,\Y+.10);
 \fill[ink] (11.4,\Y) circle [radius=1.9pt];
}
\node[anchor=east,ink] at (-.22,1.38) {Fast grid};
\node[anchor=east,ink] at (-.22,0) {Transport};
\draw[sea,very thick,->] (11.4,1.38)--(3.8,1.38) node[midway,above] {$4h=4H/3$};
\draw[rust,very thick,->] (11.4,0)--(4.275,0) node[midway,above] {$5H/4$};
\draw[slate!65,densely dotted] (3.8,1.38)--(3.8,0);
\fill[sea] (3.8,1.38) circle[radius=2.2pt];
\fill[rust] (4.275,.13)--(4.405,0)--(4.275,-.13)--(4.145,0)--cycle;
\node[sea,anchor=east] at (3.45,1.76) {$\theta=2/3$};
\node[rust,anchor=west] at (4.36,-.37) {$\theta=3/4$};
\node[ink,anchor=north] at (11.4,-.17) {update};
\end{tikzpicture}
\end{proofpic}

\section{Exact gains and the equality case}\label{app:exact-chain-gain}

\proofanchor{arg:3035}
\begin{proof}[Proof of Theorem~\ref{thm:gain-exact}]
For $\theta=j/m$ and $d=m\nu-j\ge0$, the characteristic identity \eqref{eq:two-rate-chain-full-factor} leaves the single polynomial
\[
                      F_{\nu,\theta}(Z)=Z^\nu D_q(Z)-B_\theta(Z)
\]
after removing the Schur observer factor, redundant zero roots and a nonzero normalization. Every $\nu\ge1$ occurs at each phase. At lag zero only phase zero is physical. The leading coefficient of $D_q$ is $1+2q$, and $B_0$ has degree less than $a$ because $A_{n,0}(0)=0$.

Suppose $|B_\theta|>|D_q|$ at a unit point. The strict excess persists in a neighbourhood. The root-limit result of Section~\ref{sec:common}, with $p=D_q$ and $J=B_\theta\not\equiv0$, puts a zero of $F_{\nu,\theta}$ there for every sufficiently large $\nu$. Since $B_\theta$ does not vanish there, $D_q(z)\ne0$ at the zero and $|z|^\nu=|B_\theta(z)/D_q(z)|>1$. This excludes stability and proves necessity of the weak comparison.

Under the weak comparison, take an allowed lag and suppose $F=F_{\nu,\theta}$ has no unit zero. On the unit circle, with $f=z^\nu D_q$ and $g=-F$, we have $|f+g|=|B_\theta|\le |f|<|f|+|g|$. The symmetric form of Rouch\'e's theorem \citep[Theorem~11, (40)]{MortiniRupp2014} gives $F$ and $z^\nu D_q$ the same number of interior roots. Their degrees agree, including at the permitted zero lag. Stability at one such lag therefore requires $D_q$ Schur. Conversely, for $D_q$ Schur the only possible boundary zeros are exactly the power contacts excluded in the statement. The test on $2q$ is Proposition~\ref{cOne:prop:BE} with order $a$ and gain $2q$.

For continuous transport take $\nu=\lceil\tau/H\rceil$ and $\theta=\nu-\tau/H$. Every positive integer $\nu$ occurs at every $\theta\in[0,1)$, and $\tau=0$ supplies the remaining case. The held response \eqref{eq:shifted-chain-numerator} applies to any such real phase. The sampled loop retains one past value per frame for the selected phase. Its remaining components consist of the Schur observer and the finite initial transport history described in Corollary~\ref{cor:analog-delay}. For fixed $\tau$, that history is flushed after time $\tau$. Conversely, arbitrary initial values of the retained phase register can be supplied by a bounded output history at the finitely many distinct past sample times. Thus the same root test decides stability of the physical loop for each fixed $\tau$.

\paragraph{Which phases need testing?}
For the centred cardinal B-spline $M_n$ of degree $n$,
\citet[Theorem~3.2, (3.4), and Appendix~B]{Janson2013} gives
$[s^j]A_{n,\theta}(s)=M_n(j+\theta-a/2)$.
Hence $A_{n,\theta}(e^{-i\omega})=\varphi_n(\theta-a/2,\omega)$ in the notation of
\citet[Theorem~2.1(ii),(v),(ix)]{Plonka}. By (ii) and (v) its modulus decreases
strictly with the distance of $\theta-a/2$ from the nearest integer when
$0<\omega<\pi$ (see also \citealp{Jetter1991}). Part (ix) supplies the
endpoint $\omega=\pi$. This distance is minimized
precisely on $\Theta_{n,m}$. At $\omega=0$ the comparison is strict.
A continuous transport delay therefore needs only the phase $0$ for
odd orders and $1/2$ for even orders.

\paragraph{Why the gain set has no gaps.}
For $n=1$ see the independent calculation below. Let $a=n+1\ge3$,
$u=(\pi-\omega)/2$, $u_0=\pi/a$, $R(u)=(2\cos u)^a/2$ and $t=R(u)/q$.
For any selected phase write $M(u)=|A_{n,\theta}(e^{i\omega})|/2$.
The magnitude condition is $|1+t e^{-iau}|\ge M(u)$.
By the Bernoulli factorization and variance formula of \citet[Remark~A.2, (A.22)--(A.23), and Theorem~5.3, (5.10)]{Janson2013},
\[
 4M(u)^2=\prod_j(1-4p_j(1-p_j)\cos^2u)
 \le e^{-a\cos^2u/3},\qquad \sum_j p_j(1-p_j)=a/12,
\]
where the $p_j$ are the Bernoulli parameters of the normalized numerator.
In particular $M$ is nondecreasing and positive for $u>0$.

Suppose $q>q_D=R(u_0)$ and $|1+t e^{-iau}|\le M(u)$.
We show that every smaller gain above $q_D$ gives a strict violation.
If $u\le u_0$, increase $u$ as $q$ decreases, keeping $t$ fixed
until $u_0$ is reached. The angle moves towards $\pi$, strictly
decreasing the left side. At $u_0$ further reduction of $q$ increases
$t=q_D/q$ towards one and decreases the left side again.

If $u>u_0$, set $\delta=a(u-u_0)$ and $\rho=R(u)/q_D$.
Then $1/2\le1-M\le t<\rho\le e^{-\delta\tan u_0}$ by concavity
of $\log\cos u$. We have $M\le\min(3/a,\sin u_0)$. For $3\le a\le6$
this follows from $M\le1/2$. For $a>6$, $\rho>1/2$ gives
$\cos u>2^{-1/a}\cos u_0>1/\sqrt2$, whence
$aM\le (a/2)e^{-a/12}\le6/e<3\le a\sin u_0$.
Consequently
$\delta\tan u_0<-\log(1-M)\le2M\le6/a$, giving $\delta<\pi$.
Since $|1-t e^{-i\delta}|\le M$, we have $\cos\delta>0$ and
$\sin\delta\le M\le\sin u_0$. Thus $\delta\le u_0$ and
$\rho\le e^{-\delta\tan\delta}\le\cos\delta$.
Decreasing $q$ at fixed $u$ now increases $t$ towards $\rho$,
strictly decreasing the left side as required.

At $q_D$ the comparison fails at $u_0$. At $2^a$ it is strict
since $t\le1/2$ with equality only at $u=0$, where the two terms
add. By compactness and continuity there is a unique gain $q_*>q_D$
at which the minimum gap is zero. At an odd sampling ratio for even
$n$, moving the nearest phase closer to $1/2$ increases the numerator
strictly at every contact. This proves strict ordering of the thresholds.
The limit follows by continuity, since every gain between $q_D$ and
the half-phase threshold has a strict violation there.

\begin{proofpic}{Why reducing the gain takes a contact inside the disk}{For fixed $u>u_0$ the point $t e^{-i\delta}$ moves along a ray as $q$ decreases. Its distance to $1$ falls until $t=\cos\delta$. The bound $t<\rho\le\cos\delta$ keeps the motion on this decreasing branch. The first contact $t_*$ is shown for $n=2$, $\theta=1/2$ and $\delta=0.2$ radians.}
\label{viz:a2991}\begin{tikzpicture}[x=1cm,y=1cm,font=\footnotesize,>=Stealth]
\begin{scope}[x=3.45cm,y=3.45cm]
 \fill[mist] (1,0) circle[radius=1.5571cm];
 \draw[slate,->] (-.06,0)--(1.59,0);
 \draw[slate] (1,0) circle[radius=1.5571cm];
 \draw[sea,thick,->] (0,0)--(1.53,-.31015);
 \draw[slate,dashed] (1,0)--(.96053,-.19471);
 \draw[slate] (.9194,-.18638)--(.9277,-.1452)--(.96885,-.1535);
 \fill[ink] (1,0) circle[radius=1.6pt] node[above] {$1$};
 \fill[ink] (0,0) circle[radius=1.5pt] node[above] {$0$};
 \draw[rust,thick] (1,0)--(.56335,-.11419);
 \draw[rust] (.56335,-.11419)--(.35,-.33) node[below] {contact};
 \fill[rust] (.56335,-.11419) circle[radius=2pt];
 \node[rust] at (.78,.078) {$M$};
 \node[ink] at (1,.25) {$|1-t e^{-i\delta}|<M$};
 \draw[ink] (.96053,-.19471)--(1.09,-.428) node[below] {$t=\cos\delta$};
\end{scope}
\begin{scope}[shift={(6.28,-1.23)},x=5.75cm,y=4.2cm]
 \draw[slate,->] (.245,0)--(1.46,0) node[right] {$t$};
 \draw[slate,->] (.255,0)--(.255,.745);
 \node[ink,anchor=west] at (.324,.744) {$|1-t e^{-i\delta}|$};
 \draw[slate,dashed] (.255,.45134)--(1.39,.45134);
 \node[slate,anchor=east] at (.255,.45134) {$M$};
 \draw[ink,thick,domain=.37:1.39,samples=71,variable=\w] plot (\w,{sqrt((\w-.9800666)^2+.0394695)});
 \draw[sea,line width=1.9pt,->] (.57481,.45134)--(.632,.40073)--(.68705,.35401);
 \draw[slate,dotted] (.57481,0)--(.57481,.45134) (.68705,0)--(.68705,.35401) (.98007,0)--(.98007,.19867);
 \fill[rust] (.57481,.45134) circle[radius=2pt];
 \fill[ink] (.98007,.19867) circle[radius=1.6pt];
 \node[rust,below] at (.55,0) {$t_*$};
 \node[sea,below] at (.70,0) {$\rho$};
 \node[ink,below] at (.98007,0) {$\cos\delta$};
 \node[sea] at (.827,.540) {$q\downarrow$};
\end{scope}
\end{tikzpicture}
\end{proofpic}

\paragraph{Only one contact frequency.}
At $q_*$ there is just one contact in $0<\omega<\pi$ for each worst phase.
For $a\ge3$ differentiate in $\delta=au-\pi$ and put
$C=\cos\delta$, $S=\sin\delta$, $r=\tan u$ and $F=1-2tC+t^2$.
For $u\le u_0$ contact requires $\cos\delta>0$ and $|\sin\delta|\le M\le1/2$. Together with the preceding case $u>u_0$ this gives $|\delta|\le\pi/6$ at every contact.
They have $t\le C$, since otherwise a slight gain increase would
violate the comparison. Hence $t=C-\sqrt{M^2-S^2}\ge3/2-C$,
using $M\le1/2$ and $(2C-3/2)^2-(C^2-3/4)=3(C-1)^2$.

Between the first and last contacts, inclusive, $1/2\le t\le C$
since $t$ decreases and $(\log(t/C))'=\tan\delta-r\le0$
by $\delta\le u_0$. For $\delta\ge0$, $t\ge3/2-C$ still holds
by comparison with the last contact. Thus
\[
 \frac{F''}{2t}=C-2rS+r^2(2t-C)+r'(C-t)
 \ge\begin{cases}
 C,&\delta\le0,\\
 C-2rS+3(1-C)r^2\ge(2C-1)/3,&\delta>0.
 \end{cases}
\]
For independent copies $X,Y$ of the numerator distribution,
$4M^2=\mathbb E\cos((X-Y)\omega)$ and $\mathbb E(X-Y)^2=a/6$,
so $|(M^2)''|\le1/(6a)$. Consequently $F-M^2$ has positive
second derivative throughout. A nonnegative function with this
property cannot vanish at two distinct points. The contact is
therefore quadratic. For $a=2$ this follows from the square below.
\end{proof}

\paragraph{How large is the correction to the denominator test?}
Put $r=2/\pi$ and choose $\theta\in\Theta_{n,m}$. As $a=n+1\to\infty$,
uniformly in $m$,
\[
 h:=\frac{q_*}{q_D}-1
 =\frac{M(u_0)}{\cos u_0}+O(r^{2a})
 =r^a\left(\frac{|e^2+(-1)^a e^{2\pi i\theta-2}|}{2}
                  +O(a^{-1})\right).
\]
The leading coefficient is $\cosh 2$ for continuous transport and
$\sinh 2$ for even $n$ with $m=1$.

At a contact for $q_*$ the distance of $1$ from the ray $t e^{-i\delta}$ gives
$|\delta|\le\arcsin M(u)\le\pi/6$, where $\delta=au-\pi$.
Throughout this interval \citet[Theorem~5.1, (5.3)]{Janson2013} gives
\[
 2M(u)=(r\cos u)^a
 \left|\sum_{k\in\mathbb Z}
 \frac{e^{-2\pi i k\theta}}{(1+2k-2u/\pi)^a}\right|.
\]
The terms $k=0,-1$ at $u_0$ give the stated coefficient since
$(1\mp2/a)^{-a}=e^{\pm2}+O(a^{-1})$ and $\cos^a u_0=1+O(a^{-1})$.
The remaining terms total $O(2^{-a})$ in absolute value.
The sum and its $\delta$-derivative are uniformly bounded, so
$M(u)=O(r^a)$ and $M(u)-M(u_0)=O(r^a|\delta|)$.

At contact this gives $\delta=O(r^a)$, hence $t=1+O(r^a)$ and
$h=O(r^a)$. For every $\delta=O(r^a)$ at $q_*$,
\[
 M(u_0)+O(r^{2a})\le |1-t e^{-i\delta}|
 =|h+(\tan u_0+i)\delta|+O(r^{2a}).
\]
The first inequality is tight at contact. The linear approximation
has minimum $h\cos u_0$ at $\delta=-h\sin u_0\cos u_0$.
Evaluating at these two points proves the expansion.

\paragraph{Computing the threshold.}
Choose any $\theta\in\Theta_{n,m}$, put $s=e^{i\omega}$ and $x=\cos\omega$.
Then
\[
 G(x,q)=(4-|A_{n,\theta}(s)|^2)q^2+4q\operatorname{Re}(1-s)^a+(2-2x)^a
\]
is a rational-coefficient polynomial by symmetry in $s,s^{-1}$.
The endpoint is the unique $q>q_D$ with $G(\cdot,q)\ge0$ on $[-1,1]$
and a zero there. The cutoff $q_D$ is algebraic since $\cos(\pi/a)$
is the largest root in $[-1,1]$ of $C_a(x)+1$ for the Chebyshev polynomial
$C_a(\cos t)=\cos(at)$. Real quantifier elimination
\citep[Theorem~2.27 in the preprint]{BasuSurvey2014} thus specifies a single algebraic
number. Equivalently, isolate the positive roots of
$\operatorname{Res}_x(G,\partial_xG)$ and test these conditions.
Both end frequencies are strict, so a contact is an interior critical
point. The resultant is nonzero. As a quadratic in $q$, $G$ is primitive
since the leading coefficient equals three at $x=1$ and the constant
coefficient vanishes only there. Its discriminant is negative at
$\omega=\pi-\pi/a$. Hence $G$ is squarefree in $\mathbb Q[x,q]$ and
therefore in $\mathbb Q(q)[x]$. For a contact take $z$ on the unit circle with the computed real part, and put $v=B_\theta(z)/D_q(z)$. Conjugation covers the other contact. For algebraic $z,v$ the test $z^\nu=v$ is the scalar power problem of \citet[Appendix~D, Lemma~D.1 and footnote~3 in the preprint]{ChonevOuaknineWorrell2016}. If $z$ is a root of unity, test one period of allowed lags. Otherwise their lemma bounds $\nu$ polynomially in the encoding length of the algebraic pair $(z,v)$. Equivalently, apply \citet{KannanLipton1986} to multiplication by $z$ on $\mathbb Q(z,v)$, starting at $1$ or $z$ according as zero lag is allowed or excluded. Repeat for the other phase if present.

\paragraph{Exact thresholds for two integrators.}
For $t=1-\cos\omega$ the gap is
\[
 (8+16q)t^3-\bigl(24q+q^2\theta^2(1-\theta)^2\bigr)t^2+
       \tfrac12q^2t+3q^2 .
\]
For $\theta=0$ and $1/2$ its discriminant in $t$ is respectively
$-4q^4P(q)$ and $q^4Q(q)/256$, where
\begin{align*}
 P(q)&=2q^3+18109q^2-24624q+3888,\\
 Q(q)&=q^4-7904q^3-18215296q^2+25214976q-3981312.
\end{align*}
Each has exactly one root in $(1/2,8)$, as the signs at
$-\infty,-8,0,1/2,8,+\infty$ account for all roots.
Thus $q_*(2,1)\simeq1.177237$ and $q_*(2,2)\simeq1.201776$,
on opposite sides of $19/16$.

Both thresholds are included. Indeed $P,Q$ are irreducible modulo
$11,17$ respectively, as witnessed by the unit gcds with $q^{11}-q$
and $q^{289}-q$ in the respective fields. Each threshold therefore
has a conjugate $q'<-8$. A unit root of the real closure polynomial
would give a reciprocal pair. Extending the embedding $q\mapsto q'$
to the roots preserves this pair, so one image has modulus at least one.
But for $|z|\ge1$, the normalized equation
$z^\nu((1-z^{-1})^3+2q')=q'A_{2,\theta}(z^{-1})$
is impossible since $2|q'|-8>|q'|$.
The same exclusion works in any order with a gain conjugate of modulus greater than $2^{n+1}$ and a rational phase. I checked this criterion in the 19 distinct cases for $2\le n\le10$ and $m=1,2,3$, using discriminants, modular irreducibility and real root counts. This includes continuous transport by the phase reduction. The procedure decides each fixed $(n,m)$. Whether every pair includes its endpoint remains open here.

At $q=19/16$, $\theta=1/3$, $t=11/16$ the gap is $-19543/1327104$. Every grid with $m\ge2$ comes at least as close to $1/2$. For the half phase itself the gap at $t=2/3$ is $-49/9216$. The companion applies the Schur recursion to the actual degree-$17$ closure at $d=27$, $m=2$, $\nu=14$. This closure fails the strict Schur test. Its greatest common divisor with its reciprocal is one, excluding unit-circle roots, so at least one pole lies strictly outside.

\proofanchor{arg:3219}
\begin{proof}[Proof of Corollary~\ref{cor:first-gain}]
Put $s=z^{-1}$ and $x=1-\operatorname{Re}s$. For $|s|=1$, $0\le x\le2$. At order one, $A_{1,\theta}(s)=\theta+(1-\theta)s$, with modulus at most one for every real phase. At $\theta=0$ its modulus is exactly one. The most demanding magnitude comparison is consequently $q\le |(1-s)^2+2q|$. Completing the square gives
\[
 (1+2q)\bigl(|(1-s)^2+2q|^2-q^2\bigr)
   =4\bigl((1+2q)x-q\bigr)^2+q^2(6q-1).
\]
The minimizer $x=q/(1+2q)$ belongs to $[0,2]$. Thus $q<1/6$ gives a strict excess for the return at phase zero, while $q>1/6$ gives strict dominance at every phase. The exposed denominator is Schur for every $q>0$, as the test with $a=2$ shows.

At $q=1/6$ a contact requires $\operatorname{Re}s=7/8$. The identity
\[
               |\theta+(1-\theta)s|^2=1-2\theta(1-\theta)x
\]
then leaves only $\theta=0$. Since $s\bar s=1$, each candidate satisfies $s^2-7s/4+1=0$. If it were a root of unity, $s+\bar s=7/4$ would be a rational algebraic integer and hence an integer. Its powers are therefore distinct. Resonance would require $(1-s)^2+1/3=s^{\nu+1}/6$, or, on using the quadratic equation,
\[
                    s^{\nu+1}=(4-3s)/2,\qquad
                    \bigl((4-3s)/2\bigr)^2=-s^3 .
\]
Taking fourth powers in the first identity now gives $s^{4(\nu+1)}=s^6$, forcing $4(\nu+1)=6$. No integer lag satisfies this equation. The endpoint is stable for every phase and every allowed lag, including those selected by a real transport delay.
\end{proof}

\section{Regulation with an unknown delay on the only measurement}\label{app:sensor-proof}

\proofanchor{arg:3241}
\paragraph{The delay ceiling in Corollary~\ref{thm:sensor-obstruction}.}
This is Theorem~\ref{thm:fixed-plant-boundary} at the sampled eigenvalue $\lambda=1$. Opening the measurement channel leaves the free integrator chain as a diagonal block, so $p(1)=0$. Thus $F_D(1)=1^D p(1)-J(1)=-J(1)$ for every $D\ge1$. The rotation inequality in the \hyperref[arg:4031]{proof of Theorem~\ref*{thm:fixed-plant-boundary}} at $\lambda=1$ gives, for $J(1)\ne0$,
\[
 D+\deg p< 2\operatorname{Re}\frac{J'(1)-p'(1)}{J(1)}
\]
for every admissible whole-period delay $D\ge1$.

For the observer example in the text, use $y_d(t)=t+d$ with $d=1,2$ and assign the same affine trajectory on the required finite prehistory intervals. For $n=1$, the common input is $u=1/K$. For $n\ge2$ the free chain with initial output $d$, first derivative one and higher derivatives zero generates the ramp with $u=0$. The transported output equals $t$ in both experiments. A deterministic estimator of the current output receives identical data, even if it is given both complete records. Its errors in the two experiments differ by one at every time. This establishes the distinction between estimating the state under every prescribed input and regulating the plant by choosing the input.

\proofanchor{arg:3250}
\begin{proof}[Proof of Theorem~\ref{thm:scheduled-reset}]
Measure time in ticks and put $\delta=\tau/H$. Trial $B=0,1,\ldots$
uses $n$ sweeps followed by $B$ idle ticks. In each sweep set $u=0$
for $B+n$ ticks and read at offsets $B+j$, $0\le j<n$. In coordinates
relative to the start of actuation, fit these readings at $j-n$ to a
polynomial $r$ of degree below $n$. Apply the $n$ holds $Fr/(KH^n)$
of Lemma~\ref{steer} with $w_i=i$ and clear the registers.

For $B\ge\delta$, all emissions are in the free interval. If $p$ is the
free polynomial at sweep start, then $r(X)=p(X+B+n-\delta)$.
Equation~\eqref{eq:common-sweep} gives the next polynomial
\[
 p(X+B+2n)-p(X+B+2n-\delta).
\]
Each sweep lowers the degree until the state vanishes. The final $B$
ticks flush the history and later trials preserve rest. Earlier trials
use the same bounded linear maps on arbitrary readings. Only finitely many of them can sample the initial history. For bounded histories the finite
prefix consists of bounded maps in the state and
history supremum norms, giving stability from the fixed clock start.
Summing $n(B+2n)+B$ ticks for $0\le B\le\lceil\delta\rceil$ proves the bound.
\end{proof}

For $n=2$, $H=K=1$, $\delta=5/2$, initial output $3$, velocity $-2$
and history $7-2t$, trial $B=3$ starts at tick 33 with velocity
$28371/8192$. The first sweep leaves position $141855/16384$ and zero
velocity at tick 40. The second clears the plant at tick 47, and the
channel is empty at tick 50.

\begin{proofpic}{The first successful trial for a double integrator}{In the first sweep, the readings at ticks $36$ and $37$ were emitted at $33.5$ and $34.5$, both after the input was set to zero. The first pair of holds removes the slope of the free ramp. The second removes the constant that remains. The last three ticks clear the delay channel.}
\label{viz:a3168}\begin{tikzpicture}[x=.815cm,y=1cm,font=\footnotesize,>=Stealth]
\foreach \s in {0,7}{
 \fill[mist] (\s,0) rectangle (\s+5,.67);
 \fill[sea!13] (\s+5,0) rectangle (\s+7,.67);
 \node[ink] at (\s+2.5,.335) {free motion};
 \node[sea] at (\s+6,.335) {steer};
 \foreach \j in {0,1}{
  \draw[rust,thick,->] (\s+.5+\j,.77)--(\s+3+\j,1.8);
  \fill[rust] (\s+.5+\j,.77) circle[radius=1.6pt];
  \fill[ink] (\s+3+\j,1.8) circle[radius=1.6pt];
 }
}
\fill[slate!13] (14,0) rectangle (17,.67);
\node[slate] at (15.5,.335) {flush};
\foreach \x/\v in {3/36,4/37,10/43,11/44}
 \node[above,ink] at (\x,1.82) {$\v$};
\foreach \x/\v in {0/33,5/38,7/40,12/45,14/47,17/50}{
 \draw[slate] (\x,-.1)--(\x,.67);
 \node[below,ink] at (\x,-.09) {$\v$};
}
\draw[slate] (0,0)--(17,0);
\foreach \x in {6,13}\draw[slate] (\x,0)--(\x,.104) (\x,.566)--(\x,.67);
\node[rust,anchor=west] at (4.6,1.56) {$\delta=5/2$};
\node[sea,below] at (7,-.54) {zero velocity};
\node[sea,below] at (14,-.54) {at rest};
\node[ink,anchor=west] at (14.1,1.43) {trial $B=3$};
\end{tikzpicture}
\end{proofpic}

\section{Sampled dynamics and proofs for the integrator chain}
\label{cOne:app:chain}

\subsection{The two models of the chain}
The exact held plant is the zero-order case of \citet[Theorem~1, (28)--(29)]{ArriagadaYuz2008}. Set their hold order to zero, take $r=n$ and multiply by $K$. With $a_{n,j}$ the Eulerian number counting permutations of $n$ elements with $j$ descents, this gives
\begin{equation}
 P_n(z)=\gamma\frac{E_n(z)}{(z-1)^n},\qquad
 E_n(z)=\frac1{n!}\sum_{j=0}^{n-1} a_{n,j}z^{n-1-j}.
 \label{cOne:eq:plant}
\end{equation}
Indeed $E_n(z)=z^n A_{n,0}(z^{-1})$ in the notation of Appendix~\ref{app:shifted-phase}, by \citet[(A.6)--(A.7)]{Janson2013}. Thus $E_n(0)=1/n!$, $E_n(1)=1$ and $|E_n(z)|\le1$ on $|z|=1$.
For $n=2$ the numerator is $(z+1)/2$. For $n=3$ it is
$(z^2+4z+1)/6$. These are the Euler--Frobenius sampling polynomials
\citep{AstromHaganderSternby1984,CarrascoGoodwinYuz2017}.
Backward Euler uses $s=(z-1)/(hz)$, which instead gives
\begin{equation}
 M_n(z)=\gamma\frac{z^n}{(z-1)^n},\qquad
 C(z)=\frac{\beta z}{z-1}.
 \label{cOne:eq:model}
\end{equation}
The held plant has zero direct term. The model and the controller have
direct terms $\gamma$ and $\beta$ respectively, which enter the
causal solution below.

\proofanchor{arg:3302}
\subsection{The gain threshold in Proposition~\ref{cOne:prop:BE}}
Backward Euler has amplification factor $(1-h\lambda)^{-1}$ \citep[pp.~326--327, Fig.~21.7]{Yano2013}. Schur stability requires $|1-h\lambda|>1$, excluding the neutral boundary. For the model polynomial $(z-1)^n+\alpha z^n$ take $h\lambda=\alpha^{1/n}\exp(\mathrm{i}(2k+1)\pi/n)$, $0\le k<n$. The largest cosine is $\cos(\pi/n)$, so the largest pole modulus is
\[
  \max_k |1-h\lambda|^{-1}
  =\bigl(1+\alpha^{2/n}-2\alpha^{1/n}\cos(\pi/n)\bigr)^{-1/2}.
\]
It is smaller than one precisely at the gains in the proposition.
The boundary at orders $3,4,6$ is $1,4,27$ respectively. At large
orders, taking the logarithm of the exact boundary gives
$[2\cos(\pi/n)]^n
 =2^n\exp(-\pi^2/(2n)-\pi^4/(12n^3)+O(n^{-5}))$.
For a unit step from rest the first control sample in this proportional
loop is $K_p/(1+K_p\gamma)$, which tends to $1/\gamma$.
These poles and this first sample belong to feedback around $M_n$.

\subsection{The synchronized characteristic polynomial}
\label{cOne:app:synchronized}
Substituting the signal equations~\eqref{cOne:eq:signals} gives
$(1+2CM_n-Cz^{-d}P_n)u=Cr$. Define
\begin{equation}
 D_q(z)=(z-1)^{n+1}+2qz^{n+1},\qquad
 \Phi_{n,d}(z)=z^dD_q(z)-qzE_n(z).
 \label{cOne:eq:char}
\end{equation}
The reference-to-output and reference-to-control maps from rest are
\begin{equation}
  \frac{Y}{R}=\frac{qz E_n(z)}{\Phi_{n,d}(z)},\qquad
  \frac{U}{R}=\frac{\beta z^{d+1}(z-1)^n}{\Phi_{n,d}(z)}.
 \label{cOne:eq:transfers}
\end{equation}
When stable, their DC gains are $1$ and $0$.

The polynomial for the entire synchronized state can now be read from
the frame formula, which retains the full state before cancellation. With $m=1$, $H=h$, $j=0$ and $\nu=d$,
comparison of~\eqref{cOne:eq:plant} with~\eqref{eq:shifted-chain-numerator}
identifies $N_{n,0}(z)=E_n(z)$. The factor $z^{d-\nu}$ in
\eqref{eq:two-rate-chain-full-factor} equals one. Thus the single-rate
synchronized state, including its delay register, has characteristic
polynomial
\begin{equation}
 \chi_{\mathrm{sync}}(z)=\frac{\Phi_{n,d}(z)}{1+2q}.
 \label{cOne:eq:syncdet}
\end{equation}
A direct realization for reproducing the example uses the common
controllable companion pair $(A_0,B_0)$,
$P_n=C_p(zI-A_0)^{-1}B_0$ and
$M_n=C_m(zI-A_0)^{-1}B_0+\gamma$. With $x_p=x_m=x$ it is
\[
 u=\frac{\beta}{1+2q}(x_c+r+y-2C_mx),\qquad
 x^+=A_0x+B_0u,\qquad x_c^+=u/\beta.
\]
For $d=0$ use $y=C_px$. For $d\ge1$ store $C_px$ in a shift register
of length $d$ and read its oldest value. These updates retain the
synchronized states even at delays where a factor cancels in one
reference transfer.

\proofanchor{arg:3358}
\subsection{Specialization proving Corollary~\ref{cOne:thm:chain}}
At $m=1$ the return bound~\eqref{eq:two-rate-chain-all-phases} becomes
\begin{equation}
 H_q(z)=\frac{qzE_n(z)}{D_q(z)},\qquad
 \|H_q\|_\infty\le\frac{q}{2q-2^{n+1}}<1
 \quad(q>2^{n+1}).
 \label{cOne:eq:H}
\end{equation}
Theorem~\ref{thm:two-rate-chain} gives Schur stability on the
synchronized subspace for every $d\ge0$. Its full-state
factorization~\eqref{eq:two-rate-chain-full-factor} becomes
\begin{equation}
 \chi_{\mathrm{full}}(z)=\det(zI-A_0+LC_p)\,\chi_{\mathrm{sync}}(z).
 \label{cOne:eq:repaired}
\end{equation}
With $L=0$ the first factor is $(z-1)^n$ and the cyclic matrix $A_0$
gives one Jordan block of size $n$ in the mismatch subsystem. At $n=1$
a mismatch persists. At $n\ge2$ an initial component at the end of
the Jordan chain produces growth of order $k^{n-1}$. For a simple
example, take $n=1$, $d=0$, $A_0=B_0=1$, $C_p=C_m=\gamma$.
Then $(x_c,x_m,x_p)=(0,a,2a)$ with $r=0$ gives $e=u=0$ and a constant
output $2\gamma a$. With the local measurement, observability permits
placement of all eigenvalues of $A_0-LC_p$ inside the disk
\citep{Kailath1980}. The two factors in~\eqref{cOne:eq:repaired}
then give the third part of the corollary.

\subsection{Plant-gain mismatch, delay and response speed}
If the physical plant is multiplied by $\mu\ge0$ with the nominal
model fixed, the returned transfer is $\mu H_q$. A sufficient
condition for stability of the reduced loop at all delays is thus
\begin{equation}
 0\le\mu<2,\qquad q>\frac{2^{n+1}}{2-\mu}.
 \label{cOne:eq:gainrange}
\end{equation}
Indeed this inequality makes $D_q$ Schur by Proposition~\ref{cOne:prop:BE}
and gives $\mu q/(2q-2^{n+1})<1$. For matched nominal gains the first
control sample for a unit step is $u[0]=\beta/(1+2q)$, tending to
$1/(2\gamma)$ as $\beta$ grows at fixed $\gamma$. This first-sample
calculation leaves later actuator peaks to be assessed separately.
For fixed $n,d$ the limiting polynomial as $q\to\infty$ is
\[
 q^{-1}\Phi_{n,d}(z)\longrightarrow
 z\bigl(2z^{n+d}-E_n(z)\bigr).
\]
Its nonzero roots give a residual limit on response speed.

For fixed $q>2^{n+1}$ and $d\ge2$, $\Phi_{n,d}$ has a factor $z$.
The remaining polynomial has degree $n+d$, leading coefficient
$1+2q$ and constant coefficient $-q/n!$. Applying the product bound
of Lemma~\ref{lem:common-root} gives
\[
 1>\rho(A_{\mathrm{sync},d})\ge
 \left(\frac{q}{n!(1+2q)}\right)^{1/(n+d)}
 \longrightarrow 1.
\]
For $n=3$ and $q=64$, the synchronized spectral radii at
$d=0,5,20,80,100$ are respectively
$0.7138,0.9059,0.9690,0.9916,0.9932$ (rounded).
Equation~\eqref{cOne:eq:repaired} shows that the same limiting slowdown
holds after a fixed Schur injection gain is installed.
\begin{figure}[htbp]
\centering
\includegraphics[width=.75\linewidth]{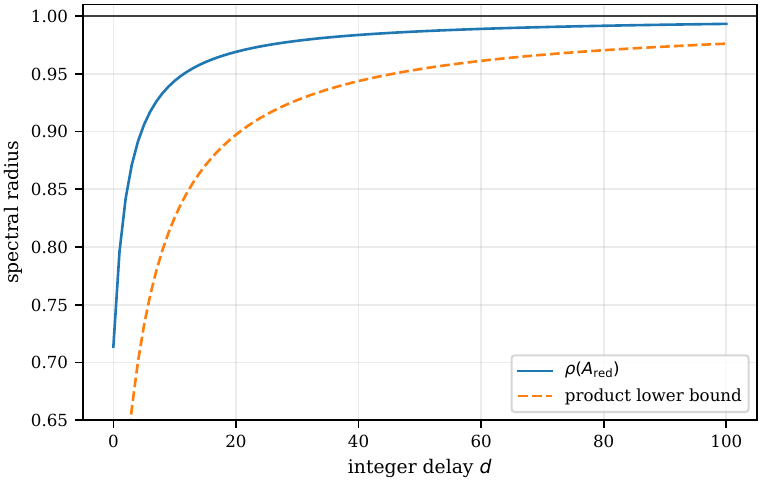}
\caption{Approach to the unit circle for three integrators at $q=64$.
The comparison curve is the explicit lower bound from the root product.}
\label{cOne:fig:rho}
\end{figure}

\section{Realization and proofs for the dual-rate predictor}\label{sec:dual-realization}
\subsection{The matrix for a specified delay}
For $i=p,f$ let $x_{i,k+1}=A_ix_{i,k}+B_iu_\ell$ and $v_{i,k}=C_ix_{i,k}$ denote the exact fast zero-order-hold models. At the controller update $y_p=v_{p,k-d}$, $y_f=v_{f,k}$ and $y_{fm}=v_{f,k-m}$. For a delay of $b\ge1$ samples, let $S_b$ be the downshift on $\mathbb R^b$, $E_b=e_1$ and $F_b=e_b^\top$. Then $\eta^+=S_b\eta+E_bv$ and the delayed output equals $F_b\eta$. This convention also covers arbitrary initial register contents. With the states ordered as $x_g=\col(x_p,\eta^p,x_f,\eta^m)$, define
\begin{equation}
 A_g=\begin{bmatrix}A_p&0&0&0\\E_dC_p&S_d&0&0\\0&0&A_f&0\\0&0&E_mC_f&S_m\end{bmatrix},
 \quad B_g=\col(B_p,0,B_f,0),\quad C_g=[\,0\ F_d\ C_f\ {-F_m}\,].
 \label{eq:Agmat}
\end{equation}
Thus $C_gx_g=y_p+y_f-y_{fm}$. A bar denotes evolution over a frame with constant input:
\begin{equation}
 \bar A_g=A_g^m,\qquad \bar B_g=\sum_{i=0}^{m-1} A_g^iB_g,\qquad
 x_{g,\ell+1}=\bar A_g x_{g,\ell}+\bar B_g u_\ell .
 \label{eq:liftfast}
\end{equation}
The slow block is $x_I^+=A_Ix_I+B_Ir_2$, $u=C_ux_I+D_ur_2$, $y_s=C_sx_I+D_sr_2$. Assume $1+D_s\ne0$. Then
\begin{equation}
 \alpha=(1+D_s)^{-1},\qquad r_2=\alpha(r+C_gx_g-C_sx_I).
 \label{eq:alpha}
\end{equation}
\begin{theorem}[Exact fixed-delay monodromy matrix]\label{thm:fixed}
At frame boundaries $X=\col(x_g,x_I)$ satisfies $X^+=\Phi_d X+\Gamma_dr$, where
\begin{equation}
 \Phi_d=\begin{bmatrix}\bar A_g+\bar B_gD_u\alpha C_g&\bar B_g(C_u-D_u\alpha C_s)\\
 B_I\alpha C_g&A_I-B_I\alpha C_s\end{bmatrix},\qquad
 \Gamma_d=\begin{bmatrix}\bar B_gD_u\alpha\\ B_I\alpha\end{bmatrix}.
 \label{eq:Phi}
\end{equation}
The fast periodic implementation is internally exponentially stable exactly when $\rho(\Phi_d)<1$.
\end{theorem}
Substitution of \eqref{eq:alpha} into the slow block and \eqref{eq:liftfast} gives \eqref{eq:Phi}. For the sampled-data framework see \citet{ChenFrancis1995}. The stability criterion is the standard monodromy test for periodic systems \citep[\S III, between (9) and (10)]{Khong2016}.
For comparison with the physical implementation, $y_{p,\ell m}=F_d\eta^p_{\ell m}$ and $u_\ell=[\,D_u\alpha C_g\quad C_u-D_u\alpha C_s\,]X_\ell+D_u\alpha r_\ell$.

\subsection{Which fast samples return to the controller?}
For the lift $\mathbf v_\ell=(v_{\ell m},\ldots,v_{\ell m+m-1})^\top$, let $W,V$ be the slow transforms of the lifted delayed and undelayed sequences. Use bilateral transforms or zero prehistory. For indices $0\le i,j<m$, set $(L_r)_{ij}=1$ if $i\ge r$ and $j=i-r$, and $(U_r)_{ij}=1$ if $i<r$ and $j=m+i-r$. All other entries vanish.
\begin{proposition}[Polyphase delay factorization]\label{prop:polyphase}
For $d=qm+r$, $0\le r<m$, and $w_k=v_{k-d}$, one has
\begin{equation}
 W(Z)=\mathcal D_{q,r}(Z)V(Z),\qquad
 \mathcal D_{q,r}(Z)=Z^{-q}(L_r+Z^{-1}U_r).
 \label{eq:Dqr}
\end{equation}
The matrix on the unit circle is unitary and $\|\mathcal D_{q,r}\|_\infty=1$.
\end{proposition}
This is the block filter of \citet[\S II, (1)--(2)]{LinPhoong2002} with block length $m$ and scalar filter $z^{-d}$. Its only nonzero polyphase component is $P_r(Z)=Z^{-q}$. The diagonalization in their (2) gives unitarity on the circle.
In particular, reading position zero gives precisely \eqref{eq:jnu}. Here and below the residue $r$ in $d=qm+r$ is distinct from the externally applied reference.
Remove the actual delay register and set $x_n=\col(x_p,x_f,\eta^m)$, $\mathcal X=\col(x_n,x_I)$. For the exposed fast part,
\begin{equation}
 A_n=\begin{bmatrix}A_p&0&0\\0&A_f&0\\0&E_mC_f&S_m\end{bmatrix},
 \quad B_n=\col(B_p,B_f,0),\quad C_n=[\,0\ C_f\ {-F_m}\,].
 \label{eq:nomfast}
\end{equation}
With $\bar A_n=A_n^m,\ \bar B_n=\sum_{i=0}^{m-1}A_n^iB_n$, the pair $(A_c,B_c)$ in \eqref{eq:Tj} is obtained from $(\Phi_d,\Gamma_d)$ in \eqref{eq:Phi} by substituting $(\bar A_n,\bar B_n,C_n)$ for $(\bar A_g,\bar B_g,C_g)$. The held control at zero reference obeys
\begin{equation}
 u_\ell=K_x\mathcal X_\ell+K_ww_\ell,\qquad
 K_x=[\,D_u\alpha C_n\quad C_u-D_u\alpha C_s\,],\qquad K_w=D_u\alpha.
 \label{eq:KxKw}
\end{equation}
Let $C_{p,j}^{(0)}$ place $C_pA_p^j$ in the physical plant columns of $\mathcal X$ and zeros elsewhere. With $\beta_j=C_p\sum_{i=0}^{j-1}A_p^iB_p$ (zero at $j=0$), the held-input evolution gives $C_j=C_{p,j}^{(0)}+\beta_jK_x$, $D_j=\beta_jK_w$. Closing the exposed loop through the phase selected by \eqref{eq:jnu} gives
\begin{equation}
 \Psi_d=\begin{bmatrix}A_c&B_cF_{\nu_r}\\
 E_{\nu_r}C_{j_r}&S_{\nu_r}+E_{\nu_r}D_{j_r}F_{\nu_r}\end{bmatrix}.
 \label{eq:Psi}
\end{equation}

\proofanchor{arg:3490}
\begin{proof}[Proof of Proposition~\ref{prop:spectral-identity} and Theorem~\ref{thm:phase}]
Order the $d$ fast plant-delay states by their sample age modulo $m$. Exactly one chain reaches the summing junction at a frame boundary. Its ages are $m,2m,\ldots,qm$ when $r=0$ and $r,r+m,\ldots,r+qm$ otherwise. The selected $\nu_r$ states and $\mathcal X$ evolve by \eqref{eq:Psi}. The other chains receive inputs from these states but do not drive them. In the permuted coordinates $\Phi_d$ is block triangular with diagonal blocks $\Psi_d$ and a direct sum of nilpotent shifts of total dimension $d-\nu_r$. This gives \eqref{eq:spectral-identity}. Apply Theorem~\ref{thm:common-delay} to \eqref{eq:Tj} with return $Z^{-\nu_r}T_{j_r}$ and use Theorem~\ref{thm:fixed} to recover exponential decay at every fast instant.
\end{proof}

\begin{proofpic}{Only one chain of register cells closes the loop}{Each circle is labelled by sample age in fast ticks. With $m=5$ and $d=14$, one frame adds five to the age. Only the chain $4,9,14$ reaches the controller, selecting phase $j_r=1$ three frames back. The remaining eleven cells contribute the factor $Z^{11}$ in \eqref{eq:spectral-identity}.}
\label{viz:a3387}\begin{tikzpicture}[x=1.136cm,y=1cm,font=\footnotesize,>=Stealth,
 cell/.style={circle,draw=slate,fill=white,inner sep=0pt,minimum size=5.1mm,text=ink},
 ret/.style={cell,draw=sea,fill=sea,text=white}]
\foreach \x/\lab in {0/{new cells},2.4/{one frame later},4.8/{two frames later}}
  \node[ink,above] at (\x,.36) {\lab};
\foreach \i/\j/\k in {1/6/11,2/7/12,3/8/13,5/10/15}{
 \pgfmathsetmacro{\h}{.69*(1-\i)}
 \node[cell] (n\i) at (0,\h) {$\i$};
 \node[cell] (n\j) at (2.4,\h) {$\j$};
 \draw[slate,->] (n\i)--(n\j);
 \ifnum\i<5
   \node[cell] (n\k) at (4.8,\h) {$\k$};
   \draw[slate,->] (n\j)--(n\k);
   \draw[slate,densely dashed,->] (n\k)--(6.6,\h);
 \else
   \draw[slate,densely dashed,->] (n\j)--(6.6,\h);
 \fi
 \node[slate,anchor=west] at (6.72,\h) {discarded};
}
\node[ret] (n4) at (0,-2.07) {$4$};
\node[ret] (n9) at (2.4,-2.07) {$9$};
\node[ret] (n14) at (4.8,-2.07) {$14$};
\node[draw=sea,thick,ink,minimum height=5.4mm,minimum width=2.4cm] (ctrl) at (8,-2.07) {controller};
\draw[sea,very thick,->] (n4)--(n9);
\draw[sea,very thick,->] (n9)--(n14);
\draw[sea,very thick,->] (n14)--(ctrl);
\foreach \i in {1,...,5}{
 \pgfmathsetmacro{\h}{.69*(1-\i)}
 \pgfmathtruncatemacro{\j}{5-\i}
 \node[anchor=east,ink] at (-1.1,\h) {phase $\j$};
 \draw[slate,->] (-1,\h)--(n\i);
}
\end{tikzpicture}
\end{proofpic}

\paragraph{A general fast subsystem.}
Theorems~\ref{thm:phase} and~\ref{thm:full-nonuniform} and Corollary~\ref{cor:gain} allow a shared fast state under their respective hypotheses. Replace \eqref{eq:nomfast} by arbitrary compatible finite-dimensional matrices $A_n,B_n,C_n$ and a second output row $C_z$. For $\ell m\le k<(\ell+1)m$ set $x_{n,k+1}=A_n x_{n,k}+B_n u_\ell$ and $z_k=C_z x_{n,k}$. Keep the slow block and the sampling order unchanged, with $1+D_s\ne0$, and solve
\[
 (1+D_s)r_{2,\ell}=r_\ell+w_\ell+C_n x_{n,\ell m}-C_s x_{I,\ell},\qquad w_\ell=z_{\ell m-d}.
\]
The two rows $C_n$ and $C_z$ may use the same states. In the phase formulas take $C_{p,j}^{(0)}=[\,C_z A_n^j\quad 0\,]$ and $\beta_j=C_z\sum_{i=0}^{j-1}A_n^i B_n$. The held-input formula for $C_j,D_j$ is unchanged. The delay register still returns exactly one phase to the controller. Permuting its states as in the preceding proof therefore gives \eqref{eq:spectral-identity} and the same retained characteristic equation. In Corollary~\ref{cor:gain} scale only $C_z$ by $\kappa_p$, keeping $C_n$ fixed.

\begin{corollary}[Plant-gain mismatch]\label{cor:gain}
Keep the fast model and slow block fixed, and multiply the physical delay-free plant output by $\kappa_p>0$. If $A_c$ is Schur and $\mu_1=\max_j\|T_j^{(1)}\|_\infty$, then $\kappa_p\mu_1<1$ suffices for stability for every $d\ge1$. If $\mu_1>0$, this means $0<\kappa_p<1/\mu_1$; if $\mu_1=0$, every positive gain qualifies.
For a shared fast state the gain multiplies $C_z$ alone.
\end{corollary}
This is Theorem~\ref{thm:phase} with $T_j=\kappa_p T_j^{(1)}$. Scaling $C_p$ multiplies $C_j,D_j$ by $\kappa_p$ and leaves $A_c$ unchanged. A fast-model gain error changes $C_n$ and may change $A_c$.

\subsection{Internal modes at long delay}
Put $p(\lambda)=\det(\lambda I-A_c)$, $n_c=\dim A_c$, and $n_j(\lambda)=D_jp(\lambda)+C_j\operatorname{adj}(\lambda I-A_c)B_c$. Use these polynomials without cancelling common factors.
\begin{proposition}[Characteristic equation of the retained realization]\label{prop:phase-characteristic}
For the phase $(j_r,\nu_r)$ of $d$,
\begin{equation}
 \det(\lambda I-\Psi_d)=\lambda^{\nu_r}p(\lambda)-n_{j_r}(\lambda).
 \label{eq:phase-characteristic}
\end{equation}
\end{proposition}
Equation~\eqref{eq:phase-characteristic} is the determinant identity of Appendix~\ref{app:common} applied to \eqref{eq:Psi} with $A=A_c$, $B=B_c$, $j=j_r$ and $\nu=\nu_r$.
\begin{theorem}[Nonuniform convergence in a nontrivial phase class]\label{thm:full-nonuniform}
Under the hypotheses of Theorem~\ref{thm:phase}, fix a phase with $n_j(\lambda)=\lambda^{s_j}\widetilde n_j(\lambda)$ and $\widetilde n_j(0)\ne0$. For $d=m\nu-j\ge1$ and $\nu>s_j$,
\begin{equation}
 \rho(\Phi_{m\nu-j})\ge |\widetilde n_j(0)|^{1/(n_c+\nu-s_j)},\qquad
 \lim_{\nu\to\infty}\rho(\Phi_{m\nu-j})=1 .
 \label{eq:full-nonuniform}
\end{equation}
The conclusion includes the shared-state realization above.
\end{theorem}
For $d=m\nu-j$, equation~\eqref{eq:jnu} selects $(j,\nu)$. The bound and limit are Lemma~\ref{lem:common-root} applied to \eqref{eq:phase-characteristic} with $\deg p=n_c$, using \eqref{eq:spectral-identity} and Theorem~\ref{thm:phase}. If $n_j$ vanishes identically, the retained characteristic polynomial is $\lambda^\nu p(\lambda)$.

\section{Phase gains, tracking and the matched scalar reduction}\label{sec:dual-implementation}
\subsection{Checking a strict gain inequality}
At a frame boundary the nominal model delay has length exactly one controller period. Keep $\theta_\ell=y_{f,(\ell-1)m}$, with update $\theta_{\ell+1}=C_fx_{f,\ell m}$. The only fast components needed for the exposed system are then
\begin{equation}
 \widehat A_n=\begin{bmatrix}A_p^m&0&0\\0&A_f^m&0\\0&C_f&0\end{bmatrix},\quad
 \widehat B_n=\col\left(\sum_{i=0}^{m-1}A_p^iB_p,\sum_{i=0}^{m-1}A_f^iB_f,0\right),\quad
 \widehat C_n=[\,0\ C_f\ {-1}\,].
 \label{eq:nominal-register-compression}
\end{equation}
Using these blocks in the construction of $A_c,B_c,C_j,D_j$ gives $\widehat A_c,\widehat B_c,\widehat C_j,\widehat D_j$. The other $m-1$ nominal-register coordinates never reach the summing junction or a phase output. They form a nilpotent complementary block under the same frame permutation, so $\det(\lambda I-A_c)=\lambda^{m-1}\det(\lambda I-\widehat A_c)$ and the transfer $T_j$ is preserved. The nominal fifty-phase exposed realization drops from 60 to 11 states.

\begin{proposition}[Strict storage test]\label{prop:storage}
Let $(A,B,C_j,D_j)$ be either exposed realization and suppose $0<\bar\mu<1$. If for each phase there is a symmetric $P_j\succ0$ with
\begin{equation}
 \mathcal L_j=
 \begin{bmatrix}
 A^\top P_j A-P_j+C_j^\top C_j&A^\top P_j B+C_j^\top D_j\\
 B^\top P_j A+D_j^\top C_j&B^\top P_j B+D_j^\top D_j-\bar\mu^2
 \end{bmatrix}\prec0,\label{eq:storage-test}
\end{equation}
then $A$ is Schur, $\max_j\|T_j\|_\infty<\bar\mu$, and the scheduled predictor is internally exponentially stable for every $d\ge1$.
\end{proposition}
The upper-left block implies that $A$ is Schur. Now apply the strict bounded-real lemma \citep[Theorem~1.2, (1.11)]{BallGroenewaldTerHorst2018} to $(A,B,C_j/\bar\mu,D_j/\bar\mu)$ with $H=P_j/\bar\mu^2$ and disk variable $Z^{-1}$. This gives the strict norm bound phase by phase. Theorem~\ref{thm:phase} then applies to the finite phase set. For the broader Kalman--Yakubovich--Popov framework see \citet{IwasakiHara2005}.
A fixed delay selects one phase, so each phase may use its own $P_j$. If numerical data incur a separate coefficient error, put $M_j=\bigl[\begin{smallmatrix}A&B\\C_j&D_j\end{smallmatrix}\bigr]$ and $W_j=\diag(P_j,1)$. Expansion of $(M_j+\Delta M_j)^\top W_j(M_j+\Delta M_j)$ gives
\begin{equation}
 \|\Delta\mathcal L_j\|_2\le \|W_j\|_2(2\|M_j\|_2\varepsilon_j+\varepsilon_j^2),
 \qquad \|\Delta M_j\|_2\le\varepsilon_j.
 \label{eq:storage-perturbation}
\end{equation}
If this upper bound is below $\lambda_{\min}(-\mathcal L_j)$, the strict inequality persists.

\subsection{Disturbance amplification, correction cycles and tracking}
\label{sec:dual-disturbance}
Assume the opened realization is Schur. With zero reference and zero initial states, let additive measurement error $e$ enter the cut path, $v=w+e$. With $j=j_r$ and $\nu=\nu_r$ this gives $v=S_{j,\nu}e$, $S_{j,\nu}=(1-Z^{-\nu}T_j)^{-1}$. If $\max_i\|T_i\|_\infty\le\bar\mu<1$, the Neumann series gives $\|S_{j,\nu}\|_\infty\le(1-\bar\mu)^{-1}$. Using $z_i=T_iv$ and $u=Uv$, $U=K_x(ZI-A_c)^{-1}B_c+K_w$, yields
\begin{align}
 \|v\|_{\ell_2}&\le\frac{\|e\|_{\ell_2}}{1-\bar\mu},&
 \|z_i\|_{\ell_2}&\le\frac{\bar\mu}{1-\bar\mu}\|e\|_{\ell_2},
 \label{eq:disturbance-bounds}\\
 \|u\|_{\ell_2}&\le\frac{\|U\|_\infty}{1-\bar\mu}\|e\|_{\ell_2}.&&
 \label{eq:control-disturbance-bound}
\end{align}
The sum of the omitted terms after $K$ corrections is bounded by a geometric series:
\begin{equation}
 \left\|S_{j,\nu}-\sum_{k=0}^{K-1}(Z^{-\nu}T_j)^k\right\|_\infty
 \le \frac{\bar\mu^K}{1-\bar\mu}.
 \label{eq:correction-tail}
\end{equation}
Each successive correction reaches the loop at least $\nu$ frames later. These slow-grid sequence estimates bound amplification while permitting settling time to grow.

For a constant nonzero reference $r_0$, let $f_0=(y_s/r_2)(1)$, $g_0=(u/r_2)(1)$, and let $p_0$ be the DC gain of the physical delay-free plant. Assume internal stability and finite DC gains. The fast prediction and its delayed copy agree at equilibrium, so \eqref{eq:r2} gives
\begin{equation}
 (1+f_0-p_0g_0)r_{2,\infty}=r_0,\quad
 \frac{y_{p,\infty}}{r_0}=\frac{p_0g_0}{1+f_0-p_0g_0},\quad
 \frac{u_\infty}{r_0}=\frac{g_0}{1+f_0-p_0g_0}.
 \label{eq:dc-balance}
\end{equation}
For the normalized benchmark $f_0=g_0=1$, $p_0=\kappa_p$, and hence
\begin{equation}
 \frac{y_{p,\infty}}{r_0}=\frac{\kappa_p}{2-\kappa_p},\qquad
 \frac{u_\infty}{r_0}=\frac1{2-\kappa_p}.
 \label{eq:dc-mismatch}
\end{equation}
At physical gains $0.8$ and $1.2$ the output settles at $2/3$ and $3/2$ of the command. Both settings meet the fifty-phase stability bound. Near $\kappa_p=1$ the first-order relative gain error is doubled. For known $p_0g_0\ne0$, the reference multiplier $(1+f_0-p_0g_0)/(p_0g_0)$ restores steady tracking while leaving the homogeneous matrix unchanged.

\subsection{Exact gain threshold in an ideal matched scalar reduction}
For the transfer identities take zero initial data. Suppose the slow and fast delay-free predictions coincide at frame boundaries, the plant equals their delay-free model followed by a delay of an integer number $D\ge0$ of slow samples, and all model copies have consistent initial conditions. If $F$ is the stable map $r_2\mapsto y_s=y_f$, then $y_{fm}=Z^{-1}Fr_2$, $y_p=Z^{-D}Fr_2$, and \eqref{eq:r2} gives
\begin{equation}
 \Delta_D=1+FZ^{-1}-FZ^{-D}=(1+FZ^{-1})(1-HZ^{-D}),\qquad
 H=\frac{F}{1+FZ^{-1}} .
 \label{eq:Delta}
\end{equation}
\begin{proposition}[Stable invertibility of the reduced loop]\label{prop:reduced}
For scalar proper $F\in\mathcal{RH}_\infty$, assume $(1+FZ^{-1})^{-1}\in\mathcal{RH}_\infty$ and $\|H\|_\infty<1$. Then $\Delta_D^{-1}\in\mathcal{RH}_\infty$ for every nonnegative integer $D$.
\end{proposition}
Use the small-gain step of Appendix~\ref{app:common} with $T_j=H$ and $\nu=D$ \citep[\S 5, Fig.~5 and the small-gain condition]{Mao2022}. In \eqref{eq:Delta} the other inverse factor is stable by assumption.
This concerns the zero-state transfer. When $F(1)=1$, then $H(1)=1/2$, so halving applies exactly at DC. The digital integrator belongs to a family of integration rules \citep{AlAlaoui1993}. We fix $\gamma=3/4$ as in the historical design. The complete one-sample gain region and the origin of this setting for the scalar loop are given in \citet[Theorem~1]{TomovC2_2026}. The inner map and reduced return are
\begin{align}
 F_a(Z)&=\frac{(a/4)(3Z+1)}{(1+3a/4)Z+a/4-1},\qquad a>0, \label{eq:Fa}\\
 H_a(Z)&=\frac{(a/4)Z(3Z+1)}{(1+3a/4)Z^2+(a-1)Z+a/4}. \label{eq:Ha}
\end{align}
The pole of $F_a$ belongs to the open disk. For the denominator of $H_a$, with coefficients $A,B,C$, the Jury quantities $A+B+C$, $A-B+C$ and $A-C$ are $2a$, $2$, $1+a/2$. All are positive, so the nominal inverse is stable \citep{Jury1982}.

\begin{proposition}[Exact scalar gain bound]
\label{prop:astar}
Let $a_\star$ be the unique root in $(3,4)$ of
\begin{equation}
 49a^4+32a^3-544a^2-512a+256=0.
 \label{eq:quartic}
\end{equation}
Then
\begin{equation}
 a_\star\approx3.39293965501671,
 \qquad
 \norminf{H_a}<1
 \iff 0<a<a_\star.
 \label{eq:astar}
\end{equation}
\end{proposition}

\begin{proof}
With $Z=e^{\jj\omega}$ and $x=\cos\omega$, one obtains
\begin{equation}
 |\operatorname{den}H_a|^2-|\operatorname{num}H_a|^2
 =\frac{1}{8}P_a(x),
\end{equation}
where
\begin{equation}
 P_a(x)=(6a^2+8a)x^2+(13a^2-16)x+(5a^2-8a+16).
\end{equation}
Its leading coefficient is positive.  The vertex first enters $[-1,1]$ through $x=1$ at
\begin{equation}
 a_0=\frac{4(\sqrt{29}-2)}{25}.
\end{equation}
For $0<a\leq a_0$, the minimum is $P_a(1)=24a^2>0$.  For $a_0<a<4$, the vertex lies in $(-1,1)$ and the sign of the minimum is the sign of
\begin{align}
 &4(6a^2+8a)(5a^2-8a+16)-(13a^2-16)^2\notag\\
 &\hspace{18mm}=-(49a^4+32a^3-544a^2-512a+256).
 \label{eq:quartic-discriminant}
\end{align}
The quartic has two sign changes, so Descartes' rule allows at most two positive roots. Opposite endpoint signs isolate one in each of $(0.3639,0.3640)$ and $(3.3929,3.3930)$. Only the second, $a_\star\in(3,4)$, lies above $a_0$. Finally, $P_a(-1)=2(16-a^2)\leq0$ for $a\geq4$.  These cases prove \eqref{eq:astar}.
\end{proof}

For $a=10,D=2$ the cleared scalar polynomial is $8.5Z^3+9Z^2-5Z-2.5$, with a real root near $-1.3344652$. For $D\ge2$ the product of the roots of the degree-$(D+1)$ cleared polynomial yields the lower bound $(a/(4+3a))^{1/(D+1)}$ on its largest root modulus, as in Lemma~\ref{lem:common-root}. The exact scalar threshold pertains to this matched transfer reduction. The full two-rate predictor is checked by Theorem~\ref{thm:phase}.

\section{Critical gain and first unstable delay for the benchmark}
\label{sec:dual-benchmark}\label{app:interval-zoh}
The historical process and model have delay-free parts $P_0(s)=(s+1)^{-4}$ and $\widehat P_0(s)=(1.5s+1)^{-2}$. Discretize both exactly with zero-order hold and keep their transport delays as separate registers. At slow period $H=5$~s let $M_s(Z)$ equal $Z$ times the slow sampled nominal transfer (a one-step-ahead prediction). With $\xi=e^{-10/3}$ its exact coefficients give
\begin{equation}
 M_s(Z)=\frac{[1-(13/3)\xi]Z^2+\xi(\xi+7/3)Z}{Z^2-2\xi Z+\xi^2}.
 \label{eq:Ms}
\end{equation}
Its zeros are zero and approximately $-0.0999653$, so its inverse is stable and proper. The implemented inner block uses separate stable realizations of $u=(F_a/M_s)r_2$ and $y_s=F_a r_2$. This specifies the controller used in the checks, including its internal modes.

\begin{figure}[htbp]
\centering
\includegraphics[width=.61\linewidth]{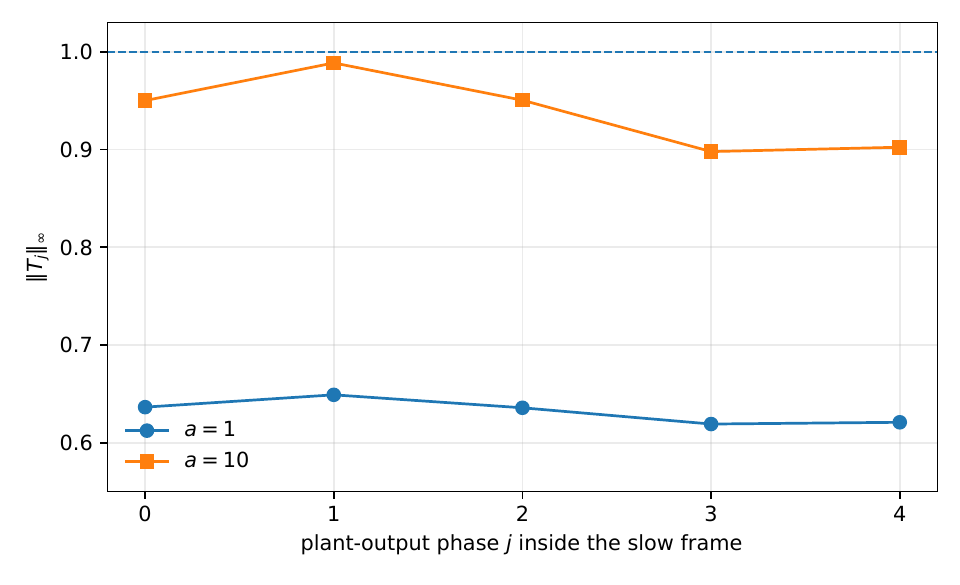}
\caption{Estimated return norm $\lVert T_j\rVert_\infty$ at each of the five measurement phases on the coarsened grid, for controller gains $a=1$ and $a=10$.}\label{fig:dual-experiments}
\end{figure}

\begin{center}
\begin{tabular}{@{}lrrrr@{}}
\toprule
Setting & $h$ (s) & $m$ & $a$ & proved upper bound on $\mu$\\
\midrule
Historical fast grid & $0.1$ & 50 & 1 & $13/20$\\
Coarsened fast grid & $1$ & 5 & 10 & $199/200$\\
\bottomrule
\end{tabular}
\end{center}
In the first row $\rho(A_c)\approx0.6264017$ and the frequency search gives $\mu\approx0.6490059$, with the largest norm at $j=10$. The strict bound $\mu<13/20$ gives the sufficient range $0<\kappa_p\le20/13$ for the physical gain ratio at the nominal model setting by Corollary~\ref{cor:gain}, and amplification bounds $20/7$ for $v$ and $13/7$ for each output phase in \eqref{eq:disturbance-bounds}. The second row keeps $H=5$~s and the continuous process but changes the fast grid. Figure~\ref{fig:dual-experiments} compares the return gains on this grid, and Figure~\ref{fig:long-delay-response} shows the corresponding step responses at $a=1$.

\subsection*{Bounding the exact zero-order-hold coefficients}
For each phase a floating-point Riccati calculation generates a candidate $P_j$. Treating stored binary64 entries as exact rationals, an $LDL^\top$ factorization checks positive pivots for both $P_j$ and $-\mathcal L_j$. To cover the exact continuous model, substitute rational intervals for its ZOH coefficients and repeat the factorization.
In companion coordinates,
\begin{equation}
 A_p^{\mathrm{ct}}=
 \begin{bmatrix}-4&-6&-4&-1\\1&0&0&0\\0&1&0&0\\0&0&1&0\end{bmatrix},\qquad
 A_f^{\mathrm{ct}}=\begin{bmatrix}-4/3&-4/9\\1&0\end{bmatrix}.
\end{equation}
Both inputs are first coordinate vectors. The output rows are $[0,0,0,1]$ and $[0,4/9]$. For $A=-cI+N$ and $N^n=0$, with $(c,n)=(1,4)$ or $(2/3,2)$, the exact held-input pair is
\begin{equation}
 A_t=e^{-ct}\sum_{k=0}^{n-1}\frac{t^kN^k}{k!},\qquad B_t=A^{-1}(A_t-I)B .
 \label{eq:interval-zoh-formula}
\end{equation}
Use $t=H$ for a complete frame and $t=jH/m$ for a phase. At rational $t$ only the scalar exponentials require enclosures. For $0\le x\le5$, the Taylor polynomial of degree 100 for $e^{-x}$ has absolute error at most $x^{101}/101!$. All subsequent interval operations round outwards to multiples of $2^{-180}$; divisions require a denominator interval excluding zero. In all 55 checks every lower pivot endpoint remains positive for the exact input data. The two bounds in the table therefore apply to the exact ZOH dynamics with the stated controller and schedule.

\subsection{When does the phase gain reach one?}

I keep the controller period of five seconds and take one second for the fast step. Suppose I increase $a$ until one of the five return norms in Figure~\ref{fig:dual-experiments} reaches one. Which phase will it be? A frequency search gives $12.0351$ to four decimal places. At this rounded gain the largest return norm already exceeds one.

\begin{theorem}[The critical gain on the five-phase grid]\label{thm:five-phase-gain}
For the plant, model and controller of this appendix with $H=5$~s and $h=1$~s, put $\mu_5(a)=\max_{0\le j<5}\norminf{T_j(\cdot\,;a)}$. There is a unique $a_5>0$ for which $\mu_5(a_5)=1$, and
\[
  12.03507380341758747005<a_5<12.03507380341758747006.
\]
We have $\mu_5(a)<1$ for $0<a<a_5$ and $\mu_5(a)>1$ for $a>a_5$. Every pair $(j,\omega)$ attaining the maximum at $a_5$ satisfies
\[
 j=1,\qquad 0.4092187822<\cos\omega<0.4092187823.
\]
More generally, for every fixed $j\in\{0,\ldots,4\}$ and every real $\omega$,
\[
 0<a<b,\quad |T_j(e^{\jj\omega};a)|\ge1
 \quad\Longrightarrow\quad |T_j(e^{\jj\omega};b)|>1 .
\]
The pair need not maximize the return at either gain.
\end{theorem}

\begin{proof}
Write $x=Z^{-1}$ and $E(t)=(6+6t+3t^2+t^3)e^{-t}$. The unit step response of the plant is $1-E(t)/6$. Subtract a copy delayed by five seconds. Six times the successive samples of the response to this single hold are
\[
 b_{j,0}=6-E(j),\qquad b_{j,k}=E(j+5k-5)-E(j+5k)\quad(k\ge1).
\]
Put $\eta=e^{-5}$ and let $N_j$ consist of the terms through degree four in
$(1-\eta x)^4\sum_{k=0}^4 b_{j,k}x^k$. For $k\ge1$, $b_{j,k}/\eta^k$ is cubic in $k$. Its fourth difference vanishes, so the infinite series gives the same numerator. Thus the phase transfer of the plant is $N_j/[6(1-\eta x)^4]$.

With the physical return open, $y_f=xM_su=xy_s$ and $y_{fm}=x^2y_s$ for zero initial data. Substituting in \eqref{eq:r2} and using \eqref{eq:Fa} and \eqref{eq:Ms} gives
\begin{equation}\label{eq:five-return}
 \begin{aligned}
 T_j(Z;a)&=\frac{aW_j(x)}{G(x)[L(x)+aV(x)]},\\
 G(x)&=6(1-\eta x)^4[3-13\xi+\xi(3\xi+7)x],\\
 W_j(x)&=3N_j(x)(3+x)(1-\xi x)^2,\\
 L(x)&=4(1-x),\qquad V(x)=6-x+2x^2+x^3 .
 \end{aligned}
\end{equation}
Neither denominator factor vanishes for $|x|\le1$. In $L+aV$ the constant term exceeds the sum of the absolute values of the other coefficients by $2a$.

This also proves stability of the opened realization for every $a>0$. In a mode with $|Z|\ge1$ each stable block has a unique response to its input. With zero reference and the physical measurement path open, \eqref{eq:r2} gives
\[
 0=[1+(1-x+x^2)F_a]r_2
   =\frac{L(x)+aV(x)}{4+3a+(a-4)x}\,r_2 .
\]
Thus $r_2=0$ and all the states vanish. The same argument applies to any internally stable physical plant driven by the opened command.

The maximizing frequency may move with $a$. Can a fixed frequency, once it fails the strict test, pass again at a higher gain? For $|x|=1$ and $c=\operatorname{Re}x$, $|T_j|<1$ is equivalent to positivity of
\[
 Q_j(a,c)=|G(L+aV)|^2-a^2|W_j|^2=A+Ba+Ca^2 .
\]
Here $A=|GL|^2\ge0$. Direct multiplication and the polynomial check below give, respectively,
\[
 B+4A=16|G|^2(1-c)(11-3c-2c^2)\ge0,\qquad C+4B>0 .
\]
Suppose $Q_j(a,c)\le0$ at $a>0$. If $C\ge0$ and $4a\le1$, then $A+aB\ge(1-4a)A\ge0$, with $B>0$ when $C=0$. If $C\ge0$ and $4a>1$, then $4(aC+B)\ge C+4B>0$. Both cases are impossible. Hence $C<0$ and $aC+B\le0$. For every $b>a$,
\begin{equation}\label{eq:five-onward}
 Q_j(b,c)-Q_j(a,c)=(b-a)[bC+(aC+B)]<0 .
\end{equation}
The denominator in \eqref{eq:five-return} is nonzero on the unit circle at positive gain. Thus \eqref{eq:five-onward} proves the assertion for any fixed phase and frequency.

Denote the two bounds on $a_5$ by $a_-,a_+$ and the open interval for the cosine by $I$. The finite checks used here are
\[
\begin{array}{ll}
 C+4B>0 & (0\le j<5,\ -1\le c\le1),\\
 Q_j(12.03515,c)>0 & (j\ne1,\ -1\le c\le1),\\
 Q_1(a_-,c)>0 & (-1\le c\le1),\\
 Q_1(a_+,c)>0 & (c\in[-1,1]\setminus I),\\
 Q_1(a_+,0.40921878227349513243)<0.&
\end{array}
\]

To verify the signs, expand the squared moduli using $x^k+x^{-k}=2\cos(k\omega)$. The degree in $c$ is at most eight. For a polynomial $q$ in the first four tests form
\[
 (s+t)^8q\bigl((s-t)/(s+t)\bigr),\qquad s,t\ge0,\quad s+t>0 .
\]
Positive coefficients suffice. Otherwise substitute $(s,t)=(2u+v,v)$ and $(v,2u+v)$, covering the two halves, and repeat. In the fourth test one can also stop if both linear inequalities defining $I$, multiplied by $s+t$, have positive coefficients on the piece. Enclose $e^{-1/3}$ between its Taylor sums of orders 49 and 50, take its powers for the exponentials, clear rational gain denominators and round outwards to multiples of $10^{-48}$. Depth limits of $18,18,48,45$, respectively, suffice. The last test is a single rational substitution with the same enclosures.

By \eqref{eq:five-onward} the other four phases remain strictly below one up to $a_+$. The minimum of $Q_1(a,c)$ over $[-1,1]$ is continuous in $a$ and changes sign between $a_-$ and $a_+$. At a zero of this minimum a frequency attains equality. By \eqref{eq:five-onward} it gives strict excess at every larger gain, and an earlier contact at any frequency would already have made the minimum negative. This proves uniqueness and both strict comparisons. Each contact gives $Q_1(a_+,c)<0$, so $c\in I$.
\end{proof}

\subsection{Which delay first makes the predictor unstable?}

Take $a=13$. Delays of $4,9,\ldots,44,49$ seconds all select phase $1$. The modulus of the return is the same for all ten delays. Each additional five seconds multiplies the return by $e^{-\jj\omega}$ on the unit circle. How many times can I add these five seconds before the system loses stability? I must also check the intervening delays, which select the other four phases.

\begin{theorem}[The first unstable delay at gain thirteen]\label{thm:first-delay-five}
For the same five-phase grid at $a=13$, the full one-frame matrix of \eqref{eq:Phi} satisfies
\[
 \rho(\Phi_d)<1\quad(1\le d\le48),\qquad
 1.000121987149<\rho(\Phi_{49})<1.000121987150 .
\]
Thus the first destabilizing positive integer delay is $49$ fast samples. It selects phase $1$ ten controller periods back.
\end{theorem}

\begin{proof}
The opened matrix is Schur by the argument following \eqref{eq:five-return}. Together with Theorems~\ref{thm:phase} and~\ref{thm:five-phase-gain} this gives stability at every positive integer delay when $0<a<a_5$.

Now set $a=13$, $k=\lceil d/5\rceil$, $j=5k-d$ and $D_d=G(L+13V)-13x^kW_j$. For $|Z|\ge1$, divide by $\det(ZI-A_c)$ in \eqref{eq:phase-characteristic} and apply \eqref{eq:spectral-identity} to obtain
\begin{equation}\label{eq:five-exterior}
 Z\in\spec(\Phi_d)\ \Longleftrightarrow\ 1=x^kT_j(Z;13)\
 \Longleftrightarrow\ D_d(x)=0 .
\end{equation}
The reduction therefore retains every marginal or unstable internal mode.

To test a radius $R\ge1$ take the coefficients of $D_d(x/R)$ in ascending order. A zero $x$ in the closed disk gives $Z=R/x$, hence $|Z|\ge R$. In the Schur test for a list $c_0,\ldots,c_n$ let $\alpha=c_0$, $\beta=c_n$. While $\alpha>|\beta|$ replace the list by
\[
  \alpha c_i-\beta c_{n-i},\qquad 0\le i<n,
\]
up to a common positive divisor. Drop any trailing zeros. For these real coefficients, Cohn's first rule preserves the counts of zeros inside and on the unit circle. If $|\beta|>\alpha>0$, the second rule gives at least one interior zero \citep[Theorem~11.5.3, Rules~1--2]{RahmanSchmeisser2002}.

With the preceding exponential enclosures the strict comparisons give
\begin{center}
\begin{tabular}{@{}llrl@{}}
\toprule
Delay $d$ & Radius $R$ & Reductions & Final test\\
\midrule
$1,\ldots,48$ & $1$ & $k+7$ each & positive constant\\
$49$ & $1.000121987149$ & $15$ & $\beta>\alpha>0$ at degree two\\
$49$ & $1.000121987150$ & $17$ & positive constant\\
\bottomrule
\end{tabular}
\end{center}
For the interval calculation put $S=10^{48}$. At each step divide by $\max(1,\lfloor S\underline\alpha^2\rfloor)/S$, where $\underline\alpha$ is the lower endpoint, and round the result outwards to multiples of $1/S$. The first row excludes all eigenvalues of modulus at least one. The second gives an eigenvalue strictly outside the smaller circle and the third puts every eigenvalue strictly inside the larger one.
\end{proof}

At $a=13$ I can thus change the delay from $44$ to $49$ seconds and lose stability without changing the return norm. Both results concern the one-second grid. The historical grid has fifty phases and requires its own test.

\begin{proofpic}{How close did phase one come to instability before the first crossing?}{At $a=13$ and $j=1$, each of the eight values used to plot the spectral radius of \eqref{eq:Phi} has error below $5\cdot10^{-8}$. At $d=19$ the radius is about $0.000255$ below one. Of all phase-one delays through the first crossing, $49$, $19$ and $44$ come closest to the unit circle, in that order.}
\label{viz:a3714}\begin{tikzpicture}[x=1cm,y=1cm,font=\footnotesize,>=Stealth]
\begin{scope}[x=.202cm,y=66cm]
 \node[ink,anchor=west] at (10.4,.007) {$\rho(\Phi_d)$};
 \foreach \y/\lab in {0/1,-.01/0.99,-.02/0.98,-.03/0.97,-.04/0.96}{
  \draw[slate!35] (11,\y)--(51,\y);
  \node[ink,anchor=east] at (11,\y) {$\lab$};
 }
 \draw[slate,dashed] (11,0)--(51,0);
 \foreach \d/\y in {14/-.0354147,19/-.0002547,24/-.0049236,29/-.0184687,34/-.0298222,39/-.0103409,44/-.0010583,49/.0001220}{
  \draw[slate!56] (\d,-.04)--(\d,\y);
  \node[ink,below] at (\d,-.04) {$\d$};
  \ifnum\d<49 \fill[sea] (\d,\y) circle[radius=2pt];\fi
 }
 \fill[rust] (49,.000122) ++(0,.00188)--++(-.61,-.0031)--++(1.22,0)--cycle;
 \node[ink,below] at (52,-.04) {$d$};
\end{scope}
\begin{scope}[shift={(12.35,0)},x=1.14cm,y=1.8cm]
 \node[ink,anchor=west] at (-.76,.324) {$10^3\bigl(\rho(\Phi_d)-1\bigr)$};
 \draw[slate,dashed] (-.6,0)--(2.58,0);
 \node[slate,left] at (-.6,0) {$0$};
 \foreach \i/\d/\y/\v in {0/19/-.2547/{-0.255},1/44/-1.0583/{-1.058},2/49/.122/{+0.122}}{
   \draw[slate!70,thick] (\i,0)--(\i,\y);
   \node[ink,below] at (\i,-1.466) {$\d$};
   \ifnum\d<49
    \fill[sea] (\i,\y) circle[radius=2pt];
    \node[sea,below] at (\i,\y-.018) {$\v$};
   \else
    \fill[rust] (\i,\y) ++(0,.069)--++(-.115,-.114)--++(.23,0)--cycle;
    \node[rust,above] at (\i+.08,.156) {$\v$};
   \fi
 }
 \draw[slate!50] (-.6,-1.466)--(2.58,-1.466);
 \node[ink,below] at (2.78,-1.466) {$d$};
\end{scope}
\end{tikzpicture}
\end{proofpic}

\subsection{What if the time constants change?}
In Appendix~H.2 of the \href{https://arxiv.org/abs/2612.06619v1}{first version} I varied the common time constant $T_p$ in $(1+T_ps)^{-4}$ from $0.08$ to $5$~s and found no phase gain as large as $0.69$. Proposition~3.4 of that version already gives the explanation. How close can I come to the bound if I keep the order and the instant of observation fixed?

\begin{corollary}[A sharp bound at every fixed phase]\label{cor:uniform-return}
Keep the model and controller of Proposition~\ref{prop:historical-cascade} with $H=5$~s and $a=1$. Let $B(x)=\sum_{k\ge0}b_k x^k$ with $x=Z^{-1}$, $b_k\ge0$ and $\sum_k b_k\le K$, where $K>0$. Then
\[
 \|B U_0\|_\infty\le K/K_* .
\]
The bound is attained by $B(x)=K$ in this sequence class. In particular, for any internally stable strictly proper rational plant with nonnegative impulse response and static gain $K>0$,
\[
 \|P_\theta U_0\|_\infty\le K/K_*,\qquad 0\le\theta\le1 .
\]
At $\theta=1$ the observation is taken at the end of the hold. For each fixed phase and each fixed order $n\ge1$, the cascades \eqref{eq:cascade-plant} satisfy
\[
 \sup_{T_1,\ldots,T_n>0}\|P_\theta U_0\|_\infty
 =\sup_{T_1=\cdots=T_n>0}\|P_\theta U_0\|_\infty=K/K_* .
\]
No finite positive choice of the time constants attains the supremum. In particular every unit-gain cascade satisfies $\|P_\theta U_0\|_\infty<0.68742067<0.69$.
\end{corollary}
\begin{proof}
We use only the command norm calculation in Proposition~\ref{prop:historical-cascade}. The series for $B$ converges absolutely and uniformly on the unit circle, with $|B(x)|\le\sum_k b_k\le K$. Multiply by $\|U_0\|_\infty=1/K_*$ from the quartic in Appendix~\ref{app:class-synthesis}.3. Taking $b_0=K$ and all subsequent coefficients zero gives equality.

The coefficients in \eqref{eq:class-bins} are nonnegative and sum to $K$. Thus $\|P_\theta\|_\infty=P_\theta(1)=K$ by the triangle inequality, in agreement with \citet[Theorem~6, $p=2$]{RantzerCDC2011}. For a cascade, two consecutive coefficients are positive, so $|P_\theta(x)|<K$ on the unit circle except at $x=1$. There $U_0(1)=1/2<1/K_*$, since $K_*<2$. Compactness gives strict inequality for each cascade.

To approach the bound let $(m,h)=(0,\theta H)$ if $\theta>0$ and $(m,h)=(1,H)$ otherwise. In either case $b_{m,\theta}$ is the mass of $g$ on $[0,h]$. With $x=Z^{-1}$,
\begin{equation}\label{eq:bin-moment}
 \|P_\theta-Kx^m\|_\infty\le 2(K-b_{m,\theta})
 \le\frac{2}{h}\int_0^\infty t g(t)\,dt
 =\frac{2K}{h}\sum_{i=1}^n T_i .
\end{equation}
The last equality follows by differentiating the plant transfer at zero. Let all $T_i$ decrease to zero together. The limit $Kx^m$ has constant modulus $K$, which proves both equalities.
\end{proof}

The error estimate holds uniformly in frequency at the chosen phase. As the observation approaches the start of the hold from the right, $h$ tends to zero. At the start itself the whole first interval belongs to the preceding command.

\subsection{Numerical checks and scope of the formal proofs}
\label{app:formalization}

In the Lean namespace \code{Phase.Concrete}, Theorem~\ref{thm:five-phase-gain} is checked by \code{Sweep.certifiedSweep} on the whole circle. For Theorem~\ref{thm:first-delay-five}, the proof of \code{Hold.Exterior.firstUnstableDelay} starts from the two continuous models and keeps separate registers for the filters and sampled signals. Its modal equations give the same test \eqref{eq:five-exterior} as the full matrix \eqref{eq:Phi}. The two realizations need only agree on the eigenvalues with $|Z|\ge1$. \code{FiveFrame.first49} uses a discrete realization of dimension $15+d$. The proof of \code{Realizes.exterior} starts from the separate component responses of the full frame and shows that its eigenvalues with $|Z|\ge1$ satisfy exactly \eqref{eq:five-exterior}. The declaration \code{realized13} constructs these responses from the held models and the separate command filters. The result \code{Benchmark.theoremH_2} gives both strict bounds for the radius of the full matrix at $d=49$ and proves stability for the preceding 48 positive delays.

For Corollary~\ref{cor:uniform-return}, the standalone namespace \code{Phase.Concrete.Uniform} uses the real offset $5\theta$ in seconds. The declarations \code{fourthSmall}, \code{fourthSharp} and \code{fourthStrict} verify the uniform frequency limit at fixed phase, the supremum and the criterion for a common bound below one for the equal fourth-order lags. In the subnamespace \code{Lag}, \code{physical} constructs the step response for every finite list of positive time constants and proves its uniqueness. The declarations \code{firstMoment}, \code{rate} and \code{sharpAtPhase} give the first moment, the concentration estimate and strict nonattainment for each such cascade, with the same supremum for every fixed positive order. For a general nonnegative impulse response the proof starts at the nonnegative bin masses.
The estimate for arbitrary nonnegative summable coefficients uses \code{Uniform.envelope} and \code{Uniform.Mass.limit}.

A separate numerical variation of the fast-model gain gave a stability boundary of the exposed subsystem near $\kappa_f=2.95636$.

An independently implemented fast schedule reproduced the output and control of the lifted model to within $10^{-14}$ at $(m,d)=(5,17)$ and $(50,40)$. With arbitrary sampled initial states in every register and model, the maximum all-state discrepancy across the additional checks $(5,17),(50,40),(7,19)$ was $1.2\,10^{-14}$. Independent checks of \eqref{eq:spectral-identity} at six delays gave characteristic-coefficient discrepancies below $3.6\,10^{-15}$. Two characteristic identities were also checked exactly on a rational example at 15 delays. Simulated equilibria for the three physical gains $0.8,1,1.2$ agree with \eqref{eq:dc-mismatch} at $d=4$ and $49$ in the coarsened model.

The formal development retains independent proofs of several facts used by citation here, including the return bound, the phase permutation, the strict storage implication and the scalar inverse. A formal proof of an earlier result does not imply a claim of priority.

The baseline project uses Lean~4.19.0. For the common return it checks the algebraic closure at zero delay, the unreduced characteristic polynomial and the spectral-radius bound. For the integrator chain it constructs the held plant, the backward-Euler output row and the observer-error dynamics. It derives the characteristic polynomial of the chronological frame with its delay register and proves the real-delay result for a bounded, pointwise-defined initial output history. The hypotheses on the local sensor and model state are those of \cref{thm:two-rate-chain,cor:analog-delay}.

The exact gain proof in Lean uses the full physical matrices, including their literal transport registers. The formal results include the weak frequency comparison, the finite contact set for each phase, the power condition at a contact and the endpoint $q=1/6$ on both sampling schedules. For each fixed grid Lean also constructs a nonzero rational polynomial in the gain whose real roots contain all possible boundaries of the weak frequency comparison. It proves that the comparison has the same outcome throughout each open interval between candidates and is strict there whenever it holds. For the delayed-only problem the project checks the obstruction for a fixed scalar-feedback realization, interpolation of the actual measurements, synthesis of the held commands, the degree drop, the clearing of the transport channel and the deadline. The orbit algorithm of \citet{KannanLipton1986} gives one way to check the third condition of Theorem~\ref{thm:gain-exact}. The Lean supplement independently decides the contact equation for a nonzero algebraic gain specified by an integer polynomial and a rational isolating interval. It constructs a common number field and checks the power condition without a bound on the delay.

The supplementary proofs also cover the square-summable disturbance estimates and correction tail in \eqref{eq:disturbance-bounds}--\eqref{eq:correction-tail}, the steady-state balances in \eqref{eq:dc-balance}--\eqref{eq:dc-mismatch}, and the large-order expansion in Appendix~\ref{cOne:app:chain}. For the benchmark the project checks the strict storage inequalities for the 50 original phases and the five coarsened phases. It records the rational witnesses and proves their complex matrix inequalities. In the published state scaling, the comparison with the exact held model covers all 264 entries of the two state and input matrices and all 660 entries of the phase output and feedthrough rows. Each entry differs from its stored value by at most $2^{-47}$. The perturbation bound preserves both strict storage inequalities in the table. The exterior test alone cannot give the seven radii below one in Figure~\ref{viz:a3714}. In \code{PicHLink} the equivalence with the full matrix extends to $|Z|\ge1/2$. Two Schur tests per point in \code{PicHNumeric} enclose all eight radii. The ranking in \code{PicHOrder} includes the unplotted delays $4$ and $9$.

For rational plants in Appendix~\ref{app:class-synthesis}, Lean starts with a finite-dimensional Hurwitz realization with no direct feedthrough. It constructs the held dynamics and integrals defining every phase, retains the four registers of the first-order nominal design and closes the physical return through the selected delay register. It proves the exact supremum $1/2$ and exponential convergence to a constant reference, including the continuous output over the transport window. For a finite vector of positive time constants it also derives the cascade transfer function, positivity and static gain from the physical state equations. For the original controller, Lean extracts the same seven upstream states from the archived eleven-state benchmark and computes the command transfer from their physical input and output ports. Coupling those states to a cascade of arbitrary order gives the full-state gain interval, including $K_*$, as well as an unstable first-order example above it. A proved enclosure of $e^{-10/3}$ gives the stated numerical bounds on $K_*$. The obstruction starts with a marginal or unstable eigenvalue of the continuous plant and ends with failure of the delayed state matrix.

\section{Constructing a predictor for an entire plant class}\label{app:class-synthesis}
\subsection{The held output and the opened command path}
Write $x=Z^{-1}$. With the left value at a switching time the exact phase bins for $0\le\theta\le1$ are
\begin{align}
 P_\theta(x)&=\sum_{k\ge0}b_{k,\theta}x^k,\qquad
 b_{0,\theta}=\mu([0,\theta H)),\notag\\
 b_{k,\theta}&=\mu([(k-1+\theta)H,(k+\theta)H))\quad(k\ge1).
 \label{eq:class-bins}
\end{align}
Indeed a unit impulse at $s$ selects the command in effect immediately before the observation time minus $s$. These intervals partition $[0,\infty)$ even for atoms, so $P_\theta(1)=K$ and $P_1(x)=x^{-1}P_0(x)$ on the circle. For densities this agrees with integrating over the usual hold intervals. For a cascade the convolution of the densities $e^{-s/T_i}/T_i$, scaled by $K$, is strictly positive for $s>0$.

\begin{proofpic}{Which hold contains an impulse at a switching time?}{An atom at $s/H=1+\theta$ samples the left limit at $(\ell-1)H$. The command there is $u_{\ell-2}$. Moving the atom just to the left on the lag axis selects $u_{\ell-1}$ instead. The endpoint convention in \eqref{eq:class-bins} assigns the entire atom to one bin.}
\label{viz:i3782}\begin{tikzpicture}[x=1cm,y=1cm,font=\footnotesize,>=Stealth]
 \node[anchor=west,ink] at (0,2.44) {Observation at $(\ell+\theta)H$, here $\theta=1/2$};
 \foreach \l/\r/\t/\col/\y in {0/1.94/0/ink/1.53,1.94/5.82/1/sea/1.79,5.82/9.70/2/ink/1.53,9.70/13.58/3/sea/1.79}{
   \fill[\col!8] (\l,.52) rectangle (\r,\y);
 }
 \foreach \l/\r/\t/\col/\y in {0/1.94/0/ink/1.53,1.94/5.82/1/sea/1.79,5.82/9.70/2/ink/1.53,9.70/13.58/3/sea/1.79}{
   \draw[very thick,\col] (\l,\y)--(\r,\y);
   \node[\col] at ({(\l+\r)/2},1.04) {$b_{\t,\theta}$};
   \fill[\col] (\l,\y) circle (2pt);
   \draw[\col,fill=white] (\r,\y) circle (2.1pt);
 }
 \foreach \x/\v in {0/0,1.94/\theta,5.82/1+\theta,9.70/2+\theta,13.58/3+\theta}{
   \draw[slate] (\x,.60)--(\x,.43) node[below,ink] {$\v$};
 }
 \draw[->,slate] (0,.52)--(14.55,.52) node[right,ink] {$s/H$};
 \draw[rust,->,thick] (6.85,2.22) -- (5.91,1.65);
 \node[anchor=west,rust] at (6.70,2.40) {atom at the boundary};
 \fill[rust] (5.82,1.53) circle (2.4pt);
 \foreach \x/\u in {.97/\ell,3.88/\ell-1,7.76/\ell-2,11.64/\ell-3}
   \node[ink] at (\x,-.34) {$u_{\u}$};
\end{tikzpicture}
\end{proofpic}

Let $M_s$ be the one-step-ahead nominal model, so the fast nominal output at frame start has transfer $xM_s$ from the command. From \eqref{eq:r2}, $y_s=F_a r_2$, $u=(F_a/M_s)r_2$ and \eqref{eq:Fa} we obtain
\begin{equation}
 U(x)=\frac{F_a(x)}{M_s(x)\{1+(1-x+x^2)F_a(x)\}},\qquad
 T_\theta(x)=P_\theta(x)U(x).
 \label{eq:class-command}
\end{equation}
Opening the measurement channel leaves the internal model and controller in the loop. Their states must be checked separately.

\subsection{Synthesis without a moment assumption}
\proofanchor{arg:measure}
\begin{proof}[Proof of Theorem~\ref{thm:measure-synthesis}]

The fast nominal model has sampled pole $1/2$ after a full hold interval. Its transfer at frame start is $Kx/(2-x)$, so $M_s(x)=K/(2-x)$ is causal and has the stable inverse $(2-x)/K$. More generally put $a=4/(20+t)$, $t\ge0$. Equation~\eqref{eq:class-command} gives $KU=N/D_t$, with
\[
  N=6-x-x^2,\qquad D_0=26-21x+2x^2+x^3,\qquad D_t=D_0+t(1-x).
\]
For $|x|\le1$, the constant coefficient $26+t$ exceeds the sum $21+t+2+1$ of the absolute values of the other coefficients. Hence $D_t$ is zero-free in the closed disk. The realization used for the first-order nominal model keeps four quantities at the start of a frame: the current and previous fast predictions $f,f_-$, the previous slow prediction $s_-$ and the previous summing-junction input $w_-$. With $v$ equal to the reference plus the returned measurement, set
\[
 s=\frac{3(v+f-f_-)+w_-+(19+t)s_-}{26+t},\qquad
 Ku=2s-s_-,\qquad w=v+f-f_--s .
\]
The next four values are $((f+Ku)/2,f,s,w)$. In the forward variable $z$, their characteristic polynomial is $(z-1/2)z^3D_t(1/z)/(26+t)$. This displays the stable model pole $1/2$ even though it cancels from the command transfer.

\paragraph{The command weights.}
Write $h_k=[x^k]KU(x)$ and $h=(h_k)_{k\ge0}$. The coefficients can be generated without subtraction, since
\[
 KU=\frac{3+x}{13+t/2-4x-x^2-tx/[2(2-x)]}.
\]
The row is
strictly decreasing for every $t\ge0$. To see why, put $A=26+t$,
$h_{-1}=v_0=0$ and $v_{k+1}=(h_k+v_k)/2$. The variable $v$ realizes
the factor $x/(2-x)$, so comparison of coefficients gives
\[
 Ah_0=6,\qquad
 Ah_{k+1}=8h_k+2h_{k-1}+t v_{k+1}+2\mathbf{1}_{\{k=0\}} .
\]
Thus $h_k>0$ and $Ah_1=5-30/A$, giving $h_0/2<h_1<h_0$.
Now $v_2=(h_1+h_0/2)/2<h_1$ and
$A(v_2-h_2)=5h_1+9h_0/2>0$. Hence $h_2<v_3<v_2$.
Once both sequences decrease, the positive recurrence preserves this
order. Indeed, subtracting consecutive recurrences gives $h_3<h_2$,
so $h_3<v_4<v_3$, and the same argument repeats.
For an explicit tail bound put $F_k=Ah_k+2h_{k-1}+t v_k$. The recurrence gives $Ah_k\le F_k\le 2Ah_k$ and $F_{k+1}=F_k-16h_k+2\mathbf{1}_{\{k=0\}}$. Thus $F_0=6$, $F_1=8-96/A$ and $F_k\le 8(1-8/A)^k$ by induction. Summing the identity gives $16\sum_{k=0}^n h_k=8-F_{n+1}$.

\paragraph{From a single shift to an arbitrary impulse.}
Let $S$ denote the right shift with zero fill. Since $h$ decreases and has mass $1/2$, for every integer $d\ge0$,
\[
 \|S^d h-h\|_1=2\sum_{j<d}h_j
 \le\min\{1,12d/(26+t)\}.
\]
Indeed the difference is nonpositive before $d$ and nonnegative thereafter and sums to zero. At an observation of age $\tau$, a plant impulse at $s$ adds a shift
\[
 k(s,\tau)=1+\lfloor(\tau+s)/H\rfloor,\qquad
 0\le k(s,\tau)-k(0,\tau)\le\lceil s/H\rceil .
\]
Thus $R_\tau=\int S^{k(s,\tau)}h\,d\mu(s)/K$. Absolute summability permits integration term by term. Subtract the single row $S^{k(0,\tau)}h$ inside the integral, using $\int d\mu/K=1$. The preceding estimate gives $\|R_\tau\|_1\le q_t$, independently of $\tau$. Dominated convergence with majorant $1$ against the finite variation measure proves the limit. Each row has sum $1/2$, which proves the two lower bounds and gives equality throughout for nonnegative normalized measures. This calculation is the quantitative step specific to this controller.

\begin{proofpic}{How much does shifting a row cost?}{For $d=2$, the shift removes $h_0+h_1$ from the first two positions. Beyond them every change is positive and the total mass is unchanged. The two shaded contributions to the absolute difference are therefore equal. A common shift of both rows leaves this calculation unchanged.}
\label{viz:i3838}\begin{tikzpicture}[x=1cm,y=1cm,font=\footnotesize,>=Stealth]
 \begin{scope}[xshift=4mm,x=0.82cm,y=10.5cm]
   \foreach \i/\a/\b in {0/0.2307692/0.0000000,1/0.1479290/0.0000000,2/0.0632681/0.2307692,3/0.0308463/0.1479290,4/0.0143579/0.0632681,5/0.0067906/0.0308463,6/0.0031939/0.0143579,7/0.0015051/0.0067906,8/0.0007088/0.0031939,9/0.0003339/0.0015051}{
     \fill[ink!17] (\i-.31,0) rectangle (\i+.31,\a);
     \ifnum\i<2\relax
       \fill[rust!25] (\i-.31,0) rectangle (\i+.31,\a);
     \else
       \fill[sea!26] (\i-.31,\a) rectangle (\i+.31,\b);
     \fi
     \draw[very thick,ink] (\i-.31,\a)--(\i+.31,\a);
     \draw[sea,thick,densely dashed] (\i-.31,\b)--(\i+.31,\b);
     \node[below] at (\i,-.003) {$\i$};
   }
   \draw[slate,->] (-.52,0)--(10.43,0) node[right] {$j$};
   \draw[densely dotted,slate] (1.50,-.006)--(1.50,.255);
   \node[rust] at (.5,.261) {loss};
   \node[sea] at (3.15,.261) {gain};
   \node at (9.94,-.022) {$\cdots$};
 \end{scope}
 \draw[ink,very thick] (9.95,2.44)--(10.76,2.44);
 \node[anchor=west,ink] at (10.91,2.44) {original $h_j$};
 \draw[sea,very thick,dashed] (9.95,1.87)--(10.76,1.87);
 \node[anchor=west,sea] at (10.91,1.87) {shifted $(S^2h)_j$};
 \node[anchor=west] at (9.87,1.05) {$\|S^2h-h\|_1=2(h_0+h_1)$};
 \node[anchor=west,slate] at (9.87,.39) {First ten terms for $t=0$};
\end{tikzpicture}
\end{proofpic}

\paragraph{Closure and tracking.}
Every row is strictly causal. Subtract the equilibrium with command $r/K$ and shared input $2r$, which is consistent since $KU(1)=1/2$. Write $v$ for the deviation of the shared input, extended by zero before update zero. The equation has the form
\[
 v_\ell=b_\ell+\sum_{j\ge1}(R_{\tau_\ell})_j v_{\ell-j},
 \qquad b_\ell=e_\ell+o(1).
\]
The initial controller transient decays exponentially, so its convolution with $\mu$ tends to zero by \citet[Lemma~4.3]{KeLogemannRebarber2009}. The effect of a bounded past command deviation at time $z$ is bounded by its supremum times $|\mu|([z,\infty))$. The free output vanishes, and all observation times tend to infinity. Any separate output history disappears after $D$. For a varying bounded reference use the zero equilibrium and include the reference in $b$.

Forward substitution gives the unique solution and $\sup|v|\le\sup|b|/(1-q_t)$. This also bounds the command, all controller states and the intersample output. For fixed $D$ the absolute row tails tend to zero uniformly in $0\le\tau\le D$. Indeed truncate the measure at a large $s$ and then truncate $h$, leaving only finitely many possible shifts of a finite row with arbitrarily small discarded norm. Every physical output time can be read from the next update with age at most $H$. Applying the tail argument with $\max(D,H)$ to these observations gives
\[
 Y:=\limsup_{z\to\infty}|y(z)-r|
 \le q_t\limsup_\ell |v_\ell|
 \le q_t\bigl(Y+\limsup_\ell|e_\ell|\bigr).
\]
Right limits of the forced response obey the same bound. Fix one age schedule. At the shared input a constant unit bias is indistinguishable from increasing the reference by one. With identical initialization this produces identical signals by causality. This proves the matching lower bound, since $q_t/(1-q_t)\to1$.

\paragraph{Attainment in frequency.}

For $|x|=1$ write $c=\operatorname{Re}x$. Direct multiplication gives
\begin{align}
 |D_0|^2-4|N|^2&=4(1-c)(5-4c)(13c+43),\label{eq:class-factor}\\
 \operatorname{Re}[(1-\bar x)D_0]&=2(1-c)(23-3c-2c^2).\label{eq:class-cross}
\end{align}
First suppose $M_2<\infty$. Write $P_\theta(x)=\sum_{k\ge0}b_{k,\theta}x^k$ and suppress $\theta$ on the coefficients. The impulse-response intervals defining these coefficients cover $[0,\infty)$, and $k\le 1+s/H$ throughout the interval for $b_k$. Thus $\sum b_k=K$, $\sum |b_k|\le L$ and $\sum k^2|b_k|\le M_2$. For $|x|=1$ the reality of the coefficients gives
\[
 |P_\theta(x)|^2-K^2
  =-\tfrac12\sum_{k,l\ge0}b_kb_l|1-x^{k-l}|^2
  \le LM_2 |1-x|^2.
\]
Indeed, $|1-x^{k-l}|\le |k-l||1-x|$ and
$\sum |b_kb_l|(k-l)^2\le 2LM_2$ by expansion of the square.
Thus $C_*\le LM_2/K^2$ in this case. For any measure with finite $C_*$, take $C\ge C_*$. Since $|N|^2=(5-4c)(10+6c)\le1225/24$, equations \eqref{eq:class-factor}--\eqref{eq:class-cross} give, for $x\ne1$,
\begin{align*}
 \frac{|D_t|^2-4|N|^2}{|1-x|^2}
 &=t^2+2t(23-3c-2c^2)+2(5-4c)(13c+43)\\
 &\ge t^2+36t+7|N|^2\ge4C|N|^2 .
\end{align*}
Here $2(13c+43)-7(10+6c)=16(1-c)$. Consequently $|D_t|^2\ge4|NP_\theta/K|^2$.
Hence $|T_\theta|\le1/2$, with equality at $x=1$ because $P_\theta(1)=K$ and $U(1)=1/(2K)$.

Conversely, if a finite setting attains the bound at every phase, then
\[
  \frac{|P_\theta(x)/K|^2-1}{|1-x|^2}
  \le\frac{|D_t(x)|^2-4|N(x)|^2}{4|N(x)|^2|1-x|^2}
  \quad (|x|=1,\ x\ne1).
\]
The right side is bounded by the same factorization, since $|N|^2=(5-4c)(10+6c)>0$ on $[-1,1]$. This proves necessity.

\paragraph{Internal stability.}
In the realization of part (iii), let $G(z)$ be the semigroup, $B,C_o$ the input and output operators and $d_0$ the direct coefficient. Thus $\mu=d_0\delta_0+C_oG(s)B\,ds$ and $\|G(z)\|\le M e^{-\alpha z}$ for some $\alpha>0$. Work in deviations from the constant state $\int_0^\infty G(s)B(r/K)\,ds$ and its controller equilibrium. Initial state deviations supply the free responses, with zero past command deviation in the variation-of-constants formula. The separate output history contributes for at most $D$ seconds.

There is a $\rho_0>1$ with
$\sup_{0\le\tau\le D}\sum_j\rho_0^j |(R_\tau)_j|<\infty$.
Indeed $h$ decays geometrically, $k(s,\tau)\le1+(D+s)/H$ and $\int \rho_0^{s/H}\,d|\mu|(s)<\infty$ for $\rho_0$ close to one. Uniformly small weighted tails at any smaller radius and continuity of each finite weight now give
$\sup_{0\le\tau\le D}\sum_j\rho^j |(R_\tau)_j|<1$
for some $1<\rho<\rho_0$ whenever the unweighted supremum is less than one. Apply forward substitution to $\rho^\ell v_\ell$ at zero error, reducing $\rho$ to accommodate the exponentially decreasing free responses. This gives a bound proportional to the initial deviations and history norm. The Schur controller then gives exponentially decreasing command deviations. So does
\[
 G(z)\Delta X(0)+\int_0^z G(z-s)B\Delta u(s)\,ds
\]
for the plant state, after a possible reduction of the rate. The output and its last $D$ seconds satisfy the same type of bound. The constants can depend on $D$.

At a fixed delay under part (ii), $R_\tau(x)$ is analytic in a disk of radius greater than one. The maximum principle gives $|R_\tau|\le1/2$ on the closed unit disk. By compactness $(1-R_\tau)^{-1}$ is analytic on a slightly larger disk, so its coefficients decrease exponentially by Cauchy's estimate. Applying this inverse to the free response gives the same state conclusion without a switching estimate.
\end{proof}

\paragraph{Why a first moment alone cannot ensure attainment.}
With $K=1$ take
\[
 \mu=\delta_0+\sum_{n\ge1}3^{-n}(\delta_0-\delta_{2^n H}).
\]
The first absolute moment is $H\sum_{n\ge1}(2/3)^n$. At phase zero remove the unit shift to obtain $P_0(x)/x=1+\sum_{n\ge1}3^{-n}(1-x^{2^n})$. At $x=\exp(i\pi/2^n)$ its real part is at least $1+2\cdot3^{-n}$, whereas $|1-x|^2\le\pi^2 4^{-n}$. Thus $C_*=\infty$. Replacing each atom at $b$ by the uniform probability density on $[b,b+H)$ preserves the phase-zero coefficients. The same obstruction occurs for an integrable impulse function. Part (i) still gives a stabilizing setting.

\begin{proofpic}{A long lag turns a small angle into half a turn}{At $x_n=\exp(i\pi/2^n)$ the atom at $2^nH$ contributes $2\cdot3^{-n}$ to the real excess. Squaring the modulus gives at least $4\cdot3^{-n}$ above one. The chord squared is at most $\pi^2 4^{-n}$, so the quotient in $C_*$ grows at least as fast as $(4/3)^n$.}
\label{viz:i3909}\begin{tikzpicture}[x=1cm,y=1cm,font=\footnotesize,>=Stealth]
 \foreach \x/\ang/\lab in {1.8/22.5/x_3,5.56/45/x_3^2,9.32/90/x_3^4,13.08/180/x_3^8=-1}{
  \begin{scope}[shift={(\x,0)}]
    \draw[slate!65] (0,0) circle[radius=1.11];
    \draw[slate!60] (-1.24,0)--(1.24,0) (0,-1.23)--(0,1.23);
    \draw[very thick,ink] (0,0)--(\ang:1.11);
    \draw[sea,->] (.50,0) arc(0:\ang:.50);
    \draw[rust,thick,densely dashed] (1.11,0)--(\ang:1.11);
    \fill[rust] (1.11,0) circle(1.55pt);
    \fill[ink] (\ang:1.11) circle(2.1pt);
    \node[below,ink] at (0,-1.21) {$\lab$};
  \end{scope}
 }
 \foreach \x in {3.68,7.44,11.20} {
  \draw[slate,->] (\x-.44,0)--(\x+.44,0) node[midway,above] {square};
 }
\end{tikzpicture}
\end{proofpic}

\proofanchor{arg:3898}
\begin{proof}[Proof of Corollaries~\ref{thm:cascade-half} and~\ref{thm:signed-synthesis}]
For a cascade the normalized impulse measure of \eqref{eq:cascade-plant} gives $q_t=1/2$ at $t=0$ and $a=1/5$. For a Hurwitz realization $|g|$ is bounded by a decreasing exponential times a constant, so the two moments in part (ii) are finite. The same comparison works for upper bounds. If $g/K\ge0$, use $C_*=0$. Both realizations satisfy part (iii). The shared-input equilibrium identity following Theorem~\ref{thm:measure-synthesis} gives optimality.
\end{proof}
\subsection{The unchanged historical controller}
\proofanchor{arg:3940}
\begin{proof}[Proof of Proposition~\ref{prop:historical-cascade}]
Write $z=Z$, $r=e^{-10/3}$, $c=1-13r/3$ and $b=r(r+7/3)$. For the one-step-ahead model \eqref{eq:Ms} and $F=F_1$ from \eqref{eq:Fa}, \eqref{eq:class-command} reduces to
\[
 U_0(z)=\frac{L_0(z)}{M_s(z)},\qquad
 L_0(z)=\frac{z^2(3z+1)}{D(z)},\qquad D(z)=10z^3-5z^2+2z+1 .
\]
The stability argument following \eqref{eq:five-return} applies with $a=1$. In the notation of that equation $D(z)=z^3[L(1/z)+V(1/z)]$. The zero of $cz+b$ is inside the unit disk because $0<b<c$.

For $x=\operatorname{Re}z$ on $|z|=1$ we have $|D(z)|^2=100-176x+60x^2+80x^3$ and $|3z+1|^2=10+6x$.
For a physical plant of DC gain $K>0$ the exact universal stability range is
$0<K\le K_*$. The number $K_*=1/\|U_0\|_\infty$ is specified by
\[
 K_*^{-2}=\max_{-1\le x\le1}
 \frac{(10+6x)(1+r^2-2rx)^2}
 {(100-176x+60x^2+80x^3)(c^2+b^2+2cbx)} .
\]
Here is a reproducible enclosure. Write $A(x,r)$ and $B(x,r)$ for the numerator and denominator of the last fraction, respectively. Taylor sums of degrees 31 and 30 for $e^{-10/3}$ enclose $r$ in $(0.03567399334725,0.03567399334726)$. For $k=1.45471332$, substitute $x=2v-1$ in $B-k^2 A$, bound each power-basis coefficient from below on that interval for $r$, and transform the result to the Bernstein basis on $0\le v\le1$. Dyadic subdivision of this quartic to a maximum depth of 14 gives positive coefficients on all 15 final subintervals. For $k=1.45471334$ the upper bound on $B-k^2 A$ is already negative at $x=0.650266$. The companion implements both tests using exact rational arithmetic. This gives the stated interval for $K_*$.
By Corollary~\ref{cor:uniform-return} every fixed cascade and phase gives a strict return norm below one even at $K=K_*$. For $K>K_*$ use the limit in \eqref{eq:bin-moment} at phase zero and order one. For all sufficiently small $T>0$ the plant $K/(1+Ts)$ gives a return norm above one. The large-delay converse in Appendix~\ref{app:exact-chain-gain} then gives failure of Schur stability at all sufficiently large whole-frame delays for that plant.

\end{proof}
Since $K_*>1$, the unit-gain case follows. At equilibrium $F(1)=M_s(1)=1$ and the two fast predictions agree, so a
constant reference is tracked exactly. If the physical DC gain $K>0$ is
known, scale the nominal plant and $M_s$ by $K$ and use $u=F r_2/(K M_s)$,
where $M_s$ in this last expression is the unit-gain model. This gives
the same normalized return and preserves tracking for all positive $T_i$.

\subsection{Uniform bounds when measurement ages change}
\proofanchor{arg:3967}
\begin{proof}[Proof of Theorem~\ref{thm:changing-ages}]
Use the command weights in the proof of Theorem~\ref{thm:measure-synthesis}. For $g/K\ge0$ part (i) already gives the stated bound. For signed densities the second moment yields another explicit tuning. In the notation of that proof $Ah_0=6$ and $Ah_k\le Ah_1<5$ for $k\ge1$.
For the right shift $S$ and $d=|i-j|>0$ this gives
\[
 (26+t)\|S^i h-S^j h\|_1
 =2(26+t)\sum_{k<d}h_k\le10d+2
 \le 2\sqrt{26}\sqrt{\max(1,i)^2+\max(1,j)^2}.
\]
The last step uses Cauchy--Schwarz on $(10,2)$ and $(d,1)$. Split $g/K$ into positive and negative parts of masses $1+m$ and $m$. If $m>0$, let $I,J$ be the bin indices from their respective normalized laws. Then
$P_\theta U=\mathbb E S^I h+m\mathbb E(S^I h-S^J h)$
in coefficient form. Since the bin containing age $s$ has index at most $1+s/H$,
\[
 m\,\mathbb E[\max(1,I)^2+\max(1,J)^2]\le M_2/|K|,\qquad
 m\le L/(2|K|).
\]
Cauchy--Schwarz gives $\sum_k|[x^k]T_\theta|\le q_t<1$ uniformly in $\theta$.

Apply the closure and exponential stability arguments of Theorem~\ref{thm:measure-synthesis} with this sharper row estimate.

With a shared port a constant unit bias acts as a unit reference increment, and $q_t\to1/2$, proving the infimum. For nonattainment fix zero delay. A positive real plant zero obstructs monotone tracking in continuous time \citep{Darbha2003,Taghavian2026}. We need to connect asymptotic gain to the response between samples. Each closed-loop phase row from the shared port sums to one by tracking. Any negative entry makes its absolute sum greater than one. In fact one periodic word suffices. Write $a_k$ for this row and $A=\sum_{k\ge0}|a_k|>1$. Choose $M$ with $2\sum_{k<M}|a_k|-A>1$. Repeat the signs of $a_{M-1},\ldots,a_0$ in that order, taking a plus sign at zero. At each time $jM+M-1$ the first $M$ terms add their absolute values. All older terms can subtract at most $A-\sum_{k<M}|a_k|$. Thus attainment requires the continuous output of one unit sample to be nonnegative everywhere and not identically zero. Its Laplace transform is strictly positive on the positive real axis, yet vanishes at every positive real plant zero because the held command decays exponentially. For example, consider the row obtained by applying held inputs directly to $P(s)=(1-s)/(1+s)^2$ at $H=1$. The step samples are $1-(1+2k)e^{-k}$. Only the first difference from time zero to time one is negative. With $M=8$ the preceding lower bound equals $6/e-1-30e^{-7}>1.17992$. The example illustrates the row argument. The contradiction for feedback uses the closed-loop row.
\end{proof}

\paragraph{Obtaining the moments.}
All inputs to this gain rule can be obtained from a state-space realization $(A,B,C_o)$. Solve $A^\top W+WA=-I$ and put $\eta=1/(2\lambda_{\max}(W))$ and $V=\|C_oW^{-1/2}\|_2\|W^{1/2}B\|_2$. Since $\tfrac{d}{ds}(z^\top Wz)=-z^\top z\le -2\eta z^\top Wz$ along the free motion, $|g(s)|\le V e^{-\eta s}$. Hence
\[
 L\le V/\eta,\qquad
 M_2\le (V/\eta)\bigl[1+2/(\eta H)+2/(\eta H)^2\bigr].
\]

\paragraph{Why a single tuning need not work for every stable rational plant.}
Consider the plants
\[
 P_\lambda(s)=\frac1{s+1}+\lambda\frac{s}{(s+1)^2},\qquad \lambda>0.
\]
They have the same stable poles (counting multiplicity) and the same DC gain. At phase zero the sampled transfer of the second summand without $\lambda$ is nonzero because its first step sample is $H e^{-H}$. For any fixed nonzero stable opened map from the received measurement to the command, there is a frequency where both transfers are nonzero. Increasing $\lambda$ then makes the magnitude of the return exceed one at that frequency. The large-delay necessity argument in Appendix~\ref{app:exact-chain-gain} rules out stability for every sufficiently long whole-frame delay for that plant. This explains why one setting suffices across the positive cascades whereas the signed case uses plant information.

\subsection{Why an unstable or marginal pole excludes a fixed design}
\proofanchor{arg:4031}
\begin{proof}[Proof of Theorem~\ref{thm:fixed-plant-boundary}]

Open the physical measurement channel. The controller and its models now evolve autonomously and may drive the plant, so the opened state matrix contains $e^{AH}$ as a diagonal block. Let $p$ be the characteristic polynomial of this whole opened matrix and let $J$ be the signed scalar return numerator, including any direct term. At integer delay $d\ge1$ the characteristic polynomial of the retained loop is $F_d(z)=z^d p(z)-J(z)$ with $\deg J\le\deg p$. A plant eigenvalue with nonnegative real part gives a root $\lambda$ of $p$ with $|\lambda|\ge1$.

If $J\equiv0$, the root persists. Otherwise, when $|\lambda|>1$, the exterior-root case of Section~\ref{sec:common} gives an exterior zero for every sufficiently large $d$. For $|\lambda|=1$ the root persists if $J(\lambda)=0$. In the remaining case apply the classical rotation inequality and its equality criterion \citep[(2)]{Dubinin2021} to a Schur $F_d$. It gives
\[
 d+\deg p
 <2\operatorname{Re}\!\left(\lambda F'_d(\lambda)/F_d(\lambda)\right)
 \le \frac{2\bigl(|p'(\lambda)|+|J'(\lambda)|\bigr)}{|J(\lambda)|}.
\]
The inequality is strict because all zeros are interior. The last bound uses $p(\lambda)=0$ and $|\lambda|=1$ and is independent of $d$. This proves necessity. For a zero-order hold, Corollary~\ref{thm:signed-synthesis} proves sufficiency.
\end{proof}

\section{A guide to the bounded controller}\label{guide}
\noindent What does the controller know when it acts? Follow a particle through
\hyperref[g:start]{two corrections}, then change one delay, the input limit or
the errors in the readings. The same examples explain the
\hyperref[g:peak]{peak position error}, the
\hyperref[g:three]{cost of extrapolation} and the
\hyperref[g:example]{value of an older measurement}.

\subsection{What does a late reading tell us?}\label{g:start}
Let $n=2$, $H=K=D=1$ and $U=8$. A particle starts at position $1$ with
velocity $2$. It coasts for three seconds. With a one-second delay the readings
at $1,2$ give the positions at $0,1$. Plotting the data at reception gives
$r(t)=2t-1$, parallel to the true line $1+2t$. If we steer the fitted particle
to rest at zero, the true particle will stop two units ahead. Both experience
the same acceleration throughout.

\noindent\begin{minipage}{\linewidth}
\par\smallskip\begin{center}\includegraphics[width=.96\linewidth]{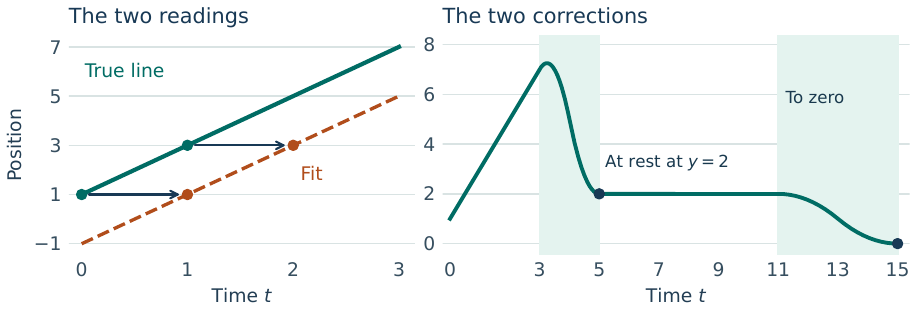}\par\smallskip\parbox{.96\linewidth}{\small\color{ink}The arrows connect each position to its later reading. The shaded intervals mark the two corrections. Between them the particle is stationary, so the delay no longer affects the readings.}\end{center}
\end{minipage}

\noindent The state $(y,y')$ changes as follows, with the acceleration above each arrow.
\[
 \begin{array}{ll}
 t=3\text{ to }5,\ \text{one-second holds}
 & (7,2)\xrightarrow{-8}(5,-6)\xrightarrow{6}(2,0),\\[2pt]
 t=11\text{ to }15,\ \text{two-second holds}
 & (2,0)\xrightarrow{-1/2}(1,-1)\xrightarrow{1/2}(0,0).
 \end{array}
\]
At $7,9$ both readings give $2$. The second correction removes this offset.
The last nonzero motion leaves the channel by $16$.

Now let just the first reading arrive without delay. Both readings give $3$
although the particle is moving. The commands $-3,3$ have zero net impulse.
At $5$ the state is $(8,2)$. The change in timing has hidden the velocity.

\subsection{How do we choose the commands?}\label{g:holds}
In the five-slot schedule the readings $z_0,z_1$ arrive at $X=6,7$.
Braking begins at $8$. The first acceleration changes the position at $10$
by $a_0/2$ during its own slot and by another $a_0$ in the next. The second
contributes only $a_1/2$. Matching velocity and position at $10$ gives
\[
 \begin{aligned}
 a_0+a_1&=-(z_1-z_0),&\qquad a_0&=(5z_0-7z_1)/2,\\
 (3a_0+a_1)/2&=-(4z_1-3z_0),& a_1&=(-3z_0+5z_1)/2 .
 \end{aligned}
\]
Thus $(1,3)$ gives $(-8,6)$, and $(2,2)$ gives $(-2,2)$. Dividing the second
pair by $KL^2=4$ gives the physical commands above.

In higher order, each change of input at $w_l$ contributes a multiple of
$(X-w_l)^n$ after the last switch. The changes sum to zero because we turn
the input off again. This cancels the top power. Lemma~\ref{steer} chooses
the remaining coefficients to cancel the fitted continuation. What survives
is the difference $p-r$ in \eqref{eq:common-sweep}. The factor two in
\eqref{update} simply expresses the same time in slots twice as long.

For example, the first run in Table~\ref{tab:data} reaches $(-31/8,3/16)$ at
$t=15$ with $L=4$. The readings at $19,23$ came from $16.5,20.5$. They give
$(z_0,z_1)=(-115,-91)/32$ and $(a_0,a_1)=(31,-55)/32$. The fitted line
lies $(3/16)(5/2)=15/32$ below the true one. This is precisely the position
at $35$, when the velocity vanishes. The next correction clears it at $75$.

\subsection{Why do the commands eventually fit the limit?}\label{g:gate}
The analyst asks whether all readings came from the current free motion.
The controller asks only whether it can apply the entire command vector.
The first question has a positive answer once $L\ge D$, since the first
reception is $L$ after the start. The second can take longer.

A freely moving particle covers a distance proportional to $L$ at fixed
speed, whereas an acceleration sustained for time $L$ produces a displacement
proportional to $L^2$. For a chain of order $n$ the corresponding powers are
at most $n-1$ and exactly $n$. Thus rejection can increase the position while
halving the bound on $A_j/L_j^n$. Even a command based on misleading early
readings respects the cap. Its contribution to this ratio is at most $GQ$,
and the geometric sum in \eqref{prefix} stays below $2GQ$.

Once the readings are from the current stage, each time error is at most
$D/L_j$ in slot units. By \eqref{pert}, a successful correction then leaves
at most $BD A_j/L_j+\Lambda\ep$. Theorem~\ref{adm} combines the two outcomes
in a single decreasing bound, so the argument never has to assume that a
first proposal succeeds.

Take $U=1/8$ in the second run of Table~\ref{tab:data}. The first readings
are $3,3$, requesting magnitude $3$. While the particle coasts along $3-2t$,
the readings for $L\ge2$ are $18-12L,18-14L$. The larger requested magnitude
is $(19L-18)/L^2$. It falls from $2414/16384>1/8$ at $L=128$ to
$4846/65536<1/8$ at $L=256$. Eight blocks have been rejected. The first
accepted stage begins at $1275$, with position $-2547$.

\subsection{Why can the motion stop exactly, or only decay?}\label{g:rate}
With exact readings and a common delay, each accepted qualified stage takes
a finite difference. For $p(X)=aX^2+bX+c$ and $\delta=d/L$,
\[
 p(2X)-p(2X-\delta)=4a\delta X+b\delta-a\delta^2 .
\]
A new shift $\delta'$ leaves $4a\delta\delta'$. The next difference is zero.
Only the degree matters, so the delay can change between stages.
Waiting for the first sufficiently long slot costs $T(L_J-H)$, the sum of
all earlier stage lengths. This accounts for the linear dependence on $D$
in \eqref{deadline}. The initial state still matters. Removing a highest
derivative of magnitude $V$ already takes at least $V/Q$.

Different shifts within a stage may preserve the degree. With bounded
delays each successive factor in \eqref{speed} is half the previous one.
Their product $(BD/L_N)^k2^{-k(k-1)/2}$ beats every fixed power of elapsed
time. For instance, for a sufficiently small $d>0$ the bounded delays
$dv_i$ turn the line $c_jX$ into $2dc_jX/L_j$ after correction. Its slope
can shrink forever without vanishing. Proposition~\ref{sharp} quantifies
this distinction.

With noise, boundedness of $A_j$ comes first. Only then can we let
$D A_j/L_j$ tend to zero in \eqref{pert}. The initial history also matters
for Proposition~\ref{small}. Start at rest at zero with $H=K=U=1$ and delay
$3$. History values $1$ at $-2,-1$ produce commands $-1,1$ and leave the
particle at $-1$ with zero velocity.

\subsection{Could another controller recover the missing information?}\label{g:jitter}
Identical records force identical commands. Two particles initially at
$\pm a$ with zero higher derivatives and identical histories remain $2a$
apart until the delay $D$ has elapsed. At least one position at $D$ is
nonzero and is reported at $2D$. Even without delay, opposite biases
$\mp\ep$ conceal initial positions $\pm\ep$ forever. At each tick one
magnitude reaches at least $\ep$, so one fixed experiment does so infinitely
often (Proposition~\ref{limits}).

The input cap adds time even after the first genuine reading
(Corollary~\ref{cor:deadline-scale}). Let $H=Q=R_0=1$ and $D=5/2$.
Start the two particles at opposite states $\pm(1,1)$. Their first
distinguishing reading can arrive at $3$, when half their state difference
is $(4,1)$. For this half-difference the classical minimum-time control
\citep[(113)--(115)]{RomanoCurti2020} accelerates at $-1$ until the
velocity reaches $-v$, then at $+1$ until rest. The net displacement is $(1-v^2)/2-v^2/2=-4$.
This takes $1+2v=1+3\sqrt2$ more seconds. On the grid, permanent rest
in both experiments requires at least $9$ seconds from the start.

An unknown emission time can also conceal a whole interval of velocities.
Start at zero with acceleration one. For every $v\in[1.4,1.55]$, the curve
$y_v(t)=vt+t^2/2$ passes through height $1.6$ between $0.8$ and $0.9$.
At time one the same reading is possible with delay $1+v-\sqrt{v^2+3.2}$.

\noindent\begin{minipage}{\linewidth}
\par\smallskip\begin{center}\includegraphics[width=.96\linewidth]{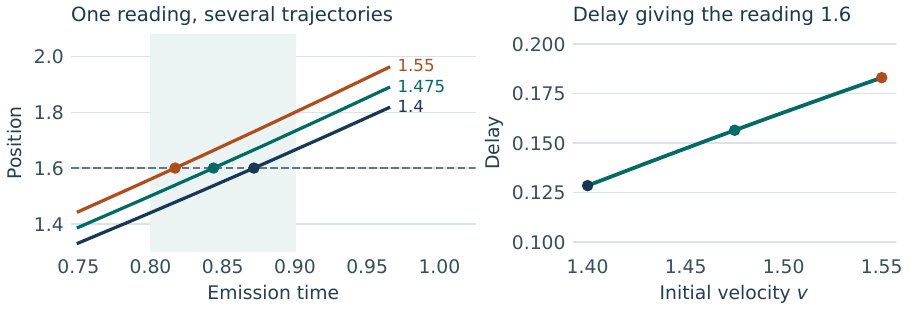}\par\smallskip\parbox{.96\linewidth}{\small\color{ink}All dots on the left give the same reading. The sensor omits the horizontal coordinate. The right panel shows the delay that conceals each initial velocity.}\end{center}
\end{minipage}

Theorem~\ref{imposs} repeats this choice. After a fixed record the possible
motions are $vt+g_k(t)$ with a common forced part. At two distinct times in
the next emission window their values differ for all but one velocity.
Choose a nonzero reading strictly between the values for an interior velocity.
It remains possible throughout a smaller closed interval of velocities.
Nested intervals give a single initial velocity for the entire record, with
nonzero positions arbitrarily late.

\subsection{Why is the worst error a stopping distance?}\label{g:peak}
Let $f$ be the discrepancy between the readings and the free positions at
reception. The fitted polynomial is $p+\cI f$, so a successful correction
leaves $-(\cI f)(2X)$. The next stage depends on this vector and one new
vector. The contribution from motion during the delay tends to zero.
At zero delay we can realize the maximizing signs of the two error vectors
over and over (Theorem~\ref{gain}). With one integrator the motion simply
joins two positions in $[-\ep,\ep]$.

For the double integrator on the five-slot schedule measure position in units of $\ep$. Repeat
$(1,-1)$. The interpolant $13-2X$ gives an incoming line $4X-13$.
At $6,7$ its values $11,15$ become $12,14$ after adding the new errors.
Section~\ref{g:holds} gives accelerations $-19,17$. At $8$ the particle
has position $19$ and speed $4$. Braking takes $4/19$ of a slot. The extra
distance is the triangle under the velocity graph,
\[
 X_*=8+4/19,\qquad y_{\rm peak}/\ep=19+\tfrac12\cdot4\cdot(4/19)=369/19 .
\]
At $9$ the state is $(27/2,-15)$. The next turning point, at $9+15/17$,
is a minimum of $117/17$. The stage ends at $(7,2)$. Recording just the
endpoint would miss most of the excursion.

\subsection{Where do the optimal times and the number five come from?}\label{g:grid}
The pair $(1,-1)$ gives the steepest falling line through two bounded errors.
Its negative is largest everywhere to the right of the second reading.
Theorem~\ref{timingpeak} writes each arc with nonnegative weights on
extrapolated heights and slopes. Thus the same signs maximize the entire
curve, including the stopping distance.

On this two-reading doubling schedule the incoming speed is $4/s$, where $s$ separates the
readings. Extrapolation to the start of braking alone gives
$1+2(2a-v_1)/s>5$, since $a\ge v_1$ and $v_1<2T\le2v_0$.
Taking the first reading as early as possible, the second as late as the
computation gap permits and two final unit holds minimizes the full peak
in \eqref{gridgain}. For $T=5$ both designs below peak at $8+4/19$.
\begin{center}
\small
\begin{tabular}{@{}lrrrr@{}}
\toprule
Reading nodes & Incoming speed & Height at $8$ & Further rise & Peak\\
\midrule
$6,7$ & $4$ & $19$ & $8/19$ & $369/19$\\
$6,8$ & $2$ & $9$ & $4/19$ & $175/19$\\
\bottomrule
\end{tabular}
\end{center}
\noindent Removing one slot of computation time saves ten units before
braking even begins. The shorter stopping distance saves only another $4/19$.

\subsection{How does a slower clock reduce five to three?}\label{g:three}
Keep the two-reading law and repeat $(\ep,-\ep)$ at zero delay.
After an accepted correction the extrapolated error line has height $\ep$
at the second reading and slope $2\ep/s_j$. Each rejected block leaves this
line unchanged. Before the next accepted input it has run for at least
$s_{j+1}$. Thus \eqref{extrapolation} gives a gain of at least
$1+2s_{j+1}/s_j$ at that instant. The ratios cannot stay uniformly below
one, since the separations are at least $H$. This is the origin of three.

In Theorem~\ref{slow} the readings are $NL_j$ apart, $L_j=H\lceil r^j\rceil$.
The ratio of consecutive slot lengths tends to $r$. At the onset of braking
the old line has run for $3+r(N+2)$ old slots in the limit. Set $r=1+1/N$.
The height in error units tends to $3+12/N+4/N^2$. The stopping distance
adds only a term of order $N^{-2}$.
\begin{center}
\small
\begin{tabular}{@{}rrrrr@{}}
\toprule
$N$ & $r$ & Height before braking & Further rise & $G(N,r)$\\
\midrule
$10$ & $1.1$ & $4.240000$ & $0.007883$ & $4.247883$\\
$100$ & $1.01$ & $3.120400$ & $0.000097$ & $3.120497$\\
$1000$ & $1.001$ & $3.012004$ & $0.000001$ & $3.012005$\\
\bottomrule
\end{tabular}
\end{center}
\noindent The time cost is visible in $t_j/L_j\le2(N+4)/(r-1)$.
Each design keeps a linear deadline, with a constant that can grow as
the gain approaches three.

\subsection{Can an old measurement restart a stationary particle?}\label{g:echo}
Take $H=K=U=1$, $D=100$ and zero initial state. Repeat five unit slots
without doubling. Read at offsets $1,2$ and act at $3,4$. Give the history
the four nonzero values in the first two rows below and set it to zero
elsewhere. Equal readings $z,z$ produce $-z,z$, displacing a stationary
particle by $-z$ and restoring zero velocity.
\begin{center}
\small
\begin{tabular}{@{}rrrrr@{}}
\toprule
Source times & Reception times & Readings & Holds & Final state\\
\midrule
$-69,-68$ & $31,32$ & $-1,-1$ & $+1,-1$ & $(1,0)$ at $35$\\
$-59,-58$ & $41,42$ & $+1,+1$ & $-1,+1$ & $(0,0)$ at $45$\\
$31,32$ & $131,132$ & $0,0$ & $0,0$ & $(0,0)$ at $135$\\
$36,37$ & $136,137$ & $1,1$ & $-1,+1$ & $(-1,0)$ at $140$\\
\bottomrule
\end{tabular}
\end{center}

\noindent\begin{minipage}{\linewidth}
\par\smallskip\begin{center}\includegraphics[width=.96\linewidth]{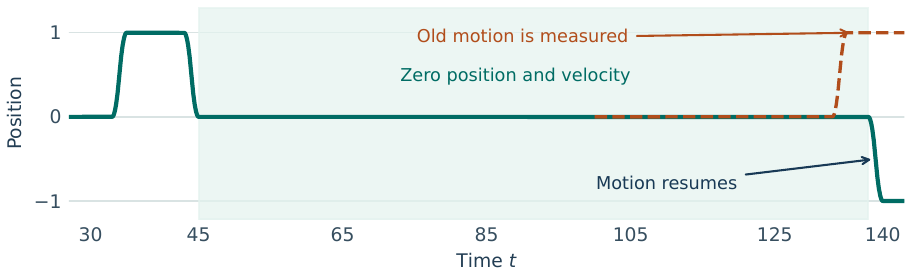}\par\smallskip\parbox{.96\linewidth}{\small\color{ink}The particle stays at zero from $45$ to $138$ (solid curve). At $136,137$ the sensor correctly reports the earlier plateau (dashed curve). The resulting commands start a new excursion.}\end{center}
\end{minipage}

\subsection{Why do two conditions per return suffice?}\label{g:nonattain}
Corollary~\ref{cor:deadline-scale} concerns all admissible laws. Here
we restrict the double integrator to the preassigned two-reading schedules
of Lemma~\ref{three}. At gain at most three, Proposition~\ref{prop:echo}
forces motion after any prescribed multiple $kD$.
The experiment in Section~\ref{g:three} then forces the lengths of late
stages to be small compared with elapsed time. The schedule is preassigned,
so the same timing holds in a second experiment with delay $D$ and exact
readings.

Imagine applying every proposal. Each signal returns after at least $D$,
and the response to a single upward step stays positive once it begins.
Place $2k+1$ pairs of history readings at distinct fractions of the first
delay interval. For large $D$ their $k$th returns are separated in time.
To eliminate each earlier return, we need only set its terminal position
and velocity to zero. The remaining free line then vanishes identically.
These $2k$ homogeneous conditions leave a nonzero choice of weights on
the $2k+1$ pairs.

The first pair with nonzero weight has a moment when its $k$th return
acts alone. Every earlier return has ended, and no later pair can yet
affect this one. Scaling all weights down preserves the nonzero position
and brings every command up to that moment within the limit. The bounded
controller therefore follows precisely this scaled motion.

\subsection{How can an old reading improve a velocity estimate?}\label{g:example}
A long secant averages velocity across many commands. We know which ones
were applied. Weight them by the time since the older reading. Integration
by parts gives
\[
 K\int_{t-L}^{t}(r-t+L)u(r)\,dr=Ly'(t)-\bigl(y(t)-y(t-L)\bigr).
\]
Adding this moment to the observed displacement and dividing by $L$ gives
the current velocity up to $(E-E_o)/L$. A late acceleration has a larger
weight because it changes the final velocity while contributing little
to displacement.

Take $m=16$, $H=K=1$, $U=4$, initial state $(-1,1)$ and a common delay
$0\le d\le1/80000$. The exact readings at $1,2$ are $-d,1-d$.
The accelerations $d-5/2,3/2-d$ leave $(d,0)$ at $4$. The next pair
$-d,d$ leaves $(0,0)$ at $8$. The particle stays there for the rest
of the scale.

At $68$ the new slot length is $h=2$. The stored reading at $2$ gives
$L=66$, $z_o=1-d$ and $\Delta=-1$. The contributions of the four early holds to
the moment sum to
\[
 \tfrac12(d-5/2)+\tfrac32(3/2-d)-\tfrac92d+\tfrac{11}2d=1 .
\]
The raw secant is $(d-1)/66$. Even the corrected estimate $s=d/66$
can disturb exact rest. Both new readings are zero, so $\ell=0$.
Test~\eqref{selector} accepts it because $L|\ell-s|=d\le1/80000$.

Now put $d=0$ and add errors $-1,1$ at $66,68$. We get $\ell=1$ and
$s=1/66$. The two sides of the test are $65$ and $3/80000$, so the
controller uses the long estimate. Its commands $-23/88,67/264$ give
$(-35/33,-1/66)$ at $72$. The local slope alone would give $(-5,-1)$.

\begin{proofpic}{Two estimates from the same last reading}{The short secant uses two errors of opposite sign. Its slope is $2/2=1$. The stored reading gives a raw slope of zero. Adding the known command moment gives $s=(0+1)/66$. The long baseline divides the error at the last reading by $66$.}
\label{viz:j4308}\begin{tikzpicture}[x=1cm,y=1cm,font=\footnotesize,>=Stealth]
 \node[anchor=west,ink] at (.03,1.73) {Recorded position at zero delay};
 \draw[slate,->] (.72,0)--(14.55,0) node[right] {$t$};
 \draw[slate] (.76,-1.23)--(.76,1.31);
 \foreach \y/\t in {-1/-1,0/0,1/1}
    \draw[slate] (.67,\y)--(.85,\y) node[pos=0,left] {$\t$};
 \foreach \x/\t/\y in {1.66/2/1,9.95/66/-1,13.43/68/1}{
   \draw[slate,densely dotted] (\x,0)--(\x,\y);
   \node[fill=white,inner sep=1.5pt,below] at (\x,-.08) {$\t$};
 }
 \draw[sea,very thick,dashed] (1.66,1)--(13.43,1);
 \draw[rust,very thick] (9.95,-1)--(13.43,1);
 \draw[line width=2.2pt,white] (4.72,-.16)--(4.88,.16) (4.90,-.16)--(5.06,.16);
 \draw[slate] (4.72,-.16)--(4.88,.16) (4.90,-.16)--(5.06,.16);
 \fill[sea] (1.66,1) circle (2.5pt);
 \fill[rust] (9.95,-1) circle (2.5pt);
 \fill[ink] (13.43,1) circle (2.5pt);
 \node[sea,below] at (5.7,.98) {equal readings at $2$ and $68$};
 \node[above,sea] at (10.03,1.02) {stored reading to latest, $L=66$};
 \node[rust,anchor=east] at (9.76,-.91) {local pair, $h=2$};
 \node[anchor=east,ink] at (14.63,-.99) {$\ell=1$};
 \draw[rust,->] (13.61,-.87)--(12.15,.17);
\end{tikzpicture}
\end{proofpic}

\subsection{How close can memory bring the gain to one?}\label{g:memory}
At the second reading let $E=z-y(t)$ and $W=h(\widehat v-y'(t))$.
Both have units of position. The estimated state goes to zero. The
difference moves freely for another $2h$, so \eqref{memoryend} reads
\[
 x_{\rm end}=-E-2W,\qquad v_{\rm end}=-W/h .
\]
The position error enters once. The velocity error affects the next
observation as well. This is where the older reading helps.

The two observations at corresponding blocks of consecutive scales are
$L=(2m+2i+1)h$ apart, even though steering takes only $2h$. Dividing the
endpoint errors by this long interval reduces their effect on velocity.
If the local estimate passes \eqref{selector}, its difference from the
long estimate is controlled too. With exact common delays within each pair
the local slope is exact once both pairs come from free motion and the
delay is small enough relative to $h$.

The error bound \eqref{memoryrec} involves earlier blocks at scales at
least $h/2$ and $h/4$. Thus $h|v|$ and $h|v_o|$ cost at most two and four
times the corresponding earlier velocity errors in position units.
For exact data and jitter the factor $6D/h$ tends to zero. Multiplying
by $h^a$ costs at most $4^a$ for any fixed $a>0$. Eventually the largest
weighted error in the last $m+1$ blocks halves every $m+1$ updates.

Opposite biases across consecutive scales force a positive excess gain
at every fixed $m$. The lower estimate comes from looking early in
the first hold of the second block. For $m=101$ the two bounds
in \eqref{eq:memory-sharp} both give $1.040636$ to six decimal places.
The lower bound one in Section~\ref{g:jitter} applies to every law.

\paragraph{Attaining one.}
Theorem~\ref{thm:anchor} lets the number $m_j$ of blocks per scale grow.
The last reading of the first block at each of the preceding $n-1$ scales
supplies a distant interpolation node. After correcting for the known
commands, an error in the slope or any higher coefficient becomes small
on the short steering interval. The error in the latest position remains.
Once the longer fit exists, use the local one only if the two agree closely. Extrapolation can amplify a small disagreement. The factor $\sigma_n$ allows for the largest amplification in the next block.

What prevents a larger excursion between readings? For a constant offset
the fraction of the move completed after $\theta$ slots is the probability
that the sum of $n$ independent uniform $[0,1]$ variables is at most
$\theta$. It increases from zero to one. For two integrators the two
accelerations for this offset are equal and opposite.
Halfway through steering the position is
$-(E_{\rm previous}+E_{\rm current})/2+o(1)$.
Even opposite errors of size $\ep$ give a midpoint tending to zero.
For every order the whole arc is a convex combination of the two
negated errors up to $o(1)$. This is why a single controller can attain
the asymptotic bound $\ep$.

\subsection{How does a controller recognize its own pulse?}\label{g:pulse}
Consider the last line of the constant-delay experiment in Section~\ref{sec:joint-numeric}. A double integrator moving freely draws a straight line. The second difference of three equally spaced positions removes this line, including its unknown slope. On the pulse the acceleration is $128$, so three points one second apart on that parabola have second difference $128$. During an ordinary correction the acceleration has magnitude at most $32$. A threshold of $64$ separates the two.

The pulse occupies $[1,4)$ but reaches the sensor on $[101.25,104.25)$. The three readings at $101,102,103$ refer to the true times $0.75,1.75,2.75$. Their values are $1.5,35.5,193.5$. Already $193.5-2(35.5)+1.5=124>64$. The proof allows one more tick, since $102,103,104$ are guaranteed to lie inside the delayed pulse. The controller has learned enough to start again without computing the value $100.25$ of the delay.

Why keep testing after a row of zeros? It might come from the history before the first command. Why does noise eventually cease to cause restarts? At scale $B$ the pulse produces a difference of order $B^n$. Over the initial part of the episode the error due to bounded ages grows at most as $B^{n-1}$. Later, the memory correction keeps position bounded independently of $B$. Each estimate covers the part of the motion where the other would be too weak.

\subsection{Why return along the same curve?}\label{g:soft}
For a double integrator at rest, accelerate at $x/9$ for nine seconds and decelerate at the same rate for nine more. The velocity is again zero, but the position has increased by $9x$. Applying the opposite pair brings the particle back. With an initial velocity the identical calculation describes the displacement from the unforced straight line. The four holds add no permanent displacement or velocity.

Start at $B=3$ as in Section~\ref{sec:soft-numeric}. With delay $100.25$, the readings at times $102,105,108$ come from $1.75,4.75,7.75$. The first is taken before the acceleration. The other two add the displacements from $1.75$ and $4.75$ seconds of acceleration. In units of $x$ the readings are
\[
 1,\qquad 1+49/288,\qquad 1+361/288 .
\]
Thus the second difference is $263x/288$. At $x=10^{-9}$ it still exceeds the threshold $x/2$ by the same factor. A fixed absolute noise level need not shrink along with $x$. Repeated tests then double the displacement scale until the noise can no longer force a restart, unless the tests have already stopped.

The alarm at $108$ tells us that an old part of the motion is still visible. For a numerical value of the delay we use the other end of the pulse. For instance, take the same first probe and $\tau=2.25$. At $39$ we see the position $2.25$ seconds before the return, with excess $r_0=(x/9)(2.25)^2/2=9x/32$ over the fitted straight line. The later residuals vanish. We read off $\sqrt{2r_0/(x/9)}=2.25$. Reducing $x$ cancels out of the quotient. A fixed measurement error would not cancel. At order two, a tenfold improvement in the guaranteed resolution at fixed amplitude requires a hundredfold reduction of the error bound. At order $n$ the corresponding factor is $10^n$.

The two areas explain the choice of duration. In units of $B$ and of the outward displacement, a leg with $m=3$ has $A_e=3$ and $A_u=2/3$. With $m=4$ the areas are $4$ and $1/2$. At unit weight the saved command area is too small to pay for the extra error area. Increasing the duration also reduces the measured difference, by a factor $9/16$ for a fixed displacement. Both comparisons favour $m=3$.

\subsection{Why does a longer wait favour a faster move?}\label{g:whole}
Imagine two particles at rest at opposite ends of the interval. Until a reading is known to come from the experiment, the same history can be shown to both. Any early displacement helps one at the expense of the other. Subtract their motions and divide by two. All the early commands disappear. What remains is exactly a trajectory that waited. This is the reason for Theorem~\ref{thm:blind}.

Once the wait is over it is tempting to forget it. Let $A$ be the remaining absolute error area. In the squared criterion
\[
 (wx+A)^2+\lambda V^2=(wx)^2+2wxA+A^2+\lambda V^2
\]
the first term is fixed, but the second increases the value of every unit of area saved during the move. With $x=c=1$ and $\lambda=16$ the best speeds for waits of $0,3,12$ holds are respectively $1/4,1/3,1/2$, repeated four, three and two times. To check these speeds, substitute $(k,\theta)=(4,1/10),(3,19/45),(2,37/54)$ into \eqref{eq:flat-weight}. The force limit stays fixed, but each unit of error area saved is worth more after a longer wait.

Why can crossing zero help? A small increase in the first acceleration saves area where the position is still positive. A short reversal at the end pays back some of that saving. With just one positive speed knot the net first-order saving is two thirds of the increment, whereas the absolute input area increases by four times that increment. If $x<c$, equating the two weighted effects gives the first line of \eqref{eq:threshold}. At $x=c$ there is no room to increase the first acceleration. Just above $c$ one can instead increase the second velocity, now at a cost of two units of input area per unit increment. This accounts for the discontinuity at the cap. To see why no more elaborate motion can do better above it, imagine charging for each velocity knot according to when it occurs. After rest we can choose how to continue these charges because the reference trajectory incurs zero further cost. The bounded continuation in Theorem~\ref{thm:plateau} covers a competitor that continues for any number of extra holds.

For a moving initial state the two-particle argument still gives a lower bound. Waiting now allows the particles to drift. Here the returning probe has a different purpose. A failed trial must leave no forced motion behind. Otherwise a fabricated history could make the next trial spend most of its effort correcting the last one. Recording the input moments lets the controller remove exactly the motion it created.

\begin{center}
\begin{tikzpicture}[x=4.4cm,y=2.1cm,>=Stealth,font=\small]
\fill[sea!8] (0,1/3) -- (1,1/3) -- (1,2/3) -- (2,1.5) -- (2,1.8) -- (0,1.8) -- cycle;
\draw[ink,->] (0,0)--(2.23,0) node[right] {$x/c$};
\draw[ink,->] (0,0)--(0,1.98) node[above] {$\lambda$};
\foreach \x/\v in {0.5/{1/2},1/1,1.5/{3/2},2/2}
 \draw[ink] (\x,0.035)--(\x,-0.035) node[below] {$\v$};
\foreach \y/\v in {0.33333/{1/3},0.66667/{2/3},1.5/{3/2}}{
 \draw[ink] (0.012,\y)--(-0.012,\y) node[left] {$\v$};
 \draw[ink!20,densely dotted] (0,\y)--(2,\y);}
\draw[sea,very thick] (0,1/3)--(1,1/3) (1,2/3)--(2,1.5);

\foreach \x in {1,2}{
 \draw[sea,dashed] (\x,0)--(\x,{(5*\x-1)/6});
 \fill[sea] (\x,0) circle[radius=3pt];}
\foreach \x/\y in {0/0.33333,1/0.33333,1/0.66667,2/1.5}
 \draw[sea,thick,fill=white] (\x,\y) circle[radius=2.6pt];
\node[ink,align=center] at (.67,1.18) {A monotone motion\\attains the minimum};
\node[ink,align=center] at (1.53,.47) {A reversal\\saves cost};
\end{tikzpicture}

\parbox{.88\linewidth}{\small\color{ink}Critical weight for three waiting holds. The solid segments and filled points give the least weight admitting a monotone minimizer. An open circle marks an excluded limiting value. At both marked distances a monotone optimum exists for every nonnegative weight.}
\end{center}

\subsection{How can a monotone optimum disappear and return?}\label{g:all-x}
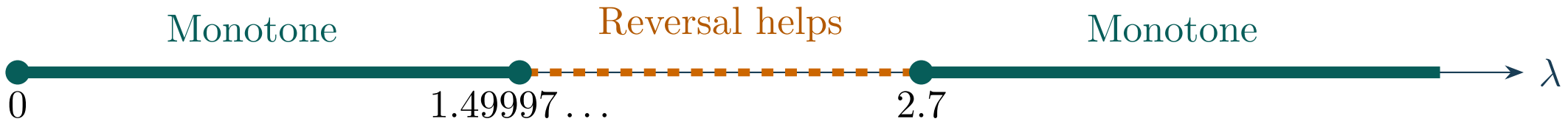
\begin{figure}[H]\centering
\begin{tikzpicture}[x=3cm,y=1cm,>=Stealth,font=\small]
\draw[ink,->] (0,0)--(4.5,0) node[right] {$\lambda$};
\draw[sea,line width=3pt] (0,0)--(1.499973,0) (2.7,0)--(4.25,0);
\draw[orange!80!black,line width=2pt,dashed] (1.52,0)--(2.68,0);
\foreach \x in {0,1.499973,2.7} \fill[sea] (\x,0) circle[radius=3.1pt];
\node[below] at (0,-.045) {$0$};
\node[below] at (1.5,-.045) {$1.49997\ldots$};
\node[below] at (2.7,-.045) {$2.7$};
\node[above,sea] at (.7,.14) {Monotone};
\node[above,orange!70!black] at (2.1,.14) {Reversal helps};
\node[above,sea] at (3.45,.14) {Monotone};
\end{tikzpicture}
\caption{At $x=4c$ and $w=0$ both endpoints belong to the monotone region. A monotone optimum continues to exist for all weights to the right.}\label{fig:weights}
\end{figure}

Consider the four-unit move. When effort is cheap, the fastest monotone path uses the successive speeds $1,2,1$. It accelerates as hard as possible and then brakes as hard as possible. A small increase of speed at the wrong instant would violate the acceleration bound. When effort is very expensive, coasting avoids repeated changes in speed. In between, the fastest admissible move has already given way to one with spare acceleration, but effort is still cheap enough for a short reversal to pay. Figure~\ref{fig:weights} shows the resulting gap.

Keep the weight at three and let the announced delay bound grow. The admissible intervals in \eqref{eq:disconnected} move to the right in steps. At first the weight lies in the upper interval. After one or two waiting holds it is in the gap. After three it is in the lower interval. A longer wait adds the same area $wx$ to every plan, but the square of the area gives more weight to any saving in subsequent tracking error. Monotonicity returns even as the best cost increases. The bound announced to the controller is what matters here. The actual delay can be any constant within it.

How do we know that another ten or a thousand holds would not help? At a moving point the absolute error has a fixed sign. At rest we are free to choose a multiplier between $-1$ and $1$. Think of the resulting $Y_j$ as the successive averages of a curve whose curvature is limited. The optimality proof must keep every average between zero and $s$. For a fixed first lower bound, placing the required mass as early as possible minimizes all later averages, by the bathtub principle in the proof of Theorem~\ref{thm:strip}. For $s\ge2/3$ we can then adjust the switch if needed and use a four-step continuation that keeps the subsequent averages in an interval of width $2/3$ indefinitely. Checking only the first few extra holds becomes a proof for all future times. At smaller widths the geometry of the saturated increments leaves just five distances above $2c$ to consider.

\subsection{Why can the best motion keep crossing zero?}\label{g:signed}
Imagine that a motion has just reached rest. Change the speed one knot before arrival by a small amount and make the opposite change at the arrival knot. A final hold restores rest. The two changes cancel in total displacement. The effect on position is spread over three holds. Two thirds of its area falls on the middle hold, where the original error has a known sign. Even if both neighbours work against us, one third of the area remains as a gain. The largest possible increase in effort is four times the speed change. This explains the price $1/12$.

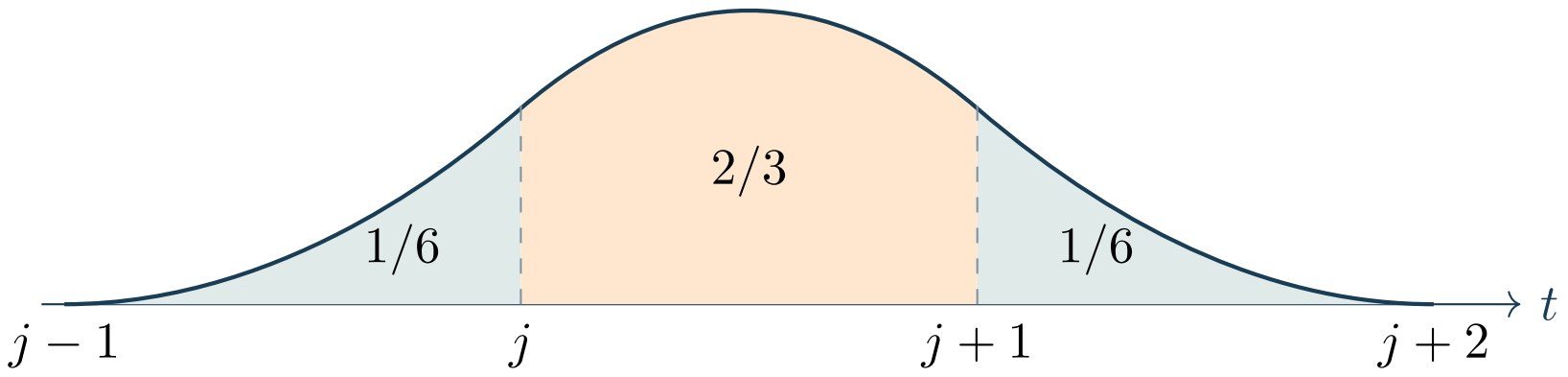
\begin{figure}[H]\centering
\begin{tikzpicture}[x=3.15cm,y=2.7cm,font=\small]
\draw[ink,->] (-.05,0)--(3.19,0) node[right] {$t$};
\fill[sea!13] (0,0) parabola (1,.5) --(1,0) --cycle;
\fill[orange!19] (1,0)--(1,.5) .. controls (1.33333,.83333) and (1.66667,.83333) .. (2,.5)--(2,0)--cycle;
\fill[sea!13] (2,0)--(2,.5) parabola bend (3,0) (3,0)--cycle;
\draw[thick,ink] (0,0) parabola (1,.5) .. controls (1.33333,.83333) and (1.66667,.83333) .. (2,.5) ..controls (2.33333,.16667) and (2.66667,0).. (3,0);
\foreach \x in {1,2}\draw[dashed,ink!55] (\x,0)--(\x,.54);
\foreach \x/\lab in {0/{j-1},1/j,2/{j+1},3/{j+2}} \node[below] at (\x,0) {$\lab$};
\node at (.74,.14) {$1/6$};\node at (1.5,.34) {$2/3$};\node at (2.26,.14) {$1/6$};
\end{tikzpicture}
\caption{The three areas of a position perturbation with zero terminal displacement and velocity. The middle area exceeds the sum of the two outer areas.}\label{fig:bump}
\end{figure}

A small acceleration reserve makes the argument repeatable. Each new final approach offers another saving. The optimum then has smaller and smaller corrections without a last one. At the critical price even a test based on a very small tolerance can be misleading. The ratio of successive speed magnitudes falls like $1/(4j^2)$, but every speed is still nonzero.

Why does the constant in Corollary~\ref{cor:levels} involve $\pi$? For a price excess $\delta$, each late step removes about $4\delta+2a^2$ from the remaining phase deficit $a$. Measuring progress by $\arctan(a/\sqrt{2\delta})$ makes the steps almost equal, each of size $\sqrt{8\delta}$. The first contact covers an angle tending to $\pi/2$. Squaring gives $\pi^2/32$ for the price. The weight in the original norm has a different scale, set by the derivative in \eqref{eq:lambda-phase}.

The four-unit example explains how the process can stop. In the optimal seven-hold path the fourth acceleration is already at its limit. The supporting prices show that no extension can improve the cost. At a much larger displacement even the last acceleration can be saturated, as it is in the twenty-hold example in Section~\ref{sec:signed-num}. The presence of overshoot alone does not determine the number of reversals.

\paragraph{How can equal leading constants conceal different thresholds?}
Imagine recording the fraction of the $j$ events already completed. In the slow part of a quadratic passage a small interval $dx$ costs about $dx/(4p+2x^2)$ steps. Scale $x$ by $\sqrt{2p}$ and the new length element is proportional to $dt/(1+t^2)$. For the spline, a rest-to-rest move of width $\ell$ at nearly constant acceleration magnitude $g$ covers $g\ell^2/4$. Covering $2K$ therefore uses $\ell\sqrt g\simeq\sqrt{8K}$. The count measures length in units of $\sqrt g\,dt$. Equating these two densities and fixing $g(0)=1$ gives $g_\circ$.

In this coordinate the whole half-line has length $\pi/2$. Dividing it into $j$ equal parts and squaring one part gives $8p\simeq(\pi/(2j))^2$. The next term remembers how each part was traversed. A symmetric spline arc loses its first-order error by cancellation about the midpoint. The discrete quadratic map takes each step from its left endpoint. MIACE also samples neighbouring phases, which cancels only part of that bias. The residual errors accumulate logarithmically in \eqref{eq:shift}. Section~\ref{sec:pass-ex} shows how to measure them.

\clearpage

\section{Proofs for bounded regulation, settling time and noise}\label{app:details}

The proofs follow Sections~\ref{sec:law}--\ref{sec:noise}. Appendix~\ref{guide} illustrates the same calculations with worked examples. In this and the following appendices the notation is local to the result cited in each proof.

\subsection{Steering and permanent admission}

\proofanchor{arg:steer}
\begin{proof}[Proof of Lemma~\ref{steer}]
By the shifted-power basis theorem \citep[Proposition~1.1 in the preprint, recorded as folklore]{Koiran2018}, the expansion $-r=\sum_l b_l(X-w_l)^n$ exists and is unique for distinct nodes in any order. Its coefficients satisfy \eqref{mom}, with $\sum_l b_l=0$ at $k=0$. Passing to consecutive differences therefore gives the hold coordinates $a_i/n!=\sum_{l\le i}b_l$. For the Vandermonde determinant and Lagrange interpolation see \citet[(1.3.13), (3.3.1)--(3.3.2)]{DLMF21}.
\end{proof}

\proofanchor{arg:one}
\begin{proof}[Proof of Lemma~\ref{one}]
For $|x|,|y|\le R$, the monomial difference identity gives
\[
 |p(x)|\le R^n\mass{p},\qquad
 |p(x)-p(y)|\le n R^n\mass{p}|x-y|.
\]
Apply the first inequality to \eqref{qualified} and expand $Fr_j$ in the cardinal basis. The applied vector is bounded by the same estimate, including when it vanishes. The free term in \eqref{trace} is bounded by $n!R^n A_j$, and each difference of positive powers by $R^n$. This proves the trace estimate. At the nodes the data differ from $p_j(v_i)$ by at most $nR^n A_jD/L_j+\ep$. Interpolating this difference and dilating the result proves \eqref{pert}. The last claim follows by dilating each monomial.
\end{proof}

\proofanchor{arg:adm}
\begin{proof}[Proof of Theorem~\ref{adm}]
Set $b_j=A_j/S_j$. For any readings the bound $\|c_j\|_\infty\le QS_j$ and \eqref{update} imply
\begin{equation}\label{prefix}
 b_{j+1}\le\tfrac12 b_j+GQ,\qquad
 b_j\le 2^{-j}A_0/H^n+2GQ .
\end{equation}
Here the factor $1/2$ is the ratio $2^{n-1}/2^n$. For $j\ge J$ the multiplier of $A_j$ in \eqref{pert} is at most $1/2$. Consequently both decisions satisfy
\[
 b_{j+1}\le b_j/2+\Lambda\ep/S_j,\qquad
 \ep/S_{j+1}\le\ep/(2S_j).
\]
It follows by addition that $V_j=b_j+(4\Lambda+1)\ep/S_j$ satisfies $V_{j+1}\le(3/4)V_j$. Indeed, the difference between the right side and the resulting upper bound is $(b_j+\ep/S_j)/4$. Since $V_J\le V$, all $j\ge J+m$ satisfy
\[
 \|Fr_j\|_\infty/S_j\le M(b_j+\ep/S_j)\le M(3/4)^{j-J}V\le Q .
\]
The proof used the estimate for both decisions before drawing a conclusion about either one.
\end{proof}

\subsection{Exact rest, changing delays and stability}

\proofanchor{arg:rest}
\begin{proof}[Proof of Theorem~\ref{rest}]
Write $\delta_j=d_j/L_j$. Interpolation in \eqref{qualified} recovers $p_j(X-\delta_j)$ exactly. Hence on every accepted qualified stage
\[
 p_{j+1}(X)=p_j(2X)-p_j(2X-\delta_j).
\]
The degree drop in \eqref{eq:common-sweep} applies separately at each stage, even when the common shift changes between stages. A nonzero constant goes to zero and the zero polynomial stays zero. A rejection merely dilates the polynomial, so any $n$ qualified acceptances suffice once the common-delay condition holds. Theorem~\ref{adm} supplies $n$ consecutive ones. Starting at the next boundary all used readings come from the current free interval and the entire trajectory then vanishes. Clearing the registers at stage boundaries and waiting a further $D$ proves the history claim. Finally $L_J\le2(H+D_*)$ by minimality, which gives \eqref{deadline}.
\end{proof}

\begin{proofpic}{Why three corrections suffice for a quadratic free motion}{Take $p_0(X)=X^2$ and let $\delta_0=1/2$ and $\delta_1=1/4$. Each new polynomial is the difference of two translates of the same polynomial. Their highest powers cancel. Once the residual is constant, any common shift gives exact rest.}
\label{viz:k4520}\begin{tikzpicture}[x=1cm,y=1cm,font=\footnotesize,>=Stealth]
 \foreach \i/\str in {0/{X^2},1/{2X-1/4},2/{1/2},3/{0}}{
  \begin{scope}[xshift=\i*3.93cm]
   \draw[slate!75,->] (-.10,0)--(2.93,0) node[right] {$X$};
   \draw[slate!75,->] (0,-.41)--(0,1.91);
   \node[ink] at (1.39,-.77) {$p_{\i}(X)=\str$};
   \ifcase\i
   \draw[ink,very thick,domain=0:1,samples=35] plot ({2.6*\x},{1.0*\x*\x});
   \or\draw[ink,very thick] (0,-.25)--(2.6,1.75);
   \or\draw[ink,very thick] (0,.5)--(2.6,.5);
   \or\draw[ink,very thick] (0,0)--(2.6,0);
   \fi
  \end{scope}
 }
 \foreach \i/\lab in {0/{1/2},1/{1/4},2/{\delta_2}}{
  \draw[sea,->,thick] ({2.86+\i*3.93},1.20)--({3.66+\i*3.93},1.20) node[midway,above] {$\lab$};
 }
\end{tikzpicture}
\end{proofpic}

\proofanchor{arg:jitter}
\begin{proof}[Proof of Theorem~\ref{jitter}]
After $\eta_j\le1$ the readings are all from the current free interval,
and Lemma~\ref{one} uses only the local bound $\eta_j$ in place of
$D/L_j$. Once $B\eta_j\le1/2$ throughout the tail, the proof of
Theorem~\ref{adm} applies from that index. With exact readings,
multiplication of \eqref{pert} gives the stated product, hence
\eqref{speed} for bounded ages. With exact readings and any $a\ge0$, eventually
$2^a B\eta_j\le1/2$, so $L_j^a A_j\to0$.
With noise, $A_{j+1}\le A_j/2+\Lambda\ep$ first gives boundedness and
then $B\eta_j A_j\to0$. This gives \eqref{tail}. Since $t\le R L_j$,
the scaled trace estimate in Lemma~\ref{one} gives
$t^r |y^{(r)}(t)|\le R^rP(A_j+\ep)$ on every sufficiently late stage. Take the upper limit and use \eqref{gate} for the command.
\end{proof}

\proofanchor{arg:sharp}
\begin{proof}[Proof of Proposition~\ref{sharp}]
Here $\eta_j=O(2^{-(1-\alpha)j})$. The product in Theorem~\ref{jitter} gives
$\log A_j\le-(1-\alpha)j^2(\log 2)/2+O(j)$.
Use Lemma~\ref{one} and $\log(t/H)=j\log2+O(1)$ on stage $j$.

Take $d>0$ with $2d\le H$ and $d\max_i v_i\le H\min(1,C)$.
Use $d_{j,i}=d\,2^{\alpha j}v_i$ and zero age at unused ticks.
These ages satisfy the bound since $1+t/H\ge2^j$ at the readings.
For $p_j(X)=c_jX$, the fit is $c_j(1-d\,2^{\alpha j}/L_j)X$.
Taking $c_0>0$ with $c_0\|FX\|_\infty\le QH^n$ gives acceptance
by induction, since
\[
 c_j=c_0(2d/H)^j2^{-(1-\alpha)j(j-1)/2}
\]
is nonincreasing. Now $y(t_j)=Tc_j$ gives equality.
\end{proof}

\proofanchor{arg:small}
\begin{proof}[Proof of Proposition~\ref{small}]
For $j<J$ put $E_j=W^j E_0$. Inductively $A_j+\ep\le E_j$. An emission in the prehistory, the current free interval or an earlier stage gives $|z_{j,i}|\le R^n E_j$. In the third case use the previous stage bounds $P E_k+\ep\le W E_k\le E_j$ for $k<j$. Thus even before the test the proposed commands have normalized magnitude at most $ME_j\le ME\le QH^n\le QL_j^n$. The stage is accepted and the scaled trace is bounded by $P E_j$. Equation~\eqref{update} gives $A_{j+1}\le2^{n-1}(1+2GM)E_j$, closing the induction. At $J$ we have $A_J+\ep\le W^J E_0$. Whenever $A_j+\ep\le E$ at $j\ge J$, the test succeeds and
\[
 A_{j+1}+\ep\le (A_j+\ep)/2+(\Lambda+1/2)\ep\le E
\]
because $E\ge(1+2\Lambda)\ep$. The scaled trace bound and $L_j\ge H$ finish the proof. The change between the initial derivatives and the coefficients of $p_0$ is an invertible linear map for fixed $H$.
\end{proof}

\subsection{Information from delayed positions}

\proofanchor{arg:limits}
\begin{proof}[Proof of Proposition~\ref{limits}]
Take two plants with initial positions $a$ and $-a$, $a>0$, all higher derivatives zero and zero prehistories. All measurements before $D$ are identical. The inputs coincide up to that time and the positions at $D$ still differ by $2a$, since a command at $D$ cannot change position instantaneously. In one experiment the position at $D$ has magnitude at least $a$. It occurs in the delayed output at $2D$. This proves the claimed order even along the subfamily $D/H\in\mathbb N$.

For the noise bound we adapt the indistinguishable-data argument of \citet[Lemma~11 in the preprint]{FoucartLiao} to the closed loop. Take initial positions $\ep$ and $-\ep$ and sensor biases $-\ep$ and $\ep$, respectively. With zero delay their observation records coincide by induction and the true positions differ by $2\ep$ forever. At each grid time one magnitude is at least $\ep$, so one fixed experiment has this property infinitely often.
\end{proof}

\begin{proofpic}{A single record can describe two different motions}{For opposite constant biases the controller sees the middle curve in both experiments. Whatever the common input does, the true positions stay $2\varepsilon$ apart. At each instant at least one absolute error is at least $\varepsilon$.}
\label{viz:k4571}\begin{tikzpicture}[x=1cm,y=1cm,font=\footnotesize,>=Stealth]
 \draw[slate,->] (.64,0)--(11.13,0) node[right] {$t$};
 \draw[slate,->] (.64,-1.51)--(.64,1.77);
 \foreach \y/\col in {1/sea,-1/rust}{
   \draw[very thick,\col,domain=0:10,samples=61] plot ({.64+\x},{\y+.48*(1-cos(36*\x))*.5});
   \node[\col,left] at (.59,\y) {$\ifnum\y<0-\fi\varepsilon$};
 }
 \draw[ink,dashed,thick,domain=0:10,samples=61] plot ({.64+\x},{.48*(1-cos(36*\x))*.5});
 \draw[ink,thin,<->] (4.54,.425)--(4.54,1.425) node[midway,left] {$\varepsilon$};
 \draw[ink,thin,<->] (4.54,-.575)--(4.54,.425) node[midway,left] {$\varepsilon$};
 \node[sea,anchor=west] at (11.56,1) {$y_+=z+\varepsilon$};
 \node[ink,anchor=west] at (11.56,0) {reading $z$};
 \node[rust,anchor=west] at (11.56,-1) {$y_-=z-\varepsilon$};
\end{tikzpicture}
\end{proofpic}

\subsection{The information and braking bounds}\label{proof:cor:deadline-scale}
\proofanchor{arg:4524}
\begin{proof}[Proof of Corollary~\ref{cor:deadline-scale}]
For the two lower bounds take delay $D$, identical prehistories and
opposite free outputs $\pm p$. Until their records differ both plants
receive identical commands. Here $\tau$ denotes a time up to which the two records agree, excluding that time itself. If no record distinguishes the plants before $\tau$, then from $\tau$ onward the half-difference has free output $p(\tau+s)$ and forcing
$w(s)=K(u_+-u_-)(\tau+s)/2$, with $|w|\le Q$. If both are at
permanent rest by $\tau+L$, cancellation of the final free polynomial
requires
\begin{equation*}
 \int_0^L(-s)^k w(s)\,ds=-k!\,p^{(n-1-k)}(\tau),
 \qquad 0\le k<n .
\end{equation*}
Indeed expand the kernel $(x-s)^{n-1}/(n-1)!$ at $x=0$ in the
continuation for $x\ge L$. The onset of permanent rest is a grid
point, since rest inside a hold forces zero input on the entire hold
and hence rest from its left endpoint.

First take $\tau=t_d$, $p^{(n-1)}(0)=QR_0$ and, for $n\ge2$,
$p^{(n-2)}(0)=QR_0^2$, with all lower derivatives zero. Put $v=w/Q$.
The zeroth moment gives $\int_0^L v=-R_0$, hence $L\ge\ell_1$.
For $n\ge2$ the last two coordinates of the half-difference, divided by $Q$, form a double integrator starting at $(X_0,R_0)$ with $X_0=R_0^2+t_dR_0$. Even with arbitrary measurable $|v|\le1$, its minimum time to the origin is $R_0+2\sqrt{X_0+R_0^2/2}=\ell_n$ by \citet[Theorem~1, (18), (23)]{RomanoCurti2019}, also \citet[(113)]{RomanoCurti2020}.

On the grid put $m=L/H$, $i=\lfloor(L+R_0)/(2H)\rfloor$, $\xi=(L+R_0)/2-iH$ and $d=(i+1/2)H$. Since $L>R_0$, $0\le i<m$. The moments $(-R_0,X_0)$ have generators $H(1,(k+1/2)H)$ for $0\le k<m$. In direction $(-d,1)$ the support bound \citep[Theorem~7]{AlthoffStursbergBuss2010} gives
\[
 X_0+dR_0=\int_0^L(s-d)v(s)\,ds\le H^2\sum_{k=0}^{m-1}|k-i|=\frac{d^2+(L-d)^2}{2}-\frac{H^2}{4}.
\]
The sum is zero for a single hold. Thus $(L-R_0)^2\ge6R_0^2+4R_0t_d+4\xi(H-\xi)$, including $\xi=0$.

For the sampling bound take $n\ge2$ and
$p(t)=a\prod_{i=0}^{n-2}(t-t_d+D-iH)$ with $a>0$ small enough
for \eqref{eq:time-radius}. The first $n-1$ nonnegative emission
times are its roots, so $\tau=t_d+(n-1)H$. All derivatives of $p$
through order $n-1$ are positive at $\tau$. If $L=(n-1)H$ sufficed,
every displayed moment of $w$ would be negative. Yet
$(-1)^{n-1}\frac{d}{ds}\prod_{i=0}^{n-1}(s-iH)$ is a positive
combination of $(-s)^k$, $0\le k<n$, and its integral against $w$
is zero since $w$ is constant between consecutive nodes. Thus at
least $n$ further holds are required.

For the upper bound let $j_0$ be the first stage with
\[
 L=L_{j_0}\ge\max\{D,2BD,R_0,(\ep/Q)^{1/n}\}.
\]
In particular $t_{j_0}\le TL$. For a single chain with $Ku\in[-Q,Q]$, the support formula of \citet[Theorem~1, (14) in the preprint]{Haddad2022} in the two signed coordinate directions bounds the input contribution to $y^{(r)}(t)$ by $Qt^{n-r}/(n-r)!$. Combining this with the free motion from \eqref{eq:time-radius} and $R_0\le L$ gives
\[
 |y^{(r)}(t_{j_0})|\le Q L^{n-r}\sum_{i=0}^{n-r}\frac{T^i}{i!}.
\]
This estimate uses only the cap before $j_0$. Expanding the free polynomial about $X=T$ now gives
\[
 b_{j_0}\le Q C'_n,\qquad
 C'_n=\sum_{r=0}^{n-1}\frac{(1+T)^r}{r!}
                 \sum_{i=0}^{n-r}\frac{T^i}{i!}.
\]
Consequently $V_{j_0}\le Q(C'_n+4\Lambda+1)$ in the proof of Theorem~\ref{adm}. Choose $m_n\ge0$ integral with $M(3/4)^{m_n}(C'_n+4\Lambda+1)\le1$. From $j_0+m_n$ onward every proposal is accepted. With exact common-delay data, Theorem~\ref{rest} then needs at most $n$ more stages and a final wait of $D$ to clear the history. Since
\[
 L_{j_0}\le 2\max\{H,D,2BD,R_0,(\ep/Q)^{1/n}\},
 \qquad t_{j_0+m_n+n}\le T2^{m_n+n}L_{j_0},
\]
both upper bounds follow with $C_n=2T2^{m_n+n}(1+2B)+1$. The lower bound is at least $(H+D+R_0)/2$, so the order is sharp.

To see attainment, observe that permanent plant rest starts at a grid point. If it starts inside a hold, the constant command must be zero and the state must already be zero at the start of that hold. A law with finite worst time thus has a largest settling time in ticks. The upper bound supplies one such law, so the set of attainable integer deadlines has a least element. This argument selects a law separately for each set of parameters.
\end{proof}

When the exact constant delay is supplied to the controller, the sampling bound is attained for all
sufficiently small $R_0$. Keep the input zero until the $n$th genuine
reading, reconstruct the free polynomial at its known emission times
and use Lemma~\ref{steer} for the next $n$ holds. The command vector
is linear in the initial state, so it fits the cap on a sufficiently
small box for fixed $D,H,K,U$.

\phantomsection\label{proof:cor:two-ticks}
\proofanchor{arg:4585}
\begin{proof}[Proof of Corollary~\ref{cor:two-ticks}]
The lower bound follows from \eqref{eq:sharp-scale}. Set $x=y(0)/(QH^2)$ and $v=y'(0)/(QH)$, so $|x|\le r^2$
and $|v|\le r$. In coordinates $(x_1,x_2)=(x-v/2,v)$, apply \citet[(2.12), (2.15)--(2.16)]{Gao2004} with unit step and unit acceleration bound. For normalized holds $a_j=u_j/U\in[-1,1]$ this gives
$\sum_{j=0}^M a_j=-v$ and $\sum_{j=0}^M(j+1/2)a_j=x$.
Only $x$ is known at the first command. At the next tick the velocity
is recovered exactly from $y(H)/(QH^2)=x+v+a_0/2$.
The remaining holds generate the planar zonotope with generators
$g_j=(1,j+1/2)$, $1\le j\le M$. Their directions are distinct.
The halfspace formula of \citet[Theorem~7]{AlthoffStursbergBuss2010}
with unnormalized normals $\pm(-i-1/2,1)$ gives
\[
 |x+(i+\tfrac12)v+i a_0|\le\sum_{j=1}^M|j-i|.
\]
For $x=r^2$ the same $a_0=s$ must work for both $v=\pm r$. Taking the larger of the two left hand sides and summing the two arithmetic progressions on the right gives the stated inequalities. Conversely $a_0=s x/r^2$ satisfies the
inequalities for the whole box. Choose feasible remaining commands
after the next reading and set the input to zero thereafter.
Use zero at any decision for which the data lie outside the design box.

Leave the input at zero until the second reading. For $s=0$ and $M=k+1$, four times the difference between the right and left sides of the $i$th inequality is
\[
 (2i-k-2-r)^2+(k-r)^2-6r^2+2(k-3r).
\]
Since $k-r\ge\sqrt6\,r>2r$, this is nonnegative for every $i$. Thus $k+2$ holds suffice. At $r=23/20$ the failure for five holds excludes every shorter time as well, since we can always add zero commands after coming to rest.
\end{proof}

\subsection{Independent changes of sample age}

\proofanchor{arg:imposs}
\begin{proof}[Proof of Theorem~\ref{imposs}]
Measure time in units of $H$ and put $J_k=k-I_k/H\subset(k-1,k)$. Give the controller the reading zero at time zero. Consider initial position zero, unknown velocity $v\in(1,2)$ in these units and all higher derivatives zero. Begin with a closed nondegenerate interval $V_0\subset(1,2)$.

Suppose the readings through time $k$ have been chosen so that every $v\in V_k$ is consistent with the record. The input through the next hold is fixed by that record. For $t\in J_{k+1}$ the position is
\[
 y_v(t)=vt+g_k(t),
\]
where $g_k$ is continuous and independent of $v$ because all forced responses are identical. Choose $s<t$ inside this open interval. The equality $vs+g_k(s)=vt+g_k(t)$ holds for at most one velocity. Choose an interior velocity avoiding it, and select a nonzero number strictly between the two resulting outputs. The strict inequalities persist on some closed nondegenerate subinterval $V_{k+1}\subset V_k$. By continuity in time the chosen number is an attainable reading for every velocity in this subinterval. Record it at $k+1$.

The nested intervals have a common velocity. For this single velocity choose, at each step, one of the emission times already shown to exist. The trajectory generates precisely the chosen record, since every command depends only on its prefix. Every positive-index reading is nonzero and the emission times tend to infinity. Thus no finite time of permanent rest exists for this experiment.
\end{proof}

\subsection{A sharp gain from two observation windows}

\proofanchor{arg:gain}
\begin{proof}[Proof of Theorem~\ref{gain}]
Since $r_j=p_j+\cI f_j$, acceptance gives $p_{j+1}=-\mathcal D\cI f_j$. Thus for two successive accepted stages the position throughout the second is exactly $\Phi_X(f_j,f_{j+1})$. This is an identity even if the delays affect both effective errors. By Theorem~\ref{adm}, it applies eventually to every consecutive pair. Given $\rho>0$, the two vectors then have all coordinates bounded by $\ep+\rho$. At each phase $X$ the induced infinity norm of the row $\Phi_X$ is its absolute row sum $\gamma_n(X)$ \citep[p.~83, after Definition~4.4]{Solomon2015}. Thus $|y|\le\Gamma_n(\ep+\rho)$ eventually. Letting $\rho$ decrease to zero gives the upper bound.

Continuity and compactness give a maximizing $X_*$. Choose each coordinate of $f,g$ to be $\ep$ times the sign of its coefficient in $\Phi_{X_*}$, taking either sign for a zero coefficient. With delay zero, effective errors equal sensor errors exactly. Apply these two vectors alternately, starting from the zero state. The output equals $\Gamma_n\ep$ at phase $X_*$ of every sufficiently late odd stage, since that stage and its predecessor are then both accepted. These times tend to infinity. Zero delay belongs to every allowed interval $[0,D]$.
For $\eta_j\to0$, use Theorem~\ref{jitter} for eventual acceptance and the bound on the effective errors. The same zero-delay experiment belongs to this larger class.
\end{proof}

\proofanchor{arg:double}
\begin{proof}[Proof of Corollary~\ref{double}]
For $n=1$ an accepted qualified hold takes the position from $y$ to $y-(y+e)=-e$. Every later position lies between the negatives of two errors or stays at one of them. Proposition~\ref{limits} gives equality. In particular exact measurements give rest after one accepted qualified stage, including with jitter.

For $n=2$ apply Theorem~\ref{timingpeak} with $T=5$ and $(v_0,v_1,a,b,c)=(6,7,8,9,10)$. Its proof uses only Theorem~\ref{gain} and the two-hold formulas. The readings are one slot apart, each hold lasts one slot and $b+c=19$. Hence \eqref{timingvalue} gives $X_*=8+4/19$ and $\Gamma_2=19+8/19=369/19$. Writing $q=X-8$ on the first hold and $s=10-X$ on the second, we obtain from \eqref{threephases} in Appendix~\ref{proof:timingpeak}
\begin{equation}\label{gain2}
 \gamma_2(X)=
 \begin{cases}
 4X-13,&5\le X\le8,\\
 19+4q-19q^2/2,&8\le X\le9,\\
 7-2s+17s^2/2,&9\le X\le10 .
 \end{cases}
\end{equation}
At zero delay, repeating $(\ep,-\ep)$ in every window attains this profile whenever the current and preceding stages are both accepted.
\end{proof}

\section{Proofs for timing, memory and the returning probe}\label{app:timing}

\subsection{Where the largest error occurs between samples}\label{proof:timingpeak}\label{proof:grid}
Use the two reading times $v_0,v_1$ and switching times $a,b,c=2T$ of Theorem~\ref{timingpeak}. Write $s=v_1-v_0$, $h=b-a$, $k=c-b$ and $S=c-a$.

\proofanchor{arg:4613}
\begin{proof}[Proof of Theorem~\ref{timingpeak}]
Put $P(X)=-(\cI f)(2X)$ and $W(X)=-(\cI g)(X)$ for the previous and current effective errors. The two normalized accelerations steering $P$ to the line $W$ are
\[
 A=-\frac{2(P-W)((b+c)/2)}{hS},\qquad
 B=\frac{2(P-W)((a+b)/2)}{kS}.
\]
This follows either by matching position and slope at $c$ or by Lemma~\ref{steer}. In the first hold the position is $P(X)+A(X-a)^2/2$. In the second it is $W(X)+B(c-X)^2/2$, obtained by integrating backwards from $c$.

To check the signs let $q=X-a$ in the first hold and set $\lambda=q^2/(hS)$. The position there is
\[
 (1-\lambda)P(a)+\bigl(q-(h+k/2)\lambda\bigr)P'
       +\lambda W((b+c)/2).
\]
In the second hold put $\mu=(c-X)^2/(kS)$. The position becomes
\[
 \mu P((a+b)/2)+(1-\mu)W(a)+(X-a-h\mu/2)W'.
\]
All multipliers are nonnegative, since $S\lambda\le q$ and $0\le\mu\le1$. For a unit error box the same choice $f=g=(1,-1)$ maximizes each displayed term. The free segment has the same signs because $2X\ge c>v_1$. Symmetry gives the maximum absolute value. Thus the exact profile is
\begin{equation}\label{threephases}
 \gamma(X)=
 \begin{cases}
 1+2(2X-v_1)/s,&T\le X\le a,\\
 1+2(2X-v_1)/s-(b+c)(X-a)^2/(shS),&a\le X\le b,\\
 1+2(X-v_1)/s+(a+b)(c-X)^2/(skS),&b\le X\le c .
 \end{cases}
\end{equation}
The first arc is increasing. On the first hold the difference $\Gamma-\gamma(X)$ equals $(b+c)(X-X_*)^2/(shS)$, with $a<X_*<b$ since $2S<b+c$. The final arc is convex and $\gamma(c)\le\gamma(a)$ because $c\le2a$. This proves \eqref{timingvalue} by Theorem~\ref{gain}.
\end{proof}

\proofanchor{arg:4642}
\begin{proof}[Proof of Theorem~\ref{grid}]
Subtracting five from \eqref{timingvalue} gives
\[
 \Gamma-5=\frac{4(a-v_1)+2(2v_0-v_1)}{s}+
             \frac{4(b-a)(2T-a)}{s(b+2T)}.
\]
Both terms are strictly positive even without minimum slot widths. With the stated constraints $v_1\le2T-2-\rho$, $s\le T-3-\rho$ and $a-v_1\ge\rho$. The numerator of the first fraction is at least $8+6\rho$. In the second, the numerator is at least eight and $b+2T\le4T-1$. The proposed nodes meet all bounds simultaneously. Equality forces the maximum separation $s$, hence both extreme observation nodes, and both holds of unit duration. The infimum follows by increasing $T$.
\end{proof}

\subsection{Delayed readings and the limiting gain of three}\label{proof:prop:echo}\label{proof:slow}

\proofanchor{arg:three}
\begin{proof}[Proof of Lemma~\ref{three}]
Start at rest with zero delay and repeat the pair $(\ep,-\ep)$. Choose $\ep>0$ small enough to admit the first block. Each accepted correction leaves as its free line the negative of the fitted error line. This line has slope $2\ep/s$ for measurement separation $s$. If there are only finitely many acceptances the last line grows without bound. Otherwise index the accepted stages alone by $j$, with receptions $u_j<v_j$, separation $s_j=v_j-u_j$ and first command at $a_j$. The line persists across all intervening rejections. Immediately before the next accepted block,
\begin{equation}\label{extrapolation}
 \frac{y(a_{j+1})}{\ep}
 =1+2\frac{a_{j+1}-v_j}{s_j}
 \ \ge\ 1+2\frac{s_{j+1}}{s_j}.
\end{equation}
The upper limit of $s_{j+1}/s_j$ is at least one, since eventual contraction by a fixed factor below one would contradict $s_j\ge H$. This proves the claim without any preliminary assumption of permanent admission.
\end{proof}

\proofanchor{arg:4652}
\begin{proof}[Proof of Proposition~\ref{prop:echo}]
Fix the zero-delay experiment in Lemma~\ref{three}. For the next paragraph only, reindex its accepted stages consecutively. Choose $\ep>0$ small enough to admit the first block and satisfy the stated one-sided bound. Finitely many acceptances would leave a line of strictly positive slope at all later stages, contradicting that bound. On the infinite accepted subsequence, \eqref{extrapolation} gives
\[
 s_j\le a_j-a_{j-1}\le a_j-v_{j-1}\le(1+o(1))s_{j-1},
 \qquad s_j=v_j-u_j .
\]
For each fixed $m$, the last $m$ spacings sum to at most $a_j$ and each is at least $(1-o(1))s_j$. Hence $\limsup s_j/a_j\le1/m$. Letting $m$ increase gives $s_j=o(a_j)$ and $a_{j+1}-a_j=o(a_j)$. Every original stage beginning between $a_{j-1}$ and $a_j$ ends by $a_{j+1}$, since the times were fixed in advance. This also covers stages discarded in that experiment. For fixed $k$ the maximum stage length $\Delta$ among stages meeting $[D/5,(k+2)D]$ is therefore $o(D)$ as $D$ increases.

Return to the full original schedule. For a constant positive delay $D$, temporarily apply all proposed commands. Define a linear operator $F_D$ on trajectories extended by zero to negative times. For each stage take the affine fit to $x(u_j-D),x(v_j-D)$ at the reception times. Starting from zero, the two holds of this stage produce the fitted line after $c_j$, with the positive sign. Sum these individual responses to obtain $F_Dx$. Only finitely many contribute on a bounded time interval. If $f$ is the response to the history readings alone, with the controller's actual negative sign, then
\[
 y=f-F_D y=\sum_{r\ge0}(-1)^r F_D^r f .
\]
This sum is locally finite since each application delays the onset by at least $D$.

The operator preserves nonnegative nondecreasing trajectories. Indeed, let the fitted line have value $A\ge0$ at $a_j$ and slope $B\ge0$. For hold lengths $l,m$ the first acceleration is $2[A+(l+m/2)B]/[l(l+m)]$. During the second hold the velocity interpolates linearly from its nonnegative value at the switch to $B$. Each individual response is thus nondecreasing.

Choose $2k+1$ distinct numbers $1/4<\theta_1<\cdots<\theta_{2k+1}<1/2$. In the stage containing $\theta_iD$ prescribe both history readings to be $-1$ and all other history readings zero. For large $D$ these stages are distinct and end before $D$. The resulting history-only response $f_i$ increases from zero to one and stays there. Its prescribed readings are possible since the reception times are distinct and the delay is constant. By induction $F_D^r f_i$, $0\le r\le k$, vanishes before $(r+\theta_i)D-\Delta$ and is strictly positive from
\[
 (r+\theta_i)D+(2r+1)\Delta
\]
onwards. For the upper estimate on the onset, once the delayed trajectory is positive a complete subsequent stage ends within $2\Delta$ and its fitted line is positive there. Monotonicity then keeps the response positive.

Write $f=\sum_i\lambda_i f_i$, $x_r=F_D^r f$, and $R_r=(r+1/2)D+(r+1)\Delta$. Impose the $2k$ homogeneous linear conditions
\[
 x_r(R_r)=x_r'(R_r)=0,\qquad 0\le r<k.
\]
There is a nonzero vector of coefficients. For this vector $x_r$ vanishes from $R_r$ onwards for every $r<k$. Indeed all initial holds end by $R_0$. If $x_r$ vanishes from $R_r$ onwards, every stage with a nonzero reading of its delayed trajectory ends by $R_r+D+\Delta=R_{r+1}$. The two terminal conditions then eliminate the entire remaining affine motion whenever $r+1<k$.

Take the first $i$ with $\lambda_i\ne0$. At $t=(k+\theta_i)D+(2k+1)\Delta$ only its contribution to $x_k$ can be nonzero, and that contribution is nonzero. The later selected stages are separated by fixed positive multiples of $D$, whereas $\Delta=o(D)$. All lower powers have already vanished and all higher powers have yet to begin. Round $t$ up to the grid point $t'=H\lceil t/H\rceil$. The selected response remains nonzero by monotonicity of its unsigned contribution. The extra time is less than $H$, so the same separations hold at $t'$ for large $D$. Thus $y(t')\ne0$ and $kD<t'<(k+1)D$.

Finally multiply the chosen history by a sufficiently small positive scalar. There are finitely many proposals through this time, each linear in the history while all blocks are accepted. Scaling makes every one admissible and the history norm at most one. Induction therefore gives the very same scaled response for the bounded controller, proving the claim.
\end{proof}

\proofanchor{arg:4685}
\begin{proof}[Proof of Theorem~\ref{slow}]
To see the uniform dependence on the data, measure time in units of $H$ and position in units of $QH^2$. Write $Y_j,V_j$ for the resulting position and velocity at stage entry, $B_j=L_j/H$, $d=D/H$, $e=\ep/(QH^2)$ and $A=\max\{1,d,e,|Y_0|,|V_0|\}$. Since $\sum_{i<j}B_i\le 2B_j/(r-1)$, the acceleration cap gives $|V_{j+1}|=O_{N,r}(A)$ whenever $B_j<4A$. At larger scales a rejection preserves the velocity and an acceptance gives
\[
 |V_{j+1}|\le\frac{2(e+d|V_j|)}{NB_j}\le\frac{1+|V_j|}{2}.
\]
Hence $|V_j|=O_{N,r}(A)$ throughout. For $B_j\ge d$ both emissions are in the current free interval. On acceptance at such a stage the terminal position is the negative extrapolated error, of size $O_N(e+d|V_j|)$. On rejection the displacement is at most $(N+4)B_j|V_j|$. At an unqualified stage the cap adds at most $(N+4)^2B_j^2/2$ to this last bound, with $B_j<d$. Summing gives $|Y_j|=O_{N,r}(AB_j)$. Thus the proposed accelerations at qualified stages are $O_{N,r}(A/B_j)$. Take $J$ to be the first index with $r^J\ge c_{N,r}A$ for a sufficiently large $c_{N,r}$. The geometric sum gives $t_{J+2}=O_{N,r}(HA)$, as claimed.

Two successive accepted qualified stages with exact common delays remove the two coefficients of the free line, since the first removes the velocity. For independent delays write $A_j$ for the coefficient mass of the free line in the coordinate $X=t/L_j$. The ratio $L_{j+1}/L_j$ is bounded and tends to $r$, and $t_j/L_j$ is bounded. The two interpolation nodes are separated by $N$ in this coordinate. The fitting errors on acceptance therefore give $A_{j+1}\le C_{N,r}(\ep+A_jD/L_j)$. This first bounds $A_j$ on the tail, then the effective errors by $\ep+o(1)$. For $\ep=0$ the product bound gives superpolynomial decay.

Now use elapsed stage coordinates $x=(t-t_j)/L_j$ and put $q=L_j/L_{j-1}$. In the preceding stage's coordinates the same instant is $N+4+qx$. At the maximizing sign pair the two lines in Theorem~\ref{timingpeak} are therefore
\[
 P(x)=1+2(3+qx)/N,\qquad W(x)=1+2(x-N-1)/N.
\]
The nonnegative weights in its proof still apply. The slope of $P$ is positive, and each argument used for extrapolation is beyond the respective observation pair. Write $a=N+2$. On the first hold the response is
\[
 P(x)-\{q(N+7/2)+1/2\}(x-a)^2/N.
\]
Its vertex is $x=a+q/\{q(N+7/2)+1/2\}$. The final arc is $W(x)+\{q(N+5/2)+3/2\}(N+4-x)^2/N$, convex with terminal value at most $P(a)$. The peak is $G(N,q)$, so $q\to r$ proves the upper bound. Zero delay and repeated opposite errors attain it asymptotically. With $r=1+1/N$ the gain tends to $3$. Combine Lemma~\ref{three} and Proposition~\ref{prop:echo} to conclude.
\end{proof}

\subsection{Keeping a reading from the preceding scale}\label{proof:memory}
Use the blocks, readings and selector in Section~\ref{sec:memory}. In particular $h$ is the current hold length and $L$ is the age of the retained reading at the second reception.

\proofanchor{arg:4708}
\begin{proof}[Proof of Theorem~\ref{memory}]
Write $x=y(t)$, $v=y'(t)$, $v_o=y'(t-L)$, $E=z-x$, $E_o=z_o-y(t-L)$ and $W=h(\widehat v-v)$. Integration gives $\Delta=v-v_o$ and $L(s-v)=E-E_o$. Once $D\le\kappa h$, both second readings come from free motion, including the old one at scale $h/2$. Consequently
\[
 |E|\le D|v|+\ep,\quad |E_o|\le D|v_o|+\ep,\quad
 |W|\le \frac{h\{2\kappa h(|v|+|v_o|)+2\ep\}}{L-2\kappa h}.
 \tag{M}\label{memoryerror}
\]
Indeed, for the local choice the right side of \eqref{selector} is at most $\kappa h(|v|+|v_o|+2|\widehat v-v|)$. For the long estimate the first two bounds suffice. With exact common delays within each pair we have $\ell=v$, so \eqref{selector} succeeds even if the two pairs have different delays.

\emph{The actuator test eventually succeeds permanently.}
Let $Q=UK$. Start the estimate at the first scale $h_*$ with $j\ge1$ satisfying
\[
 D\le\kappa h_*,\quad |y'(0)|\le mQh_*,\quad
 |y(0)|\le m^2 Qh_*^2,\quad \ep\le Qh_*^2/1000 .
\]
At every subsequent scale including $h_*$ the elapsed time is below $8mh$ at reception. Hence $|v|,|v_o|\le9mQh$ by the cap alone. Substitution in (M) gives $|E|,|W|\le Qh^2/100$. Direct integration of an accepted block gives the end position and velocity
\begin{equation}\label{memoryend}
 x_{\rm end}=-E-2W,\qquad v_{\rm end}=-W/h .
\end{equation}
If $h'$ is the next scale in use, $h\le h'\le2h$. Thus at the next second reading $|x'|\le 7Q(h')^2/100$ and $h'|v'|\le2Q(h')^2/100$. In particular $|z'|+3|b'|/2\le(8+9/2)Q(h')^2/100$, so the next block passes.

At the start of scale $h_*$ the cap gives $|y|\le13m^2Qh_*^2$ and $|y'|\le5mQh_*$, since the preceding elapsed time is below $4mh_*$. If all ensuing proposals are discarded until scale $h=\lambda h_*$, free motion gives
\[
 \frac{|z|+3|b|/2}{Qh^2}\le
 \frac{13m^2}{\lambda^2}+\frac{40m^2+15m/2}{\lambda}+\frac1{40}
\]
at the first decision there. This is less than one for any dyadic $\lambda\ge 100m^2$. Thus a first acceptance occurs within a number of scales depending only on $m$. In the exact common-delay case $W=0$. The first accepted block kills the velocity and the next removes the constant position error. The controller continues to apply zero even while older data remain in memory, by \eqref{selector}. This proves the claimed deadline since $h_*=O_m(H+D)$ for fixed initial data. Flushing the memory and the delayed output takes at most another $m$ blocks and $D$ time units.

\emph{The asymptotic gain.}
Number the successive blocks by $k=jm+i$. Once all relevant blocks pass, \eqref{memoryend} implies
$h|v|\le2|W_{k-1}|$ and $h|v_o|\le4|W_{k-m-1}|$. Substitution in (M) gives
\begin{equation}\label{memoryrec}
 |W_k|\le\frac{\kappa(2|W_{k-1}|+4|W_{k-m-1}|)+\ep}{m-\kappa}.
\end{equation}
The maximum of the first $m+1$ relevant magnitudes and $\ep/(m-7\kappa)$ is an invariant bound by induction. Taking upper limits now gives $B_W=\limsup_k |W_k|\le\ep/(m-7\kappa)$. Hence $v\to0$ and $\limsup_k|E_k|\le\ep$.

During the free part of block $k$, the position has magnitude at most $|E_{k-1}|+6|W_{k-1}|$. At elapsed time $\theta h$ from the second reading, the position equals $p x-(1-p)E+qhv+rW$, with
\[
 (p,q,r)=
 \begin{cases}
 (1-\theta^2/2,\ \theta-3\theta^2/4,\ -3\theta^2/4),&0\le\theta\le1,\\
 (p,\ p/2,\ p/2-\theta),\quad p=(2-\theta)^2/2,&1\le\theta\le2 .
 \end{cases}
\]
Thus $0\le p\le1$, $|q|\le1$ and $|r|\le2$. The upper limit throughout the motion is at most $\ep+(6+2+2)B_W$. If $\ep=0$, the local velocity error obeys $|W_k|\le D|v|$ even for two different delays, and the long estimate gives $|W_k|\le hD(|v|+|v_o|)/L$. Thus the coefficient multiplying the previous maximum in the homogeneous recurrence can be taken as $6D/h$. For every fixed $a>0$, multiplying by $h^a$ increases this coefficient by at most $4^a$ because the two earlier scales are at least $h/4$. Eventually this factor times $6D/h$ is below $1/2$. The running maximum of $m+1$ weighted errors then halves every $m+1$ blocks. Equations \eqref{memoryend} and the trace above give the asserted decay since physical time is at most $8mh$ in a block.

\emph{Lower bound.}
Choose zero delay and repeat $(-\sigma\ep,\sigma\ep)$ in every pair at scale $j$, with $\sigma=(-1)^j$. Then $E=\sigma\ep$ and $E_o=-\sigma\ep$. The two choices give $W=2\sigma\ep$ or $W=2\sigma\ep h/L$. Either way the end position has magnitude at least $(1+4h/L)\ep$ after permanent acceptance. Taking the first block of each scale proves the lower bound in \eqref{memorygain}.
\end{proof}

\begin{proof}[The sharper bounds in \eqref{eq:memory-sharp}]
Keep the notation for $E,W,p,q,r$ from the preceding proof. Write $d_i=L/h=d+2i$ and use cyclic indices for the preceding block. From \eqref{selector}, for either choice of estimate,
\[
 |d_iW_k-(E_k-E_{k-m})|\le
 \kappa(2|W_{k-1}|+4|W_{k-m-1}|+2|W_k|).
\]
The preceding bound on $B_W$ gives $\limsup_j |W_{jm+i}|\le 2(1+\beta)\ep/d_i$.
Let $\rho=h_k/h_{k-1}$, equal to two for $i=0$ and one otherwise. At the second reading, $x=-E_{k-1}-(2+2\rho)W_{k-1}$ and $hv=-\rho W_{k-1}$. In the trace above $p,q,-r$ are nonnegative. The normalized excess over one is therefore asymptotically bounded by $2(1+\beta)$ times
\[
 g_i(\theta)=\frac{(2+2\rho)p+\rho q}{d_{i-1}}-\frac r{d_i}.
\]
The free part is covered by $g_i(0)$. On the second hold $g_i$ is convex and $g_i(2)=2/d_i$. On the first hold, among $i\ge1$ the largest value at each phase occurs for $i=1$, where $d g_1=4+\theta-A\theta^2$. At the scale change $d_{m-1}=2d-3$ and
\[
 (2d-3)g_0\le6+2\theta-3\theta^2\le19/3,
 \qquad g_0<4/d .
\]
Thus the maximum is $C_m/2$ at $i=1$, $\theta=1/(2A)$. In the alternating-scale experiment above the errors $E$ and $W$ have sign $\sigma$ in both blocks $0,1$ of each scale, with $|E|=\ep$ and $|W|\ge 2\ep/d_i$. All contributions at that phase have the same sign, proving the lower bound.
\end{proof}

\subsection{Unit gain and a linear deadline}

\proofanchor{arg:thm:anchor}
\begin{proof}[Proof of Theorem~\ref{thm:anchor}]
\emph{Estimation.} Put $A=\|p\|$ and let $B$ be the largest of $A$ and the corresponding norms at the retained times, each in its own coordinate. Constants $c_n$ below may increase from line to line. At late scales slot lengths on the last $n$ scales are comparable, as are their block counts since $m_{j-i}\ge m_j-i$. A stored time is the midpoint of the first block of its scale. Consecutive stored times are separated by at least half the earlier scale's duration, as are the newest stored time and $t$. Thus in $X/m_j$ all long nodes stay in a bounded interval with pairwise distances bounded below by a positive constant depending only on $n$.

Once all these free intervals are qualified, every reading error relative to the contemporaneous position is bounded by $W=\ep+c_n DB/h$, by differentiating the free polynomials. Interpolation at separated nodes, first in $X$ and then in $X/m_j$, gives
\[
 \|p^s-p\|+\|p^\ell-p\|\le c_n W,\qquad
 \|p^\ell-p-E_t\|\le c_n W/m_j .
\]
Indeed the constant term is exact up to $E_t$, and every other coefficient acquires at least one factor $1/m_j$.

\emph{Admission.} The elapsed time is at most $c_n m_j h$. Integrating the cap gives $B=O((m_jh)^n)$, hence $W=o(h^n)$ since $m_j\le j+1$. If all later blocks were rejected, free motion would give $A=O((m_jh)^{n-1})=o(h^n)$, forcing acceptance. After any late acceptance \eqref{eq:common-sweep} gives
\[
 p_{\rm next}(X)=(p-\widehat p)(n+\lambda(n+X)),\qquad
 \lambda=h_{\rm next}/h\in\{1,2\}.
\]
The substitution has norm at most $(3n+2)^{n-1}$. Thus $A_{\rm next}\le c_n W=o(h^n)$, so the next block also passes. Eventually $A_{\rm next}\le c_n\ep+B/2$. Induction with a ceiling covering the finite past and $2c_n\ep$ bounds every subsequent norm.

\emph{Between readings.} The selector now gives $\widehat p-p=E_t+o(1)$ in norm and $\limsup|E_t|\le\ep$. The next free interval therefore has position $-E_t+o(1)$ uniformly. To follow the correction itself, the normalized holds for the constant polynomial $1$ are $-(-1)^i\binom{n-1}{i}$, $0\le i<n$. Their cumulative effect is $-L_n(X)$, where
\[
 L_n(X)=\frac1{n!}\sum_{i=0}^n(-1)^i\binom ni(X-i)_+^n .
\]
By the classical formula in \citet[Theorem~3.1, (3.2)]{Janson2013}, $L_n$ is the distribution function of a sum of $n$ independent uniform variables on $[0,1]$. Thus $0\le L_n\le1$ and $L_n=1$ on $[n,\infty)$. Uniqueness in Lemma~\ref{steer} verifies the holds. With $E_-$ the previous last error, linearity of \eqref{trace} now gives, uniformly for $0\le X\le n$,
\[
 y(t+hX)=-(1-L_n(X))E_- -L_n(X)E_t+o(1).
\]
The entire motion stays asymptotically between the two signed errors. Proposition~\ref{limits} supplies equality. Bounded normalized traces and holds give $y^{(r)}=O(h^{-r})$ for $1\le r<n$ and $u=O(h^{-n})$.

\begin{proofpic}{Why the correction stays between the two errors}{For $n=2$ the shaded part of the unit square is $u_1+u_2\le X$. Its area $L_2(X)$ is the weight of $-E_t$ in the position, up to a vanishing remainder. The unshaded part weights $-E_-$. In order $n$ the same argument uses the unit cube in $n$ dimensions.}
\label{viz:l4926}\begin{tikzpicture}[x=1cm,y=1cm,font=\footnotesize,>=Stealth]
 \foreach \i/\X/\val in {0/{1/2}/{1/8},1/{1}/{1/2},2/{3/2}/{7/8}}{
  \begin{scope}[xshift=\i*3.16cm,x=2cm,y=2cm]
   \fill[mist] (0,0) rectangle (1,1);
   \ifcase\i
    \fill[sea!35] (0,0)--(.5,0)--(0,.5)--cycle;
    \draw[sea,thick] (.5,0)--(0,.5);
   \or
    \fill[sea!35] (0,0)--(1,0)--(0,1)--cycle;
    \draw[sea,thick] (1,0)--(0,1);
   \or
    \fill[sea!35] (0,0)--(1,0)--(1,.5)--(.5,1)--(0,1)--cycle;
    \draw[sea,thick] (1,.5)--(.5,1);
   \fi
   \draw[ink] (0,0) rectangle (1,1);
   \node[above,ink] at (.50,1) {$X=\X$};
   \node[below,sea] at (.50,0) {$L_2=\val$};
  \end{scope}
 }
 \begin{scope}[shift={(9.75,0)},x=2.06cm,y=2cm]
  \draw[slate,->] (0,0)--(2.25,0) node[right] {$X$};
  \draw[slate,->] (0,0)--(0,1.24) node[left] {$L_2$};
  \draw[slate,dotted] (0,1)node[left]{$1$} --(2,1)--(2,0);
  \draw[sea,very thick,domain=0:1,samples=27] plot(\x,{\x^2/2});
  \draw[sea,very thick,domain=1:2,samples=27] plot(\x,{1-(2-\x)^2/2});
  \foreach \x/\y in {.5/.125,1/.5,1.5/.875}{
     \draw[slate,densely dotted] (\x,0)--(\x,\y);
     \fill[ink] (\x,\y) circle[radius=2pt];
  }
  \foreach \x in {0,1,2} \node[below] at (\x,0) {$\x$};
 \end{scope}
\end{tikzpicture}
\end{proofpic}

\emph{Exact readings and time to rest.} When $\ep=0$ and $h\ge c_n Dm_j$ with a sufficiently large constant, the sum of local norms is at least $B/2$ and the discrepancy is at most $\sigma_n B/(2m_j)$. The local rule then always applies. After admission $A_{\rm next}\le c_n DA/h$, which gives decay faster than every power of time since at least one such factor is gained per scale. In particular the physical derivatives and input have the same rapid decay. For a common delay the local interpolant is a translate of $p$. Each accepted block removes a degree by \eqref{eq:common-sweep}.

For arbitrary replacements in blocks with $h<D$, only the command cap is needed up to a scale at which the whole archive consists of qualified readings. The estimates from this scale onwards are independent of every replacement.
For a uniform estimate put $J=\lceil\log_2(S/H)\rceil$, $M=m_J$. Start at scale $j_0=J+\lceil\log_2(c_n M)\rceil$, of slot length $h_0\asymp_n SM$. Increasing $c_n$ ensures the preceding local test from there on, since $m_{j_0+k}\le M+\lceil\log_2(c_n M)\rceil+k$. Take $c_n$ large enough also to have $j_0\ge n$ and all retained scales qualified. An acceptance then propagates. Indeed invertibility of $F$ gives $A\le2\|\widehat p\|\le c'_n Q h^n$ at acceptance, and the next norm is smaller by a factor at most $c'_n D/h$.

At the start of this scale the cap bounds derivative $r$ by $O_n(Q(Mh_0)^{n-r})$. If all trials up to slot length $\lambda h_0$ have failed, Taylor expansion over at most $O_n((M+\log_2\lambda)\lambda h_0)$ time gives
\[
 \frac{A}{Q(\lambda h_0)^n}\le c'_n (M+\log_2\lambda)^n/\lambda .
\]
A dyadic $\lambda$ between $c''_n M^n$ and $2c''_n M^n$ forces admission for large enough $c''_n$. Including $n$ further blocks costs $O_n(SM^{n+2})$ in total. Choosing $m_{j+1}=\min(m_j+1,\lfloor\omega(2^j)^{1/(n+2)}\rfloor)$ gives $M^{n+2}\le\omega(S/H)$ as claimed.
\end{proof}

\proofanchor{arg:thm:joint}
\begin{proof}[Proof of Theorem~\ref{thm:joint}]
\emph{Waiting.} Before the first episode the position is a polynomial of degree below $n$. If no reading triggers an episode, its values at unbounded arguments stay within $[-\ep,\ep]$. It is therefore constant in that interval. For exact constant delay a nonzero polynomial must be detected by the first $n$ positive ticks strictly after $\tau$. If the polynomial is zero, only an earlier history reading can start the clock. Thus whenever a start occurs, $B\le\tau+nH$ in this case.

\emph{A uniform bound after the first corrections.}
Suppose $B\ge R_0$, $D\le E$ and $M(2\Lambda+1)\ep\le Q(cB)^n/8$. The cap from time zero gives
$|y^{(r)}(E)|\le Q(R_0+E)^{n-r}$ by successive integration. In the first coarse coordinate the mass therefore satisfies
\[
 A_0\le W Q(cB)^n(n+3)/c\le Q(cB)^n/(8M).
\]
All $n$ windows are qualified. By Lemma~\ref{one} the contraction factor is at most $JD/(cB)\le1/2$. Induction gives $A_i\le (JD/(cB))^i A_0+2\Lambda\ep$, so that every proposal fits. In particular
\begin{equation}\label{eq:joint-seed}
 A_n\le (JD)^n Q/(4M)+2\Lambda\ep=:Z_0 .
\end{equation}
The cancellation of the power of $B$ here will also control erroneous flags.

\emph{Exact constant delay.}
Use $D=\tau$ in the preceding estimates. The identity
\[
 \Delta_B^n y(s)=\int_{[0,B]^n}Ku(s+x_1+\cdots+x_n)\,dx
\]
follows by repeated integration. If $\tau\ge E$, the first multiple $s$ of $B$ at or after $B+\tau$ is an allowed start. Its delayed window lies entirely in $[B,E]$. Its difference is $QB^n$, so a flag is raised by $\tau+(n+2)B$, unless a restart has already occurred. If $\tau\le B$, all tested windows after translation start at or beyond $E$. Their differences have magnitude at most $QB^n/4$.

For $\tau\le E$, acceptance of the first $n$ vectors suffices for exact rest at $S_0$, even when $B<R_0$. Each interpolant is a translate of the free polynomial and \eqref{eq:common-sweep} removes a degree. As $h_0\ge\tau$, the seed readings and every subsequent proposal vanish until a possible restart. Any detector flag must come from $s<E+\tau$ and hence arrives before $CB$. Rejection in the coarse part also schedules a restart at $CB$.

Consequently there is no restart once $B\ge\max(\tau,R_0)$. Every earlier restart satisfies $CB\le B'\le C\max(B,\tau)$ since $C\ge3n+5$. The starts grow geometrically until the last one, which is at most $C\max(B_{\rm first},\tau,R_0)$. This proves the deadline.

\emph{An uninterrupted final episode.}
Fix the observed ages and errors up to interruption and extend them arbitrarily within their bounds. For now continue the active blocks with all proposals applied. This describes the motion up to the first rejection and the entire motion if none occurs. Write $p$ for the current free polynomial, $A=\mass p$, and $E_v=z(v)-y(v)$. If $h_{j-1}\ge D$ and $Z$ bounds all masses so far, including the quiet blocks, then each old and current reading has
\[
 |E_v|\le W_j:=\ep+nR^n DZ/h_{j-1}.
\]
Indeed its delayed point is in the free part of its own block. The backward correction preserves precisely $E_{b_i}$ at each anchor. Hence $r(a+bX)-p(X)$ is the interpolant of these errors evaluated at $a+bX$. The block count gives $|a|\le8n$ and $b\le1$. In \eqref{eq:recenter} the constant term of this interpolation error cancels. Every surviving difference of powers contains a factor $b$. Thus, for constants depending only on $n$,
\begin{align}
 \mass{\widehat p-p-E_t}&\le k_n b W_j,\nonumber\\
 A_{\rm next}&\le J_f W_j,\qquad
 \|F\widehat p\|_\infty\le J_f(Z+W_j).\label{eq:joint-rec}
\end{align}
For the second line use \eqref{eq:common-sweep} with $X=2T+\lambda(X'-T)$, $\lambda=1$ or $2$, and boundedness of the fixed linear maps. The same calculation gives $\mass{p_{\rm next}+E_t}\le k'_n b W_j$.

In any episode lasting forever there are no rejections. Choose a scale so late that $J_fnR^n D/h_{j-1}\le1/2$ and $h_{j-1}\ge D$. Take $Z$ to cover the finite prefix, the first mass at this scale and $2J_f\ep$. Induction in \eqref{eq:joint-rec} keeps this bound forever. Now $W_j\to\ep$ and $b\to0$. With $-$ denoting the previous active block, the step response $L_n$ in the proof of Theorem~\ref{thm:anchor} gives
\[
 |y(s)|\le\max(W_-,W_j)+K_f(b_-W_-+bW_j)
\]
throughout the block. Indeed the constant terms give a convex combination of $-E_-$ and $-E_t$, and the linear trace map bounds the two remainders. This includes the free slots. The upper limit is at most $\ep$. Equality is attained by the constant position and history $\ep$ with error $-\ep$, for which the controller waits forever. Proposition~\ref{limits} supplies the lower bound for any controller.

\emph{Why the restarts stop under noise.}
It remains to justify the existence of that final episode. For all sufficiently large $B$, \eqref{eq:joint-seed} applies. The $n$ quiet changes of coordinate and the first active change have bounded norm depending only on $n$. We can therefore choose $Z$ independent of $B$ large enough for these masses and $2J_f\ep$. Increase the threshold on $B$ so that the preceding induction works from the very first active block, $nR^nD/h_0\le1$ and $(J_f+1)Z\le Qh_0^n/4$, taking $J_f\ge1$. Then $J_fW_j\le Z$, so all proposals fit. From $CB$ onwards the output is bounded by $(1+2K_f)(\ep+Z)$.

For $s\ge(C+1)B$ and $B\ge D$, every delayed argument is now in this bounded tail. The sum of the absolute difference coefficients is $2^n$, so the test cannot fire for large $B$. For earlier tests the undelayed difference has magnitude at most $QB^n/4$. Up to $(C+n+1)B$ the cap bounds the speed by $Q((C+n+2)B)^{n-1}$, also for $n=1$ almost everywhere. Variable ages and errors change the difference by at most
\[
 2^n\bigl(\ep+DQ((C+n+2)B)^{n-1}\bigr)=o(QB^n).
\]
Thus no first flag is possible at sufficiently large $B$. Geometric growth excludes infinitely many restarts.
\end{proof}

\subsection{Stability and identification with a returning probe}

\proofanchor{arg:prop:probe}
\begin{proof}[Proof of Proposition~\ref{prop:probe}]
The outward profile is the step response of the moving-average cascade in \citet[(15)--(16)]{BiagiottiMelchiorri2012} with all widths $T_i=mB$. In leg coordinates it is $L_n$, with the unique holds from Theorem~\ref{thm:anchor}. Reflecting the uniform variables about $1/2$ gives $L_n(x)+L_n(n-x)=1$ on $[0,n]$. Hence both the area under the unit profile and the area above it are $n/2$. The return profile is $1-L_n$ and the added derivatives of orders $1,\ldots,n-1$ vanish at each endpoint. Summing the absolute binomial coefficients gives \eqref{eq:probe-areas}.

For $\alpha>0$ and $n\ge2$ the unconstrained minimum occurs when $A_e^2=(n-1)\alpha A_u^2$, at
\[
 m_*=\left(\frac{(n-1)\alpha\,4^n}{n^2}\right)^{1/(2n)} .
\]
Indeed the derivative of the squared one-leg cost has the sign of $A_e^2-(n-1)\alpha A_u^2$, which increases strictly. At $m=n+1$, $A_u\le1$ and $A_e^2>n-1$. For $n=1$ the command area is constant. The restriction $m\ge n+1$ leaves room for $n$ differences of step $B$ and one alignment interval. On a window inside the first hold the difference is $\Delta/m^n$. For general weights, put $\mu=\binom{n-1}{\lfloor(n-1)/2\rfloor}$. On the integer grid set $m_0=\lceil\max(n+1,(\mu\Delta/Q)^{1/n}/B)\rceil$. Compare $\max(m_0,\lfloor m_*\rfloor)$ and $\max(m_0,\lceil m_*\rceil)$ for $n\ge2$. Use $m_0$ for $n=1$.
\end{proof}

\proofanchor{arg:thm:soft}
\begin{proof}[Proof of Theorem~\ref{thm:soft}]
\emph{What a quiet interval reveals.}
Suppose $g\ge2D$. In the coordinate $X=(v-B)/B$, the emission times of the $n$ diagnostic readings lie in $[-1,0]$, separated by at least $1/(2(n+1))$. They lie in the same free motion. Each cardinal numerator has coefficient mass at most $2^{n-1}$. Bounding its denominator by the separation gives
\[
 \mass p\le K_d(M_g+\ep),\qquad B^r|y^{(r)}(B)|\le r!K_d(M_g+\ep).
\]
The unknown nodes are used only in the proof. If the cap in \eqref{eq:soft-update} is inactive and $A\ge\ep$, the last bound is at most $sA$. If the cap is active and $B\ge R_0$, the global input bound gives $B^r|y^{(r)}(B)|\le B^r Q(R_0+B)^{n-r}\le sA$ as well.

\emph{A sufficiently large episode cannot restart.}
Measure time in units $B$ and position in units $A$. The marker has first lobe one, subsequent ordinary commands are bounded by $1/4$, and the normalized uncertainty bounds are $d=D/B$ and $\eta=\ep/A$. By the preceding estimate and successive integration, the derivatives at $e$ in these units are bounded by $\lambda^{n-r}$. The first coarse mass is therefore at most $Wc^n\lambda/c$. The argument of \eqref{eq:joint-seed} applies for $d,\eta$ sufficiently small and gives
\[
 A_{\rm seed}\le (Jd)^n/(4M)+2\Lambda\eta .
\]
This tends to zero with $d,\eta$. In \eqref{eq:joint-rec} we may take $Z$ to be the larger of a fixed multiple of this seed bound and $2J_f\eta$. The first fine slot is now $2^nc$. For sufficiently small $d,\eta$ the recurrence is invariant from the first active block, all proposals fit and the normalized output after $C$ is at most $2^{-(n+2)}$. Before $C+n+1$ the normalized speed after the pulse is bounded by $(\lambda+C+n+1)^{n-1}$. The two detector estimates of Theorem~\ref{thm:joint} now exclude an alarm. Thus one constant $\kappa\ge2(n+1)$, depending only on the order, suffices for
\begin{equation}\label{eq:soft-stop}
 B\ge\kappa(D+R_0),\quad A\ge\kappa\ep
 \quad\Longrightarrow\quad\text{no restart}.
\end{equation}
At each restart $B'\ge2B$ and both entries in the outer minimum of \eqref{eq:soft-update} are at least $2A$. The first $A$ is strictly positive. Infinitely many restarts would contradict \eqref{eq:soft-stop}. On the final episode the argument following \eqref{eq:joint-rec} applies with its own fixed units, however small $A$ is. The silent bias example again attains the bound $\ep$.

\emph{Time to rest.}
For a constant delay $\tau\ge E$, the aligned window in the first lobe gives a flag by $\tau+(n+2)B$ unless an earlier flag intervenes. For $\tau\le E$ the coarse readings are qualified. On acceptance the $n$ degree drops give exact rest, the quiet seed contains no old data, and no fine proposal can fail. Every detector flag then arrives by $(2e+n)B$ since its window must start before $E+\tau$. A coarse rejection is acted on at $CB$. It follows that $t\le C\max(B,\tau)$ at any restart. Combining \eqref{eq:soft-bridge}, \eqref{eq:soft-stop} with $D=\tau$, and $g_{\rm first}\le\tau+nH$ gives
\[
 T_{\rm settle}\le (n+1)(1+2T)C^2\kappa\,(\tau+nH+R_0).
\]
No bound on the magnitude of the prehistory enters this estimate.

\emph{Small data before the first probe.}
We give the uniformity argument because a finite number of restarts for each trajectory would not by itself prove stability. Below all unnamed constants may depend on $n,H,D,K,U$. Take $\delta\le QH^n$, so $R_0=H$ is admissible. For bounded $g/H$ the initial free motion through $B$ is bounded in the scaled derivatives by a constant times $\delta$. For $g=kH\ge 2(n+1)(2D+H)$ put $l=\lfloor k/(n+1)\rfloor$. The earlier readings at $ilH$, $1\le i\le n$, all vanish. Their emission times are nonnegative and separated by at least $B/(4(n+1)^2)$. Interpolation in the same coordinate bounds the free polynomial mass by $n[8(n+1)^2]^{n-1}\ep$. This bounds the entire initial interval, including the first triggering reading and all diagnostics.

\emph{Uniform estimates through an interruption.}
At the start of an episode let $X$ bound $A,\ep$ and all $B^r|y^{(r)}(B)|$, taking their maximum. Up to $CB$ the scaled derivatives and input are $O(X)$ by the cap $\mu A/B^n$ and integration. In the fine part consider the slot length $h$ of the current block. Until the previous scale is long enough for the invariant in \eqref{eq:joint-rec}, the number of blocks and the ratio $h/B$ are bounded in terms of $n,D/H$ alone. The same cap estimate therefore covers this prefix, even with arbitrary earlier readings. From that point the invariant gives masses and normalized proposals $O(X)$ on every accepted prefix. The trace formula \eqref{trace} gives
\[
 h^r|y^{(r)}(v)|=O(X),\qquad Kh^n|u(v)|=O(X).
\]
At a first rejected proposal the estimate holds up to the decision since the block is still quiet. At a detector report inside a hold it holds up to interruption. In particular these bounds carry no factor depending on the report time.

For the transition \eqref{eq:soft-bridge}, apply Proposition~\ref{small} with initial period $h$. If $h\ge\max(D,2JD)$ all observation windows are qualified, so only the initial scaled derivatives and $\ep$ are needed. Otherwise $h/B$ and the elapsed time in units of $B$ up to the interruption are bounded by constants depending on $n,D/H$. Earlier readings in this latter case can be bounded by the maximum over the preceding trajectory. The number of unqualified stages is uniformly bounded because $h\ge H$. For sufficiently small incoming data the gate condition of Proposition~\ref{small} holds since $Qh^n/4\ge QH^n/4$. At the end the derivatives scaled by $(2^kh)^r$ satisfy the same estimate, by the coefficient bound in that proof. Since $B'/(2^kh)\le(n+1)(1+2T)$, the free diagnostic interval preserves it. Formula \eqref{eq:soft-update} then bounds the new amplitude too.

\emph{Closing the small-data estimate.}
There are at most $1+\lceil\log_2(\kappa(D+H)/H)\rceil$ starts below $\kappa(D+H)$, by geometric growth. At each such start enlarge $X$ to include $\delta$ and the largest past peak in the units of \eqref{eq:soft-stability}. Iterating the preceding bounds gives $O(\delta)$ with a uniform constant. Use the original local $X$ again at and above the threshold. Once above this threshold all transitions are qualified, increasing $\kappa$ to cover $2J$ if necessary. Every episode there which restarts has $A<\kappa\ep$ by \eqref{eq:soft-stop}. Its incoming $X$ is $O(\ep)$ by the diagnostic estimate, using the global cap estimate in the saturated case. Consequently its peak and the data for the next start are $O(\ep)$ independently of the earlier starts. Only the final episode can have a larger $A$, and its incoming bound has already been obtained. Choosing $\delta_*$ small enough for the finitely many early bounds and this single uniform late bound justifies every use of Proposition~\ref{small}. This proves \eqref{eq:soft-stability}.
\end{proof}

\proofanchor{arg:cor:read-delay}
\begin{proof}[Proof of Corollary~\ref{cor:read-delay}]
The qualification on the sampling time matters. A plant at rest can have a nonzero reading at time zero coming from an isolated value of the prehistory, with every later sample zero. This record need not identify the delay. Once the first positive-time trigger occurs, compute one estimate per episode and retain it until the next is available. The final episode in the exact case satisfies $\tau<E$, by the first-lobe test. We work throughout with $\tau\le E$. The first coarse stage coasts long enough to take all the following readings, since $c\ge2e+n+1$.

Write $p$ for the free polynomial continued from $B$. The returning probe adds nothing to $p$ from $E$ onwards until the first coarse command. Fit the polynomial $P(v)$ of degree less than $n$ to $z(E+v)$ at $v=E+iB$, $0\le i<n$. All these samples were emitted at or after $E$. Without measurement error the fit is $p(E+v-\tau)$ identically. Thus each measured residual
\[
 \widetilde r_j=z(E+jB)-P(jB),\quad 0\le j\le e,
\]
differs from its error-free value $r_j$ on the same motion by at most $\rho$. Indeed, for $j<e$ the exact norm of the raw error functional is $1+\sum_i|l_i(j)|$ by \citet[Proposition~2]{CarnicerKhiarPena2019} applied at the distinct nodes $j,e,\ldots,e+n-1$. Each numerator factor in $|l_i(j)|$ is largest at $j=0$, so the bound is sharp there. At $j=e$ the same sample cancels. For $jB\ge\tau$ we have $r_j=0$. On the last hold the added motion has its first $n$ terminal data zero, counting position, and its $n$th derivative is $(-1)^n q$. Integrating backwards gives
\[
 r_j=q(\tau-jB)^n/n!\qquad (0\le\tau-jB\le 2B),
\]
since $mB\ge 2B$. The earlier data need not satisfy this formula.

Take the last $j$ with $\widetilde r_j>\rho$. Return zero if there is none. Otherwise set
\begin{equation}\label{eq:delay-read}
 \widehat\tau=jB+\left(\frac{n!\,(\widetilde r_j-\rho)}{q}\right)^{1/n}.
\end{equation}
Every selected index has $jB<\tau$. If $\tau>a$, the grid point $j_0=\lceil(\tau-a)/B\rceil-1$ has $a<\tau-j_0B\le a+B\le2B$. Hence $r_{j_0}>2\rho$ and a qualifying index exists. Consequently the zero default is valid, and any selected index lies within $2B$ of the delay, also when $\tau\le a$. For $w=\widehat\tau-jB$ we get
\[
 w^n\le(\tau-jB)^n\le w^n+a^n\le(w+a)^n .
\]
This proves the enclosure. For exact data $a=0$. When $\tau>0$ the last index is then $\lceil\tau/B\rceil-1$, even at a grid contact. For $\tau=0$ all residuals vanish. The two sets of readings share $2E$, so $e+n$ readings suffice. The last reading is available at $(2e+n-1)B<cB$, before the first coarse command or any restart. The proof of Theorem~\ref{thm:soft} gives $B=O_n(H+D+R_0)$ for the last episode, so the same order bound holds for the time to the last estimate. The law never has to decide that an episode is final.

For the minimax lower bound use the indistinguishable-data argument of Proposition~\ref{limits} with delays $0$ and $a$. The two true residual vectors are zero except that the second has initial entry $qa^n/n!=2\rho$. Both can give the same observed vector $(\rho,0,\ldots,0)$ under independent residual errors. Any estimate then has error at least $a/2$ for one of the two delays. The midpoint attains the bound by the enclosure. Errors created by the common polynomial fit can be correlated, so this lower bound concerns the residual model alone.
\end{proof}

\proofanchor{arg:prop:soft-limit}
\begin{proof}[Proof of Proposition~\ref{prop:soft-limit}]
From $a>0$ at zero delay let $k$ be the first positive tick at which the position differs from $a$. Before that tick all samples are $a$. With delay $kH$ and history $a$, either initial sign $\pm a$ gives the same commands up to that tick. Adding the same nonzero displacement to both signs increases one of the magnitudes. More generally, if the nominal record stays in $[-a,a]$ until it reaches zero at tick $\ell$, use delay $\ell H$ and initial position $-a$. At the negative times $(i-\ell)H$, $0\le i<\ell$, use the corresponding zero-delay values $y(iH)$ and set the history to zero elsewhere. The displacement is $-a$ and the new position at that tick is $-2a$.
\end{proof}

\section{Proofs for the cost of waiting and monotone motion}\label{app:cost}

\subsection{Bounding the cost of the whole transient}

\proofanchor{arg:thm:total}
\begin{proof}[Proof of Theorem~\ref{thm:total}]
\emph{The two unavoidable areas.}
Write $V=QR_0$, $W_d=H\lceil D/H\rceil$. For $n\ge2$ start two chains with highest derivative $\pm V$, all lower data zero, equal histories and delay $D$. Commands agree up to $L=\max(H,W_d)$, excluding the right endpoint. At zero delay the first positions also agree. Each chain spends at least $V$ in absolute input area to annul its highest derivative. After $L$ the forcing of the half-difference has magnitude at most $Q$. Integration of its position up to $L+s$, followed by the triangle inequality, gives
\[
 \max({\cal E}_+,{\cal E}_-)\ge
 \frac{V(L+s)^n}{n!}-\frac{Qs^{n+1}}{(n+1)!}\qquad(s\ge0).
\]
At $s=nR_0$ the right side is at least $V(L+nR_0)^n/(n+1)!$. In particular $L+nR_0\ge S/2$. For $n=1$ apply Corollary~\ref{cor:one-total} at $x=V$. Its moving area is at least both $xH/2$ and $x^2/(2Q)$. For $n=1$, adding $xD$ to the larger of the two moving-area bounds gives at least $xS/4$. Thus in every order a single experiment has both $\mathcal E\ge VS^n/F_n$ and $\mathcal V\ge V$, where $F_n=2^n(n+1)!$. Cauchy's inequality gives
\[
 V(S^n+\sqrt\alpha)\le F_n\mathcal E+\sqrt\alpha\,\mathcal V
 \le \sqrt{F_n^2+1}\,\mathcal J_\alpha .
\]
This holds even if the controller knows all three parameters. In particular it holds for each member of either family of experiments in the normalized comparison. For the reverse bound the essential point is the order of the choices. Each construction below fixes a single law before the withheld parameters are chosen.

\emph{An announced delay bound.}
Use Section~\ref{sec:law} with initial slot $h$ the smallest positive grid multiple at least $\max(D,2JD)$, with $J$ as in \eqref{eq:joint-clock}. All windows are qualified. By Lemma~\ref{one}, $A_j/L_j^n$ at least halves on every step, accepted or rejected. Put $s=\max(h,R_0)$. If $h\ge R_0$, the initial Taylor polynomial has mass at most $W Vh^{n-1}$, so $|Ku|\le MWV/h$ throughout. For $h<R_0$ the physical cap itself is $V/s$. Thus in either case $|Ku|\lesssim_n V/s$.

At the first $L_j\ge R_0$ the freely propagated initial polynomial has mass at most $WV L_j^{n-1}$. Indeed its argument is $L_j X-Th$. The forced part, initially zero, has mass at most $2GQ L_j^n$ by \eqref{prefix} applied to the actual commands alone. Within a bounded number of further doublings all vectors fit. Another $n$ sweeps remove all degrees. The elapsed time is $O_n(s)$ and successive integration gives $|y|\lesssim_n Vs^{n-1}$. Integrating both estimates proves the first assertion. This argument also allows a different common delay on each qualified window.

\emph{An unannounced delay bound.}
Choose a grid length $b\ge\max(H,R_0)$. We first show
\begin{equation}\label{eq:budget-est}
 T_{\rm settle}\lesssim_n b+D,\quad
 {\cal E}\lesssim_n V(b+D)^n,\quad
 {\cal V}\lesssim_n V(1+\log(1+D/b)).
\end{equation}
The difficulty is to keep an unsuccessful attempt from adding to the position error throughout the rest of the experiment. I limit the absolute input area of each attempt to a constant times $V$. For $n\ge2$ I also cancel its forced motion before restarting. Each restart at least doubles the time scale. We must add the efforts of all attempts. For $n\ge2$ only the current attempt contributes to the forced position. For $n=1$ a projection keeps the cumulative signed input in $[-V,V]$ and hence $|y|\le2V$. This is why the logarithm occurs only in the effort bound. Appendix~\ref{proof:thm:total} gives the controller, proves \eqref{eq:budget-est} and verifies the noise bound.

Round $\max(H,R_0)$ upwards to a grid point for the fast law. For the weighted law round $\max(H,R_0,\alpha^{1/(2n)})$ upwards instead. Then $\sqrt\alpha\le b^n$ and $b^n(1+\log(1+D/b))\le(b+D)^n$. The weighted effort is absorbed into the same order as the error area. This proves \eqref{eq:total-rate}.
\end{proof}

\subsection{The cost of restarting when the delay bound is unknown}\label{proof:thm:total}
\begin{proof}[Proof of \eqref{eq:budget-est} in Theorem~\ref{thm:total}]
Write $V=QR_0$ and take $b\ge\max(H,R_0)$ on the sampling grid. We estimate the settling time and the two areas for exact readings and an unknown constant delay. We also check the asymptotic error bound for varying ages and bounded measurement errors.

For $n=1$ start with $h=2b$, $I=0$. Coast for $h$, read $z$, then change the cumulative signed input $I$ linearly in the next $h$ to the projection of $I-z$ onto $[-V,V]$. Double $h$ and repeat. Each change costs at most $2V$ and fits the cap. Once $h\ge D$, $I-z$ equals the negative initial position up to the measurement error. Projection cannot increase its distance from that point. Linear interpolation preserves the limiting bound $\ep$, and exact observations give permanent rest after the first qualified change. This proves \eqref{eq:budget-est} since $|y|\le2V$. In this scalar case the age may even change at each reading. As soon as $h\ge D$, every possible emission lies in the same coast, where the position is constant.

For $n\ge2$ we modify the returning probe of Theorem~\ref{thm:soft}. Two changes are essential. Limit the total input area of each attempt, and remove its entire forced motion before trying again. Thus the next attempt starts on the original free trajectory, whatever the previous readings may have been.

Start watching at $b$ and take $g$ to be the first grid time from then on with a nonzero reading. If none occurs the waiting argument of Theorem~\ref{thm:joint} applies. As before $B=(n+1)g$. In \eqref{eq:soft-update} replace $QB^n/\mu$ by $VB^{n-1}/\mu$. The same replacement is made on every attempt. Keep the two legs, detector, coarse sweeps, ordinary bound $q/4$ and constants $c,C$ of \eqref{eq:soft-clock}. Scale zero stays quiet and the first active block still ends at $CB$. Throughout the fine schedule use $n m_j$ blocks at scale $j$, where
\[
 m_j=2^{\lfloor j/2\rfloor},\qquad h_j=2^jh_0 .
\]
Retain anchors in blocks $i m_j$, $0\le i<n$. Test each proposed vector also against the remaining absolute input allowance $P_0 A/B^{n-1}$ for that attempt. Reserve $\mu C$ in normalized units for the entire interval through $CB$, including the probe. Debit every accepted fine vector in full. This conservative rule may charge part of the first vector twice. A failed test raises a flag and the vector is discarded. Here $P_0$ is an order-dependent constant chosen below. At the first flag stop issuing commands until $t=\max(CB,t_{\rm flag})$, truncating any ongoing hold at the flag. All such events are grid events. A coarse rejection is reported as soon as the last sample of the rejected vector is available. Another implementation keeps the gated commands until $t$ and then interrupts. The allowance covers either convention, since both apply a prefix of the same continued attempt. In each case the correction uses only the holds actually applied.

\emph{Removing the forced motion.}
At $t$ compute the contribution of the applied inputs to the derivatives of orders $r<n$ by integration of the known holds. In absolute value each contribution is at most
\[
 P_0 V\,t^{n-1-r}/(n-1-r)! .
\]
Use Lemma~\ref{steer} with consecutive nodes $0,\ldots,n$ and slot $h=L t$, where $L\ge1$ is a fixed integer. The mass of the forced polynomial in this coordinate is at most $nP_0 V h^{n-1}$. Hence each of the $n$ commands in force units is bounded by $M_0 nP_0 V/h$, with $M_0$ the coefficient-norm bound for this steering map. Taking $L\ge M_0 nP_0$ ensures the cap since $t\ge R_0$. The cost of this correction is at most $M_0 n^2P_0 V$. It restores every derivative of the free trajectory. Take $g'=(1+nL)t$ for the next quiet interval, keeping $2A$ as the lower request in the amplitude update. There is no need to estimate the initial derivatives. The $n$ input moments suffice.

\emph{Why the allowance suffices.}
In the units $B,A$ of an attempt the allowance is $P_0$. The proof of \eqref{eq:soft-stop} applies at sufficiently large $B/(D+R_0)$ and $A/\ep$ (omit the second ratio if $\ep=0$). In the saturated case this uses restoration of the free jet. Indeed,
\[
 B^r|y^{(r)}(B)|\le V B^r(R_0+B)^{n-1-r}\le 2^{n-1-r}\mu A .
\]
The unsaturated case is unchanged. For \eqref{eq:joint-rec}, the anchor spacing is now $T m_{j-1}h_{j-1}$. The ratio of consecutive block counts is at most two, and the factor multiplying $X$ in \eqref{eq:recenter} is $2/(Tm_{j-1})\to0$. Thus the same bounded extrapolation and invariant apply. Before $CB$ the normalized force is at most $\mu$. From the first active scale onwards there is a uniform bound $Z_n$ on each normalized hold coefficient $\lvert Ku\rvert h_j^n/A$, by \eqref{eq:joint-rec} with sufficiently small normalized uncertainties. Consequently the entire normalized effort of the uninterrupted candidate is bounded by
\[
 \mu C+n^2 Z_n\sum_{j\ge0}\frac{2^{\lfloor j/2\rfloor}}{2^{j(n-1)}}
 \le \mu C+3n^2 Z_n .
\]
The last series is bounded by grouping even and odd indices. Choose this last upper bound for $P_0$. This comparison is made before imposing the extra test, so no first failure is possible in a sufficiently large attempt. In fact take $Z_n=1$. Both the seed bound and the invariant $Z$ in the proof of \eqref{eq:soft-stop} tend to zero with $D/B$ and $\ep/A$. Hence $J_f(Z+W_j)\le1$ uniformly for sufficiently small bounds on these ratios.

Both entries in the amplitude minimum at least double after each restart since $n\ge2$ and $B'\ge2B$. Thus there are finitely many restarts even with bounded noise. On the last attempt the argument of \eqref{eq:joint-rec} yields the asserted limiting gain. For all orders the two initial positions $\pm\ep$ with constant matching histories and opposite biases are indistinguishable when $\ep\le QR_0^n$, proving sharpness.

\emph{Adding up the attempts.}
For constant delay and exact readings, the first trigger, if any, occurs by $b+D+nH$. The same aligned first lobe as in Theorem~\ref{thm:soft} gives $t\le C\max(B,D)$ at each failed attempt. For $\tau\le E$ either a coarse rejection occurs, or those sweeps produce rest and all fine proposals vanish. The allowance can only move a flag earlier. No attempt fails when $B\ge\kappa(D+R_0)$ for a fixed order-dependent $\kappa$. Thus the last start is $O_n(b+D)$, and geometric growth bounds the number of attempts by $O_n(1+\log(1+D/b))$. Each spends $O_n(V)$ including restoration. At any time before final rest the current forced position is bounded by $O_n(V t^{n-1})$ since completed attempts contribute zero. The initial free position is bounded by $V(R_0+t)^{n-1}$. More explicitly, put $P=(1+M_0 n^2)P_0$ and let $T_*$ be the deadline from the attempt count, enlarged if needed so that $T_*\ge R_0$. The input since the last launch has absolute integral at most $PV$, including the correction. Before the first launch its contribution is zero. Hence
\[
 |y(t)|\le V(R_0+t)^{n-1}+PVt^{n-1},\qquad
 {\cal E}\le (2^{n-1}+P)VT_*^n .
\]
This proves \eqref{eq:budget-est} and explains why the logarithm in the effort estimate does not enter the error area.
\end{proof}

\proofanchor{arg:prop:replay-cost}
\begin{proof}[Proof of Proposition~\ref{prop:replay-cost}]
Let $L_0$ be the first grid multiple at least $H+R_0$ and $L_j=L_0 b_*^j$ where $b_*\ge\max(2,2c)$ is the integer in Proposition~\ref{prop:replay-cost}. Use delay $L_j$ and choose the initial highest derivative $-(-1)^j QR_0$, other data zero. Since $L_{j+1}\ge c(H+L_j+R_0)$, the cumulative signed force by $L_{j+1}$ must equal $(-1)^j QR_0$. For the next experiment prescribe its prehistory to replay the entire preceding record strictly before $L_{j+1}$. This is a finite list, hence a bounded prehistory suffices. Causality preserves all commands through that interval. Induction forces at least $(2j+1)QR_0$ of absolute effort in the experiment with delay $L_j$. This uses only the deadline on the highest derivative. Either final sign can be prescribed by choosing the starting sign of the alternating sequence. For $L_j\le D<L_{j+1}$ we have $L_0\le 2(H+R_0)$, so the numerator is at most $1+\log 3+(j+1)\log b_*$, which is at most $(2j+1)(1+\log 3+\log b_*)$. For $D<L_0$ use zero delay.

For the second assertion repeat the construction starting at $L_0=H\lceil(H+R_0+L)/H\rceil$. Put $a=\alpha^{1/(2n)}$ and $j=\lceil C_0\rceil$. If $H+R_0+L_j\le a$, the cost bound implies $\mathcal V\le2C_0 QR_0$, whereas the replay requires at least $(2j+1)QR_0$. Therefore $a<H+R_0+L_j\le(1+2b_*^j)(H+R_0+L)$.

Finally take any nominal record requiring a nonzero command and replay its prefix through that command on an initially zero plant with a fixed longer delay. Choose the first nonzero hold, say $Ku=w_0$. The error area on that hold is $|w_0|H^{n+1}/(n+1)!$, independent of the declared radius. Even a zero weight on effort cannot remove this obstruction. Let $R_0$ decrease to zero. This argument uses the freedom to prescribe history independently of the state.
\end{proof}

\subsection{Reduction to one trajectory and finite horizons}

\proofanchor{arg:thm:blind}
\begin{proof}[Proof of Theorem~\ref{thm:blind}]
Prescribe equal histories at the two extreme initial positions and delay $D$. Until $wH$ their inputs agree. The half-difference of the trajectories is therefore an admissible waiting trajectory. Its two absolute areas are bounded componentwise by the means of the corresponding areas. Its cost cannot exceed the larger of the two costs, by the triangle inequality in the plane. Monotonicity towards zero is preserved in this half-difference. Conversely, leave the input zero until $wH$. The reading then gives the true initial position $x_0$, including at a grid contact. Apply the chosen commands multiplied by $x_0/x$. Every area is multiplied by $|x_0|/x$ and the cap is preserved.
\end{proof}

\proofanchor{arg:cor:one-total}
\begin{proof}[Proof of Corollary~\ref{cor:one-total}]
After the wait use the largest admissible slope towards zero, then a slope of magnitude $r/H$ for one hold if needed. No law can spend less than $x$ in force area on the waiting trajectory. During the first $k$ active holds the position is at least $x-Qt$ in elapsed time. For any subsequent linear piece with endpoints $a,b$ the area is at least $H|a+b|/2\ge H(|a|-|b|)/2$. Summing gives at least $Hr/2$ for the remaining motion even with crossings. The proposed trajectory attains both bounds.
For the general inequality extend each motion by rest. The position difference stays at $\Delta$ during the common holds and is at least $\Delta-2Qt$ at time $t$ after them. Integrate over the next $m$ holds and use $|y_1|+|y_2|\ge y_1-y_2$. At time $(w+m)H$ the difference $\Delta_m$ is at least $\Delta-2QmH$. The same telescoping argument bounds the remaining area of the absolute difference from below by $H|\Delta_m|/2$. The force difference must have signed integral $-\Delta$. Taking $\Delta=2x$ and $m=k$ recovers the two lower bounds for the extreme pair.
\end{proof}

\proofanchor{arg:thm:repair}
\begin{proof}[Proof of Theorem~\ref{thm:repair}]
Keep the initial area $W$ in every prefix. On one unit hold let $p$ be the position polynomial and $a=\int_0^1|p|$. The primitive vanishing at zero has degree at most $n+1$ and its values at $i/(n+1)$, $0\le i\le n+1$, lie in $[-a,a]$. Thus $p$ is a linear combination of derivatives of the cardinal polynomials on these nodes with coefficients bounded by $a$. From the endpoint jet use the $n$ unit commands of Lemma~\ref{steer}. Both those commands and their position trace are linear in $p$. Apply this operation to each cardinal derivative. Let $L_n$ be the largest of one, the sum of all resulting absolute command areas and the sum of their absolute position areas. Then each replacement command is bounded by $L_na$, as is each additional area. The increase over the prefix cost is at most $P_1a$. The smallest of the first $N$ hold areas is at most $U_0/N$, proving the additive assertion.

For the sharper estimate consider any competitor with $J\le U_0$, padded by zeros. We have $E\ge x/4$. On the first active slot the position is $x+zt^n$. Its integral against $1-(n+2)t/(n+1)$ equals $nx/(2(n+1))$ and the multiplier has modulus at most one. Let $T_i$ be the remaining error area after $i$ active holds and $a_i=T_i-T_{i+1}$. On dropping the tail after hold $i+1$, the decrease in squared cost is at least $E T_{i+1}$. The decrease in cost is therefore at least $\eta T_{i+1}$. If $P_1 a_i\le\eta T_{i+1}$, the replacement fits the cap and costs no more than the removed tail. Otherwise $T_{i+1}<\rho T_i$. If none of the first $N-1$ cuts works, the last hold under consideration has $a_{N-1}\le U_0\rho^{N-1}$. Its replacement fits and adds at most $d_N$. Taking the infimum proves the claim without assuming an infinite-horizon minimizer.
\end{proof}

\subsection{The best monotone motion and its competitors}

\proofanchor{arg:thm:greedy}
\begin{proof}[Proof of Theorem~\ref{thm:greedy}]
A speed $v$ obliges the particle to cover at least $f(v)$ counting the present knot. The function is strictly increasing with slopes at least one. Until the braking constraint is active the speed rises to its limit or remains there. Once active, $f(v)-v=f((v-c)_+)$, so speed decreases by $c$ down to zero, with the last decrement possibly smaller. The first braking step cannot drop by more than $c$, since the preceding choice reserved at least the compulsory tail. Thus the motion is feasible, finite and unimodal.

For any competitor bounded by $p$ its partial sums satisfy
\[
 S_j\le\min\{S_{j-1}+\min(jc,p),\,S_{j-1}+f^{-1}(x-S_{j-1})\}.
\]
Both expressions are nondecreasing in $S_{j-1}$. Hence the greedy choice maximizes every $S_j$ by induction. A related argument compares squared speeds on a spatial grid in time-optimal path planning \citep[Lemma~1 of the preprint]{PhamPham2018}. Here summing $x-S_j$ over the time grid gives the smallest first moment. Take $p$ equal to the peak of the competitor. Its variation is at least $2p$, whereas the constructed motion has variation at most $2p$.

\begin{proofpic}{What is gained by moving half a unit three knots earlier?}{Both profiles have $x=7$, $c=1$, peak $p=2$ and variation $V=4$. Moving $1/2$ from knot $5$ to knot $2$ raises three partial sums by $1/2$ each. By \eqref{eq:whole-grid} the error area falls by $3/2$, whatever the wait.}
\label{viz:m5205}\begin{tikzpicture}[x=1cm,y=1cm,font=\footnotesize,>=Stealth]
  \begin{scope}[x=1.01cm,y=1.05cm]
    \foreach \y in {.5,1,1.5,2} \draw[slate!23] (0,\y)--(6,\y);
    \draw[->,slate] (0,0)--(6.48,0) node[right,ink] {$j$};
    \draw[->,slate] (0,0)--(0,2.38) node[above,ink] {$v_j$};
    \foreach \y/\lbl in {1/1,2/2}\node[left,ink] at (0,\y) {$\lbl$};
    \foreach \x in {0,...,6}\node[below,ink] at (\x,-.03) {$\x$};
    \draw[sea,very thick,line join=round] plot coordinates {(0,0) (1,1) (2,2) (3,2) (4,1.5) (5,.5) (6,0)};
    \draw[rust,thick,dashed,line join=round] plot coordinates {(0,0) (1,1) (2,1.5) (3,2) (4,1.5) (5,1) (6,0)};
    \foreach \x/\y in {2/1.5,5/1}
      \draw[rust,fill=white,thick] (\x,\y) ++(-.055,-.052) rectangle ++(.11,.104);
    \foreach \x/\y in {0/0,1/1,2/2,3/2,4/1.5,5/.5,6/0}\fill[sea] (\x,\y) circle (1.7pt);
    \draw[sea,very thick] (1,2.51)--(1.6,2.51) node[right] {greedy};
    \draw[rust,thick,dashed] (3.4,2.51)--(4,2.51) node[right] {competitor};
  \end{scope}
  \begin{scope}[shift={(8.24,0)},x=.95cm,y=3.45cm]
    \node[ink] at (2.9,.762) {$S_j^{\rm greedy}-S_j^{\rm competitor}$};
    \draw[slate!50,densely dotted] (0,.5)--(6,.5);
    \draw[->,slate] (0,0)--(6.43,0) node[right,ink] {$j$};
    \draw[->,slate] (0,0)--(0,.64);
    \node[left,ink] at (0,.5) {$1/2$};
    \foreach \x in {0,...,6}\node[below,ink] at (\x,-.009) {$\x$};
    \foreach \x in {2,3,4}{
      \filldraw[sea,fill=sea!11,thick] (\x-.36,0) rectangle (\x+.36,.5);
      \node[sea] at (\x,.25) {$\frac12$};
    }
    \foreach \x in {0,1,5,6}\fill[sea] (\x,0) circle (1.7pt);
  \end{scope}
\end{tikzpicture}
\end{proofpic}

For an explicit finite list let $U_0$ be a feasible monotone cost. Any improving peak satisfies $x^2/[2(U_0-wx)]\le p\le x$, by integrating $(x-pt)_+$. Use the attained peak, counting the ramp $c,\ldots,rc$ with $rc\le p\le(r+1)c$, then $k\ge1$ copies of $p$ and a braking tail starting at $b\in[(p-c)_+,p]$. A repeated ramp endpoint can be counted in the plateau. On $(m-1)c\le b\le mc$, $m\ge1$, the equation
\[
 x=cr(r+1)/2+kp+mb-cm(m-1)/2
\]
makes $b$ affine in $p$. The restrictions define an interval, the error area is affine there and the effort is $2p$. Clip the quadratic vertex to the interval. The bounds on $p$ bound $k$ by $x/p_{\min}$ and both $r,m$ by $1+x/c$.
\end{proof}

\proofanchor{arg:thm:plateau}
\begin{proof}[Proof of Theorem~\ref{thm:plateau}]
For sufficiency we need a comparison which continues to hold after the proposed motion has stopped. In Appendix~\ref{proof:thm:plateau} I extend the multiplier for the error area beyond that time and balance it against the changes in the absolute input area. The acceleration constraint gives the two additional endpoint cases $x=c$ and $x=2c$.
For the quantitative bound apply the same linear comparison with cap $\max(c,p)$. For both lists it gives
\[
 E^\circ(E-E^\circ)+\lambda V^\circ(V-V^\circ)\ge0 .
\]
Expanding both squares now proves the claim. When $p>c$ this gives a lower bound only. When $p\le c$ the list attains it and both deviations must vanish at any optimum of positive weight.

For necessity first suppose $0<x<c$ and $\lambda<(w+1)/12$. Every monotone competitor of peak $p$ has $E\ge wx+x+(x-p)$ and $V\ge2p$. The sum of the resulting weighted squares decreases up to $p=x$, so the single knot $x$ is best among monotone motions. For $x<c$ take instead $v_1=x+h$, $v_2=-h$ and $v_3=0$, with $0<2h<c-x$. Then $V=2x+4h$. The signed error integral after waiting is $x-h$. For later use, if $y>0$ on $[0,N)$ and $y=0$ on $[N,M]$, the right derivative in the position direction $r$ is
\[
 E'(0+)=\int_0^N r+\int_N^M|r|.
\]
Indeed, $(|y+hr|-|y|)/h$ tends pointwise to $r$ before $N$ and to $|r|$ thereafter as $h\downarrow0$. Its modulus is bounded by $|r|\in L^1[0,M]$, so dominated convergence applies. The same formula follows from the area subgradients used below in the proof of Theorem~\ref{thm:strip}. Here the last slot contributes $-h/6$ to the signed area and $h/6$ to the absolute area. Thus $E'(0+)=-1+2/6=-2/3$, and
\[
 (J^2)'(0+)=2x[-2(w+1)/3+8\lambda]<0 .
\]
Finally, if $c<x<2c$ and $\lambda<a_0/(6c)$, use $E\ge wx+2x-v_1$ and $V\ge2v_1$. The resulting bound on $J^2$ decreases for $0\le v_1\le c$ and is attained by $(c,x-c)$. Replace this list by $(c,x-c+h,-h)$ with $0<2h<2c-x$. Again $E'(0+)=-2/3$ by the same last-slot argument. Now $V=2c+2h$ and $(J^2)'(0+)=2[-2a_0/3+4\lambda c]<0$. This proves both exclusions.
\end{proof}

\subsection{Optimality of the flat and residual velocity profiles}\label{proof:thm:plateau}
\begin{proof}[Sufficiency in Theorem~\ref{thm:plateau}]
We compare the proposed profiles with all signed finite motions of displacement $x$, including those that continue after the proposed stopping time. The two lists are those following \eqref{eq:threshold}.

Write $v^*$ for either list, $N=k+1$, $a=E_*$ and $b=\lambda V_*=2\lambda p$, where stars denote the proposed motion. In the second case take $\theta=0$. Both formulas give $2b/a=k(k-1+2\theta)/2$. The second weight runs continuously between its two endpoints as $p$ decreases. The intervals cover all weights from $(w+1)/12$ upwards before imposing the cap. For $c<x\le2c$ the peak first reaches $c$ on the $k=2$ residual branch at $\lambda=a_0/(4c)$ and decreases thereafter.

We need an inequality that will remain true after the proposed motion has stopped. Write $\Lambda_j(t)=(1-|t-j|)_+$. For a continuous piecewise linear $F$ with $F(0)=0$, $|F'|\le1$ and $F(t)=t$ up to $N$, integration by parts gives
\[
 \int |y|\ge\int F'y=\int Fv,\qquad v=\sum_{j\ge1}v_j\Lambda_j .
\]
There is equality for $v^*$. Put $\beta=k+\theta$ and $d_j=\int_0^\infty \Lambda_j(t)(F(t)-\beta)\,dt$. Since both displacements equal $x$, $E-E_*\ge\sum_j d_j(v_j-v_j^*)$.

Set $g_1=b$ and $g_{j+1}=g_j+a d_j$. Up to $j=N-1$, $d_j=j-\beta$, so $g$ decreases to $g_N=-b$. In the second case $g_k=g_N$, covering both braking steps. Continue $F-\beta$ linearly through values $\delta=1-\theta,z,0$ at $N,N+1,N+2$, then keep it zero. Use $z=\theta$ for $k\ge2$ and $z=2\theta-1$ for $k=1$. The slope bound holds. The only remaining increments divided by $a$ are
\[
 d_N=(-\theta+4\delta+z)/6,\qquad d_{N+1}=(\delta+4z)/6,\qquad d_{N+2}=z/6.
\]
For $k\ge2$ these are nonnegative with sum $5/6\le2b/a$. For $k=1$ their partial sums are $\delta/2,2\theta/3,\theta-1/6$, all in $[0,\theta]=[0,2b/a]$ precisely in the required range. Thus $|g_j|\le b$ throughout, and $g_j\Delta v_j^*=b|\Delta v_j^*|$ for $\Delta v_j=v_j-v_{j-1}$. Summing by parts gives
\[
 b(V-V_*)\ge \sum_jg_j\Delta(v_j-v_j^*)=-a\sum_jd_j(v_j-v_j^*).
\]
Adding the error inequality multiplied by $a$ proves optimality by expansion of the two squares.

At $x=c$ we can use the cap to strengthen the error bound. Integrate the position with multiplier one on the first two holds, $-7/12$ on the first half of the third and $1/12$ on the second half, then zero. Substitution of the three quadratic pieces cancels $v_2,v_3$ and gives
\[
 E\ge (w+1)x+3(x-v_1)/4\ge (w+1)x .
\]
The single knot $x$ is therefore optimal at zero weight and also at $(w+1)/12$ by the preceding proof. Affinity of each squared cost in the weight proves optimality between the two.

For $c<x\le2c$ take $v^*=(c,x-c)$, $N=3$, $a=a_0$ and $\beta=2$. This time let $F-\beta$ take the values $1,0,-1,0,1,\ldots$ periodically at the successive integers from $N$ onwards, interpolating linearly. This continuation gives successive $d_j$ equal to $2/3,0,-2/3,0,\ldots$ from $j=N$. Put $g_1=a-b$ and $g_2=g_3=-b$. The same recursion holds. Since $v_1^*=c$ the first support can be any $g_1\ge b$, using $v_1\le c$. Subsequent supports remain in $[-b,b]$ when $2b\ge 2a/3$. Together these conditions give exactly the asserted interval for $(c,x-c)$.

At $x=2c$ the last braking step is also saturated. Use multiplier one on the first three holds, $-7/8$ on the fourth and $7/8$ times the negative of the previous half-slot multiplier on the fifth, then zero. Integration gives
\[
 E\ge(w+2+11/32)x-(1+11/32)v_1-(11/32)(v_2-v_3)
 \ge (w+2)x-c.
\]
The two inequalities $v_1\le c$ and $v_2-v_3\le c$ give the last step. Interpolation between zero weight and $a_0/(6c)$ proves the remaining assertion at this endpoint.
\end{proof}

\paragraph{A second optimality test for Section~\ref{sec:whole-numeric}.}\label{detail:cap}
Use the construction in Appendix~\ref{proof:thm:plateau}, allowing $g_j$ to support $b|\Delta v_j|$ on $[-c,c]$ at the proposed increment. At the positive endpoint this permits $g_j\ge b$ and at the negative endpoint $g_j\le-b$. For the candidate stopping at $N$, choose $g_1,\beta$ by the affine conditions $g_{j+1}=g_j+a(j-\beta)$ before $N$ and the support inequalities. For $\delta=N-\beta\ge0$, extend $F$ by $N-\min(t-N,\delta)$ for $t>N$. Then $d_N\ge\delta-1/3$, all later $d_j$ are nonnegative, and their sum including $d_N$ is $\delta/2-1/6+\delta^2/2$ by the partition of unity. It suffices that
\[
 g_N+a(\delta-1/3)\ge-b,\qquad
 g_N+a(\delta/2-1/6+\delta^2/2)\le b.
\]
A failed test leaves the question open for that test alone.

\subsection{Testing all later reversals}

\proofanchor{arg:thm:strip}
\begin{proof}[Proof of Theorem~\ref{thm:strip}]
\emph{Where the inequalities come from.}
At the proposed motion the right derivative of $J^2$ in any feasible direction is $2E(\dot E+(s/2)\dot V)$, with $E>0$ and $s$ fixed at \eqref{eq:pressure}. Thus $J^2$ and $E+(s/2)V$ have the same optimality test there by convexity, even at zero weight. For a fixed finite horizon $M>N$ pad the motion with zeros. In the velocity coordinates the constraints are the box on the increments, fixed endpoints and $\sum v_i=x$.

The position depends affinely on the knots in $L^\infty[0,M]$, where $y\mapsto\int_0^M|y|$ is finite and continuous. By \citet[(1.12), Corollaries~2C and~3A]{Rockafellar1971}, the area subgradients act on position variations as $\int_0^M\phi\,\Delta y$. Since $y>0$ before $N$ and vanishes thereafter, the measurable multipliers are exactly $\phi=1$ before $N$ and $|\phi|\le1$ afterwards, up to null sets. Write $F(t)=\int_0^t\phi$. Integration by parts gives the coefficients $\int F\Lambda_i$ on the displacement hyperplane, where $\Lambda_i(t)=(1-|t-i|)_+$.

The convex optimality condition on this polyhedron now gives a displacement multiplier $\beta$ and supports $g_i$ of $(s/2)|d|$ on $[-c,c]$ at the chosen increments. Specifically
\[
 g_{i+1}-g_i=\int F\Lambda_i-\beta,\qquad 1\le i<M .
\]
Indeed, sum by parts after applying the subgradient sum and linear composition rules \citep[Theorems~23.8 and~23.9]{Rockafellar1970}. Both areas are finite everywhere and the constraints are polyhedral, so feasibility suffices. Each $g_i$ includes the normal cone contribution of its cap. For $i<N$ the right side is $i-\beta$. Setting $\delta=N-\beta$ and $g_N=-s/2-e$ gives $g_i+s/2=P_i$ and exactly \eqref{eq:prices}.

For $1\le j\le M-N$, the quantity $g_{N+j}+s/2$ is the average over $[j-1,j]$ of
\[
 B(t)=-e+\delta/2-1/6+\delta t+\int_0^t(t-r)q(r)\,dr,\qquad q(r)=\phi(N+r).
\]
Indeed $B'(t)=F(N+t)-\beta$, so differences of averages give the triangular integrals above. In the first integral the part of $\Lambda_N$ to the left of $N$ contributes $\delta/2-1/6$. Integration gives \eqref{eq:strip} since every added increment is zero. In particular $0\le e\le\delta$ by the first average, and $\delta\le N/2$ by $d_1>0$. These bounds and weak-star compactness on the half-line give a common solution if solutions exist for every $M$, by nested closed constraints. Conversely each such solution supports the proposed motion against every finite competitor by truncation, just as in Theorem~\ref{thm:plateau}.

\emph{A single switch suffices for necessity.}
Start with $q=-1$. Among changes to meet the first lower bound, take $q=1$ on $[0,u]$ for the least possible $u$, then $-1$. Direct integration gives $Y_j=P^{+}_j-e$. This choice minimizes every subsequent average simultaneously subject to the first lower bound. On $0\le t<1$ the ratio
\[
 \frac{K_j(t)}{K_1(t)}=\frac{2j-1-2t}{(1-t)^2}
\]
is increasing for $j\ge2$. Put $g=(1+q)/2$ and $d\mu=K_1(t)\,dt$ on $[0,1)$. Nonnegativity of the kernels allows us to set $g=0$ later and reduce its first-slot mass to the least required. At fixed mass the bathtub principle \citep[Theorem~1.14]{LiebLoss2001} minimizes every $\int(K_j/K_1)g\,d\mu$ on the same initial interval. Zero and full mass force $g=0$ and $g=1$, respectively, almost everywhere on the first slot. Hence \eqref{eq:finite-strip} is necessary already at $M=N+K$.

\emph{Completing the motion of the multiplier.}
For $j\ge2$ successive differences in \eqref{eq:future} are $\delta+2u-j$. The maximum is therefore at the index in the statement, which is at most $K$. If $P^{+}_2<e+2/3$, increase $u$ until equality. This is possible since $P^{+}_2(\delta,1)=2\delta+2/3$. With the adjusted value, still denoted by $u$, put $z=\delta+2u$. Then
\[
 P^{+}_2-P^{+}_1=z-1-u^3/3,\qquad
 P^{+}_2=2z-4/3-u-u^2 .
\]
Thus $P^{+}_2\ge e+2/3$ implies $z\ge1+(e+u+u^2)/2$ and $P^{+}_2\ge P^{+}_1$. If an adjustment was made, $P^{+}_1\ge e$ also gives $z\le 1+2/3+u^3/3\le2$. The new maximum over $j\ge2$ is then $e+2/3\le e+s$. Otherwise the original bound still holds.

Let $m=\max(2,\lceil z\rceil)$ and $h=m-z\in[0,1]$. Keep the switched multiplier through time $N+m$. From there prescribe $F-\beta$ at successive integer knots by repeating
\[
 -h,\quad h-1,\quad h,\quad 1-h
\]
with linear interpolation. The incoming value one step earlier is $1-h$. Slopes have modulus at most one. The next four differences of averages are $-2h/3,-2(1-h)/3,2h/3,2(1-h)/3$, and repeat. Thus the averages stay between their maximum and that maximum minus $2/3$. This proves \eqref{eq:strip} and sufficiency.
\end{proof}

\begin{proofpic}{Why the support stays in the strip after four holds}{For $h=1/3$ the first two changes in the averages are $-2/9$ and $-4/9$. The next two undo them. In general the total drop is $2h/3+2(1-h)/3=2/3$, so the entire continuation fits in the strip once $2/3\le Y_m\le s$.}
\label{viz:m5321}\begin{tikzpicture}[x=1cm,y=1cm,font=\footnotesize,>=Stealth]
  \begin{scope}[x=1.02cm,y=1.48cm]
    \node[ink] at (3.1,1.12) {$F(N+m+r)-\beta$};
    \draw[->,slate] (-.32,0)--(6.4,0) node[right,ink] {$r$};
    \foreach \y/\lbl in {-.66667/{-2/3},.66667/{2/3}}{
      \draw[slate!40,densely dotted] (0,\y)--(6,\y);
      \node[left,ink] at (0,\y) {$\lbl$};
    }
    \foreach \x in {0,...,6}{
      \draw[slate!20] (\x,-.7)--(\x,.7);
      \node[below,ink] at (\x,-.76) {$\x$};
    }
    \draw[sea,very thick,line join=round] plot coordinates {(0,-.33333) (1,-.66667) (2,.33333) (3,.66667) (4,-.33333)};
    \draw[sea,thick,dashed] (4,-.33333)--(5,-.66667)--(6,.33333);
    \foreach \x/\y in {0/-.33333,1/-.66667,2/.33333,3/.66667,4/-.33333,5/-.66667,6/.33333}
      \fill[sea] (\x,\y) circle (1.8pt);
  \end{scope}
  \begin{scope}[shift={(8.78,0)},x=.89cm,y=2.96cm]
    \node[ink] at (2.7,.56) {$Y_{m+r}$};
    \fill[mist] (0,-.33333) rectangle (6,.33333);
    \foreach \y/\lbl in {.33333/{Y_m},-.33333/{Y_m-\frac23}}{
      \draw[slate!65] (0,\y)--(6,\y);
      \node[left,ink] at (0,\y) {$\lbl$};
    }
    \foreach \x in {0,...,6}
      \node[below,ink] at (\x,-.38) {$\x$};
    \draw[->,slate] (6,-.38)--(6.4,-.38) node[right,ink] {$r$};
    \draw[rust,thick] plot coordinates {(0,.33333) (1,.11111) (2,-.33333) (3,-.11111) (4,.33333)};
    \draw[rust,thick,dashed] (4,.33333)--(5,.11111)--(6,-.33333);
    \foreach \x/\y in {0/.33333,1/.11111,2/-.33333,3/-.11111,4/.33333,5/.11111,6/-.33333}
      \fill[rust] (\x,\y) circle (1.8pt);
  \end{scope}
\end{tikzpicture}
\end{proofpic}

\subsection{Why just five larger displacements remain}\label{proof:thm:shortlist}
Write $j=N-i$ in \eqref{eq:pressure}. For the averages $Y_j$ on the subsequent holds use the function $B$ from the proof of Theorem~\ref{thm:strip}. We are in the range $x>2c$, $0\le s<2/3$.

\proofanchor{arg:4862}
\begin{proof}[Proof of Theorem~\ref{thm:shortlist}]
If the last decrement is unsaturated then $e=0$ and $Y_1\ge\delta-1/3$ gives $\delta<1$. Every earlier price is positive, so all earlier increments are nonnegative. The first is saturated since $N\ge3$ and $f_{N-1}\ge f_2>1$. This contradicts $v_{N-1}<c$. Hence $v_{N-1}=c$.

Whenever $f_j\ge e$ for $j\ge1$, $\delta\le(j+1)/2$, so $f_{j+1}-f_j=j+1-\delta\ge1>s$. Thus at most one earlier price lies in $[0,s]$. In forward time there is a run of $+c$ increments, at most one intermediate increment, then a run of $-c$ increments. The sum of the increments vanishes, so the possible intermediate increment is zero or can be included in a saturated run. Hence $v_i=c\min(i,N-i)$.

Write $N=2m+\varepsilon$ with $\varepsilon\in\{0,1\}$, and $k=m-1+\varepsilon$. Then $x/c=m(m+\varepsilon)$ and \eqref{eq:prices} implies $f_k\le e+\varepsilon s$. The nonnegative kernels $K_2-K_1$ and $K_2-3K_1$ give
\[
 Y_2-Y_1\ge\delta-1,\qquad Y_2-3Y_1\ge 2e-\delta-1/3 .
\]
Both bounds follow by substituting $q=-1$. Thus $\delta\le1+s$, $2e\le\delta+1/3+s$, and
\[
 (k+1+\varepsilon)s\ge k(k-1)/2-2/3 .
\]
This excludes $k\ge4$ and gives the two lower bounds for $k=3$. For $k=2$ it gives $1/12$ and $1/9$, respectively.

For $N=7,8$ take $s_0=7/15,7/12$, respectively, $\delta=1+s_0$ and $e=\delta-1/3$. The prices satisfy \eqref{eq:prices} from $s_0$ to $2/3$. Use $q=-1$ for two holds, $q=2-\delta$ for one, then zero. We get $Y_1=0$, $Y_2=s_0$. On the third hold $B$ decreases from $3\delta/2-11/6$ to $2\delta-17/6$, both in $[0,s_0]$, then stays constant. For $N=4$ the same test as at $x=2c$ in Theorem~\ref{thm:plateau}, shifted by one hold, gives for every signed competitor
\[
 E\ge(w+3+11/32)x-(2+11/32)v_1-(1+11/32)v_2-(11/32)(v_3-v_4).
\]
Using $v_1\le c$, $v_3-v_4\le c$ and $V\ge2v_2$ proves optimality of $(c,2c,c)$ for $s\le2/3$ by the supporting inequality for $E+(s/2)V$.

For $N=5,6$ the feasible widths in $[0,2/3]$ form a closed interval by compactness and convexity. At $s=2/3$ use $\delta=11/10$, $e=4/5$, $q=-7/10,-2/5$ on successive holds, then zero. The first two averages are strictly inside the interval and $B$ is constant from time two with value $8/15$. This proves the assertion about the endpoints.

For $N=5,6$ the corresponding displacements $r=x/c$ are $6,9$, respectively. One can compute $\sigma_r$ with a prescribed error. Take an even integer $L\ge7000$ and use a mesh of width $L^{-3}$ on each of the first $L$ holds. For the lower program impose just these $L$ averages, relaxing each end by $2/L^2$. The kernels are 1-Lipschitz, so replacing an exact control by cell means is feasible. For the upper program impose the unrelaxed averages, $B'(L)=0$ and $0\le B(L)\le s$. Continue with zero control. Write $\ell_L,u_L$ for the least widths of the two rational linear programs. Then
\[
  \ell_L\le\sigma_r\le u_L,\qquad u_L-\ell_L\le 7000/L .
\]
The last estimate is intended to establish convergence. Much smaller programs suffice for the numerical bounds in Section~\ref{sec:all-ex}.

To see this, start from any feasible lower width $s\le2/3$. Put $h=1/L$, $v_i=B'(i)$ and $a_i=B(i)+v_i/2$. On slot $i$ the control $q_i(t)=q(i+t)$ contributes its moments against $1$, $3/2-t$ and $(1-t)^2/2$ to $v_{i+1}-v_i$, $a_{i+1}-a_i-v_i$ and $Y_{i+1}-a_i$, respectively. Thus $|a_i|\le3$ for $i<L$ and $|v_i|\le8$ for $i\le L-2$. Two further updates give $|a_i|\le14$ and $|v_i|\le10$ through $L$.

Shrink the knot data by $\theta_i=1-ih$. To pass exactly from one scaled knot to the next, add to $\theta_iq_i$ the two-level function
\[
 5d-4b+8(b-d)\mathbf1_{[0,1/2)}(t),\qquad
 d=-hv_{i+1},\quad b=-ha_{i+1}.
\]
Its first two moments just listed are $d,b$, and its magnitude is at most $106h$. Thus the terminal data vanish and the new averages lie in $[-107h,s+107h]$. Mix the entire construction with fraction $7000h$ of the preceding solution at $2/3$. Its control has magnitude at most $7/10$ and its averages have slack at least $1/60$. This removes both violations, preserves the terminal conditions and increases the width by at most $7000h$. All changes use the same mesh.

\end{proof}

\subsection{The gap at four cap units and the set of weights}

\proofanchor{arg:thm:four}
\begin{proof}[Proof of Theorem~\ref{thm:four}]
Divide all speeds and distances by $c$. The squared cost is divided by $c^2$ and $\lambda$ is unchanged. For peak $p\in[1,2]$, the greedy profiles and their areas are
\[
\begin{array}{c|c|c}
 p&\text{positive knots}&E-4w\\ \hline
 {[4/3,2]}&(1,p,2-p/2,1-p/2)&11-3p/2\\
 {[1,4/3]}&(1,p,p,3-2p)&13-3p .
\end{array}
\]
Omit a zero at the end. On either open segment the stationary value of $s=4\lambda p/E$ equals the magnitude of the area slope. At a corner take the interval between adjacent slopes. This follows also from convexity of the best area as a function of the speed cap by mixing trajectories. Just below $p=1$ the profile is $(p,p,p,p,4-4p)$ and the slope magnitude is ten.

At $p=2$, $s=2\lambda/(w+2)$. The price conditions give $1-\delta\le e$ and $e+s\le3-2\delta$. Write $t=1-u$. The first lower bound and third upper bound of Theorem~\ref{thm:strip} imply
\[
 \delta\ge1/2+t^3/6,\qquad
 5\delta-19/3+5u-u^2\le0 .
\]
Hence $5t^3-6t^2-18t+1\le0$. The polynomial is strictly decreasing on $[0,1]$, so $t\ge t_0$ and $s\le2-\delta\le s_0$. At equality use $\delta=1/2+t_0^3/6$, $e=1-\delta$, $u=1-t_0$. The largest upper test is at $j=3$ and holds with equality. The same profile is optimal at zero weight by Theorem~\ref{thm:shortlist}. Affinity of squared cost in $\lambda$ gives the whole first interval.

For $4/3<p<2$ the first and last braking steps give $e=0$ and $f_2=0$, so $\delta=3/2$. Then $P^{+}_2\ge5/3>s=3/2$, an impossibility. At $p=4/3$ we have $e=0$, $s=f_3=6-3\delta$ with $1\le\delta\le3/2$. The second test requires $s\ge2\delta-4/3$, equivalently $s\ge8/5$. This is sufficient with $u=0$. Since $E=4w+9$, this is precisely the second endpoint in \eqref{eq:disconnected}.

For $1<p<4/3$ take $\delta=1$, $e=u=0$, $s=3$. The same parameters work at $p=1$ throughout $3\le s\le6$. From $s=6$ through $s=10$ use the $k=4$ flat branch of Theorem~\ref{thm:plateau}. Its subsequent branches supply the remaining profiles, all with peak at most one. These cases exhaust the monotone optima.

For $\lambda=3$ the upper interval applies only at $w=0$. Since $6/5<s_0<3/2$, the lower interval applies precisely at integers $w\ge3$. Now use $w=\lceil D/H\rceil$ and the equality of attainable bounds, with and without monotonicity, in Theorem~\ref{thm:blind}.

One can exhibit the improvement throughout the gap. For a direction $\xi$ in the velocity knots let $\dot E,\dot V$ denote the right derivatives along that direction. By the derivative formula in the proof of Theorem~\ref{thm:plateau}, only the position variation after the original stop enters $\dot E$ in absolute value. The following lists, starting at knot one, are padded with zeros. Here $b=t_0^2/(3+2t_0-t_0^2)$.
\[
\begin{array}{c|c|c|c}
p& \xi &\dot E&\dot V\\ \hline
2&(0,-2+2b,1,1,-b,-b)&(2-3b)s_0&-4+6b\\
4/3<p<2&(0,0,1,1,-1,-1)&-5/3&2\\
4/3&(0,1,1,1,-3/2,-3/2)&-4&5
\end{array}
\]
Every list sums to zero and points inwards or tangentially at saturated increments. For the first row the position variation on the first extra slot is $(1-t)^2/2+bt^2/2-2b$, with its only zero there at $1-t_0$. Integrating on either side and on the two remaining negative slots gives the displayed derivative using the cubic. In the last two rows the whole extra tail is nonpositive. Substitution gives $\dot E+(s/2)\dot V<0$ in each corresponding part of the gap.
\end{proof}

\proofanchor{arg:cor:components}
\begin{proof}[Proof of Corollary~\ref{cor:components}]
The unbounded interval follows from \eqref{eq:flat-weight} and the intervening residual profiles. On the compact interval of smaller weights a fixed feasible monotone motion gives a uniform cost bound. The peak and length bounds in Theorem~\ref{thm:greedy} therefore give a common finite horizon for a choice of best monotone motion at each such weight. Whenever some monotone motion is globally optimal this choice is also globally optimal.

There are only finitely many patterns of the five increment types in \eqref{eq:prices} up to this horizon. For fixed $N$ and pattern, feasibility of \eqref{eq:prices} and \eqref{eq:strip} depends on the motion only through $s$. The allowed values of $s$ form an interval by convexity. Given two optimal motions with the same pattern, interpolate their velocities and their prices separately. The velocity interpolation preserves signs, saturation types, displacement and first stopping time. Its areas $E,V$ are continuous and strictly positive. Thus $\lambda=sE/(2V)$ varies continuously between the two original weights. Every intervening weight admits a monotone optimum with that pattern.

Finally, along any converging sequence of weights in the bounded region take the uniformly short optimal monotone motions, pad by zeros and pass to a convergent subsequence. Feasibility and cost are continuous in these coordinates. Comparison with each fixed signed competitor passes to the limit. The union is closed, so taking the closure of each of finitely many intervals adds no weights.
\end{proof}

\section{Proofs for finite settling, reversals and contact asymptotics}\label{app:reversal}

\subsection{Relaxed minimizers and the terminal test}\label{detail:local}

\proofanchor{arg:thm:relax}
\begin{proof}[Proof of Theorem~\ref{thm:relax}]
\emph{The cost of stopping.} The monic quadratic of least $L^1$ norm on $[0,1]$ is $(t-1/4)(t-3/4)$, of norm $1/16$, by the theorem of \citet{KZ1873} in the form of \citet[Corollary~2.6, (2.8)]{Dryanov2012} rescaled from $[-1,1]$. The leading coefficient of the position on slot $i$ is $-D_i/2$, so $|D_i|\le32a_i$.

For the repair in Theorem~\ref{thm:repair}, let $A,B,C$ be the signed position integrals on the first quarter, middle half and last quarter of this slot. Put $z_i=y(i)-v_i/2$. Integrating gives
\[
 3z_i=-13A+19B-13C,\qquad
 3(z_i-v_i)=-77A+67B-45C .
\]
Thus $|z_i|+|z_i-v_i|\le32a_i$, $|z_i|\le19a_i/3$ and $|v_i|\le32a_i$. Summing $|D_i|\le32a_i$ from $i=n$ gives the effort-tail estimate. Both the speed knots and increments are absolutely summable, even at zero effort weight. In particular $y(i),v_i\to0$ and $\sum v_i=x$.

Keep the trajectory up to knot $i$ and use the next speeds $z_i,0$. This gives exact rest in two holds. The added effort is at most $32a_i$. The new position on the first hold is $z_i(1-t^2/2)+v_i(1-t)^2/2$ in local time. Including the last hold gives area at most $|z_i|+|v_i|/6\le12a_i$. For large $i$ the repair fits the cap. The repaired costs converge to the original cost.

\emph{Existence.} Use the compact-control case of \citet[Appendix~B, Theorem~10.1, p.~292]{KG1988}, based on \citet[Theorems~1--2]{KG1985}. Augment the knot state by nonnegative accumulated areas $(A_i,B_i)$, initially $(wx,0)$, with increments $(a_i,|D_i|)$. Charge the increase in $A_i^2+\lambda B_i^2$ at each step. The sum is $J^2-(wx)^2$. The initial state is fixed, the constraint graph is closed, the controls lie in $[-c,c]$, and both the transition and the nonnegative stage cost are continuous. A finite feasible motion exists. This gives a relaxed minimum, and the repair identifies its value with the finite infimum.

\emph{A bound retaining the initial position.} The classical estimate $V\le12T_0$ follows by even reflection from \citet[(1.2) in the Russian original]{Vinogradov2020} with $r=m=2$ and $\sigma=\pi$. For a start at rest on the half-line we can retain a boundary term.
\begin{equation}\label{eq:spline-bound}
 V+6x\le V+W_0\le12T_0,\qquad W_i=|D_i|+6a_i .
\end{equation}
Write $b_i=\int_i^{i+1}y$. Then $b_0=x-D_0/6$, so $W_0\ge6x$. Integrating on adjacent slots gives
\[
 6(b_{i-1}-2b_i+b_{i+1})=-(D_{i-1}+4D_i+D_{i+1})
\]
with $b_{-1}=b_0$, $D_{-1}=D_0$. Thus $5|D_0|\le6a_0+W_1$ and, for $i\ge1$,
$2|D_i|\le24a_i+W_{i-1}-2W_i+W_{i+1}$. Summing through $n$ gives
$2\sum_{i=0}^n |D_i|+2W_0\le24\sum_{i=0}^n a_i+W_{n+1}-W_n$.
Now $W_n\to0$, proving \eqref{eq:spline-bound}.

\emph{Decay.} At an optimum, if $32a_i\le c$ then $T_i\le P a_i$. Indeed, let $E',V'$ refer to the repair. We have $E'\le E-T_i+12a_i$ and $V'-V\le32a_i$. Optimality and \eqref{eq:spline-bound} for both motions give
\[
 (T_i-12a_i)(E+E')\le E^2-(E')^2
 \le\lambda(V'-V)(V'+V)\le384\lambda a_i(E+E').
\]
Cancel the positive factor $E+E'$. Among slots $0,\ldots,M$ at least one has $32a_i\le c$, so $T_M\le Pc/32$. Thereafter $a_i\ge T_i/P$ also in the case $32a_i>c$, proving \eqref{eq:signed-decay}.

\emph{Why a nonsettling optimum must oscillate.} An identically zero slot in an optimum implies permanent rest from that slot, since deleting any subsequent excursion strictly saves area. Far enough out all increments are strictly inside the cap. Take an integer $\ell$ with $\ell^2>4\beta$. Suppose the error has one weak sign $\sigma\in\{-1,1\}$ on a late block starting at $i$. Change only $D_i,D_{i+\ell},D_{i+2\ell}$ by $h\sigma\ell(1,-2,1)$, $h>0$. The changes in knot velocity are $h\sigma\ell$ for $\ell$ knots and $-h\sigma\ell$ for the next $\ell$. Their sum is zero, so both the position and the velocity agree with the original motion after $2\ell+1$ holds. The error has strict sign $\sigma$ almost everywhere on the block, since each slot polynomial is nonzero. Its area derivative is the signed first moment of the velocity change divided by $h$, namely $-\ell^3$. The effort derivative is at most $4\ell$. The sign of the right derivative of the squared cost is the sign of $\dot E+\beta\dot V$, which is negative.

\begin{proofpic}{Three changes in acceleration preserve both terminal conditions}{Take $\ell=3$ and divide the changes by $h\sigma\ell$. The two blocks of velocity knots sum to zero. Each negative knot occurs three holds after its positive partner, so the first moment of the normalized change is $-9$. Multiplication by $\sigma^2\ell=3$ gives the area derivative $-27$.}
\label{viz:m5454}\begin{tikzpicture}[x=1cm,y=1cm,font=\footnotesize,>=Stealth]
  \begin{scope}[x=.87cm,y=.73cm]
    \node[ink] at (3,1.93) {Changes in $D_{i+r}$};
    \draw[->,slate] (-.35,0)--(7.46,0) node[right,ink] {$r$};
    \foreach \x in {1,2,4,5,7}{\fill[slate] (\x,0) circle (1.2pt);}
    \foreach \x in {0,6}{
      \draw[sea,very thick] (\x,0)--(\x,1);
      \fill[sea] (\x,1) circle (2pt) node[above] {$+1$};
      \node[below,ink] at (\x,0) {$\x$};
    }
    \draw[rust,very thick] (3,0)--(3,-2);
    \fill[rust] (3,-2) circle (2pt) node[right] {$-2$};
    \node[above,ink] at (3,0) {$3$};
  \end{scope}
  \begin{scope}[shift={(7.91,0)},x=.87cm,y=1cm]
    \node[ink] at (3.5,1.41) {Changes in $v_{i+r}$};
    \fill[sea!13] (0,0)--(1,1)--(3,1)--(3.5,0)--cycle;
    \fill[rust!13] (3.5,0)--(4,-1)--(6,-1)--(7,0)--cycle;
    \draw[->,slate] (-.35,0)--(7.46,0) node[right,ink] {$r$};
    \draw[sea,very thick,line join=round] (0,0)--(1,1)--(3,1)--(3.5,0);
    \draw[rust,very thick,line join=round] (3.5,0)--(4,-1)--(6,-1)--(7,0);
    \foreach \x in {1,2,3}{
      \fill[sea] (\x,1) circle (1.8pt);
      \node[below,ink] at (\x,0) {$\x$};
    }
    \foreach \x in {4,5,6}{
      \fill[rust] (\x,-1) circle (1.8pt);
      \node[above,ink] at (\x,0) {$\x$};
    }
    \node[sea] at (2,.51) {$+1$};
    \node[rust] at (5,-.51) {$-1$};
    \fill[ink] (0,0) circle (1.8pt) node[below] {$0$};
    \fill[ink] (7,0) circle (1.8pt) node[above] {$7$};
  \end{scope}
\end{tikzpicture}
\end{proofpic}

A reversal is a change of sign of the velocity, ignoring intervals of rest. Arbitrarily many alternating position signs require arbitrarily many reversals by the mean value theorem. The same existence theorem applies with a bound $R$ on reversals. Append a sign $\sigma_i\in\{-1,1\}$ satisfying $\sigma_i v_i\ge0$ and a counter in $\{0,\ldots,R\}$, initially zero. Choose the next sign as a discrete control and count each sign change. The graph remains closed and the initial sign is free. Linear interpolation and free signs at zero make this equivalent to the reversal bound. A minimizing subsequence with that bound would give a relaxed optimum with at most $R$ reversals, hence a finite one. Taking $R=q-1$ gives the asserted transfer of any fixed lower bound. Conversely, a finite optimum supplies a constant minimizing sequence.
\end{proof}

\paragraph{Sufficiency of the local test~\eqref{eq:bump-support}.}
For the adjacent velocity variations of Section~\ref{sec:signed}, the support condition makes the first-order terms vanish. For two finite motions the velocity difference has sum zero and is a sum of the adjacent differences defining~\eqref{eq:bump}, with coefficients equal to its running sums. Thus the linear terms in the support inequalities cancel. This proves optimality for $E+\beta V$ and hence for $J$ at $\lambda=\beta E/V$. For a geometrically decaying candidate and bounded slopes the same comparison with any finite competitor holds by absolute convergence of the running sums. For relaxed minimizers \eqref{eq:signed-decay} gives the same convergence. This observation also permits comparison between such minimizers.

\proofanchor{arg:thm:tail-price}
\begin{proof}[Proof of Theorem~\ref{thm:tail-price}]
If the middle slot of \eqref{eq:bump} has constant weak sign and is nonzero, the favourable variation saves at least $1/3$ in area to first order even if both neighbours are adverse. Its effort derivative is at most four. The derivative estimate follows by domination by $B_j$, including at zeros. Thus the three increments cannot all be slack. The last nonzero hold has one sign since it ends at rest, and the next increment is zero. This proves the first assertion.

In the nonsettling case the increments tend to zero, so every sufficiently late open hold contains both signs. At a knot with $y(j)y'(j)\ge0$, such a crossing would end with the derivative pointing away from zero and with strictly larger magnitude. Indeed, after reflection the quadratic starts nonnegative with nonnegative slope, becomes negative and must have negative curvature. Its final slope is less than the negative of its initial slope by the trapezoidal rule. Repetition contradicts $v_i\to0$. Thus $y(j)v_j>0$ at late knots. Two crossings in a slot would end with the derivative pointing outwards. Hence the knot signs alternate, and so do the velocity signs. The single extremum follows the crossing.

Finally \eqref{eq:spline-bound} gives $V<12E$ since $x>0$. Hence $\beta<1/12$ even at $\lambda=1/144$. For the stated weights $P\le44/3$ and $\rho\le41/44$. With $M=\lceil32(U-wx)/c\rceil$, \eqref{eq:signed-decay} gives $T_{M+39}<c/32$ since $(41/44)^{39}(44/3)<1$. A saturated slot costs at least $c/32$. Applying the first assertion gives \eqref{eq:stop-limit}.
In the nonsettling case, $|D_i|\le32a_i\le32T_{M+39}<c$ for $i\ge M+39$. For every $j\ge M+40$ the three increments in \eqref{eq:bump} are therefore slack. An identically zero slot would imply permanent rest. The middle slot must contain both signs, and the preceding argument gives the claimed order and uniqueness of the crossing and reversal from this index onwards.
\end{proof}

\subsection{Crossing phases and the critical weight}

\proofanchor{arg:thm:cascade-opt}
\begin{proof}[Proof of Theorem~\ref{thm:cascade-opt}]
\emph{The crossing times.} At zero price with slack increments, \eqref{eq:bump-support} reads $\int B_j\phi=0$. On a bounded interval the Hobby--Rice theorem \citep{HobbyRice1965} gives a sign function annihilating $m$ such moments with at most $m$ sign changes \citep[Theorem~A]{Pinkus1976}. For the spline system these conditions describe the knots of optimal interpolation \citep{MRW1976,GaffneyPowell1976}. See \citet[Chapter~XIII, pp.~193, 199]{Boor2001} for the sign formulation and the independent derivations. We need the signs on a half-line, the nonzero moments when effort is priced and a continuation beyond the last moving slot.

Fix $0\le\beta\le1/6$ and minimize $E+\beta V$. The polynomials $L,C,R$ and the crossing equation~\eqref{eq:clipped} are given immediately after Theorem~\ref{thm:cascade-opt}. In that equation $\theta_0=0$ encodes a positive first hold. The upper limit $2/3=C(1)$ permits a last hold with no interior crossing.

Iterate the right side followed by $C^{-1}$, starting from the zero sequence. All three polynomials are increasing on $[0,1]$. Each iterate is nondecreasing both in $j$ and in the iteration count. The pointwise limit solves \eqref{eq:clipped}. Passing to the limit in $j$ gives $3\tau^2-2\tau^3=\min(1,1/2+6\beta)$ for its limit $\tau$. For $\beta>1/12$ the expression before clipping eventually exceeds $2/3$, so some $\theta_m=1$. For $\beta\le1/12$ equality would require $\theta_{m-1}=1$, impossible by descent. Use $m=\infty$ when there is no contact and otherwise take the first contact.

\begin{proofpic}{Reaching the end of a hold or only approaching it}{In \eqref{eq:clipped} the first contact with $1$ occurs at $j=4$ for $\beta=1/10$. For $\beta=1/12$ the limit is also $1$, but a first contact would force the preceding phase to equal $1$ as well.}
\label{viz:m5480}\begin{tikzpicture}[x=1.03cm,y=7.25cm,font=\footnotesize,>=Stealth]
  \foreach \y/\lbl in {.7/{0.7},.8/{0.8},.9/{0.9},1/1}{
    \draw[slate!32,densely dotted] (.4,\y)--(10.3,\y);
    \node[left,ink] at (.4,\y) {$\lbl$};
  }
  \draw[slate,->] (.4,.62)--(.4,1.04) node[above,ink] {$\theta_j$};
  \draw[slate,->] (.4,.62)--(10.55,.62) node[right,ink] {$j$};
  \foreach \x in {1,...,10}
    \draw[slate] (\x,.62)--(\x,.607) node[below,ink] {$\x$};
  \draw[slate!75,dashed,thick] plot coordinates {(1,.6644867) (2,.7345210) (3,.7598389) (4,.7704145) (5,.7750743) (6,.7771744) (7,.7781303) (8,.7785674) (9,.7787676) (10,.7788595)};
  \foreach \x/\y in {1/.6644867,2/.7345210,3/.7598389,4/.7704145,5/.7750743,6/.7771744,7/.7781303,8/.7785674,9/.7787676,10/.7788595}
    \draw[slate,fill=white,thick] (\x,\y) ++(-.046,-.0062) rectangle ++(.092,.0124);
  \draw[sea,very thick] plot coordinates {(1,.7260962) (2,.8215459) (3,.8671816) (4,.8942163) (5,.9121382) (6,.9248961) (7,.9344401) (8,.9418474) (9,.9477619) (10,.9525924)};
  \foreach \x/\y in {1/.7260962,2/.8215459,3/.8671816,4/.8942163,5/.9121382,6/.9248961,7/.9344401,8/.9418474,9/.9477619,10/.9525924}
    \fill[sea] (\x,\y) circle (1.7pt);
  \draw[rust,thick,densely dotted] (4,.947)--(4,.99);
  \draw[rust,thick] (1,.7757539)--(2,.8985409)--(3,.9757328)--(4,1);
  \draw[rust,thick,dashed] (4,1)--(10,1);
  \foreach \x/\y in {1/.7757539,2/.8985409,3/.9757328,4/1}
    \draw[rust,thick,fill=white] (\x,\y) circle (2.1pt);
  \node[rust,above] at (4,1.002) {$m=4$};
  \node[anchor=west,rust] at (10.4,1.014) {$\beta=1/10$};
  \node[anchor=west,sea] at (10.4,.938) {$\beta=1/12$};
  \node[anchor=west,slate] at (10.4,.77886) {$\beta=1/16$};
\end{tikzpicture}
\end{proofpic}

The nondecreasing solution is unique. For two such solutions take the positive parts of the differences in \eqref{eq:clipped}, sum to $n$ and shift indices. The sum of the positive differences of $C-L-R$ is at most the positive difference of $R$ at $n+1$. This uses the common ordering of $C,L,R$ at each index. The boundary term vanishes in the limit since both solutions tend to the same $\tau$. Now $C-L-R=t^2-2t^3/3$ is strictly increasing. Interchanging the solutions proves equality. Pointwise continuity in $\beta$ follows by subsequence compactness and uniqueness. Iteration also gives monotonicity in $\beta$.

\emph{The speeds.} Seek $v_j=(-1)^{j+1}p_j$ for $j\ge1$, with $p_j>0$ up to $m$ and zero beyond. Consider the backward recursion~\eqref{eq:ratios}.

Use $r_j=0$ for $j\ge m$ if $m$ is finite. Dropping $L$ in \eqref{eq:clipped} and successively inserting $0,1/4,2/5$ as lower bounds for the next phase gives $\theta_j>4/9$ for all $j\ge1$. On $[0,5/13]$ the fraction maps back to that interval since it is at most $(1-\theta_j)/(1+\theta_j)$ when $\theta_j<1$ and is zero otherwise. Its derivative in $r_{j+1}$ is at most $(1+\theta_j)^{-2}$, by the same denominator bound. Thus backward iteration has a unique limit independent of the remote terminal value in this interval. The ratios are continuous in $\beta$ by uniform contraction.

Set $p_1=x/(1/2+H_1)$ and $p_{j+1}=r_jp_j$. Then $y(j)=(-1)^{j+1}p_j H_j$ for $j\ge1$. Indeed the first hold gives $y(1)=x-p_1/2$, and \eqref{eq:ratios} is precisely the trapezoidal identity $H_j+r_j H_{j+1}=(1-r_j)/2$. The oriented position on each active slot $1\le j\le m$ is
\[
 p_j\left(H_j-t+(1+r_j)t^2/2\right).
\]
Its first zero is $\theta_j$. For $j<m$ the other endpoint has the opposite sign, and the extremum at $1/(1+r_j)$ is strictly later than the crossing. For finite $m$ the last polynomial is $p_m(1-t)^2/2$. This gives exactly $m-1$ reversals and $m+1$ holds when $m$ is finite.

The largest increment in modulus is $p_1(1+r_1)$. This gives exactly the cap condition $x/c\le K(\beta)$ stated after Theorem~\ref{thm:cascade-opt}.

To see that $K$ is nondecreasing, write $A=1+2H_{j+1}$ and $t=\theta_j$. Then $r_j=(1-t)^2/(A-t^2)$ and $H_j=t-(1+r_j)t^2/2$. The derivatives of $H_j$ in $t$ and $H_{j+1}$ are
\[
 \frac{A(1-t)(A-t)}{(A-t^2)^2},\qquad
 \frac{t^2(1-t)^2}{(A-t^2)^2}\le1/4 .
\]
They are nonnegative. Backward comparison, with the influence of a remote endpoint tending to zero, gives nondecreasing $H_j$ and nonincreasing $r_j$ in $\beta$. All series converge geometrically. In fact $K$ is continuous and strictly increasing on $[0,1/6]$. Continuity follows from uniform convergence of the backward construction. Before $\theta_1$ reaches one at $1/6$, it increases strictly with price by the first clipped equation, and so does $H_1$. Thus $K(1/6)=1$ and the construction applies at an individual price exactly when $x/c\le K(\beta)$.

\emph{Optimality during motion.} Set $g_i=(-1)^i\beta$ on the active slots and use the actual position sign for $\phi$. For $1\le j<m$ the integral in \eqref{eq:bump-support} is
\[
 (-1)^{j+1}\{2[C(\theta_j)-L(\theta_{j-1})-R(\theta_{j+1})]-1/3\}.
\]
It equals $(-1)^{j+1}4\beta$ by \eqref{eq:clipped}. This completes the support when $m=\infty$.

\emph{Optimality after a finite stop.} Multiply both supports by the sign on the last moving slot for this calculation, so $\phi=1$ there and $g_m=-\beta$. Write
\[
 d=\tfrac12-\theta_{m-1}^3/3-2\beta,\qquad |d|\le 2\beta-1/6 .
\]
The lower bound uses $\theta_{m-1}\le1$ and the upper bound follows from clipping at $m$. Let $\phi$ on slot $m+k$, $k\ge1$, be the constant $(-1)^k+\Delta_k$. All corrections vanish except
\[
 d\ge0:\ (\Delta_2,\Delta_3)=(-3d,2d),\qquad
 d=-z<0:\ (\Delta_1,\Delta_2)=(3z,-2z).
\]
These values keep $|\phi|\le1$. With $Y_j=g_{m+j}+\beta$, \eqref{eq:bump-support} from the last moving slot onwards gives
\[
 Y_j=\frac{1-(-1)^j}{12}+jd+\Delta_j/6+\sum_{1\le k<j}(j-k)\Delta_k,\quad j\ge1 .
\]
At $j=1$ the preceding piece contributes $1/6-\theta_{m-1}^3/3$. Thereafter the second differences are just the three constants of $\phi$ weighted by $1/6,2/3,1/6$. For $d\ge0$ the first three values are $1/6+d,3d/2,1/6+d/3$, followed by $0,1/6$ periodically. For $d=-z<0$ they start at $1/6-z/2,2z/3$, followed by $1/6+z,z$ periodically. All belong to $[0,2\beta]$. This proves optimality over arbitrary horizons.

\emph{Uniqueness.} Finite repair extends the comparison to all relaxed motions. Any minimizer for $E+\beta V$ has a geometric tail as well, since $T_i\le(12+32\beta)a_i$ whenever the repair fits. A second minimizer must give equality in the area support. It must therefore vanish at every prescribed interior crossing by continuity. If $m$ is finite, the second motion is also zero after slot $m$. Indeed, on the eventual alternating constant part of $\phi$ every common endpoint has position zero, so the velocity knots alternate with equal modulus and hence vanish. On any corrected slot with $|\phi|<1$ the position is identically zero. If the first future slot is uncorrected, its left endpoint is zero by the sign change and its right endpoint is at rest, forcing the whole slot to be zero.

If the two first speeds differ, the difference in their positions and the difference in their position derivatives at knot one have the same strict sign. Passing through a zero in a quadratic slot then ends with both differences of the opposite strict sign and with strictly larger derivative magnitude, as in Theorem~\ref{thm:tail-price}. This cannot continue indefinitely, and is also inconsistent with both motions ending at rest on the last slot. Thus the first speeds agree. The common zeros successively fix the remaining accelerations. This proves uniqueness, including when $\beta=0$.

\emph{Returning to the squared cost.} Write $A_\beta=T_0/x$ and $V_\beta=V/x$ for the constructed motion. Both are continuous by uniform geometric domination. The first crossing already determines the normalized optimal linear value,
\[
  A_\beta+\beta V_\beta=1-(1-\theta_1)^3/3+2\beta .
\]
Indeed, for the uncapped problem with $x=1$ change only $v_1$ by $h$ while changing the initial error to $1+h$. The error changes by $h(1-t^2/2)$ and $h(1-t)^2/2$ in local time on the first two holds and is unchanged thereafter. Differentiating the area at zero gives $1-(1-\theta_1)^3/3$ by the sign on the second hold. The effort derivative is two. The value for the new displacement scales by $1+h$, so comparison for both signs of $h$ gives the identity. Comparing the two linear costs at two different prices shows that $A_\beta$ is nondecreasing and $V_\beta$ nonincreasing. Consequently
\eqref{eq:lambda-phase} gives a continuous strictly increasing parametrization. The supporting inequality proves optimality for the squared cost and its equality implies equality for the linear cost. At $\beta=1/6$ already $\theta_1=1$ and $v_1=x$, giving $\lambda=(w+1)/12$. Below that price $\theta_1<1$. Theorem~\ref{thm:plateau} covers larger weights. Each fixed phase is strictly below one at $\beta=1/12$, so the first clipped index tends to infinity when that price is approached from above.

\emph{An enlarged displacement range.} For $0<r=x/c\le1$ let $b(r)=0$ if $r\le\kappa$ and $b(r)=K^{-1}(r)$ otherwise. The preceding comparisons give the unique relaxed optimum throughout
\[
  \lambda(b(r))\le\lambda\le(w+1)/12 .
\]
In this interval finite attainment is equivalent to $\lambda>\lambda_*(w)$. In particular the entire sequence of reversal thresholds still applies for $r\le K(1/12)$. This includes $r=0.90$ by the enclosure of $K(1/12)$ in Section~\ref{sec:signed-num}.

No claim about the shape of the constrained optimum below $\lambda(b(r))$ is needed.

\emph{The limiting ratios.} For $\beta<1/12$, the backward contraction in \eqref{eq:ratios} gives convergence to its constant-phase fixed point. Equivalently $H_j\to(1-q)/(2(1+q))$, giving \eqref{eq:phase-limit}. The multiplier $-q$ is the root in $(-1,0)$ of the same shifted sampling polynomial as in \eqref{eq:shifted-chain-numerator}:
\[
 2Z^2 A_{2,\tau}(Z^{-1})=P_{2,1-\tau}(Z)
 =(1-\tau)^2+(1+2\tau-2\tau^2)Z+\tau^2 Z^2 .
\]
Here $P$ denotes the Euler--Frobenius polynomial of \citet[Table~1 and (B.3)--(B.5)]{Janson2013}. Thus $3-2\sqrt2$ is the familiar modulus for midpoint interpolation. The price selects the limiting phase of the optimal crossings.

At the critical price put $e_j=1-\theta_j\downarrow0$. Expanding \eqref{eq:clipped} yields
\[
 e_j/2+e_j^2/2-e_j^3/3
 =e_{j-1}/2-e_{j-1}^2/2+e_{j-1}^3/6+e_{j+1}^3/6 .
\]
First $e_j/e_{j-1}\to1$, then $1/e_j-1/e_{j-1}\to2$. Summing gives $e_j\sim1/(2j)$. Since $r_j\le(1-\theta_j)/(1+\theta_j)$, the denominator of \eqref{eq:ratios} tends to one and $H_j\to1/2$. This proves \eqref{eq:phase-critical}.

\emph{Other displacements.} For a nonsettling optimum at any displacement with $\beta<1/12$, Theorem~\ref{thm:tail-price} gives late alternating signs and decreasing speeds by the trapezoidal identity. The increments are then nonzero and slack. Both signs of \eqref{eq:bump} are admissible, so the unclipped moment equation holds eventually. At the limsup of the phases it gives $(C-L-R)(\limsup\theta_j)\le1/6+2\beta$, and at the liminf the reverse inequality holds. Strict increase forces convergence. The same backward contraction applies on a sufficiently late tail.
\end{proof}

\proofanchor{arg:cor:levels}
\begin{proof}[Proof of Corollary~\ref{cor:levels}]
Contact $\theta_j=1$ implies $\theta_{j+1}=1$, giving $2\beta+L(\theta_{j-1})\ge1/3$. Conversely, if $\theta_j<1$, use $C(\theta_j)-R(\theta_{j+1})\le C(\theta_j)-R(\theta_j)<1/2$. Thus contact is equivalent to the price inequality. The left side is continuous and strictly increasing in $\beta$. At $\beta_j$, the condition for $j+1$ holds strictly since $\theta_j=1$ and $\beta_j>1/12$. The map $\lambda(\beta)$ is continuous and strictly increasing. At $\beta_1=1/6$ the optimal knot is $v_1=x$ with all subsequent speeds zero, giving the first weight and no reversals. The enlarged range in Theorem~\ref{thm:cascade-opt} includes every $\beta_j$. If a minimizing subsequence had fewer reversals, compactness as in Theorem~\ref{thm:relax} would give another optimum with at most that many. Indeed each finite list of strictly alternating knot signs persists under coordinatewise convergence. This contradicts uniqueness.

To obtain the first limit in \eqref{eq:phase-clock}, put $\delta=\beta_j-1/12$. The recurrence holds with equality up to and including first contact. In terms of $a=1-\theta_{i-1}$, $d=1-\theta_i$, $h=1-\theta_{i+1}$ it reads
\[
 a-d=4\delta+a^2+d^2-(a^3+2d^3+h^3)/3,\qquad 0\le h\le d\le a .
\]
The corresponding one-sided flow time is given in \eqref{eq:flow-angle}. For full passage through a quadratic tangency see \citet[Theorem~II.3 in the preprint]{Canela2022}. The implicit recurrence requires a separate estimate. We prove it once, to second order, in Theorem~\ref{thm:four-passages}. For this calculation we need the contact equation and convergence $\beta_j\downarrow1/12$, both established above. Taking the leading term of \eqref{eq:shift} for $M_j=\delta$ gives $j\sqrt{\delta}\to\pi/(2\sqrt8)$. The second limit in \eqref{eq:phase-clock} then follows from the right derivative computed next.

For the change of parameter put $z_i=C(\theta_i)$. At and above $1/12$, $\theta_i\ge1/2$ for $i\ge1$. On this range the derivatives of $L\circ C^{-1}$ and $R\circ C^{-1}$ are bounded by $1$ and $1/6$, respectively. In the norm $\sup_{i\ge1}2^{-i}|z_i|$ the update \eqref{eq:clipped} therefore has Lipschitz constant at most $1/2+2/6<1$, with the zeroth entry fixed. Take two prices $1/12\le a<b$ with $b\downarrow1/12$. Their coordinatewise difference quotients are bounded by $O(2^i)$ uniformly in the pair. Every diagonal limit solves the same linearized equation, since each fixed coordinate is eventually unclipped at both prices. The same contraction gives uniqueness of this limit. In \eqref{eq:ratios} the derivative in the next ratio is at most $4/9<1/2$ and the remaining derivatives are bounded since $H_i\ge\theta_i/(1+\theta_i)$. Backward summation gives the same $O(2^i)$ bound and convergence of the difference quotients for the ratios. Since $r_i\le1/3$, the products defining the speeds have summable difference quotients bounded by a constant times $(2/3)^i$. To recover the area derivative, compare the supporting costs at prices $a<b$. They give
\[
 -a(V_b-V_a)\le A_b-A_a\le-b(V_b-V_a).
\]
Thus the secants converge even when both prices move. At $p=1/12$ we have $A'_+=-pV'_+$ and
\[
 \lambda'_+(p)=\frac{w+A_p}{V_p}
 -p\,\frac{pV_p+w+A_p}{V_p^2}\,V'_+(p)
 \ge \frac{w+A_p}{V_p}>0 .
\]
\end{proof}

\paragraph{Enclosing the two thresholds and the cap.}\label{detail:brackets}
For the bounds in Section~\ref{sec:signed-num} use the monotone crossing equation and backward speed recursion.
To reproduce these bounds, iterate \eqref{eq:clipped} on indices $1,\ldots,47$ from below and above, using zero and one, respectively, also at the artificial right boundary. At index zero always use zero. Use $\beta=0$ for $\kappa$ and $\beta=1/12$ for the other two bounds. Each step brackets the actual solution by monotonicity. After 86 iterations with outward rounding on a grid of mesh $10^{-42}$, insert $0\le r_{47}\le5/13$ and apply \eqref{eq:ratios} backwards. Evaluate $(1/2+H_1)/(1+r_1)$ for $K(\beta)$. Integrate each quadratic on the two sides of its prescribed crossing. The uncounted area and effort are each bounded by $2p_{47}/(1-5/13)$. A finite stop is recorded only when the lower phase bound reaches one and the previous upper bound is strictly below one.

\subsection{Finite optimal motions at larger displacements}

\proofanchor{arg:thm:signed-four}
\begin{proof}[Proof of Theorem~\ref{thm:signed-four}]
Use the two branches defined after Theorem~\ref{thm:signed-four}.

The first branch integrates the improving direction of Theorem~\ref{thm:four} until the third increment vanishes. On the second branch the two largest speeds agree. The knots in \eqref{eq:seven} sum to four and satisfy the cap. On the fifth hold, at local time $u$, the position is
\[
 h\{(1-u)^2/2+bu^2/2-2b\}.
\]
It crosses zero at $u=1-t$ for $h,t>0$. The remaining two holds have negative position before rest. Integration gives
\begin{align*}
 E&=4w+8+h\left[3-14b/3+bt^2+3bt-(1+b)t^3/3\right],\\
 V&=4-(4-6b)h,\qquad \lambda=sE/(2V).
\end{align*}
On the first branch the bracket equals $(2-3b)s_0$. On the second, differentiating gives
\[
 \frac{dV}{dt}=\frac{20t(t+3)}{(9+6t-5t^2)^2},\qquad
 \frac{dE}{dt}=-\frac{s}{2}\frac{dV}{dt},\qquad
 \frac{ds}{dt}=t^2-6t/5-9/5<0 .
\]
Thus $\lambda$ increases continuously from the lower to the upper endpoint.

Use the supports in Theorem~\ref{thm:strip} with the split at $N=4$ and switch $1-t$. The multiplier is positive one up to $5-t$, then negative one through time seven. It agrees with the actual sign. For the first four increments the shifted supporting prices are
\[
 6-3\delta-e>s,\qquad s,\qquad 1-\delta-e\in[0,s),\qquad -e<0 .
\]
The third price is zero at $t=t_0$, and otherwise its increment is zero. Indeed $1-\delta-e=(5t^3-6t^2-18t+1)/15$. The next three prices are $0$, a value strictly between $0$ and $s$, and $s$, by \eqref{eq:future}. These are exactly the required supports for the remaining negative, zero and positive increments. Since $2<\delta+2(1-t)<3$, the four-step continuation of Theorem~\ref{thm:strip} starts after the seventh hold. This gives a supporting inequality against every finite signed motion. The bounded periodic prices and the geometric decay of Theorem~\ref{thm:relax} extend the comparison to any relaxed minimizer by absolute convergence.

For a competitor with coordinates $\widetilde E,\widetilde V$, write $\Delta E=\widetilde E-E$, $\Delta V=\widetilde V-V$. The loss is
\[
 \widetilde J^2-J^2=(\Delta E)^2+\lambda(\Delta V)^2+
              2E(\Delta E+s\Delta V/2).
\]
The support makes the last term nonnegative. For example, reduce $h$ by $d\in[0,h]$ at fixed $t$. If $R$ denotes the bracket in the formula for $E$, the loss becomes
\[
 [R^2+\lambda(4-6b)^2]d^2+2E[(2-3b)s-R]d .
\]
The linear term vanishes on the first branch. The quadratic term is strictly positive for $d>0$.

For equality, the strict prices force the first increment to be one, the fourth to be minus one and the sixth to be zero. After time seven the periodic multiplier has modulus strictly below one on alternate slots. The position must vanish there, and also on each intervening slot since it has zero endpoint speeds and constant acceleration. The crossing at $5-t$ fixes $v_5=v_6=-bv_4$, and conservation of displacement gives \eqref{eq:seven}. Equality of the squared cost under the support requires the same $V$ since $\lambda>0$, fixing $h$. Outside the open gap use Theorem~\ref{thm:four}.
\end{proof}

\paragraph{The twenty-hold motion at $x=80c$.}\label{detail:twenty}
For the motion in Section~\ref{sec:signed-num} take $c=1$ and $x=80$. We show that its increments minimize the linear cost at every price up to $1/8$.
Choose $\phi$ equal to the position sign up to time 20, then $1/2,-7/24,1/24$ on the intervals separated by $20,21,21.5,22$, and zero thereafter. Write $Q_i(t)=((t-i)_+^3-(t-i-1)_+^3)/6$. The coefficients in the lower bound $E\ge wx+x\int\phi-\sum_i g_i D_i$ are
\[
\begin{split}
 g_i={}&2Q_i(18-\sqrt2)-Q_i(20)+(Q_i(21)-Q_i(20))/2\\
 &-7(Q_i(21.5)-Q_i(21))/24+(Q_i(22)-Q_i(21.5))/24 .
\end{split}
\]
For $z=18-i\ge3$ substitution gives $g_i=z^2/2-(17/8+2\sqrt2)z+11/6+\sqrt2$. This convex quadratic is below $-1/8$ at $3$ and $9$, and increasing above $1/8$ from $10$ onwards. The remaining nonzero coefficients are
\[
 (g_{16},g_{17},g_{18},g_{19})=(23/12-14\sqrt2/3,-17/8,-1/2,1/8).
\]
Thus $g_iD_i\ge1/8$ on the twenty moving holds and $g_i=0$ thereafter. The increments minimize $\beta|D_i|-g_iD_i$ on the cap for $\beta\le1/8$. This proves the claimed range. For $\beta<1/12$ the last hold also illustrates the saturation required by Theorem~\ref{thm:tail-price}.

\subsection{Perfect splines and the common leading constant}

\proofanchor{arg:thm:arc-count}
\begin{proof}[Proof of Theorem~\ref{thm:arc-count}]
For $r=2$, (4)--(5) of the cited preprint reduce by Tonelli to finiteness of $\int_0^\infty g$ and $\int_0^\infty t g(t)\,dt$. The envelopes $f_+=f_-=1$ satisfy Assumptions~2 and~3. With $n=j-1$, Theorem~2(a),(c) and Remark~2 give $K_j(g)=\min\{a_j^+,a_j^-\}$, $j$ finite contacts and the final opposite value at infinity. Every interior contact is at rest. The velocity has a limit at infinity by integrability of $g$, and boundedness forces that limit to be zero. Every interval between two rests requires a switch. This uses all $j-1$ knots after the first interval and forces $t_0=0$.

On the first interval the terminal velocity fixes the displacement. On each later interval $[a,b]$ the switch must bisect the mass $g(t)\,dt$ to restore zero velocity. Integrating once more gives the absolute displacement, including for $b=\infty$,
\begin{equation}\label{eq:median-arc}
 2K_j(g)=\int_0^{t_1} t g(t)\,dt
 =D_g(a,b),\qquad D_g(a,b)=\min_s\int_a^b |t-s|g(t)\,dt .
\end{equation}
For $j>1$ normalize $g(t)\,dt$ on $[t_1,\infty)$. The last $j-1$ cells have equal absolute errors and their mass medians minimize these errors. They therefore give a scalar Gersho quantizer of order one \citep[Definition~1.1, (G1)--(G4)]{Kreitmeier2013}. The first centre is fixed at zero by the initial contact.

For finite $L$ consider the ordinary partition problem with the \emph{same} cost $\sqrt{D_g}$ on every interval in $u$-coordinates. It is continuous, also at $L$ by the moment bound, and strictly increasing under proper inclusion by positivity. On intervals shrinking to any finite $t$ the ratio of this cost to $\Delta u$ tends to $1/2$. Indeed, bounding $g$ by its extrema reduces the calculation to $\min_s\int_a^b|t-s|\,dt=(b-a)^2/4$. For domination, monotonicity gives
\[
 D_g(a,b)\le\int_a^b(t-a)g(t)\,dt\le \tfrac12\big(u(b)-u(a)\big)^2.
\]
This verifies Definitions~3.1 and~3.2 of \citet{TilliZucco2020} with density $1/2$ and majorant $1/\sqrt2$. Apply their Theorems~2.11 and~3.6 and Corollary~2.15. The minimax partition into $m$ cells has a common cost $q_m$, with $m q_m\to L/2$. Its points $v_i^{(m)}$ satisfy $\max_i|v_i^{(m)}-iL/m|\to0$ by convergence of the distribution functions to a continuous limit.

Replacing the first cost in \eqref{eq:median-arc} by the ordinary one can only lower it. Merging the first two cells instead gives ordinary costs all at least $\sqrt{2K_j(g)}$. The minimax and maximin bounds yield
\[
 q_j\le\sqrt{2K_j(g)}\le q_{j-1}\qquad(j\ge2).
\]
Starting from $L$ and matching costs backwards on the last $j-1$ cells now gives $v_{i-1}^{(j-1)}\le u(t_i)\le v_i^{(j)}$ for $1\le i\le j$. This proves both limits. If $L=\infty$, restrict the partition to $[0,R]$ and subdivide to obtain $j$ cells. Their ordinary costs are at most $\sqrt{2K_j(g)}$. Apply the finite-interval minimax lower bound and let $R\to\infty$.

\emph{Where does the extra contact go?}
For $j>1$ apply \citet[Definition~2.8 and Theorem~2.11]{TilliZucco2020} directly on $(0,\infty)$. The first cost $\int_a^b t g(t)\,dt$ and the later costs $D_g(a,b)$ are continuous by the moment bound, strictly increasing under inclusion and zero on empty intervals. Thus \eqref{eq:median-arc} determines a unique partition. For $j=1$ there is no interior contact.

If the longer partition had at least the same common cost, comparison from the left would put its $j$th contact at infinity with one cell still to come. The strictly smaller cost moves each interior contact to the left when counted from zero, and to the right when counted from infinity, where only median costs occur.
\end{proof}

\proofanchor{arg:thm:four-passages}
\begin{proof}[Proof of Theorem~\ref{thm:four-passages}]
\emph{Flow.} The classical expansion of the first root $y_j=W_t^{(1)}(2j)$ gives $j-A/\sqrt{O_j}=-1/2+O(j^{-2})$ \citep[Ch.~1, Exercise~5.1, p.~13]{Olver1974}. For the derivation see \citet[(3.2)--(3.3) in the preprint]{Markushin2002}. Equation~\eqref{eq:flow-angle} gives $\alpha_i=i\sqrt{8O_j}$.

\emph{Two discrete passages.} Put $\eta=\sqrt{8p}$. Read the MIACE deficits backwards, $x_k=e_{j-k}$. In the notation of Corollary~\ref{cor:levels}, a step takes $d$ to $a$ and the preceding value is $h$, with $h=d=0$ initially. Write $F=4p+2d^2$. For small $a$, $\Delta=a-d\le F+4a\Delta$, and the adjacent step gives $d-h\le F$. Substitution in the exact cubic equation gives, uniformly,
\[
 \Delta=F+2d\Delta-\tfrac43d^3+O(F^2)
       =F+2dF-\tfrac43d^3+O(F^2).
\]
Indeed $\Delta=O(F)$, the cubic replacements cost $O(d^2F+F^3)$ and $\Delta-F=O(F^{3/2})$. The translation $z=2x+\eta^2/6$ absorbs the mixed term in the next formula. For the explicit map use $z=2x$. Both steps then have the form
\[
 z^+-z=R\{1+(1-q)z\}+O(R^2),\qquad R=\eta^2+z^2,
\]
with $q=1/3$ and $1$, respectively. This is where the two discrete problems separate.

With their parameters $p=0$, $q=-q_S$ and $\varepsilon=\eta$, the corrected coordinate of \citet[(3.8)--(3.9), Proposition~3.4, journal version]{Bedford2017} is
\[
 W_\eta(z)=\eta^{-1}\arctan(z/\eta)+\tfrac q2\log R .
\]
For the analytic reference map obtained by dropping $O(R^2)$ their estimate gives $W_\eta(z^+)-W_\eta(z)=1+O(R)$. It transfers to our actual steps since $W_\eta'=O(1/R)$ along the perturbation. Only a local estimate is needed. There $z^+-z\ge R/2$, so the sum of absolute errors up to any small endpoint is bounded by a constant times that endpoint.

In the first row $p=\beta_j-1/12\to0$ by the contact criterion, and in the explicit row $4jp\le1$. For fixed $r$, $z_{j-r}$ tends to a positive limit that decreases to zero as $r\to\infty$. For $M$ this is the critical profile, and for $D$ it follows by iterating the positive inverse of $z\mapsto z+z^2$ from $2$. On the last $r$ steps each increment of $W_\eta$ has a limit, since the common $P/\eta$ cancels. The preceding error sum is $O(z_{j-r})$ for all sufficiently large $r$ and then $j$. This proves convergence of the full signed error sum. Evaluating at $z_0=0$ or $\eta^2/6$ and $z_j=2+O(\eta^2)$ gives
\[
 j=P/\eta-q\log\eta+\mathrm{constant}+o(1).
\]
Hence $\eta\sim P/j$ and \eqref{eq:shift} follows. Partial sums have bounded error uniformly, so $\arctan(z_k/\eta)=k\eta+O(\eta|\log\eta|)$. Undoing the translation costs $O(\eta)$ in angle. Reversing the index and complementing the angle for $M$ proves the stated bounds.

\emph{Spline.} Here $u(t)=\arctan t$. Put $H=\sqrt{8K_j}$. Equation~\eqref{eq:median-arc} gives $\alpha_1=\arcsin(H/\sqrt2)$. On a later angular interval $[\alpha,\gamma]$ of width $w$ and midpoint $m$, write $D=D_{g_\circ}(\tan\alpha,\tan\gamma)=H^2/4$. At $s=\tan m$ the integral in \eqref{eq:median-arc} equals $\sin^2(w/2)$ and its derivative is $\sin(2m)\sin^2(w/2)$. These follow by substituting $t=\tan v$ and pairing $m\pm v$ in the integral. The minimizing median lies to the left of the test point. Between them the second derivative is at least $2\cos^4m$, so
\[
 0\le\sin^2(w/2)-D\le\tan^2m\,\sin^4(w/2).
\]
Restricting to the left half also gives $D\ge \cos^4m\,(\tan m-\tan\alpha)^2/4\ge\sin^2(w/2)/16$, since $\cos\alpha\le2\cos m$. Consequently
\[
 H\le w\le 2\pi H,\qquad 0\le w-H=O(w^3/\cos^2m).
\]
On the $(k+1)$st interval from the right, $k\ge0$, we have $\cos m\ge(2k+1)H/\pi$. Thus $w/H-1=O((k+1)^{-2})$, giving bounded total excess and uniform angular error $O(1/j)$.

\begin{proofpic}{Why the median lies to the left of the angular midpoint}{Under $t=\tan v$ the mass $g_\circ(t)\,dt$ becomes $\cos^2 v\,dv$. On the illustrative interval $[\pi/12,5\pi/12]$ the two equal angles have masses differing by $1/4$. Moving the switch to $v_*\simeq0.578$ balances the masses, so the velocity returns to zero.}
\label{viz:m5710}\begin{tikzpicture}[x=1cm,y=1cm,font=\footnotesize,>=Stealth]
  \foreach \a/\u/\lbl in {0/45/{Equal angles},8.04/33.108751/{Equal masses}}{
    \begin{scope}[shift={(\a,0)},x=.095cm,y=2.3cm]
      \fill[sea!13] (15,0)--plot[domain=15:\u,samples=35] (\x,{cos(\x)^2})--(\u,0)--cycle;
      \fill[rust!13] (\u,0)--plot[domain=\u:75,samples=35] (\x,{cos(\x)^2})--(75,0)--cycle;
      \draw[->,slate] (13,0)--(80,0) node[right,ink] {$v$};
      \draw[slate] (15,0)--(15,{cos(15)^2}) (75,0)--(75,{cos(75)^2});
      \draw[ink,very thick,domain=15:75,samples=61] plot (\x,{cos(\x)^2});
      \draw[slate,dashed] (45,0)--(45,.5);
      \draw[sea,thick] (\u,0)--(\u,{cos(\u)^2});
      \fill[sea] (\u,{cos(\u)^2}) circle (1.8pt);
      \node[ink,below] at (15,0) {$\pi/12$};
      \node[ink,below] at (45,0) {$\pi/4$};
      \node[ink,below] at (75,0) {$5\pi/12$};
      \node[ink] at (45,1.096) {\lbl};
      \node[slate] at (64,.68) {$\cos^2 v$};
      \ifdim\a pt=0pt
        \node[sea] at (29,.37) {$\frac{\pi}{12}+\frac18$};
        \draw[slate,thin] (52,.19)--(56,.47)--(60,.47);
        \node[rust,right] at (60,.47) {$\frac{\pi}{12}-\frac18$};
      \else
        \node[sea,below] at (\u,0) {$v_*$};
        \node[sea] at (24,.35) {$\frac{\pi}{12}$};
        \node[rust] at (40,.24) {$\frac{\pi}{12}$};
      \fi
    \end{scope}
  }
\end{tikzpicture}
\end{proofpic}

For convergence of the excess set $X_{k,j}=(P-\alpha_{j-k})/H$. On a regular interval with reversed endpoints $a=X_{k,j}$, $b=X_{k+1,j}$ the scaled median $y$ bisects $\int_a^b\sin^2(Hv)\,dv$. The displacement identity is
\[
 \sin^2(Hy)-\tfrac12(\sin^2(Ha)+\sin^2(Hb))=H^2/4 .
\]
For each fixed $k$ the endpoints are bounded. Starting with $X_{0,j}=0$, the limiting endpoints satisfy
\[
 \left(\frac{a^3+b^3}{2}\right)^{2/3}-\frac{a^2+b^2}{2}=\frac14 .
\]
The left side increases strictly from zero to infinity for $b>a$, so induction gives unique limits $X_k$. Dominated convergence now yields
\[
 P/H-j\ \longrightarrow\ 1/\sqrt2-1+\sum_{k\ge0}(X_{k+1}-X_k-1).
\]
In particular no logarithm arises on the spline side.

Finally, \eqref{eq:matched} follows by taking tangents at interior fractions. Conversely, its product limit and the MIACE profile imply $u(\tan(Ps))=Ls$ by \eqref{eq:arc-count}. Differentiating gives $\sqrt{g(t)}=(L/P)/(1+t^2)$. Normalization fixes $L=P$.
\end{proof}

\subsection{Individual spacings and the half-step correction}

\proofanchor{arg:cor:passage-spacing}
\begin{proof}[Proof of Corollary~\ref{cor:passage-spacing}]
Expand the inverse square in \eqref{eq:shift} and subtract. The convergence of each constant term is needed for adjacent levels. A bounded error alone would not suffice. The order for large $j$ follows by comparing the logarithmic coefficients.

For the weight spacing use the two-price limit proved in Corollary~\ref{cor:levels}. The secant of \eqref{eq:lambda-phase} between $\beta_{j+1}$ and $\beta_j$ tends to $\lambda'_+(1/12)$. Multiplication by the price spacing proves the claim.
\end{proof}

\proofanchor{arg:cor:flow-finite}
\begin{proof}[Proof of Corollary~\ref{cor:flow-finite}]
As $j$ increases, $\rho_j$ decreases to zero in \eqref{eq:flow-angle}. Thus $y_j$ increases to $P$ and $j^2O_j=y_j^2/8$. What is left after subtracting the half step? We have $2\delta_j=1-\arctan(\rho_j)/\rho_j$. In the Stieltjes representation of $\phi_2$ in \citet[Sections~4.3.2 and~5.1]{KeadyStieltjes2018} take $z=1/\rho_j^2$ and $s=t^2$. This gives
\[
 j^2\delta_j=j^2O_j\,\frac{\rho_j-\arctan \rho_j}{\rho_j^3}
             =j^2O_j\int_0^1\frac{t^2}{1+\rho_j^2t^2}\,dt .
\]
Both factors increase strictly, the second to $1/3$. This proves the sharp estimate and the lower bound on $O_j$. The weaker bound $O_j\le C_*/[j(j+1)]$ follows from \citet[(4.9) in the preprint]{Markushin2002} at $2j$.

To find the best shift, put $z_j=j+1/2-\delta_j$. Since $\rho_j^2=2O_j$, the same integral gives
\[
 \frac{O_j}{3(1+2O_j)}<\delta_j<\frac{O_j}{3}
 =\frac{C_*}{3z_j^2},\qquad
 \gamma_j=\frac14-(2j+1-\delta_j)\delta_j .
\]
We have $3/10<C_*=\pi^2/32<5/16$ and $\delta_j<1/8$, so $z_j>j+3/8$. Now $O_1>C_*/(3/2)^2>2/15$, whence
\[
 \frac{2}{57}<\delta_1<\frac{5}{48(11/8)^2}<\frac1{16}.
\]
It follows that $1/10<(3-\delta_1)\delta_1<3/16$. For $j\ge2$,
\[
 (2j+1)\delta_j<\frac{5(2j+1)}{48(j+3/8)^2}
 \le\frac{25}{48(19/8)^2}<\frac1{10},
\]
since the middle expression decreases. Thus $\gamma_1$ is the unique minimum, proving both optimality and the equality case.

Finally, at $p=D_j$ the integral of $1/(4p+2x^2)$ over each discrete step is strictly less than one. The flow reaches one before time $j$.
\end{proof}

\subsection{Why the scaled price cannot turn again}\label{app:peak}

\proofanchor{arg:4904}
\begin{proof}[Proof of Theorem~\ref{prop:finite-prices}]
The difficulty with using \eqref{eq:shift} directly is that it gives the error in a single price. To locate the maximum I have to compare that error at two consecutive indices. I shall let the price vary between two contacts. Only the last phase is needed to tell how far we have travelled between them.

\paragraph{Finite comparisons.}
Take trial phases $0=u_0\le u_1\le\cdots\le u_j=u_{j+1}=1$. Solve each row of \eqref{eq:clipped} for the price before clipping,
\[
 b_i=\tfrac12\big(C(u_i)-1/6-L(u_{i-1})-R(u_{i+1})\big),\qquad 1\le i\le j .
\]
Then $\min b_i\le\beta_j\le\max b_i$. Append ones and iterate at $\beta_j$. If all $b_i>\beta_j$, the iterates decrease weakly and the first update already makes coordinate $j$ less than one. If all $b_i<\beta_j$, the iterates increase weakly and the input to the clip at $j$ stays strictly above $2/3$. By uniqueness the limit in either case must be the contact solution, which has equality before clipping at $j$. Both alternatives are impossible.

At $j=1$ we have $M_1=1/12$ and $K_1=1/4$. For $2\le j\le1024$, \texttt{check\_peak.py} reads the trial phases on the grid $1/N$, $N=10^{22}$. For $(u_{i-1},u_i,u_{i+1})=(a,x,z)/N$ the integer $12N^3(b_i-1/12)$ is
\[
 3N^2x+3Nx^2-2x^3-a^3+(N-z)^3-3N^3 .
\]
Multiply the least and greatest integers in row set $j$ by $j^2$ and compare with the next pair. The intervals are strictly ordered upwards through $477$ and downwards from $477$ through $1024$. In units of $U_j$ the smallest rise exceeds $9.95\cdot10^{-10}$ and the smallest drop exceeds $8.65\cdot10^{-10}$. The same bounds give
\[
 U_{174}<0.30842513<C_*<0.30842514<U_{175},
 \qquad 4M_{1024}<1.2\cdot10^{-6}.
\]
The bounds on $C_*$ follow from 24 and 25 terms in each alternating series for $\pi/4=\arctan(1/2)+\arctan(1/3)$.

A single rational number for each $j$ separates the two contact sequences over the required finite range. In fact, with $S_j=96386/[125(50j+9)^2]$,
\[
 M_j<S_j<K_j\quad(1\le j\le99),\qquad K_j<S_j<M_j\quad(100\le j\le174).
\]
To find such a number I multiplied both columns by $(j+0.18)^2$. The open intervals between the products have a common point, $0.3084352$. Only the resulting rational inequalities are used. For the spline, $2K_j$ lies between the least and greatest trial costs in \eqref{eq:median-arc} by \citet[Theorem~2.11 and Corollary~2.15]{TilliZucco2020}. The program \texttt{check\_separator.py} checks the first cost with prescribed centre zero and bounds every remaining median and cost in the reversed coordinate $u=\pi/2-\arctan t$. It uses Taylor polynomials of degree $43$ for $2u-\sin(2u)$ and $1-\cos(2u)$ with error at most $4^{44}/44!$. All trial coordinates, including those for the prices, are in the companion archive.

\paragraph{What to differentiate.}
Fix $j\ge1024$. Put $p_i=4M_i$, $\bar p=1.2\cdot10^{-6}$ and let $p_{j+1}\le p\le p_j$. The prices themselves decrease by Corollary~\ref{cor:levels}, so $0<p<\bar p$. Write
\[
 d_i=1-\theta_i(1/12+p/4),\quad
 A(t)=t-t^2+t^3/3,\quad B(t)=t+t^2-2t^3/3,\quad H(t)=t^3/3 .
\]
Here $d_0=1$, $d_{j+1}=0$. At each of the first $j$ rows, including the contact at the upper endpoint, put $(a,d,h)=(d_{i-1},d_i,d_{i+1})$. Then
\begin{equation}\label{eq:peak-row}
 A(a)=p+B(d)-H(h),\qquad 0\le h\le d\le a .
\end{equation}
At row $j+1$ clipping gives $A(d_j)\le p$, with equality at $p_{j+1}$. At $p_j$ we have $d_j=0$. Thus the function
\[
 Y(p)=\frac p4\left(j+\frac{A(d_j)}p\right)^2
\]
takes exactly the values $U_{j+1}$ and $U_j$ at the left and right endpoints. It suffices to show that $Y$ increases with $p$.

Define $(\mathcal L z)_i=bz_i-\ell z_{i-1}-r z_{i+1}$ with
\[
 b=B'(d)=1+2d-2d^2,\qquad \ell=(1-a)^2,\qquad r=h^2 .
\]
Since $d\le B(d)-H(d)\le A(1)=1/3$, we have $b>\ell+r$ whenever $d>0$. At $d=0$ the preceding deficit is positive, so strict dominance still holds. At the last row $r=0$. A negative minimum is therefore impossible if the left boundary value and every row of $\mathcal L z$ are nonnegative. This proves invertibility on the free coordinates. Let $q$ solve
\[
 \mathcal L q=1,\quad q_0=q_{j+1}=0,\qquad 0\le q_i\le i .
\]
For the upper comparison use $b-2r+(i-1)(b-\ell-r)\ge1$.

To see directly why $q_i=-d_i'(p)$, take two prices $p$ and $p+k$ on this segment. The equations for the differences have the same form, with each derivative replaced by its secant along the straight line joining the two profiles. The coefficient inequalities hold along that line and hence also for the averaged derivatives. The same comparison gives $|d_i(p+k)-d_i(p)|\le i|k|$. Each of the three row coefficients changes by at most $2(j+1)|k|$, since the absolute second derivatives of $A,B,H$ are at most two on the unit interval. Applying $\mathcal L$ at $p$ to the difference of the profiles therefore gives $-k$ with error at most $8(j+1)^2k^2$ in each row. Comparing once more with $q$ gives
\[
 |d_i(p+k)-d_i(p)+kq_i(p)|\le 8i(j+1)^2 k^2 .
\]
This also proves the one-sided assertions at both contacts.

\paragraph{A comparison for the sensitivity.}
Put
\[
 v(t)=p+2t^2-4t^3/3,\quad
 X(t)=2t^2/\bar p,\quad
 c(t)=\frac{\log(1+X(t))-X(t)/(1+X(t))}{6}-8t-\frac1{200}.
\]
I claim that
\begin{equation}\label{eq:peak-barrier}
 W_i=(i+c(d_i))v(d_i)-d_i-2p q_i\ge0,\qquad 20\le i\le j .
\end{equation}
The main part $iv(d_i)$ comes from the speed of passage. The logarithm compensates for the cubic term in the discrete step. The small negative constant will make the final comparison strict.

First consider the left boundary. The following two short sweeps give $0.02452<d_{20}<0.025$ throughout the price interval. On the grid of mesh $10^{-8}$ in $[0,1]$ start with $u_0=1$ and all other $u_i=0$. Sweep from $1$ to $21$ and then from $1$ to $20$, replacing $u_i$ by the largest grid point with
\[
 B(u_i)<A(u_{i-1})+H(u_{i+1})-\bar p .
\]
Each update preserves the lower bound by \eqref{eq:peak-row}. For the upper bound start at one and iterate $(B-H)^{-1}A$ twenty times, rounding up and adding one grid unit each time. This uses $h\le d$. The two terminal values are $0.02454097$ and $0.02465114$ (\texttt{check\_barrier.py}). Now $1+X(d_{20})>1000$, so $c(d_{20})>0.77$ since $(11/10)^{72}<1000$ and $\log(11/10)\ge2/21$ by the midpoint estimate for the reciprocal. With $a_0=0.02452$ and $z=2-4(0.025)/3$,
\[
 W_{20}\ge (20.77za_0-1)a_0-(40-20.77)\bar p>0
\]
by $v(d_{20})\ge p+za_0d_{20}$ and $q_{20}\le20$.

\paragraph{Propagation to the last row.}
Write $x=a-d$, $y=d-h$. Then $0\le y\le x$. Indeed $A(d_j)\le p$ starts the backward induction at the last row. If $h-d_{i+2}\le y$, subtraction of the next equation (or the clipping inequality) gives
\[
 x\ge A(a)-A(d)\ge B(d)-B(h)-H(h)+H(d_{i+2})
 \ge (1+2h-3h^2)y\ge y .
\]
For the clipped last row use $d_{j+2}=0$. For $20<i\le j$ we now have $a\le1/40$. Put $F=p+2d^2$, $m=(a^2+ad+d^2)/3$, $n=(d^2+dh+h^2)/3$. Two useful identities are
\[
 v(d)=x(1-a-d+m)-yn,\qquad
 v(a)=x(1+a+d-3m)-yn .
\]
Since $(1-2a)x\le v(d)\le(1-d)^2x$ and $v(d)\ge(1-2d/3)F$,
\begin{equation}\label{eq:peak-small}
 F\le x\le F/(1-2a)<0.002,\qquad
 0.99x\le\ell v(a)\le x,\qquad 0\le r v(h)\le d^2x .
\end{equation}
For the middle pair use $(1-2a)(1+a+d-4a^2)\ge1-x-8a^2$ and $(1-a)^2(1+2a)\le1$.

Let $v_i=v(d_i)$. Write $v(d)=x\ell+x^2(1-d-2x/3)-yn$ and $v(a)-v(d)=x(2a+2d-4m)$. Subtracting $2a+2d-4m$ from $b-\ell-r$ leaves $2dx+x^2/3+y(d+h)$. This gives
\[
\begin{aligned}
 (\mathcal L v)_i={}&x\ell\{2dx+x^2/3+y(d+h)\}\\
 &+(b-\ell-r)\{x^2(1-d-2x/3)-yn\}
     +r\{v(d)-v(h)\}\ge0 .
\end{aligned}
\]
Indeed $yn\le xd^2\le x^2/2$. For the remaining terms put $E=\ell v(a)-r v(h)-(\mathcal L d)_i-2p$. Since $(\mathcal L d)_i+2p=x-(a^3+2d^3+h^3)/3$ and $a+h\ge2d$,
\[
 E\ge4d^3/3-x^2-9a^2x\ge4d^3/3-6x^2 .
\]
Here we used $a^2/x=d^2/x+2d+x\le1/2+2a$.

The reason for the choice of $c$ is that its increment can be estimated before any of the small quantities are divided out. Write $D=\bar p+2d^2$, $P=\bar p+2a^2$. The midpoint and trapezoidal estimates for the integral of $1/t$ on $[D,P]$ give
\[
 \frac{2(P-D)}{P+D}\le\log\frac{P}{D}\le\frac{P^2-D^2}{2PD}.
\]
Subtracting $\bar p(P-D)/(PD)$ and using $P-D=2x(a+d)$ gives
\[
 0\le3PD\,\{c(a)-c(d)+8x\}\le x(a+d)(a^2+d^2).
\]
Keeping both factors in $PD$ is useful. We have $D\ge(1-2a)x$ and $P=D+4dx+2x^2\ge(1+2d)x$. Hence $PD\ge(1-2x-4ad)x^2$. On expanding $(a+d)(a^2+d^2)$ with $a=d+x$, we get
\[
\begin{aligned}
 &(a+d)(a^2+d^2)x^2-4d^3PD\\
 &\qquad\le x^2\{4d^3(2x+4ad)+6d^2x+4dx^2+x^3\}
 \le 5x^2PD .
\end{aligned}
\]
Indeed the braces are bounded by $D^2/10+31Dx/10+x^2/8$ since $2d^2\le D$ and $a\le1/40$. Now use $19x\le20D$ and $D\le P$. It follows that
\[
 3x\{c(a)-c(d)+8x\}\le 4d^3+5x^2 .
\]
With \eqref{eq:peak-small} and the lower increment bound on $[h,d]$ this gives
\[
\begin{aligned}
 \ell v(a)(c(d)-c(a))&\ge(8\cdot0.99-5/3)x^2-4d^3/3
                      \ge6.2x^2-4d^3/3,\\
 r v(h)(c(d)-c(h))&\ge-8d^2x^2\ge-0.01x^2 .
\end{aligned}
\]
As $i+c(d)>0$, summation gives
\[
 (\mathcal L W)_i=(i+c(d))(\mathcal L v)_i+E+
 \ell v(a)(c(d)-c(a))+r v(h)(c(d)-c(h))\ge0.19x^2 .
\]
The minimum argument with left endpoint $20$ proves \eqref{eq:peak-barrier}.

\paragraph{The sign of the difference.}
Take $d=d_j$. From $A(d)\le p$ we have $d\le2p$. Hence $c(d)<-2d$ by $\log(1+X)\le X$ and $d\le2\bar p$. At this row the two identities
\[
\begin{aligned}
 p-A'(d)v(d)&=(2d-d^2)(p-A(d))+d^3(7/3-3d+d^2),\\
 2dp+dA'(d)-A(d)&=2d(p-A(d))+d^2(1-4d/3+2d^2/3)
\end{aligned}
\]
have nonnegative right sides. Apply \eqref{eq:peak-barrier} to obtain
\[
 2p A'(d)q_j+A(d)<(j-2d)A'(d)v(d)-dA'(d)+A(d)\le jp .
\]
Consequently
\[
 Y'(p)=\frac{j+A(d)/p}{4p}\{jp-A(d)-2pA'(d)q_j\}>0 .
\]
This proves $U_{j+1}<U_j$ for every $j\ge1024$. The finite comparisons complete the proof of strict unimodality. Since the limit is $C_*$ by \eqref{eq:phase-clock}, every member of the decreasing part lies strictly above $C_*$. The crossing at $175$ is therefore the only one.

\paragraph{Why the spline cannot catch up.}
The first arc of the spline has a prescribed centre. We can pay for this restriction by giving more of the available angle to the arc at infinity. I shall prove the uniform estimate
\[
  (j+1/30)^2 K_j\le C_*\qquad(j\ge1).
\]
For $j\ge100$ put $w=\pi/[2(j+1/30)]$. In the coordinate $\arctan t$ give the first arc width $7w/10$, each of the $j-2$ middle arcs width $w$, and the last arc width $4w/3$. These lengths add up to $\pi/2$. By the minimax comparison used above it suffices to keep every cost in \eqref{eq:median-arc} below or equal to $w^2/4$. The first cost is $\tfrac12\sin^2(7w/10)\le w^2/4$. On each middle arc the angular midpoint gives the upper bound $\sin^2(w/2)\le w^2/4$ from Theorem~\ref{thm:four-passages}.

Measure the last arc from infinity, writing $v=\pi/2-\arctan t$ and $x=4w/3<1/25$. Its accumulated mass and first moment, each multiplied by four, are
\[
 F(v)=2v-\sin(2v),\qquad S(v)=1-\cos(2v).
\]
For $0\le v\le x$ we have
\[
 \frac{799}{400}v^2\le S(v)\le2v^2,\qquad
 \frac{799}{600}v^3\le F(v)\le\frac43v^3 .
\]
Indeed $2v^2-2v^4/3\le S(v)\le2v^2$ and $F'=2S$. If $y$ is the median, then $2F(y)=F(x)$ gives $y^3\le(400/799)x^3<(4x/5)^3$. Four times the last cost is therefore
\[
 2S(y)-S(x)\le 4(4x/5)^2-\frac{799}{400}x^2
 =\frac9{16}x^2=w^2 .
\]
Thus $2K_j\le w^2/4$. For $1\le j\le99$ the same finite enclosures used for $S_j$ above give $(j+1/30)^2K_j<0.307524<C_*$. This proves the estimate for every positive index. In particular $j^2K_j<C_*<U_j$ for $j\ge175$. Together with the finite comparison through $174$ this excludes any further change of order.
\end{proof}

\section{Proofs for the triple integrator and the sampling phase}\label{ic:app:proofs}
We use the units of \eqref{ic:eq:units}. The time origin is the start of the active motion except when we compare the two delayed experiments. The symbols $K_\theta,c_*,\alpha_*,\beta_*$ refer to the constants in \eqref{ic:eq:root}--\eqref{ic:eq:ab}.
\subsection{Finite stops and the geometric motion}

\proofanchor{arg:ic:lem:repair}
\begin{proof}[Proof of Lemma~\ref{ic:lem:repair}]
On the polynomials of degree at most $n$ on $[0,1]$, the integral of the absolute value is a norm. It bounds all endpoint derivatives and the highest coefficient up to constants depending on $n$. The per-interval areas tend to zero. For the repair, the map from $n$ successive constant inputs to the change in terminal state has rows, in reverse order, given by integrals of $1,t,\ldots,t^{n-1}/(n-1)!$ over consecutive unit intervals, in reverse time. A nonzero polynomial of degree below $n$ cannot have zero integral on each of $n$ such intervals, since it would have a zero inside each. The map is invertible. Steering to zero therefore costs $O(\|X_j\|)$ in area and peak input for a fixed order, where $X_j$ is the state at tick $j$. For sufficiently late $j$ the cap is respected. Finally a diagonal subsequence of a minimizing sequence of bounded inputs converges on every finite prefix. The corresponding positions converge uniformly there, and taking the supremum of the prefix areas gives attainment.
\end{proof}

\proofanchor{arg:ic:lem:potential}
\begin{proof}[Proof of Lemma~\ref{ic:lem:potential}]
Both expressions for the signed integral give $y_j+v_j/2+a_j/6+u_j/24$. Multiply the identities on consecutive intervals by $1,-1,1,\ldots$ and sum. Only the two endpoint terms survive, and the last tends to zero by \cref{ic:lem:repair} when the area is finite. Equivalently, if $A_i$ are the four successive signed quarter-interval integrals, direct evaluation gives $2F(X_j)=-5A_0+27A_1-25A_2+7A_3$.
\end{proof}

\proofanchor{arg:ic:th:mode}
\begin{proof}[Proof of Theorem~\ref{ic:th:mode}]
Substitute the input into \eqref{ic:eq:dyn}. At fractional time $s\in[0,1]$ the position is
\begin{equation}\label{ic:eq:cubic}
 y(j+s)=v_j s(1-s)\big[1-(r-1)s\big].
\end{equation}
The bracket is positive, so alternating signs attain equality in \eqref{ic:eq:pot}. Every other minimizer must have these same weak signs, hence zero position at every positive integer by continuity. The first equation in \eqref{ic:eq:dyn} then determines the input successively. Nonzero velocities never vanish. Apply \cref{ic:lem:repair}.
\end{proof}

\subsection{Bounds from the free prefix and the stopped motion}

\proofanchor{arg:ic:lem:cut}
\begin{proof}[Proof of Lemma~\ref{ic:lem:cut}]
The only new inputs are $-b_{j-3}+3b_{j-2}-3b_{j-1}$, $-b_{j-2}+3b_{j-1}$, $-b_{j-1}$. In \eqref{ic:eq:inverse} the largest absolute coefficients of the corresponding rows are $1759/3,718/3,185/3$. The remaining spline masses of the three retained coefficients are $1/24,12/24,23/24$. Positivity bounds the area by $[715+35\cdot185]e_j/72<101e_j$.
\end{proof}

\begin{proofpic}{Why cutting the coefficients leaves three more holds}
{Each row shows one translate of the cubic spline $B$ in \eqref{ic:eq:spline}. The shaded area gives its mass after tick $j$. Setting $b_i=0$ for $i\ge j$ leaves just these three contributions, so by $j+3$ the position and its first two derivatives vanish.}
\label{viz:o5989}\begin{tikzpicture}[x=1.62cm,y=1cm,font=\footnotesize,>=Stealth]
  \def\cardinal{(0,0) .. controls (.33333,0) and (.66667,0) .. (1,.25)
      .. controls (1.33333,.5) and (1.66667,1) .. (2,1)
      .. controls (2.33333,1) and (2.66667,.5) .. (3,.25)
      .. controls (3.33333,0) and (3.66667,0) .. (4,0)}
  \foreach \k/\tick in {0/j-3,1/j-2,2/j-1,3/j,4/j+1,5/j+2,6/j+3}{
    \draw[slate!26] (\k,-.05) -- (\k,2.96);
    \node[above,text=ink] at (\k,2.96) {$\tick$};}
  \node[anchor=east,text=slate] at (-.35,3.18) {weight};
  \node[text=slate] at (7.07,3.18) {mass from $j$};
  \foreach \i/\y/\n/\mass in {0/2.06/3/1,1/1.03/2/12,2/0/1/23}{
    \begin{scope}[shift={(0,\y)},yscale=.80]
      \draw[slate!48] (0,0) -- (6.28,0);
      \node[anchor=east,text=ink] at (-.35,.41) {$b_{j-\n}$};
      \node[text=sea] at (7.07,.41) {$\mass/24$};
      \begin{scope}[xshift=\i*1.62cm]
        \draw[slate,dashed,semithick] \cardinal;
        \begin{scope}
          \clip (3-\i,-.1) rectangle (4.1,1.15);
          \fill[sea!21] \cardinal -- cycle;
          \draw[sea,very thick] \cardinal;
        \end{scope}
      \end{scope}
    \end{scope}}
  \draw[rust,thick] (3,-.08) -- (3,2.98);
\end{tikzpicture}
\end{proofpic}

\proofanchor{arg:ic:th:all}
\begin{proof}[Proof of Theorem~\ref{ic:th:all}]
Use four consecutive blocks of $m$ holds with inputs $(-a,a,a,-a)$, $a=x/(2m^3)$. Integration gives displacement $-2am^3$ and zero terminal velocity and acceleration. The velocity keeps one weak sign, and $y(t)+y(4m-t)=x$ during the motion. Its area is $M$. Consequently $A_N\le E_*\le M$ and \cref{ic:lem:repair} gives attainment.

On any minimizing prefix let $R_j=\sum_{i=j}^{N-1} e_i$. For a relaxed optimum use the entire remaining area instead. When $587e_j\le1$, cutting at $j$ is a competitor and gives $R_j\le101e_j$. Otherwise $R_j\le M<587M e_j$. Hence $R_{j+1}\le q_0 R_j$. In the finite problem $e_{N-1}\le Mq_0^{N-1}$. If it is small enough to cut, keep the prefix up to $N-1$ and apply \cref{ic:lem:cut} to obtain \eqref{ic:eq:all}. Otherwise $\eta_N\ge C e_{N-1}> C/587\ge M$ and the estimate holds trivially. Restriction proves monotonicity.

The area minimizers form a nonempty closed convex subset of $\ell^2$. Indeed they belong to $\ell^1$ by \eqref{ic:eq:inverse}, the cap is closed, and area is the supremum of continuous prefix areas. Write $u^\dagger$ for the projection of zero on this set and $u^{(N)}$ for the unique regularized vector. Comparison with the first $N$ entries of $u^\dagger$ yields
\[
 \sum_{j<N}e_j^{(N)}\le E_*+\sqrt{\eta_N}\|u^\dagger\|_2^2,\qquad
 \|u^{(N)}\|_2^2\le\|u^\dagger\|_2^2+\sqrt{\eta_N}.
\]
Every weak subsequential limit respects the cap and has every prefix area at most $E_*$. Weak lower semicontinuity of the norm therefore identifies it with $u^\dagger$. Weak compactness on bounded sets in this Hilbert space gives weak convergence of the sequence, and convergence of norms gives strong convergence.
\end{proof}

\proofanchor{arg:ic:cor:mesh}
\begin{proof}[Proof of Corollary~\ref{ic:cor:mesh}]
Quarter alignment gives $\|q\|_1\le l_j$. If the four coefficients of the hold are $a,b,c,d$, the quadratic Bernstein coefficients of $y'$ are $(c-a)/2,c-b,(d-b)/2$. The corresponding rows of \eqref{ic:eq:inverse} have maximum absolute entries $92,116,92$, respectively. Hence $|y'|\le116l_j$. Only cells with a change of sign can lose area. Each contains a root, so its loss is bounded by $116l_j\Delta^2/2$ by integrating the distance to that root. There are at most three such cells. In particular $e_j\le (1+\kappa_{\rm mesh})l_j$.

The proof of \cref{ic:lem:cut} uses only $\|q\|_1$. Thus if $587l_j\le1$ it gives a legal stop costing at most $101l_j$ from $j$ onwards in true area. The remaining cell optimum satisfies the same estimate, since cell cost never exceeds area. At other ticks use the upper bound $M$. The argument of \cref{ic:th:all} now gives $l_{N-1}\le Mq_0^{N-1}$. Cut at $N-1$ if possible, otherwise use the four-block motion, whose cost in this case is at most $\eta_N$.
\end{proof}

\subsection{The first command to saturate}

\proofanchor{arg:ic:th:small}
\begin{proof}[Proof of Theorem~\ref{ic:th:small}]
\emph{A homogeneous comparison.}
Let $C_*$ be the least area from unit displacement without the input cap. It is attained. Indeed, \eqref{ic:eq:inverse} gives $|b_j|\le239 e_j$, and applying the third-difference row to that inverse gives $|u_j|\le768 e_j$. A minimizing sequence has a common cap, so \cref{ic:lem:repair} applies. Among its minimizers let $P_*$ be the least peak input. The same compactness argument attains $P_*>0$: peak zero would leave the position identically one. Homogeneity and attainment in both problems now give the first assertion with $x_c=1/P_*$, apart from the numerical bounds.

Below the threshold, scale a free minimizer with peak $P_*$. At the threshold every capped minimizer must have peak one, since a smaller peak after rescaling would contradict the choice of $P_*$. All inputs of a finite-area motion tend to zero by the bound $|u_j|\le768e_j$. Hence a positive peak is attained. Above the threshold, failure to attain the cap would give uniform slack. Mixing in a sufficiently small positive proportion of the scaled free minimizer would then preserve feasibility and, by convexity, strictly decrease the area.

\emph{Bounding individual commands.}
With unit initial displacement let $F_N=\sum_{j<N}e_j$. For an arbitrary bounded step function $|\sigma|\le1$ supported on $[0,N]$, write the linear functional in the spline basis as
\[
 \int \sigma y-\eta u_i=c+\sum_{j=0}^{N-1}r_j b_j,\qquad \epsilon=\max_j|r_j|,\qquad i<N.
\]
Only the coefficients of negative index enter the constant $c$. The preceding coefficient estimate gives
\begin{equation}\label{ic:eq:tilt}
 c+\eta u_i\le (1+239\epsilon) F_N.
\end{equation}
This holds without any cap. Both signs of $\eta$ can be used, and $\eta=0$ gives a lower bound for $F_N$.

Here are the rational certificates used in this argument. The files \path{linear.json} and \path{narrow.json} list the interval endpoints, the constant sign-test values and $\eta$. For a direct check, integrate the four polynomials in \eqref{ic:eq:spline} on each piece, subtract $\eta(-1,3,-3,1)$ at indices $i-3,\ldots,i$, sum the entries of negative index, and take the largest absolute remaining entry. The script \path{verify_linear.py} performs these operations and \eqref{ic:eq:tilt} with fractions. The two upper inputs are the witnesses at $.25$ and $.34$ in \path{witnesses.json}, rescaled to unit displacement. Denote their respective upper areas after rescaling by $U$ and $W$. Their unrounded bounds give $U<1.392079054$ and $W<1.393$.
\begin{center}\small
\begin{tabular}{@{}rlll@{}}\toprule
$N$ & $|\eta|$ & Upper area used & Consequence\\\midrule
12 & 0 & none & $F_{12}>1.39207747$\\
12 & $1/350$ & $W$ & $u_1>2.73$, \ $|u_i|<2.61$ for $0\le i<12$, $i\ne1$\\
18 & 0 & none & $F_{18}>1.39207896$\\
18 & $1/9000$ & $U$ & $3.06126<u_1<3.06316$\\\bottomrule
\end{tabular}
\end{center}
For $j\ge12$ and total area at most $W$ the remaining bound is $|u_j|\le768(W-F_{12})<.71$. All free minimizers have area at most $U<W$, whence their peak is $u_1$ and the stated bounds for $C_*,x_c$ follow.

Finally rescale an optimum for $0<x\le.34$ to displacement one. Its area cannot exceed $W$, since scaling down the $.34$ witness respects the cap. Consequently every original input except the second has magnitude below $.34\cdot2.61<1$ and the second is positive. The preceding saturation argument forces the second command to be one for $x_c\le x\le .34$.
\end{proof}

\subsection{Reaching the sampling zero from rest}

\proofanchor{arg:ic:th:rest}
\begin{proof}[Proof of Theorem~\ref{ic:th:rest}]
\emph{How to find the crossing.}
Try a supporting sign $\sigma$ which is $+1$ up to $1+s$, $-1$ until tick 3 and then $+1,-1,+1,\ldots$ on successive holds. For any competitor of finite area the signed integral is
\begin{align*}
 \int_0^\infty \sigma y
 &=2\int_0^{1+s}y-\int_0^3 y+F(X_3)\\
 &=(2s-\tfrac12)x+
 \frac{(1+s)^4-s^4-14}{12}u_0+
 \frac{s^4-1}{12}u_1 .
\end{align*}
The first equality uses \cref{ic:lem:potential} with the alternating signs retained. The second follows by integrating the impulse terms $u_j[(t-j)_+^3-(t-j-1)_+^3]/6$. The coefficient of $u_2$ vanishes. The first command is intended to be free, so its coefficient must vanish as well. This gives \eqref{ic:eq:root}. The remaining coefficient is negative, which selects $u_1=1$. At this choice of sign, for every competitor,
\begin{equation}\label{ic:eq:gap}
 E(y)-\ell(x)=2\int_{\{\sigma y<0\}} |y(t)|\,dt+
 \frac{1-\theta^4}{12}(1-u_1).
\end{equation}

\begin{proofpic}{Why the signed area singles out the second command}
{Moving the first reversal of $\sigma$ changes the two coefficients in the signed integral. At $s=\theta$ the coefficient of $u_0$ vanishes. The coefficient of $u_1$ is still negative, so $u_1=1$ gives the smallest possible signed integral.}
\label{viz:o6064}\begin{tikzpicture}[x=1cm,y=1cm,font=\footnotesize,>=Stealth]
  \begin{scope}[x=1.215cm]
    \node[anchor=west,text=ink] at (-.27,3.03) {Trial sign $\sigma$ for $s=0.6$};
    \foreach \k in {0,...,5}{
      \draw[slate!30] (\k,.5) -- (\k,2.48);
      \node[below,text=slate] at (\k,.5) {$\k$};}
    \draw[slate,->] (-.15,1.45)--(5.35,1.45) node[right] {$t$};
    \node[left,ink] at (0,2.28) {$+1$};
    \node[left,ink] at (0,.62) {$-1$};
    \draw[thick,rust,dashed] (1.6,.6)--(1.6,2.54);
    \draw[very thick,sea] (0,2.28)--(1.6,2.28) (3,2.28)--(4,2.28);
    \draw[very thick,ink] (1.6,.62)--(3,.62) (4,.62)--(5,.62);
    \foreach \k in {3,4,5}{\draw[slate,densely dotted] (\k,.62)--(\k,2.28);}
    \node[above,rust] at (1.6,2.28) {$1+s$};
    \node[sea] at (5.13,2.28) {$\cdots$};
  \end{scope}
  \begin{scope}[xshift=7.92cm]
    \node[anchor=west,text=ink] at (-.25,3.03) {Coefficients near the selected phase};
    \draw[slate!50] (0,.36)--(0,2.72);
    \draw[slate!32,densely dotted] (6,.36)--(6,2.72);
    \draw[slate!55] (-.05,.62) -- (.05,.62) (-.05,2.42) -- (.05,2.42);
    \node[left,slate] at (-.03,.62) {$-.05$};
    \node[left,slate] at (-.03,2.42) {$+.05$};
    \draw[slate,->] (-.06,1.52)--(6.5,1.52) node[right] {$s$};
    \node[left,slate] at (0,1.52) {$0$};
    \draw[slate!65,densely dashed] (2.812,.32)--(2.812,2.7);
    \draw[sea,very thick] plot[domain=0:6,samples=35,variable=\t]
      (\t,{1.52+18*((1.94+\t/120)^4-(.94+\t/120)^4-14)/12});
    \draw[ink,very thick,dashed] plot[domain=0:6,samples=35,variable=\t]
      (\t,{1.52+18*((.94+\t/120)^4-1)/12});
    \fill[sea] (2.812,1.52) circle (1.8pt);
    \fill[ink] (2.812,1.31234) circle (1.8pt);
    \node[above,sea] at (4.73,2.18) {$u_0$};
    \node[below,ink] at (5.14,1.34) {$u_1$};
    \node[below,slate] at (0,.36) {$0.94$};
    \node[below,rust] at (2.812,.36) {$\theta\simeq0.96343$};
    \node[below,slate] at (6,.36) {$0.99$};
  \end{scope}
\end{tikzpicture}
\end{proofpic}

\emph{Constructing an equality case.}
With $u_1=1$, the equations at tick 3 give
\[
 6y_3=6x+19u_0+7+u_2,\quad
 2v_3=5u_0+3+u_2,\quad a_3=u_0+1+u_2 .
\]
Impose $y_3=0$ and $a_3=-2rv_3$. Writing $c_*=2u_0+1$ gives $u_2=\beta_*$ and $x=(3-(6+r)c_*)/6$. The remaining equation $6y(T)=6x+K_{\theta}u_0+\theta^3=0$ gives precisely \eqref{ic:eq:ab}.

Direct rational substitution bounds $\theta$ between $.9634$ and $.9635$ and $r$ between $1.732$ and $1.733$. Refining by bisection gives
\[
 .126<c_*<.128,\quad -.437<\alpha_*<-.436,\quad
 -.727<\beta_*<-.722,\quad .046<v<.047 .
\]
The input cap holds, with strict slack except at tick 1. The velocity is negative inside the first hold. During the second it is $\alpha_*(1/2+s)+s^2/2$ at fractional time $s$. This is a convex quadratic negative at both ends. Hence the position decreases through its first zero at $T$. On the third hold,
\[
 y(3-s)/s=-v-rvs-\beta_* s^2/6,\qquad 0<s\le1 .
\]
The convex right side is negative at 0 and 1. Thus $y$ has the required sign until tick 3, and \cref{ic:th:mode} supplies all subsequent signs. Both terms in \eqref{ic:eq:gap} vanish.

\emph{Uniqueness, including the initial distance.}
Equality forces $u_1=1$ and zeros at $T,3,4,\ldots$. The unstable component of the knot dynamics after tick 3 must vanish by \cref{ic:lem:repair}. The preceding elimination therefore fixes $c_*,x,u_0,u_2$, and every subsequent input is fixed by the next knot. Since an optimum exists whenever the value is finite, equality of the infimum cannot occur at another displacement. The velocities after tick 3 are nonzero at every finite tick.
\end{proof}

\proofanchor{arg:ic:cor:wait}
\begin{proof}[Proof of Corollary~\ref{ic:cor:wait}]
For $X=0$ take zero input. Otherwise take opposite extreme positions and delay $D$. The two controls coincide on $[0,wH)$, so the half-difference stays at the positive extreme and then follows admissible held dynamics with the same cap. Its area cannot exceed the greater of the two areas. Conversely, wait until tick $w$, read the initial position, and scale an optimum from the positive extreme by the signed ratio of that position to the positive extreme. The cost scales by the absolute ratio. With a finite-stop requirement use \cref{ic:lem:repair} and the same scaling. Finite attainment is equivalent to finite attainment from $X$, by the same scaling and the half-difference argument. In particular it fails for $X=x_*$ and throughout the interval of \cref{ic:th:continuation}.
\end{proof}

\subsection{Moving all crossings at once}

\proofanchor{arg:ic:lem:constraint}
\begin{proof}[Proof of Lemma~\ref{ic:lem:constraint}]
Eliminating $u_j$ from \eqref{ic:eq:dyn}, the coordinate $w_j=a_j+2rv_j$ satisfies
\begin{equation}\label{ic:eq:unst}
 w_{j+1}=\mu^{-1}w_j+6(1+r)(y_{j+1}-y_j).
\end{equation}
Multiply by successive powers of $\mu$ and sum backwards. Boundedness gives
$w_3/[6(1+r)]=Y_0-(1-\mu)\sum_{k\ge0}\mu^kY_k$.
Direct propagation of the first three commands, with $6z=6x+K_{\theta}u_0+\theta^3 u_1$, gives the alternative expression
$Y_0+(A-1)x-Az+[A\theta^3-(3+r)]u_1/6$.
Equating these and using $(A-1)x_*=(3+r-A\theta^3)/6$ proves the claim.
\end{proof}

\proofanchor{arg:ic:th:continuation}
\begin{proof}[Proof of Theorem~\ref{ic:th:continuation}]
\emph{The signs determine the crossing times.}
Take $\sigma$ initially positive, changing sign at the displayed zeros. Set
\[
 G_j=\int_0^\infty \sigma(t)B(t-j)\,dt .
\]
Varying a coefficient $b_j$ in \eqref{ic:eq:spline} adds a multiple of $B(\cdot-j)$. Because $u_1=b_1-3b_0+2x$, the required support equations are
\begin{equation}\label{ic:eq:support}
 G_j=0\quad(j\ge2),\qquad G_0+3G_1=0,\qquad G_1<0 .
\end{equation}
At $d=0$ these follow from the signed integral in \cref{ic:th:rest}, with $G_1=(\theta^4-1)/12$.

Write $\ell_\gamma$ for sequences indexed from zero with norm $\sup_k\gamma^{-k}|z_k|$. Fix $\delta_0=d$. The equations $G_{k+1}=0$, $k\ge1$, are independent of $T(d)$ while $T(d)<2$. They define a $C^2$ map between the corresponding weighted sequence spaces near zero. Indeed, relative to the old sign each displaced zero contributes
\[
 -2(-1)^i\int_0^{\delta_i} B(3+i+s-j)\,ds
\]
to $G_j$. Only $|i-k|\le2$ enter for $j=k+1$. The spline is $C^2$ and the ratios of the weights at these indices are bounded. The derivative, after multiplication of row $k$ by $-3(-1)^k$, is
\[
 (Lh)_k=4h_k-h_{k-1}-h_{k+1}.
\]
On $h_0=0$ the off-diagonal part has norm at most $\gamma^{-1}+\gamma<4$. The Neumann series inverts $L$. The implicit function theorem gives $\delta(d)$ with $\delta'_k(0)=\rho^k$, the unique weighted solution of the homogeneous recurrence with first entry one.

In fact $f_k=(L\delta)_k=O(d^2\gamma^{2k})$ by the same finite stencil. If $w_k=\delta_k-\rho\delta_{k-1}$ for $k\ge1$, then $w_k=\rho(w_{k+1}+f_k)$. Backward summation gives $w_k=O(d^2\gamma^{2k})$. Since $\gamma^2<\rho$, the telescoping series for $\delta_k/\rho^k$ gives \eqref{ic:eq:shifts}. For $\psi=B+3B(\cdot-1)$ the remaining scalar equation has derivative $2\psi(T)=K_{\theta}/3>0$ in the first crossing time. A second application of the implicit function theorem gives
\[
 T'(0)=\frac{\psi(3)-\rho\psi(4)}{\psi(T)}=\frac{13-3\rho}{K_{\theta}}>0 .
\]
The strict inequality in \eqref{ic:eq:support} persists.

\emph{Constructing positions with those zeros.}
Keep $b_i=x$ for $i<0$. Put $b_k=\mu^k z_k$ for $k\ge0$ and use the unknowns $x,z_0$ and $w_k=z_{k+1}-z_k$ in $\ell_\gamma$ (reusing the letter $w$). At $d=0$ the equations $y(3+k)=0$ say
\[
 b_k+4b_{k+1}+b_{k+2}=0.
\]
Boundedness forces $b_k=b_0\mu^k$, with $b_0=x_*+\alpha_*\ne0$. At general $d$ impose $6\mu^{-k}y(3+k+\delta_k)=0$. These equations define a continuously differentiable map into $\ell_\gamma$. At zero shift the left side equals
\[
 -w_k+\mu^2 w_{k+1}
\]
by $1+4\mu+\mu^2=0$. The change due to the shift is bounded by a constant times $|\delta_k|(|x|+|z_0|+\|w\|_\gamma)$, since the partial sums defining $z_k$ are bounded and only five neighboring coefficients can enter. The same estimate for coefficient variations and bounded derivatives of $B$ give Fréchet differentiability. The exceptional term at $k=0$ from $b_{-1}=x$ obeys the same estimate. The displayed operator on $w$ is invertible because $\mu^2\gamma<1$. Thus for $x,z_0,d$ near their old values there is a unique nearby $w$, continuously differentiable in these parameters.

Finally impose $u_1=1$ and $y(T(d))=0$. At zero shift $w=0$ for all nearby  $x,z_0$. Equivalently the two scalar equations at that parameter are
\[
 2x+(\mu-3)z_0=1,\qquad
 (6-K_{\theta})x+K_{\theta}z_0+\theta^3=0.
\]
The second equation has used the first to substitute $u_1=1$. The determinant $2K_{\theta}-(\mu-3)(6-K_{\theta})$ is strictly positive by the root enclosures in \cref{ic:th:rest}. Thus $x,z_0$ are continuously differentiable functions of $d$.

\emph{The displacement is a valid parameter.}
Differentiate \eqref{ic:eq:link} along this family at $d=0$. The fixed-time derivatives of $y(T)$ and $Y_k$ are $pT'(0)$ and $-v\mu^k\rho^k$ respectively, by differentiation of the moving zeros. The coefficient estimates above justify differentiation of the geometrically weighted series. Hence
\begin{equation}\label{ic:eq:xprime}
 (A-1)x'(0)=A pT'(0)+\frac{(1-\mu)v}{1-\rho^3}>0 .
\end{equation}
This supplies a motion at every displacement in a neighborhood. The implicit function argument gives a neighborhood without specifying its radius. For the stated interval we use the quantitative estimates below in the proof of Theorem~\ref{ic:th:curvature}. The direct construction in \code{LocalContinuation.lean} verifies the feasible signs, the cap and the inverse parametrization for $|x-x_*|<10^{-10}$.

\emph{Feasibility and global uniqueness.}
The normalized profiles $\mu^{-k} y(3+k+s)$ converge in $C^2[0,1]$ to the old profile \eqref{ic:eq:cubic} with $v$ replaced by $v_d=v\lim z_k/(x_*+\alpha_*)$. For all $k$ they are uniformly close to the old profile when $d$ is small, because the partial sums defining $z_k$ differ uniformly from $x_*+\alpha_*$ by $O(|d|)$. The same coefficient formula gives the limit of normalized inputs, $6(\sqrt3-1)v_d$. All formerly slack commands stay slack. The old profile has strict sign inside and nonzero derivatives at both ends. Uniform closeness therefore excludes extra zeros away from small knot neighborhoods and gives strict monotonicity across each such neighborhood. The first three holds are handled by ordinary $C^1$ closeness at the two simple zeros. The constructed signs are precisely $\sigma$.

For any finite-area competitor $\widetilde y$ from this same state, absolute summability from \eqref{ic:eq:inverse} and \eqref{ic:eq:support} give
\[
 \int_0^\infty\sigma(\widetilde y-y)=
 \sum_{j\ge0}G_j(\widetilde b_j-b_j)=G_1(\widetilde u_1-1)\ge0 .
\]
This proves global optimality. Equality forces $\widetilde u_1=1$ and the same zeros. The first zero then fixes $u_0$ because $(1+s)^3-s^3>0$ for $s=T(d)-1$. Thus $\widetilde b_0=b_0$. On bounded differences $h_i=\widetilde b_i-b_i$ with $h_i=0$ for $i\le0$, the unscaled knot equations at $d=0$ have diagonal $4$ on $h_{k+1}$ and off-diagonal row sum at most $2$. Moving the evaluation points changes the operator norm on $\ell^\infty$ by $O(\sup|\delta_k|)$. The resulting operator is still injective. This proves uniqueness even among competitors for which no geometric decay was presumed.

Finally the mean value theorem gives $y_{3+k}=-\mu^k\delta_k(v_d+o(1))$. By \eqref{ic:eq:shifts}, $D(d)\ne0$ whenever $d\ne0$ is small. This proves the position ratio. The velocity limit \eqref{ic:eq:asympt} precludes a finite stop in all cases.
\end{proof}

\subsection{The change in optimal area}

\proofanchor{arg:ic:th:curvature}
\begin{proof}[Proof of Theorem~\ref{ic:th:curvature}]
Use the exact gap identity \eqref{ic:eq:gap} relative to the old signs. The new trajectory still has $u_1=1$. At the first zero the mismatch contributes $p\,T'(0)^2d^2+o(d^2)$ including the factor two. At zero $3+k$ the contribution divided by $d^2$ tends to $v\rho^{3k}$, because the old speed is $v\rho^k$ and $\delta'_k(0)=\rho^k$. To justify the sum, the normalized profile bound in \cref{ic:th:continuation} gives speed at most $C_1\rho^k$ near this zero. The displaced interval has length at most $C_2|d|\gamma^k$. The quotients are therefore bounded by a summable multiple of $\rho^k\gamma^{2k}$. Thus the coefficient in the variable $d$ is
\[
 pT'(0)^2+\frac{v}{1-\rho^3}.
\]
Use $T'(0)=A/(1-\mu)$ and divide by $x'(0)^2$ from \eqref{ic:eq:xprime}. This gives exactly \eqref{ic:eq:curv}.

\begin{proofpic}{Why the cost of shifting a crossing decays like $\rho^{3k}$}
{The new motion disagrees with the old sign between the two zeros. Equation~\eqref{ic:eq:gap} counts this area twice, giving the crossing speed times the squared shift to leading order.}
\label{viz:o6184}\begin{tikzpicture}[x=1cm,y=1cm,font=\footnotesize,>=Stealth]
  \node[anchor=west,text=ink] at (0,3.2) {Local linear approximation};
  \fill[rust!20] (2.12,1.8)--(2.12,.66)--(4.4,1.8)--cycle;
  \draw[slate,->] (0,1.8)--(6.23,1.8) node[right] {$t$};
  \draw[slate,dashed,thick] (.17,.825)--(3.35,2.415);
  \draw[sea,very thick] (1.25,.225)--(6.35,2.775);
  \draw[rust,thick] (2.12,.66)--(2.12,1.8);
  \draw[slate!65,densely dotted] (2.12,1.8)--(2.12,2.7) (4.4,1.8)--(4.4,2.7);
  \draw[<->,ink] (2.12,2.66)--(4.4,2.66) node[pos=.5,fill=white,inner sep=2pt] {$\delta_k$};
  \fill[slate] (2.12,1.8) circle (1.7pt);
  \fill[sea] (4.4,1.8) circle (1.7pt);
  \node[anchor=south east,text=slate] at (2.12,1.83) {old zero};
  \node[anchor=north west,text=sea] at (4.4,1.78) {new zero};
  \node[anchor=east,text=rust] at (1.97,.91) {height};
  \node[anchor=west,text=ink] at (7.5,3.2) {Leading terms near tick $3+k$};
  \foreach \h/\word/\formula in {2.52/{width}/{|d|\,\rho^k},1.84/{speed}/{v\rho^k},1.16/{height}/{v|d|\,\rho^{2k}},.31/{twice the area}/{vd^2\,\rho^{3k}}}{
    \node[anchor=west,text=slate] at (7.5,\h) {\word};
    \node[anchor=west,text=ink] at (11.4,\h) {$\formula$};}
  \draw[slate!50] (7.6,.775)--(14.55,.775);
\end{tikzpicture}
\end{proofpic}

\emph{Bounding the remainder by supporting lines.}
We give the quantitative argument separately. It also avoids differentiating the value function. Let $I(t)=24\int_{-\infty}^t B(s)\,ds$ and put $s=T(d)-1$. Use the moving sign in \eqref{ic:eq:support} and allow the competitor to start at a different displacement. The terms with negative spline indices have coefficient equal to the initial displacement. The two remaining terms give $G_1(\widetilde u_1-1)-2G_1(\widetilde x-x)$. The first summand is nonnegative. Thus $E_*$ has a supporting line at $x(d)$ of slope $m(d)$ given by
\begin{align*}
 24m(d)={}&60+48s-2\big[I(2+d)+I(3+d)+I(4+d)\\
 &\hspace{58pt}-I(3+\delta_1)-I(4+\delta_1)+I(4+\delta_2)\big].
\end{align*}
In particular $m(0)=2\theta-1/2$. For clarity we record the estimates used in the formal proof. For $|d|\le10^{-8}$ they are
\begin{align*}
 |\delta_j-d\rho^j|&\le 10000d^2(\rho^j-\rho^{2j}),\\
 |s-\theta-T'(0)d|&\le33000d^2,\\
 |h-x'(0)d|&\le 4000000d^2,\qquad |d|\le100|h|,\qquad h=x(d)-x_* .
\end{align*}
The first bound uses lower and upper sequences for the five-point crossing recurrence. The second follows by substitution in the support equation involving $T$. The third follows from the equations for the initial spline coefficients. The interval and these bounds are proved in the companion development, in particular \path{LocalContinuation}, \path{LocalSlope} and \path{DifferDerivative}.

At $2,3,4$ the derivatives of $I$ are $16,4,0$ respectively. The truncated fourth powers in $I$ give a first-order remainder bounded by $64z^2$ for a shift $|z|\le1$ at any of the three knots. Substitution gives
\[
 \left|m(d)-m(0)-\left(2T'(0)+\frac{\rho-5}{3}\right)d\right|\le70000d^2.
\]
Using $\rho^2-4\rho+1=0$ and \eqref{ic:eq:xprime}, the coefficient of $d$ is $2Cx'(0)$. Thus the supporting slope differs from $m(0)+2Ch$ by at most $K_0 h^2$, where $K_0=10^4(70000+8000000C)$. Divide the segment from $0$ to $h$ into $M$ equal parts. Bound each increment between the two supporting lines at its endpoints, reversing the inequalities when travelling to the left. After subtraction of the linear and quadratic increments the total error is at most $K_0|h|^3+Ch^2/M$. Letting $M$ increase gives the stated estimate.
\end{proof}

\subsection{The sampling phase in any order}

\proofanchor{arg:ic:th:parity}
\begin{proof}[Proof of Theorem~\ref{ic:th:parity}]
\emph{Counting zeros.}
There is at least one zero per hold, with a knot counted only once, because consecutive values at the same phase have opposite signs unless both are zero. Two distinct zeros per half-open hold would give at least $2N$ distinct zeros on $[0,N]$. Repeated Rolle gives at least $2N-(n-1)$ zeros of $y^{(n-1)}$. This continuous function is affine with nonzero slope on each of $N$ intervals and has at most $N$ distinct zeros there. Letting $N$ grow yields a contradiction. Hence the crossing has a single phase, possibly the knot itself.

\emph{Sufficiency.}
Take $\tau=1$ throughout the unit hold in odd order, and $\tau=1$ before its midpoint and $-1$ after it in even order. Define
\[
 Q(z)=\frac{\int_0^1\tau(s)e^{sz}\,ds}{1+e^z}
 =\begin{cases}
 \tanh(z/2)/z & n\ \text{odd},\\
 (\operatorname{sech}(z/2)-1)/z & n\ \text{even}.
 \end{cases}
\]
The coefficient of degree $n$ vanishes by parity. Write $Q_{<n}$ for the truncation just below degree $n$ and $\mathcal D$ for differentiation. For every polynomial piece of every competitor,
\begin{equation}\label{ic:eq:Q}
 \int_0^1 \tau(s)y(j+s)\,ds=
 [Q_{<n}(\mathcal D)y]_j+[Q_{<n}(\mathcal D)y]_{j+1}.
\end{equation}
Indeed, compare through degree $n$ the power series obtained by multiplying the definition by $1+e^z$. Equivalently, test the identity on the coefficients of $e^{sz}$. Only derivatives continuous across the knots enter. Alternating the identity gives an area bound as in \cref{ic:lem:potential}. The prescribed zero makes the signs of \eqref{ic:eq:pure} match the alternating test up to a global sign. Equality forces zeros at all its sign changes. The coefficient of $u_j$ in the position at time $j+s$ is $s^n/n!$. Thus either the next knot or the current midpoint determines the command uniquely.

\emph{Necessity.}
The cardinal spline $B_n=\mathbf 1_{[0,1]}^{*(n+1)}$ is supported on $[0,n+1]$ and is $C^{n-1}$. On successive open holds its $n$th derivative takes the values $(-1)^k\binom nk$, $0\le k\le n$. Sufficiently late controls have strict slack. We can therefore add a small multiple of either sign of $B_n$ shifted to a late integer. This leaves the initial data and the entire subsequent motion past the support unchanged. The zero set on the support has measure zero, so dominated convergence permits differentiation of the area. For crossing phase $\eta$ stationarity reads
\begin{equation}\label{ic:eq:stat}
 \int_0^\eta D_n(s)\,ds=\int_\eta^1 D_n(s)\,ds,\qquad
 D_n(s)=\sum_{k\in\mathbb Z}(-1)^k B_n(s+k).
\end{equation}
On $(0,1)$, $D_0=1$, $D'_n=2D_{n-1}$ by the spline derivative formula, and $D_n(1-s)=(-1)^nD_n(s)$ by reflection. Also $D_n(s+1)=-D_n(s)$. Every positive even index therefore has $D_n(0)=D_n(1)=0$. Induction now shows that even indices have a constant strict sign inside and odd indices are strictly monotone with their unique zero at $1/2$. Indeed an odd index integrates a function of one sign, and the next even index starts and ends at zero with just one interior turn. For even $n$ equation \eqref{ic:eq:stat} selects the midpoint by symmetry and strict sign. For odd $n$ the total integral vanishes and only the two endpoints solve it. Finally nonzero geometric states never settle in finite time.
\end{proof}

\begin{proofpic}{Which division of a hold makes the two signed integrals equal?}
{The shaded regions show the signed areas of $D_n$ on each half of a hold. For $n=2$ the two halves agree. For $n=3$ they cancel, and the integral from $0$ to $\eta$ stays positive until $\eta=1$. Thus \eqref{ic:eq:stat} selects the midpoint in the first case and the knot in the second.}
\label{viz:o6237}\begin{tikzpicture}[x=1cm,y=1cm,font=\footnotesize,>=Stealth]
  \node[anchor=west,text=ink] at (-.25,3.19) {$D_2(s)=2s^2-2s$};
  \node[anchor=west,text=ink] at (7.65,3.19) {$D_3(s)=\tfrac43 s^3-2s^2+\tfrac13$};
  \begin{scope}[yshift=2.25cm,x=6.15cm,y=4.2cm]
    \fill[sea!16] (0,0) .. controls (.33333,-.66667) and (.66667,-.66667) .. (1,0) --cycle;
    \draw[slate,->] (-.05,0)--(1.055,0) node[right] {$s$};
    \draw[ink,very thick] (0,0) .. controls (.33333,-.66667) and (.66667,-.66667) .. (1,0);
    \draw[sea,thick,dashed] (.5,0)--(.5,-.5);
    \fill[sea] (.5,0) circle (1.7pt);
    \node[above,text=slate] at (0,0) {$0$};
    \node[above,text=sea] at (.5,0) {$1/2$};
    \node[above,text=slate] at (1,0) {$1$};
    \node[text=sea] at (.267,-.166) {$-1/6$};
    \node[text=sea] at (.733,-.166) {$-1/6$};
  \end{scope}
  \begin{scope}[xshift=7.9cm,yshift=1.44cm,x=6.15cm,y=3.63cm]
    \fill[sea!16] (0,0)--(0,.33333) .. controls (.16667,.33333) and (.33333,.16667) .. (.5,0) --cycle;
    \fill[rust!18] (.5,0) .. controls (.66667,-.16667) and (.83333,-.33333) .. (1,-.33333) --(1,0)--cycle;
    \draw[slate!60] (0,0)--(0,.33333) (1,0)--(1,-.33333);
    \draw[slate,->] (-.05,0)--(1.055,0) node[right] {$s$};
    \draw[ink,very thick] (0,.33333) .. controls (.33333,.33333) and (.66667,-.33333) .. (1,-.33333);
    \foreach \t in {0,1}{\fill[sea] (\t,0) circle (1.7pt);}
    \node[below,text=sea] at (0,0) {$0$};
    \node[above,text=sea] at (1,0) {$1$};
    \node[above right,text=slate] at (.5,0) {$1/2$};
    \node[text=sea] at (.169,.132) {$+5/48$};
    \node[text=rust] at (.831,-.132) {$-5/48$};
  \end{scope}
\end{tikzpicture}
\end{proofpic}

\subsection{When two optimal modes are combined}

\proofanchor{arg:ic:th:mix}
\begin{proof}[Proof of Theorem~\ref{ic:th:mix}]
\emph{The order of the profiles.}
Both cubics are positive on $[0,1]$ and $R$ increases strictly from $1$ to $\rho$. Here are details of a short rational check. The roots lie respectively in
\[
 (-.361341225901,-.361341225900),\qquad
 (-.013725429298,-.013725429297)
\]
by opposite endpoint signs and reciprocity. For a degree-$m$ polynomial with power coefficients $c_i$, its Bernstein coefficients are $\sum_{i=0}^j c_i\binom ji/\binom mi$. Substituting the enclosures above gives the following entries to three decimals, each within $.001$ of the displayed value.
\begin{center}\small
\begin{tabular}{@{}lrrrrr@{}}\toprule
$q_a$ & 1 & 1.306 & .732 & .361 & \\
$q_b$ & 1 & .165 & .043 & .014 & \\
$q'_a q_b-q_a q'_b$ & 3.423 & 1.033 & .270 & .063 & .017\\\bottomrule
\end{tabular}
\end{center}
The basis is nonnegative and sums to one. The endpoint follows from $P_z(1)=z$. Also $P_a^{(4)}<0<P_b^{(4)}$ by the cubic coefficients.

\emph{Where a sign can change.}
Use the sign $\sigma(j+s)=(-1)^j\tau(s)$ from \eqref{ic:eq:Q} in even order. The sign of \eqref{ic:eq:comb} relative to $\sigma$ is that of $R(s)-k\rho^{-j}$. For $k\le1$ the signs agree almost everywhere, and \eqref{ic:eq:Q} proves optimality. For $k>1$ the initial input is negative and the absolute inputs decrease strictly, since their magnitudes are sums of two positive decreasing geometric sequences. Only the initial input can be saturated.

Let $J$ be the last index with $k\rho^{-J}>1$. On every earlier hold the sign is reversed throughout. On hold $J$ it is reversed up to $\eta$, where $R(\eta)=k\rho^{-J}\in(1,\rho]$. All later signs agree. For any compact spline variation from the same initial state the integral against $\sigma$ is zero by \eqref{ic:eq:Q}. The area derivative is therefore determined entirely by the reversed pieces. Differentiability follows as in \cref{ic:th:parity}. Put
\[
 I(t)=\int_0^t \tau(s)s^4\,ds
 =\begin{cases}t^5/5&t\le1/2,\\ (1/16-t^5)/5&t>1/2.\end{cases}
\]
The variation $B_4(\cdot-J)$ gives derivative $-2(-1)^J I(\eta)/24$. If $J>0$ or the first input is slack, both directions are allowed and $\eta=\zeta$. For $J=0$ at saturation the positive direction is allowed, so $I(\eta)\le0$, equivalently $\zeta\le\eta\le1$.

\emph{Testing the preceding hold.}
When $J>0$, varying by $B_4(\cdot-J+1)$ gives derivative
\[
 \frac{-2(-1)^{J-1}}{24}\left[I(1)-
 \int_0^\zeta\tau(s)\big((1+s)^4-5s^4\big)\,ds\right].
\]
Here $I(1)=-3/16$. The other integral equals $[2(3/2)^5-1-(1+\zeta)^5]/5>0$, since $\zeta<3/5$ and $I(\zeta)=0$. Hence $J\ge2$ is impossible. When $J=1$ the derivative is positive, requiring $u_0=-1$. This leaves exactly the stated possibilities.

\emph{Global comparison.}
Let $\delta y$ be the difference of any finite-area competitor and the candidate. Write $\delta u_i$ for the input differences. By \eqref{ic:eq:Q} the integral of $\sigma\delta y$ is zero. For $J=0$ the integral of $\operatorname{sgn}(y)\delta y$ is $-2I(\eta)\delta u_0/24$, nonnegative in every retained case. For $J=1$ subtract $\delta u_0 B_4$ from $\delta y$. The remainder vanishes on the first hold and is a multiple of $s^4$ on the second. Its integral against $\operatorname{sgn}(y)-\sigma$ vanishes because $I(\zeta)=0$. The removed term contributes the positive derivative above times $\delta u_0\ge0$. This proves optimality by the supporting inequality for absolute value. Equality forces the competitor to follow the same weak signs and hence vanish at each midpoint, since $\zeta>1/2$ and all retained motions change sign there. Those zeros fix every input. The slow component persists, ruling out finite attainment.
\end{proof}

\subsection{The two integrals and the cost of waiting}

\proofanchor{arg:ic:th:full}
\begin{proof}[Proof of Theorem~\ref{ic:th:full}]
All three problems use either exact areas or the cell sums on each hold. Denote the quantities used by $a_j$ and their sum by $A$, and use $V$ over the same horizon. In either case \eqref{ic:eq:inverse} gives $|u_j|\le768a_j$. The four-block comparison has effort $4m|x|/(2m^3)$, so the triangle inequality gives $P\le W+M_\lambda$ at a minimum and $A\le M_\lambda$. Here and below $P$ denotes the corresponding norm when applied to a prefix. Existence on the infinite horizon follows by taking a coordinatewise convergent subsequence in the input cube and passing to every fixed prefix. The two coordinates $W+A,\sqrt\lambda V$ are convex and nonnegative. At two minimizers they must agree, since otherwise the squared Euclidean norm at the midpoint motion is strictly smaller.

Let $R_j$ and $S_j$ be the remaining area and remaining effort at a minimizer. If $587a_j\le1$, cut the spline as in \cref{ic:lem:cut}. Its new tail has true area at most $101a_j$ and effort at most $(1759+718+185)a_j/3<888a_j$ when $a_j>0$, with both quantities zero for $a_j=0$. Mix the original and the cut input with a small fraction $\tau$ of the cut input. The mixed squared cost is bounded above by
\[
 (W+A+\tau(101a_j-R_j))^2+\lambda(V+\tau(888a_j-S_j))^2 .
\]
This bound is exact at $\tau=0$ and has nonnegative right derivative there. Since $A>0$ by the quarter inverse,
\[
 R_j+\beta S_j\le(101+888\beta)a_j,\qquad
 \beta=\frac{\lambda V}{W+A}\le768\lambda .
\]
For $587a_j>1$ simply use $R_j\le M_\lambda$. In all cases $R_j\le C_\lambda a_j$. Iteration gives exponential decay, including on minimizing prefixes.

At tick $N-1$ the cut adds at most $\sqrt{101^2+888^2\lambda}\,a_{N-1}$ to the norm computed up to that tick. In the cell problem the cost of restoring true areas on earlier holds is at most $174\Delta^2 M_\lambda$ by \cref{ic:cor:mesh}. If the cut condition fails, $\eta_{\lambda,N}\ge M_\lambda$ and the four-block motion suffices. This proves both estimates. The cell problem uses epigraph variables for the absolute signed integrals and controls. Its objective is increasing in their nonnegative sums, with effort variables dispensable at zero price.

Finally the minimizers form a nonempty closed convex set in $\ell^2$ by the prefix characterization and the effort bound. The two comparisons in the proof of \cref{ic:th:all} apply verbatim with the prefix norm, $P_*$ and $\eta_{\lambda,N}$. They give the claimed strong convergence.
\end{proof}

\proofanchor{arg:ic:cor:miace}
\begin{proof}[Proof of Corollary~\ref{ic:cor:miace}]
For $X>0$ apply the half-difference argument of Theorem~\ref{thm:blind} in the units of \eqref{ic:eq:units}. The initial contribution is exactly $wX$. Scaling the optimal motion by the signed ratio $x/X$ scales both integrals, including the waiting area, by $|x|/X$. Use \cref{ic:th:full} for the finite stops. For $X=0$ take zero input.
\end{proof}

\proofanchor{arg:ic:cor:trade}
\begin{proof}[Proof of Corollary~\ref{ic:cor:trade}]
For any feasible pair $(E,V)$, the same mixture argument as above gives
\[
 (W_i+E_i)(E-E_i)+\lambda V_i(V-V_i)\ge0 .
\]
Apply it to the opposite optimum and add. Completing the square gives the upper bounds. A smaller area with no greater effort would contradict optimality for $W_1$. If the areas agree, the efforts agree.

\begin{proofpic}{How much extra effort can a longer wait justify?}
{The radius bounds the extra effort and the diameter bounds the area saved. At $x=\lambda=1$ and waits $0$ and $2$, every optimal pair gives the same rounded point $(0.12,0.25)$ by Corollary~\ref{ic:cor:trade} and the bounds that follow it.}
\label{viz:o6314}\begin{tikzpicture}[x=1cm,y=1cm,scale=.90,font=\footnotesize,>=Stealth]
  \fill[sea!12] (0,0) arc[start angle=180,end angle=0,radius=3.04cm]--cycle;
  \draw[sea,very thick] (0,0) arc[start angle=180,end angle=0,radius=3.04cm];
  \draw[slate,->] (-.17,0)--(6.55,0) node[right] {$a$};
  \draw[slate,->] (0,-.15)--(0,3.43) node[above] {$b$};
  \draw[slate,dashed] (0,3.04)--(3.04,3.04)--(3.04,0);
  \draw[rust,densely dotted,thick] (.736,0)--(.736,1.505)--(0,1.505);
  \fill[rust] (.736,1.505) circle (2.1pt);
  \node[anchor=west,text=rust] at (.84,1.505) {$\Delta W=2$};
  \node[left,slate] at (0,3.04) {$1/2$};
  \foreach \t/\n in {0/0,3.04/{1/2},6.08/1}{\node[below,slate] at (\t,-.02) {$\n$};}
  \node[anchor=west,text=ink] at (7.7,3.08) {Area saved};
  \node[anchor=west,text=ink] at (11.18,3.08) {$a=-\Delta E/\Delta W$};
  \node[anchor=west,text=ink] at (7.7,2.36) {Effort added};
  \node[anchor=west,text=ink] at (11.18,2.36) {$b=\sqrt{\lambda}\,\Delta V/\Delta W$};
  \draw[slate!48] (7.8,1.98)--(14.65,1.98);
  \node[anchor=west,text=sea] at (7.7,1.42) {$(a-\tfrac12)^2+b^2\le\tfrac14,\quad b\ge0$};
  \node[anchor=west,text=rust] at (7.7,.58) {$x=\lambda=1,\quad (a,b)\simeq(0.12,0.25)$};
\end{tikzpicture}
\end{proofpic}

To certify the strict example, take any step function $\sigma$ as in \eqref{ic:eq:finitecert}, let $c_j=\int_0^N\sigma h_j$ and choose $\beta\ge0$. Every admissible input satisfies
\[
 E+\beta V\ge x\int_0^N\sigma-\sum_{j<N}(|c_j|-\beta)_+ =: F .
\]
Indeed minimize $c_j u_j+\beta|u_j|$ on the unit interval of signed commands. Cauchy--Schwarz gives the lower bound $L=(W+F)_+^2/(1+\beta^2/\lambda)$ on the squared cost. If a stopping motion has effort $v$ and a certified area upper bound $a$, set $U'=(W+a)^2+\lambda v^2$. The preceding variational inequality still holds when the trial area is increased to $a$. Expanding $U'$ therefore gives
\[
 (a-E_i)^2+\lambda(v-V_i)^2\le U'-L\qquad (W=W_i).
\]
In \code{Illustrated.Trade.figO5} the bounds from \code{effort.json} give $0.1202095\le a\le0.1218345$ and $0.246769\le b\le0.248394$ for every optimal pair in Figure~\ref{viz:o6314}.
\end{proof}

\proofanchor{arg:ic:p:price}
\begin{proof}[Proof of Proposition~\ref{ic:p:price}]
Take a late two-sided translated $B_n$ variation. Its area derivative vanishes by \eqref{ic:eq:stat}. Each input on its support is nonzero and the input signs alternate. Hence the derivative of $V$ is $\pm\sum_{k=0}^n\binom nk=\pm2^n$. Since $V>0$, one orientation strictly improves the squared objective.
\end{proof}

\section{Lean declarations and independent derivations}\label{app:lean-index}

Section~\ref{sec:verify} explains how to locate a result in the archive. Here we follow several proofs from the variables in the paper to those used in Lean. In the bilateral delay calculation of Appendix~\ref{sec:dual-realization}, the prehistory is arbitrary. The fast-clock estimate in Section~\ref{sec:two-rate-chain} includes both the initial state and the delay memory. Its constants may depend on the fixed delay. Three declarations in \code{PredictorsR7} illustrate why the choice of state matters. In Lemma~\ref{lem:common-root}, \code{fullRadius2_2} needs only spectral inclusion. In Corollary~\ref{thm:sensor-obstruction}, \code{unitRoot5_4} evaluates the full characteristic polynomial at one before cancellation. In Theorem~\ref{thm:five-phase-gain}, \code{physicalPersistenceH1} checks persistence for the two physical responses at the specified phase and frequency.

\subsection{The bounded controller and its checks}

The controller sees a record of readings. The proof also has access to the ages that generated that record. Keeping the two separate lets us ask whether a proposed command is determined by the observations available when it is issued. Lean represents motion by polynomials and truncated powers over the reals. The simulator uses rational data, and the comparison in Table~\ref{tab:same-data} is a separate exact calculation. In the table below, names beginning with \code{result_} belong to \code{PredictorsPaper}, and \code{Trial} abbreviates \code{Steer.Schedule.Trial}. For the predictor proofs see Section~\ref{app:formalization}.

\begin{center}
\small\renewcommand{\arraystretch}{1.23}
\begin{tabular}{@{}>{\raggedright\arraybackslash}p{.37\linewidth}>{\raggedright\arraybackslash}p{.59\linewidth}@{}}
\toprule
Step in the argument & Selected Lean declarations\\\midrule
Unique steering law & \code{Steer.steering}, \code{Steer.linear}\\
One observation window & \code{result_7_1}\\
Admission and exact rest & \code{result_7_2}, \code{Trial.settle}\\
Bounded and sublinear ages & \code{result_8_2}\\
Sharp rate and stability & \code{result_8_3}, \code{Trial.proposition8_4}\\
Information and braking limits & \code{result_9_1}, \code{result_9_2}, \code{result_9_3}\\
Two-window gain & \code{Trial.theorem10_1}, \code{Steer.Window.corollary10_2}\\
Peak time and optimal grid & \code{result_11_1}, \code{result_11_2}\\
Preassigned clocks & \code{result_11_4}, \code{result_11_5}\\
Velocity from stored readings & \code{result_11_6}\\\bottomrule
\end{tabular}
\end{center}

In Lemma~\ref{steer} the unknowns in the moment equations are the successive changes of command divided by $n!$, including the final return to zero. The coefficient of degree $n$ in the free polynomial vanishes. The corresponding moment equation makes the changes sum to zero. Pairwise distinct nodes suffice for uniqueness, and their increasing order gives the physical holds. Multiplying the partial sums by $n!$ recovers the unique vector of $n$ cancelling commands. Linearity then gives the steering law for every polynomial of degree below $n$.

Between switches the stage equations give the derivatives of the motion, and the pieces agree through order $n-1$ at each junction. The proof allows arbitrary earlier readings before the first qualified stage. For stability at small initial data it bounds those readings from the physical history at reset. Common ages on qualified windows give exact rest. For sublinear ages, \code{Steer.Schedule.sharpExample} realizes the limiting exponent with a single age function and a linear free trajectory. In the gain calculation the alternating errors must occur on the actual sampling grid. The continuous peak is then found by comparing endpoints and stationary values on each piece. These checks assume exact arithmetic. Rounding, implementation timing and finite register size require separate analysis.

\paragraph{The controller before and after admission.}
A lower bound based on indistinguishable histories requires two feasible motions. In \code{PredictorTiming.Echo}, prescribing two values on the affine continuation imposes the same constraints as prescribing a value and a slope. This gives a delayed echo on the sampling grid. The comparison for preassigned schedules relates the spacing of samples to the settling deadline. The controller with memory instead starts with the stored samples, reconstructs the feedback trajectory including its prehistory, and bounds the supremum of the continuous-time upper limits for each positive error level. An alternating record tests the estimate from below.

In Corollary~\ref{cor:deadline-scale} equality of records forces cancellation of moments. The sampling restriction supplies a second lower bound. For the upper bound we estimate the free Taylor polynomial and the forced motion under the input cap. One detail matters when taking the infimum over real deadlines. If the output vanishes from a point inside a hold onwards, polynomial identity forces it to vanish from the start of that hold. This is the step \code{Steer.Lower.roundsDown}.

For Corollary~\ref{cor:two-ticks}, \code{ClockRest.deadline} uses the ordered field laws and the least upper bound property for bounded increasing sequences. It allows a deadline anywhere within a hold. For rational $r$, \code{ClockRest.two_tests} reduces the least deadline to integer comparisons. The three examples are checked in \code{ClockTwo.examples}. In particular, at $r=23/20$ the braking bound is four holds and the minimum is six.

\subsection{From phase rows to measured data}
For Theorem~\ref{thm:measure-synthesis} the starting point in \code{PaperMeasure.lean} is a signed measure. Write $d\mu/K=w\,d\nu$, where $\nu=|\mu|/|K|$ and $w$ is the sign of the normalized measure. The identity $\int w\,d\nu=1$ fixes the row sum. Its absolute sum calls for a different estimate, since taking absolute values loses cancellation. The proof of \code{signed_limit} uses only the finiteness of $\nu$. For the density $1/(s\log^2 s)$ on $[e,\infty)$, the proof in \code{Logarithmic.lean} gives the tail $1/\log T$ for $T\ge e$ and shows that every positive moment diverges. Nevertheless the density is nonnegative, so the absolute sum already equals $1/2$ for every setting.

An impulse measure can hide an unstable mode. The proof of \code{switching_internal} therefore starts again from the semigroup realization. It follows the state between successive samples, including the recent history and the four controller registers. For a constant age, \code{fixed_phase_tuning} uses the frequency estimate and an analytic inverse. This last step relies on the same row being used at every update.

A physical reading fixes both the frame and the phase of a return row. The proof of \code{PredictorsR8.paper3_7} combines the positive recurrence for the command row with bounds for the signed phase rows. Given an exponentially decaying open realization and the row bound, the closed loop has a common decay rate for every allowed sequence of ages. The same calculation controls the noise between sampling instants. For the converse, a positive real zero imposes a constraint on the causal convolution. Together with the tracking sums it produces a periodic error that rules out attainment even at zero delay. The declarations \code{paper3_7_infimum} and \code{paper3_7_zero} distinguish the infimum over controllers from its attainment.

For Theorem~\ref{thm:gain-exact}, \code{R8Chain.paper5_2_grid} and \code{R8Chain.paper5_2_transport} connect the physical matrices to the two sampling schedules. The weak frequency inequality determines the candidate ray of gains. At its algebraic boundary the powers of the contact point decide whether a delay produces resonance. The analytic reduction in the paper uses the Bernoulli factorization and variance of \citet[Theorem~5.3 and Remark~A.2]{Janson2013} and the phase comparison of \citet[Theorem~2.1]{Plonka}. For the large-order correction, multiplication by a complex exponential restores periodicity. The endpoint and derivative identities then give the Fourier coefficients, and absolute summability gives pointwise inversion. The uniform estimates at the selected phases give the normalized limits $\cosh 2$ for continuous transport and $\sinh 2$ for even $n$ with $m=1$.

\paragraph{Two implementations from measured data.}
Theorem~\ref{thm:anchor} asserts existence. The witness in \code{theorem11_7_physical} uses a different grid-aligned clock from the example in the proof. Its time unit is $32nH$ and its position unit is $Q(32nH)^n$. The formal construction places both sets of samples on the grid, uses $3n$ real cells and converts the gain, convergence and deadline estimates back to physical units. Both constructions allow arbitrary readings on earlier unqualified blocks.

For Theorem~\ref{thm:joint}, the order fixes the constant $C$ before $H,K,U$ are chosen. The law in \code{UnitReset.Joint.Clocked.Cycle.joint} uses at most $4n$ persistent real registers. The asymptotic gain bound allows changing ages and measurement errors. The linear deadline assumes exact measurements and one constant delay throughout the experiment. Even with zero delay the plant output at a tick depends only on earlier commands. This gives a unique execution. To study an interruption we continue a second execution with the next restart suppressed. The commands agree before the restart and the outputs agree through it. Thus the local equations and flags for every reached episode can be read from the physical grid. The two memory layouts give the same replies on each observation stream.

Every tolerance strictly above $\ep$ eventually bounds the output error. A constant signal hidden by a constant bias attains the limiting bound. The proof allows every initial jet and the least admissible $R_0$. After the output and command reach permanent rest, the earlier motion must still clear the sensor window. Derivatives at switches are right derivatives.

\subsection{The adaptive law and MIACE}
The returning probe has two tasks. Its first excursion must be detectable, and its last hold must permit accurate inversion. The declaration \code{result_11_9} compares the two integrals and the detectable probes. In the namespace \code{UnitReset.Joint.Clocked.Cycle}, \code{soft} gives the reset stability assertion of Theorem~\ref{thm:soft}. Here \code{Epoch.record} derives the interpolation data from the same execution. The estimate in \code{corollary11_11} uses only readings already received. With exact readings and a constant delay, a nonzero reading triggers eventual exact recovery. A delay common to the specified observation window admits an error bound obtained by carrying the raw measurement error through interpolation and inversion. The midpoint lower bound assumes independent residuals. Errors in a single interpolation fit can be correlated. The finite checks \code{Probes.read_56} and \code{Probes.noise_64} cover the 56 readout tests and the 64 noise tests, respectively.

\paragraph{The complete transient.}
The cost of an interrupted trial includes the part of its last hold that was actually applied. The proof therefore follows the two banks of commands and the credit test up to each cut. It converts the common allowance into a bound for the input integral and joins the correcting motions to restore the state. An early cut can change later readings and hence the coarse decisions, even when the release time is unchanged. For Theorem~\ref{thm:total}, \code{result_11_13} combines the scalar case with the construction for $n\ge2$. Both interruption conventions give the same estimates for the actual input and position. Exactness is needed only at sampling instants. The silent case is included.

Two endpoint experiments give the explicit lower coefficient. When a delay bound is announced, one law suffices for the upper estimate. Each individual trajectory has finite cost, yet the costs of a competing law may have infinite supremum. The minimax comparison therefore uses the extended reals and includes the hidden parameters in the supremum. For an unannounced bound, \code{result_11_14} compares a common initial segment at different scales. In the blind interval, \code{BlindInterval.minimax} relates the normalized convolution to the physical held trajectory. For Theorem~\ref{thm:repair}, \code{result_11_17} joins the cancelling inputs to an arbitrary prefix and gives attainment and the two error estimates. The observed cells provide the dual lower bound.

\paragraph{The double integrator.}
The monotone problem reduces to a finite list of clipped quadratic minima. To compare with signed motions in Theorem~\ref{thm:strip}, one can separate over all horizons at once on finitely supported variations. An argument by extension to $L^2$ and Hilbert space duality gives a measurable density of modulus at most one on each unit interval. The independent proof in Lean uses only the three moments of this density seen by the quadratic kernel.

For \eqref{eq:strip} the file \code{R8Integral.lean} uses the Daniell construction of the Lebesgue integral. A majorant starts with a signed Riemann integrable function and adds nonnegative Riemann integrable terms. At each point some finite partial sum dominates the integrand. The index may depend on the point. Applying the upper test to both signs determines the integral. The proof of \code{lebesgueGauge} assigns a separate mesh to each term, with a geometric error budget. At a tag only finitely many meshes are needed. Completing the remaining subintervals for each nonnegative term bounds the tagged sum.

For necessity, \code{R8Density.lean} realizes the three moments on each unit interval by a mixture of two sign functions with finitely many jumps. Joining the intervals gives a single Borel multiplier. For sufficiency, the moment inequalities follow directly from the integrals and the pointwise bound, so no change of representative is required. In \code{R8Strip.lean} the unit sums carry a factor of $18$ and the kernel a factor of two. Dividing by $36$ gives \eqref{eq:strip} at the article index $j$, represented internally by $j-1$. The equivalence concerns this integral test and applies to both least widths in Theorem~\ref{thm:shortlist}.

In \code{MeshConverges.lean}, \code{Grid.both} gives attainment for the two finite programs and the gap bound $7000/L$ for even $L\ge7000$. Lean calls this mesh horizon $N$. The separate profile index takes the values $5,6$ for $\sigma_6,\sigma_9$, respectively. The rational enclosures of width $10^{-26}$ in Section~\ref{sec:all-ex} use a separate finite certificate with 25 coefficients for the lower bound and a constant continuation for the upper bound. The finite-union assertion for the admissible weights is in \code{theorem11_23_physical}.

\paragraph{Finite and infinite optimal motions.}
The signed extension proves compactness, exact repair and equality with the finite infimum. For Theorem~\ref{thm:relax}, \code{PredictorsR7.area11_24} derives both effort estimates and absolute summability of the velocity knots from finite error area and the motion equations. The reversal criterion then applies to every minimizing sequence. The local sign bound, \eqref{eq:spline-bound} and geometric decay give \eqref{eq:stop-limit}. In Theorem~\ref{thm:tail-price}, \code{PredictorsR6.reversals11_25} combines the decay estimate with a local three-slot variation to verify both alternatives from slot $M+40$. At $x=4c$, \code{theorem11_28_all_cap} gives the seven-hold optimum and uniqueness throughout the open gap, including among relaxed minimizers.

Passing from the clipped equations to a physical motion requires summability, exact area and effort, and a dual comparison on the infinite grid. The equality case gives uniqueness. Inverting the weight map then identifies the threshold in \code{result_11_26} and the reversal intervals in \code{result_11_27}. The two-price estimate controls the remainder on the right at $1/12$. At interior prices the derivative of the optimal linear value is $V_\beta$. The same comparison gives both the leading term and the spacing of the effort weights.

The declarations \code{thresholdDigits} and \code{oneWaitDigits} enclose $\kappa$, $K(1/12)$, $\lambda_*(0)$ and $\lambda_*(1)$ by rationals. The two threshold intervals lie on opposite sides of $1/20$. The seven rows in Section~\ref{sec:signed-num} specify the price exactly. Rounding the corresponding weight can move it across the transition. For the four waiting costs at $\lambda=3$ in Section~\ref{sec:all-ex}, \code{FourCapWait.lean} proves why only the first and last monotone optima remain globally optimal. The crossing at $x=5$ in Section~\ref{sec:whole-numeric} improves strictly on the monotone optimum. At $x=80$, $c=1$, Appendix~\ref{detail:twenty} compares the one-reversal motion with all finite horizons in the stated weight range.

\paragraph{Counting and comparison.}
For Theorem~\ref{thm:arc-count} the text cites \citet{Kovalenko2020}. Lean proves the needed second-order case independently. The proof balances the cells in cumulative mass coordinates, constructs their contacts on the half-line and compares the spline with every bounded competitor having at most the prescribed number of knots. The declaration \code{arcCountPhysical} uses the paper's index $j$ and gives strict interlacing and both length laws. With finite length and $g(0)=1$, matching the whole limiting profile singles out $g_\circ$. The declaration \code{fourPassagesPhysical} compares the four expansions. The summed defects and endpoint terms determine the adjacent spacings and eventual order. For the first change of order, \code{PassageAngle.finiteCrossing} gives $M_j<K_j$ for $1\le j\le99$ and $K_j<M_j$ for $100\le j\le174$. The proof uses the same rational separator on both sides of the crossing. Bounds for the exponential remainder reduce the signs of the residuals to integer comparisons.

\subsection{Independent checks in Lean~4.19}

At what point in the proof of Theorem~\ref{imposs} do we commit ourselves to one velocity? In \code{TenJitter.lean}, the common record is chosen before taking the intersection of the velocity intervals. Only then are the emission times selected. The declaration \code{theorem9_4} in \code{TenJitterPlant.lean} applies this construction to the truncated powers of the held input for every order $n\ge2$. The results \code{delayLower} and \code{noiseLower} use the same causal regulator model for Proposition~\ref{limits}.

The proof in \code{PassageAngle.roundedRows} verifies all 24 rounded entries of Section~\ref{sec:pass-ex}. In \code{PassageAngle.Sharp}, \code{strictRise}, \code{sharpUpper} and \code{sharpLimit} prove the assertions on $j^2\delta_j$ in Corollary~\ref{cor:flow-finite}. The file \code{TenUpper.lean} gives the sharp denominator shift. The declarations \code{extremum}, \code{strengthened} and \code{uniqueness} establish the strict separation, the bound and its equality case.

Why do we need the constant after the logarithm in \eqref{eq:shift}? If a bounded remainder alternated between two values, it would affect the limit of the spacing. The proof in \code{TenShifts.lean} uses two corrected times. Write $p=4S_j$, $F(z)=p+2z^2$ and $T(z)=\int_0^z du/F(u)$. For the two discrete rows they are
\[
 W_D=T+\tfrac12\log(F/p),\qquad
 W_M=T+\tfrac16\{\log(F/p)+p/F\}.
\]
In the second formula the rational term accounts for the preceding deficit in the cubic equation. For either corrected time the error in a step from $d$ to $a$ is bounded in absolute value by a constant times $a-d$. Thus we can retain a fixed number of steps at the exit, take the limit there and make the sum of the discarded errors arbitrarily small. For the spline the discarded excess after $r$ intervals is bounded by a constant times $1/(r+1)$ in \code{splineSeries}. The declaration \code{profiles} in \code{TenMatched.lean} proves the three limits in \eqref{eq:matched}.

In \code{TenFour.lean}, \code{corollary11_31} gives the four expansions, both separations, the adjacent spacings and the eventual order. For the flow we can go two powers further. Substitution of $j^2\delta_j\to\pi^2/96$ in $O_j=C_*/(j+1/2-\delta_j)^2$ gives
\[
 O_j=C_*\left\{\frac1{j^2}-\frac1{j^3}+\frac{3}{4j^4}
          +\frac{\pi^2/48-1/2}{j^5}\right\}+o(j^{-5}).
\]
The proof in \code{flowFifth} uses an exact polynomial identity after clearing the denominator. This is also a check against the classical root expansion cited in Theorem~\ref{thm:four-passages}.

For the bounded controller we can start at the polynomial recurrence of Section~\ref{sec:law}. The proof of \code{eventuallyAdmitted} allows the earlier readings to be arbitrary. After permanent admission, \code{linearResponse} expresses the position throughout a block in terms of just two error vectors. To see that the upper bound is attained, one must exhibit a run of the same controller. In \code{theorem10_1} the run starts at rest with zero delay and alternates the two sign vectors of a maximizing row. For two integrators \code{corollary10_2} checks the value $369/19$ at $8+4/19$ and the bound at every other phase. The declaration \code{exactPhysical} returns to the physical sampling grid. For the variable nodes of Theorem~\ref{timingpeak}, \code{physical11_1} constructs the trajectory from the initial state, history, sample ages and errors. The sharp envelope uses two consecutive admitted stages. In Theorem~\ref{memory}, \code{theorem11_6_physical} bounds the supremum of the continuous-time limit superiors under the same controller for every permitted input stream.

For Theorem~\ref{thm:blind}, \code{BlindInterval.blind} works at each prescribed cost bound. This avoids assuming that an infimum is attained. In \code{TenDistributionComplete.lean} the construction of the contact partition starts from the continuous positive nonincreasing weight and its finite moment. The proof gives the finite and infinite length laws. In the independent development, \code{arcCountPhysical} and \code{freeOptimal} construct an alternating spline and prove that it attains the minimum over bounded competitors with at most $j-1$ knots. The contact equations identify the partition in Theorem~\ref{thm:arc-count}.

In \code{PriceTheorem.lean} the declaration \code{theorem12_1} proves Theorem~\ref{prop:finite-prices} for all positive indices. It combines the comparisons through $1024$ with a proof for every larger index. The transition between successive contacts is constructed in \code{physicalCrossings}. It uses the derivative of the actual phases, the discrete minimum principle and a bound on the increment of the logarithmic correction. For the spline, \code{jointSeparator} compares the prices through $174$. The proof of the shifted bound in \code{shiftedAll} uses an explicit trial partition.

The proof of \eqref{eq:phase-clock} in \code{PriceNineLimitWeight.lean} takes a shorter route to the leading term. With $T(b,X)=\int_0^X(b+t^2)^{-1}\,dt$ the result \code{contactTime} gives
\[
 \left|T(8U_j,2j)-1\right|\le 12\varepsilon+\frac{36}{j\varepsilon}\qquad(\varepsilon>0).
\]
Indeed, put $x=a-d$ in the contact equation of Corollary~\ref{cor:levels} and $F(d)=4M_j+2d^2$. The cubic equation gives $x\le(1+24a)F(d)$, $F(a)\le(1+5a)x$ and $a^2\le3x$. Thus the increment of $jT(8U_j,2jz)$ from $z=d$ to $z=a$ differs from one by at most $24a\le12\varepsilon+36x/\varepsilon$. The increments telescope and the $x$ sum to one. Taking $\varepsilon=j^{-1/2}$ and comparing with fixed values of $b$ on either side of $\pi^2/4$ gives the price limit. The result \code{phaseClock} then applies the right derivative to obtain the weight limit.

\subsection{Optimal motion of integrator chains}
The chain proofs use Lean~4.33.1 over a complete linearly ordered field, with unit hold and input bound as in \eqref{ic:eq:units}. The modules \code{IntegralTriple}, \code{IntegralGeneral}, \code{IntegralFourth} and \code{IntegralImproper} take the area from variation of a polynomial primitive to tagged Riemann sums and the improper integral at arbitrary real end times.

For chains of any order, \code{finite_repair} constructs a bounded stop. The phase test \code{phase_criterion} includes necessity, uniqueness and exclusion of finite stops. The fourth-order classification is \code{two_stable_modes}. For the triple integrator, \code{result_13_5} and \code{result_16_1} construct minimizers at zero and arbitrary effort price, respectively. Both \code{mesh_duality} and \code{finite_rational_stop} eliminate input coordinates. The former retains a supporting signed test, the latter produces rational bounds and a rational stop.

In \code{exact_from_rest} the position vanishes at every tick from the third onwards. The proof of \code{continuation_cost} constructs the neighboring family and its cost expansion directly from the crossing sequence. This gives a guaranteed radius without assuming it is maximal. The proofs of \code{sensor_area_physical} and \code{sensor_minimax} allow arbitrary prehistory.

To see how a cost bound locates the optimal motion, compare the two rows after Corollary~\ref{ic:cor:trade}. The rational trials give upper bounds. The lower estimate used in \code{strict_totals} confines the area and effort of every optimum to the displayed intervals, even if the optimizer never stops. The sensitivity estimate is \code{result_16_3}. The proof of \code{excludes_geometric_tail} uses a directional variation of the specified mode.

\section*{Reproducibility and declarations}\label{reader:repro}
\addcontentsline{toc}{section}{Reproducibility and declarations}
\noindent The \leanlink{Lean archive} includes the paper, the proof index \code{Statements.md} and the record of a clean build in \code{FreshBuild.json}. The build started with no compiled project files. Lean~4.19.0 checked 2,328 modules and Lean~4.33.1 checked 322 in a separate environment. The 2,650 modules include 35 for the individual statements and diagrams. The counts exclude the toolchains and external libraries. The axiom reports allow only \code{propext}, \code{Classical.choice} and \code{Quot.sound}.

\Needspace{5\baselineskip}To repeat the build, install the dependencies listed in \code{README.md} and run \code{python3 -B -X utf8 rebuild93.py} from the archive root. To check the saved evidence, run \code{python3 -B Lean/validate.py} and \code{python3 -B check_additions.py}. The \maplink{interactive map and numerical laboratory} link the results to the experiments.

Latchezar P. Tomov is the sole author and declares no competing interests or specific funding for this study. OpenAI ChatGPT/Codex assisted with literature searches, drafting, mathematical derivations, software and verification. The author directed the successive derivations and experiments, starting from his work of 2007. The author is responsible for the arguments, sources and final manuscript.
\begingroup
\small\linespread{0.93}\selectfont
\setlength{\bibsep}{0.02em}
\renewcommand{\bibsection}{\section*{References}\addcontentsline{toc}{section}{References}}

\endgroup
\end{document}